\documentclass[11pt,reqno]{amsart}

\usepackage[a4paper,top=30mm,bottom=25mm,left=30mm,right=30mm,headsep=7mm]{geometry}
\usepackage[english]{babel}

\usepackage{amssymb,mathtools,mathrsfs,esint}
\mathtoolsset{showonlyrefs}
\numberwithin{equation}{section}
\usepackage[shortlabels]{enumitem}
\usepackage{graphicx}
\usepackage{mathalpha}
\ifPDFTeX
  \usepackage[utf8]{inputenc}
\fi
\usepackage[babel]{microtype}
\normalsize
\linespacing=\baselineskip
\allowdisplaybreaks[2]

\usepackage[dvipsnames]{xcolor}
\usepackage[breaklinks=true,pagebackref=true,hypertexnames=false]{hyperref}
\definecolor{paperlink}{RGB}{16,120,255}
\hypersetup{
  colorlinks=true,
  bookmarksdepth=2,
  pdfpagemode=UseNone,
  citecolor=paperlink,
  linkcolor=paperlink,
  urlcolor=paperlink,
  pdfstartview=FitH,
  pdftitle={The Entropic Repulsion Height of the 2D Harmonic Crystal above a Hard Wall}
}

\makeatletter
\def\@settitle{%
  \begin{center}%
    \uppercasenonmath\@title
    \Large\@title
  \end{center}}

\def\@setauthors{%
  \vskip21pt plus6pt minus3pt
  \andify\authors
  \begin{center}%
    {\tiny BY\par}\medskip
    {\normalsize\scshape\authors\par}%
  \end{center}}

\def\@setaddresses{%
  \par\bigskip\noindent
  \begin{minipage}{\linewidth}
    \centering\footnotesize\scshape
    \colorlet{paperlink}{blue!55!black}\urlstyle{same}%
    \def\address##1##2{##1\\##2}%
    \def\email##1##2{\\E-mail: \textnormal{\color{paperlink}\nolinkurl{##2}}}%
    \def\urladdr##1##2{\\URL: \textnormal{\url{##2}}}%
    \@tempcnta=0
    \def\author##1{%
      \end{tabular}%
      \advance\@tempcnta by 1
      \ifodd\@tempcnta\hfill\else\par\medskip\fi
      \begin{tabular}[t]{@{}l@{}}}%
    \begin{tabular}[t]{@{}l@{}}\addresses\end{tabular}%
  \end{minipage}\par}

\renewenvironment{abstract}{%
  \global\setbox\abstractbox=\vtop\bgroup
  \vskip10pt
  {\normalfont\normalsize\contentsnamefont\centering\abstractname\par}%
  \Small
  \list{}{%
    \leftmargin3pc
    \rightmargin3pc
    \labelwidth0pt
    \listparindent\normalparindent
    \itemindent0pt
    \parsep0pt plus1pt
    
  }%
  \item[]
}{%
  \vspace*{-10pt}
  \endlist\egroup
}

\newbox\aiusagebox
\newenvironment{aiusage}{%
  \global\setbox\aiusagebox=\vtop\bgroup
  \normalfont\Small
  \list{}{%
    \leftmargin3pc
    \rightmargin3pc
    \topsep0pt
    \partopsep0pt
    \parsep0pt
    \itemsep0pt
    \listparindent0pt
    \itemindent0pt
  }%
  \item[]%
  \nobreak\vspace{4pt}%
  {\normalfont\normalsize\contentsnamefont\centering AI usage\par}%
  \nobreak\vspace{2pt}%
  \noindent\ignorespaces
}{%
  \par\endlist\egroup
}

\let\@secnumfont\@empty
\def\section{\@startsection{section}{1}{0pt}%
  {20pt plus4pt minus4pt}
  {.5\linespacing}
  {\normalfont\bfseries}}
\def\subsection{\@startsection{subsection}{2}{0pt}%
  {.5\linespacing plus.7\linespacing}
  {-.5em}
  {\normalfont\scshape}}
\def\subsubsection{\@startsection{subsubsection}{3}{0pt}%
  {.5\linespacing plus.7\linespacing}
  {-.5em}
  {\normalfont\itshape}}
\let\@afterindenttrue\@afterindentfalse
\@afterindentfalse
\def\paragraph{\@startsection{paragraph}{4}{0pt}%
  {.5\linespacing plus.7\linespacing}%
  {-.5em}%
  {\normalfont\fontseries{sb}\selectfont}}

\renewenvironment{proof}[1][\proofname]{%
  \par
  \pushQED{\qed}%
  \normalfont
  \topsep6pt plus6pt\relax
  \trivlist
  \item[\hskip\labelsep\slshape #1\@addpunct{.}]%
  \ignorespaces
}{%
  \popQED
  \endtrivlist
  \@endpefalse
}
\DeclareRobustCommand{\qed}{%
  \leavevmode\unskip\penalty9999\hbox{}\nobreak
  \ifmmode
    \makebox[0pt][l]{\qquad\hbox{\qedsymbol}}%
  \else
    \qquad\hbox{\qedsymbol}%
  \fi
}
\renewcommand{\qedsymbol}{\rule[.47pt]{4pt}{6pt}}
\makeatother

\newcounter{namedconstant}

\makeatletter
\AtBeginDocument{\let\cst@label\label}
\newcommand{\Cst@new}[1]{%
  \begingroup
  \let\Cst@savedhref\@currentHref
  \refstepcounter{namedconstant}%
  \ifmeasuring@\else
    \def\cst@key{#1}%
    \ifx\cst@key\@empty\else
      \cst@label{const:#1}%
    \fi
  \fi
  \ensuremath{C_{\thenamedconstant}}%
  \global\let\@currentHref\Cst@savedhref
  \endgroup
}
\newcommand{\Cst}{%
  \@ifnextchar\bgroup{\Cst@new}{\Cst@new{}}%
}
\makeatother

\newcommand{\Cget}[1]{%
  \ensuremath{C_{\ref{const:#1}}}%
}

\newcounter{namedsmallconstant}

\makeatletter
\newcommand{\cst@new}[1]{%
  \begingroup
  \let\cst@savedhref\@currentHref
  \refstepcounter{namedsmallconstant}%
  \ifmeasuring@\else
    \def\cst@key{#1}%
    \ifx\cst@key\@empty\else
      \cst@label{smallconst:#1}%
    \fi
  \fi
  \ensuremath{c_{\thenamedsmallconstant}}%
  \global\let\@currentHref\cst@savedhref
  \endgroup
}
\newcommand{\cst}{%
  \@ifnextchar\bgroup{\cst@new}{\cst@new{}}%
}
\makeatother

\newcommand{\cget}[1]{%
  \ensuremath{c_{\ref{smallconst:#1}}}%
}

\newtheoremstyle{plain}
  {.5\linespacing}{.5\linespacing}
  {\itshape}{1em}{\scshape}{.}{.5em}
  {\thmname{#1}\thmnumber{ #2}\thmnote{\normalfont{} (#3)}}
\theoremstyle{plain}
\newtheorem{theorem}{Theorem}[section]
\newtheorem*{theorem*}{Theorem}
\newtheorem{proposition}[theorem]{Proposition}
\newtheorem*{proposition*}{Proposition}
\newtheorem{lemma}[theorem]{Lemma}
\newtheorem*{lemma*}{Lemma}
\newtheorem{corollary}[theorem]{Corollary}

\newtheoremstyle{definition}
  {.5\linespacing}{.5\linespacing}
  {\upshape}{1em}{\scshape}{.}{.5em}
  {\thmname{#1}\thmnumber{ #2}\thmnote{\normalfont{} (#3)}}
\theoremstyle{definition}
\newtheorem{definition}[theorem]{Definition}

\newtheoremstyle{remark}
  {.5\linespacing}{.5\linespacing}
  {\upshape}{1em}{\scshape}{.}{.5em}
  {\thmname{#1}\thmnumber{ #2}\thmnote{\normalfont{} (#3)}}
\theoremstyle{remark}
\newtheorem{remark}[theorem]{Remark}
\newtheorem*{remark*}{Remark}

\def\Z{\mathbb{Z}}
\def\R{\mathbb{R}}

\def\E{\mathbb{E}}
\def\P{\mathbb{P}}

\def\Var{\mathbb{V}\mathrm{ar}}

\DeclareMathOperator*{\argmin}{arg\,min}
\renewcommand{\Cap}{\operatorname{Cap}}
\newcommand{\dist}{\operatorname{dist}}
\newcommand{\diam}{\operatorname{diam}}

\newcommand{\ind}[1]{\mathbf{1}_{\{ #1 \}}}
\newcommand*{\dif}{\ensuremath{\mathop{}\!\mathrm{d}}}

\renewcommand{\hat}[1]{\widehat{#1}}

\newcommand{\inrad}{\operatorname{inrad}}

\colorlet{DarkGreen}{ForestGreen!50!black}

\title[Entropic Repulsion for the 2D Harmonic Crystal]{Entropic Repulsion for the 2D Harmonic Crystal:\\
Sharp Asymptotics for the Repulsion Height}

\newcommand{\Technion}{Technion -- Israel Institute of Technology}

\author{Maximilian Fels}
\address[Maximilian Fels]{University of Cologne\\ K\"{o}ln, Germany}

\author{Oren Louidor}
\address[Oren Louidor]{\Technion \\ Haifa, Israel}

\author{Heng Ma}
\address[Heng Ma]{\Technion \\Haifa, Israel}

{\def\and{, }\hypersetup{pdfauthor={\authors}}}
\date{\today}

\begin{document}

\begin{abstract}
We study entropic repulsion for the two dimensional discrete Gaussian free field on a planar domain, subject to the condition that it stays positive in the bulk. 
We show that the repulsion height, represented by the conditional mean
of the field in the bulk, matches the typical depth of its
unconstrained minimum, up to a constant from above and the log-star of the domain volume from below.
Along the way we obtain sharp asymptotics for the right tail of the minimum of the field, over subsets of vertices which are at least any prescribed distance away from the boundary of the domain.   
The latter improve upon and interpolate between known asymptotics for the right tail of the centered minimum and capture the transition from double-exponential decay in the full domain to Gaussian decay in the bulk. 
\end{abstract}

\setcounter{tocdepth}{2}

\begin{aiusage}
We used large language models (LLMs) to 
search literature, write latex code, articulate sentences, generate figures and proofread the manuscript, during which some suggestions for simplifications were followed. {\bf All arguments and ideas are ours}, except for the routine proofs of
Lemmas~\ref{lem:discrete-continuous-distance},
\ref{lem:cap-convergence} and~\ref{lem:dudley}, which were left for the LLM to devise, and can be found in the appendix.
\end{aiusage}

\maketitle

\begingroup
\setlength{\intextsep}{0pt}
\begin{figure}[!htbp]
  \centering
  \includegraphics[width=\linewidth]{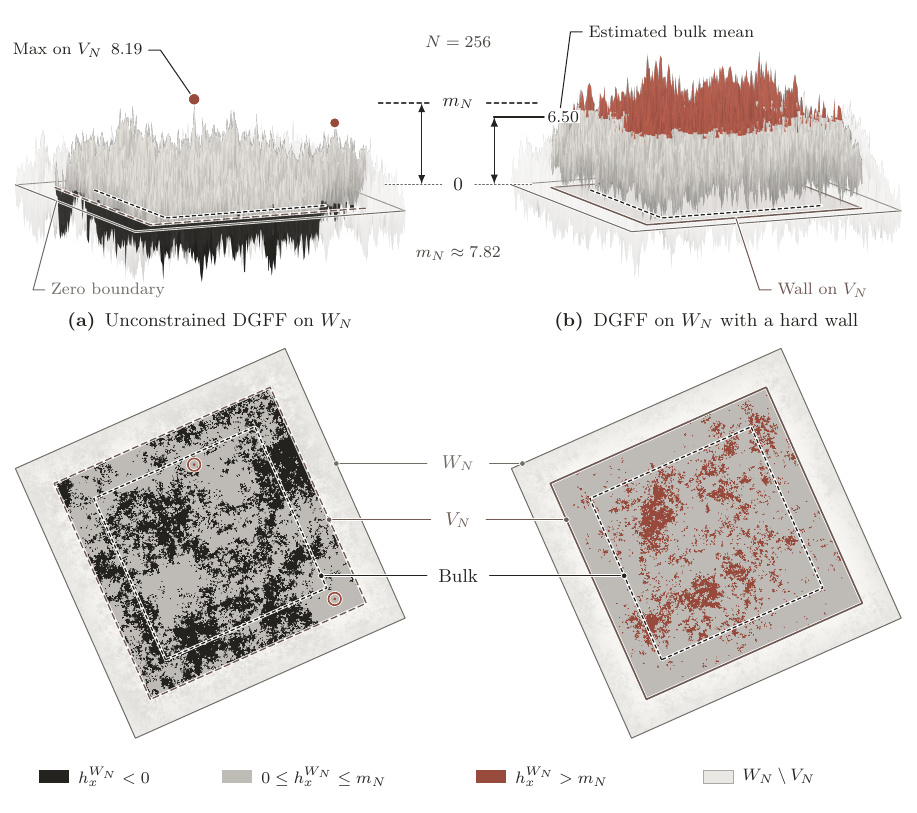}
\end{figure}
\clearpage
\endgroup

\begingroup
\let\leftmark\empty 
\tableofcontents
\removelastskip
\ifvoid\aiusagebox\else
  \vskip10pt
  \box\aiusagebox
\fi
\newpage
\endgroup

\section{Introduction and main results}
\subsection{Setup and main results}
\label{sec:setup}

For $D\subset\Z^2$, the discrete Gaussian free field (DGFF) on $D$ with zero boundary conditions is the centred Gaussian field $h^D=(h^D_x:x\in\Z^2)$ with covariance
\begin{equation}\label{eq:intro-green}
 \E \bigl[  h^{D}_x h^{D}_y \bigr]   = G_{D}(x,y) \quad  \text{ for } x, y  \in  \mathbb{Z}^2 , 
\end{equation}
and $h^D\equiv0$ on $D^c\coloneq\Z^2\setminus D$, where $G_D$ is the Green function of simple random walk on $\Z^2$ killed upon exiting $D$. For a  domain $\mathsf{D}$, which is a non-empty, bounded  connected open subset of $\R^2$, we write   
write $D_N\coloneq N\mathsf D\cap\Z^2$ for the lattice approximation of $\mathsf D$ at scale~$N$.

  Let $\mathsf V \Subset \mathsf W$ be domains with $\mathsf V$ compactly contained in $\mathsf W$.  We study the DGFF $h^{W_N}$ conditioned on the \emph{hard wall event}
\begin{equation}
\Omega^{W_N}_{V_N,+}\coloneq\bigl\{h^{W_N}_x\ge0\text{ for all }x\in V_N\bigr\}\,.
\end{equation}
Viewing $h^{W_N}$ as a random interface, $\Omega^{W_N}_{V_N,+}$ requires this interface to stay above a hard wall (at height zero) on the macroscopic region~$V_N$. 
In $V_N$,  the unconstrained interface typically dips below zero by an amount of order $\log N$.
The hard wall favors an upward shift of the interface over $V_N$. Raising the interface costs \emph{energy}, but yields an \emph{entropic} gain by allowing a wider range of downward fluctuations without crossing the wall. 
 The upward shift resulting from this energy-entropy competition is
known as \emph{entropic repulsion}~\cite{LM87,Velenik06}.
 
We quantify this shift by studying the conditional mean height in the bulk
of~$V_N$, namely for $x\in V_N^\delta$, where $V_N^\delta\equiv(\mathsf V^\delta)_N$ and, for $\delta>0$,
\[
\mathsf V^\delta\coloneq
\bigl\{u\in\mathsf V:\dist(u,\mathsf V^c)\ge\delta\bigr\}\,.
\] 
Henceforth, we also set for $N \ge 1$,
\begin{equation}\label{eq:center_max}
	m_N :=   2\sqrt{g}    \log N  - \frac{3}{4} \sqrt{g} \log (\log (N \vee e) ) \quad \text{ and }    \quad g: = \frac{2}{\pi}.
\end{equation}
We recall that the log-star function is defined as
$
\log^{\star} (N) = \min\{\, k \ge 0 : \log^{(k)} N \le 1 \,\}$, 
where $\log^{(k)}$ denotes the logarithm iterated $k$ times,
i.e.,  $\log^{(k)} N = \log (\log^{(k-1)} N )$.

\begin{theorem}
    \label{thm:Repulsion-height} 
Let $\mathsf V\Subset\mathsf W$ be domains, meaning that the closure
of $\mathsf V$ is contained in $\mathsf W$.
Then given any $\delta>0$, there exists a large constant $C>0$  such that for all sufficiently large $N$, 
  \begin{equation}
m_N - C \log^{\star}(N)  \le  \E \bigl[  h^{ W_{N} }_x  \,\bigm|\,  \Omega^{W_N}_{ V_{N} ,+}  \bigr]  \le m_N + C \quad  \text{ for all } x \in V^{\delta}_N . 
  \end{equation} 
 In particular, we have,  uniformly in $x\in V^{\delta}_N $, 
 \begin{equation}
  \lim_{N \to \infty} \frac{2 \sqrt{g} \log N -  \E \bigl[  h^{ W_{N} }_x  \bigm| \Omega^{W_N}_{ V_{N} ,+}  \bigr]  }{ \log\log N }  =   \frac{3}{4} \sqrt{g} \, . 
 \end{equation}
\end{theorem}


It is by now well known~\cite{BZ12,BDZ16} that the minimum of the unconstrained field is tight around $-m_N$. As such, Theorem~\ref{thm:Repulsion-height} shows that under the hard wall constraint the field lifts to the height of its unconstrained minimum, up to (and including) second order. %
Combining Theorem~\ref{thm:Repulsion-height}, and its proof, with
the Brascamp--Lieb inequality gives the following corollary.

\begin{corollary}\label{cor:mean height}
Let $\mathsf V\Subset\mathsf W$ be domains and assume that $\mathsf V$
is Lipschitz. There exist constants $c,C>0$, depending only on
$\mathsf V$ and $\mathsf W$, such that for all sufficiently large $N$
and all $t\ge0$,
\[
  \P\Bigl(
    m_N-C\log^\star N-t
    \le \frac{1}{|V_N|}\sum_{x\in V_N}h_x^{W_N}
    \le m_N+C+t
    \,\Bigm|\,\Omega^{W_N}_{V_N,+}
  \Bigr)\ge 1-2e^{-ct^2}.
\]
\end{corollary}

 

We also derive asymptotics of a similar order for the probability of the hard wall event itself. This is included in the next theorem, in which uniform asymptotics for the right tail of the minimum of the field in the bulk are obtained, for a large range of deviation values.
We recall that the \emph{capacity} of $\mathsf V$ relative to $\mathsf W$ is
\begin{equation}\label{eq:cap-continuum}
\Cap^{\mathsf W}(\mathsf V)\coloneq\frac18\,
\inf\Bigl\{\int_{\R^2}|\nabla F(u)|^2\,\dif u\colon
F\in H^1_0(\mathsf W),\ F=1\text{ a.e.\ on }\mathsf V\Bigr\}\,,
\end{equation}
where $H^1_0(\mathsf W)$ is the closure of $C_c^\infty(\mathsf W)$ in the Sobolev space $H^1(\R^2)$.
The $\frac18$ normalization is used to obtain convergence of the discrete to the continuous capacity without further normalization, under the current normalization of the Green function in~\eqref{eq:intro-green} (see Lemma~\ref{lem:cap-convergence}).

\begin{theorem}\label{thm:HW-prob}
Let $\mathsf V\Subset\mathsf W$ be domains with $C^{1,1}$ boundaries. For all $N\ge1$ and $1\le t \le  m_N$,
\begin{equation}\label{eq:HW-prob}
-\log\P\Bigl(\min_{x\in V_N}h^{W_N}_x\ge-m_N+t\Bigr)=\Cap^{\mathsf W}(\mathsf V)\,\bigl[ t-2\sqrt g\log t\bigr]^2+O (t)\,,
\end{equation}
where the implicit constant in $O (t)$ may depend on $\mathsf V$ and $\mathsf W$.
\end{theorem}

\noindent Plugging in $t=m_N$ gives,
\begin{corollary}\label{cor:HW-11g}
Let $\mathsf V\Subset\mathsf W$ be as in Theorem~\ref{thm:HW-prob}. Then, as $N\to\infty$,
\begin{equation}\label{eq:HW-11g}
-\log\P\bigl(\Omega^{W_N}_{V_N,+}\bigr)
=\Cap^{\mathsf W}(\mathsf V)\bigl(m_N-2\sqrt g\log\log N\bigr)^2+O(\log N)\,.
\end{equation}
\end{corollary}

\noindent Note that the $(\log\log N)^2$ term is absorbed in the error term in~\eqref{eq:HW-11g}.

As it turns out, in order to obtain sharp asymptotics for the right tail of the minimum of the field in the bulk, one also needs similar asymptotics, albeit in lesser precision, for the right tail of the minimum \emph{over the entire domain}. Asymptotics of this nature are the subject of the next result, which handles, more generally, the right tail of the minimum over its $L$-interior $V_{N,L}$, for all $L \geq 1$, including the case $L=1$, where $V_{N,1}=V_N$. Here,
\begin{equation}
V_{N,L} \coloneq \bigl\{x\in V_N : \dist(x,V_N^{c})\ge L\bigr\} \,.
\end{equation}

For a precise statement, for $N\ge1$ and
$s\in (-\infty, m_N]$, let
\[
\mathsf{H}_{N,s}(R)
\coloneq m_R-m_N+s
= 2\sqrt g\,\log\Bigl[e^{\beta s}\,\frac RN\,
\Bigl(\frac{\log (N \vee e)}{\log (R \vee e)  }\Bigr)^{3/8}\Bigr] \ ,
\quad R\ge1 ,
\]
where here and throughout, we define  
\[
\beta \coloneq 1/(2\sqrt g)=\sqrt{2\pi}/4 \,.
\]
Given $L\ge1$, we also let%
\begin{equation}\label{eq:def-Lstar}
L_\star\equiv L_\star(s)\coloneq\min\bigl\{R\ge L\colon \mathsf H_{N,s}(R)\ge1\bigr\}\,.
\end{equation}
Note that 
since $m_R$ is continuous and strictly increasing in $R\ge1$, so is
$\mathsf H_{N,s}(R)$ for each fixed $N$ and $s$.
Consequently, it is not difficult to check
(see~\eqref{eq:L-nondecreasing-asy} below) that
\begin{equation}\label{eq:asymp-L-star}
 L_\star \asymp
L \vee \Bigl[  N e^{-\beta s}  \Bigl(   \frac{1+m_N-s}{\log N}\Bigr)^{3/8}   \Bigr] \quad \text{ and } \quad 
\mathsf H_{N,s}(L_\star)=1\vee\mathsf H_{N,s}(L).
\end{equation}
Finally, we let
$\inrad(\mathsf V)\coloneq\max_{u\in \mathsf V}\dist(u,\mathsf{V}^{c})$
denote the \emph{inradius} of $\mathsf V$, namely the radius of the largest open disk contained in $\mathsf V$.

\begin{theorem}
\label{thm:HWProb-zero}
Let $\mathsf V$ be a domain with $C^{1,1}$ boundary. Then for
all sufficiently large $N$, any $1\le L\le\inrad(\mathsf V)\,N/2$ and any
$0 \le s \le m_N$,
 \begin{equation}\label{eq:HWProb-zero}
  -\log\P\Bigl(\min_{x\in V_{N,L}} h^{V_N}_x \ge - m_N + s \Bigr)
  \asymp \frac{N}{L_\star(s)}\,\mathsf{H}_{N,s}\bigl(L_\star(s)\bigr)^2 ,
 \end{equation}
where $\asymp$ means that the ratio between the left and right hand sides is bounded between two positive constants which may depend on $\mathsf V$.%
\end{theorem}

 Theorems~\ref{thm:HW-prob} and~\ref{thm:HWProb-zero} are both
consequences of Theorem~\ref{thm:HWProb}, which also plays a key role
in the proof of Theorem~\ref{thm:Repulsion-height}.
As the statement of Theorem~\ref{thm:HWProb} requires some further
preparation, we defer it to Section~\ref{sec:reduction}, to which
the impatient reader may turn directly.

Theorem~\ref{thm:HWProb-zero} exhibits two regimes for the decay of the right tail of the minimum over $V_{N,L}$. As long as $\mathsf H_{N,s}(L)\le1$, namely for $0\le s\le m_N-m_L+1$, we have $\mathsf H_{N,s}(L_\star)=1$, and the right hand side of~\eqref{eq:HWProb-zero} is
\begin{equation}\label{eq:regime-double-exp}
\frac{N}{L_\star}\asymp e^{\beta s}\Bigl(\frac{\log N}{1+m_N-s}\Bigr)^{3/8}\,.
\end{equation}
The decay is thus double exponential in $s$, and does not depend on $L$. Once $\mathsf H_{N,s}(L)\ge1$, namely for $s\ge m_N-m_L+1$, we have $L_\star=L$, and the right hand side of~\eqref{eq:HWProb-zero} becomes
\begin{equation}\label{eq:regime-gaussian}
\frac NL\,\bigl(m_L-m_N+s\bigr)^2\,,
\end{equation}
so that the decay is Gaussian in $s$.

The transition between the two regimes occurs when $s=m_N-m_L+O(1)$, which is precisely when $N/L$ is comparable to the right hand side of~\eqref{eq:regime-double-exp}. In particular, the theorem interpolates between the case of the entire domain, $L=1$, in which the decay is double exponential for all $0\le s\le m_N$, and the case of the bulk, $L\asymp N$, in which it is Gaussian as soon as $s$ is larger than a constant.

We note that the Gaussian decay for the right tail of the minimum in the bulk, as given by Theorem~\ref{thm:HWProb-zero}, is not as sharp as that given by Theorem~\ref{thm:HW-prob}. Indeed, nailing the speed of the decay requires a more delicate analysis. On the other hand, the double exponential decay of the right tail of the minimum in the full domain is obtained up to $O(1)$ in the (double) exponent.  


\begin{corollary}\label{cor:lower-tail}
Let $\mathsf V$ be as in Theorem~\ref{thm:HWProb-zero}. Then for all sufficiently large $N$ and all $0\le s\le m_N$,
\begin{equation}\label{eq:lower-tail-general}
\log\Bigl(-\log\P\Bigl(\min_{x\in V_N}h^{V_N}_x\ge-m_N+s\Bigr)\Bigr)
=\beta s+\frac38\log\Bigl(\frac{\log N}{1+m_N-s}\Bigr)+O(1)\,.
\end{equation}
In particular, given $\delta>0$,  for all $0 \le s\le m_N - \delta \log N$,
\begin{equation}
\log\Bigl(-\log\P\Bigl(\min_{x\in V_N}h^{V_N}_x\ge-m_N+s\Bigr)\Bigr)=\beta s+O_{\delta}(1)\,,
\end{equation}
while for $s=m_N$,
\begin{equation}\label{eq:positivity-full}
-\log\P\bigl(\min_{x\in V_N}h^{V_N}_x\ge 0 \bigr)\asymp N\,.
\end{equation}
\end{corollary}

\subsection{Context and relation to the state of the art}
\label{sec:context}
Fields such as the DGFF were introduced in statistical physics as \emph{effective interface models}: simplified descriptions of the interface separating two coexisting phases, in which the interface is the graph of a random height function whose law depends only on the height differences. A basic question in this framework is how such an interface is affected by a wall, namely a substrate which it cannot cross. This question arose in the physics literature in the study of wetting and related phase transitions, where it was recognized that the wall repels the interface even when there is no direct interaction between the two; see, e.g., the review of Fisher~\cite{Fis84}, where the one-dimensional case is discussed in detail.

The first mathematically rigorous treatment of entropic repulsion in higher dimensions is due to Bricmont, El Mellouki and Fr\"ohlich~\cite{BEF86}, who considered integer-valued interfaces at low temperature. Shortly after, Lebowitz and Maes~\cite{LM87} treated real-valued interfaces, including the DGFF, in the presence of a soft wall. Sharp asymptotics for the DGFF above a hard wall were then derived in a series of works, starting with that of Bolthausen, Deuschel and Zeitouni~\cite{BDZ95} in dimensions three and higher (see also~\cite{Deu96,DG99}), with partial extensions to non-Gaussian gradient fields~\cite{DG00}. We refer to the surveys~\cite{Bol02,Velenik06} for a comprehensive account.

The hard wall problem for the DGFF in the, arguably most physical, yet notoriously difficult, dimension two was studied by Bolthausen, Deuschel and Giacomin in~\cite{BDG01}.
For the case of $\mathsf W=(0,1)^2$ and a smooth domain $\mathsf V\Subset\mathsf W$, they showed
\begin{equation}\label{eq:BDG01}
    \frac{\E\bigl[h_x^{W_N}\bigm|\Omega^{W_N}_{V_N,+}\bigr]}{\log N}
    \enspace\xrightarrow[N\to\infty]{}\enspace2\sqrt g\,,
\end{equation}
uniformly in $x\in V_N$.
Crucial in the derivation of~\eqref{eq:BDG01} was the identification of the leading order asymptotics for the height of the unconstrained minimum. Indeed, the authors showed that
\[
  \frac{\min_{x\in W_N}h^{W_N}_x}{\log N}
  \enspace\xrightarrow[N\to\infty]{\P}\enspace-2\sqrt g\,.
\]
They then argue, both heuristically and rigorously in the constructive proof of~\eqref{eq:BDG01}, that the field lifts, to first order, to the height of its unconstrained minimum, to make room for the latter to attain, to first order, its unconditional value.

More than a decade later, the problem of deriving asymptotics for the minimum of the DGFF received renewed interest, with the second order term~\cite{BZ12}, tightness, first subsequentially~\cite{BDZ11} and then completely~\cite{BZ12}, and finally a full weak limit~\cite{BDZ16} being derived in the seminal works of Bramson, Ding and Zeitouni. In particular, it was shown that 
  \begin{equation}
    -\min_{x\in W_N}h^{W_N}_x-m_N
    \underset{N\to\infty}{\Longrightarrow}
    \frac{G+\log Z}{\sqrt{2\pi}}\,,
    \label{eq:BDZ-weak-convergence}
  \end{equation} 
where $G$ is a standard Gumbel random variable, $Z$ is the total mass of the so-called critical Liouville Quantum Gravity measure on~$\mathsf W$, and the two are independent of each other. The full extremal process of $h^{W_N}$ was derived by Biskup and Louidor in the three papers~\cite{BL1,BL2,BL3}. See~\cite{Biskup20} for a more extensive historical account.

Theorem~\ref{thm:Repulsion-height} thus improves upon~\eqref{eq:BDG01} by deriving the second order term in the mean lift of the field under the conditioning. It shows that, up to and including second order, it matches the (negative) height of the unconstrained minimum of the field.

Another crucial ingredient in the proof of the hard wall repulsion in~\cite{BDG01}, and a result of great interest in its own right, is the asymptotic value of the hard wall probability itself, which the authors show to satisfy
\[
  -\log\P\bigl(\Omega^{W_N}_{V_N,+}\bigr)
  =\Cap^{\mathsf W}(\mathsf V)\,m_N^2\,\bigl(1+o(1)\bigr)\,.
\]
Second order asymptotics for the log-probability above were derived recently by Fels, Louidor and Wu in~\cite{FLW26}, where the right tail of the (centered) minimum of the field in the bulk was studied. The authors showed that for all $N\ge1$ and $t_0\le t\le e^{\sqrt{\log N}}$,
\begin{equation}\label{eq:FLW-right-tail}
-\log\P\Bigl(\min_{x\in V_N}h^{W_N}_x\ge-m_N+t\Bigr)
=\Cap^{\mathsf W}(\mathsf V)\,
  \bigl(t-\theta_t\log t\bigr)^2\,,
\end{equation}
where $t_0$ depends on $\mathsf V$ and $\mathsf W$, and $\theta_t$ is bounded between two positive constants. In particular, taking $t=m_N$ gives
\begin{equation}\label{eq:FLW}
-\log\P\bigl(\Omega^{W_N}_{V_N,+}\bigr)
=\Cap^{\mathsf W}(\mathsf V)\,
  \bigl(m_N-\theta_N\log\log N\bigr)^2\,,
\end{equation}
where $\theta_N$ is again bounded between two positive constants. Corollary~\ref{cor:HW-11g} thus identifies this $\theta_N$ to be $2\sqrt g+o(1)$.

Asymptotics for the right tail of the minimum in the \emph{full domain} were also studied before. Deuschel and Giacomin~\cite{DG00} studied the hard wall problem in the full domain and all dimensions $d\ge2$, and in particular showed
\begin{equation}\label{eq:DG00}
-\log\P\bigl(\Omega^{V_N}_{V_N,+}\bigr)\asymp N^{d-1}\,.
\end{equation}
Corollary~\ref{cor:lower-tail} recovers this result in the case $d=2$. For smaller right tail deviations $s\le(\log N)^{2/3}$, Ding~\cite{ding13} showed that
\begin{equation}\label{eq:ding-double-exponential}
\log\Bigl(-\log\P\Bigl(\min_{x\in V_N}h^{V_N}_x\ge-m_N+s\Bigr)\Bigr)\asymp s\,.
\end{equation}
Corollary~\ref{cor:lower-tail} thus establishes the precise speed in the double exponential decay of the right tail and extends the range of the validity of the asymptotics above.

We remark that sharp asymptotics for the \emph{left} tail of the minimum are well known and easier to derive. For instance, when $\mathsf V$ is a square, Ding and Zeitouni~\cite{DZ14} showed that for all $1\le s<\sqrt{\log N}$,
\begin{equation}\label{eq:left-tail}
\P\Bigl(\min_{x\in V_N}h^{V_N}_x\le-m_N-s\Bigr)\asymp s\,e^{-\sqrt{2\pi}\,s}\,.
\end{equation}
In fact, when $N\to\infty$ followed by $s\to\infty$, the ratio between the two sides of~\eqref{eq:left-tail} tends to a positive constant~\cite[Proposition~4.1]{BDZ16}; see also~\cite{BL2} for the case of general domains.
Unlike the right tail, the form of the left tail is universal for extreme values of log-correlated fields.

\paragraph{Relation to the hard wall problem on the tree.}
The theorems above should be contrasted with analogous results for the DGFF on the rooted binary tree. 
For depth $n\ge1$, the latter is the centered Gaussian field $h^{\mathbb T_n}=(h^{\mathbb T_n}_x)_{x\in\mathbb T_n}$, where $\mathbb T_n$ is the rooted binary tree of depth $n$, whose covariance is given by the (suitably normalized) Green function of a simple random walk on that graph, killed upon hitting the root. Equivalently, it is a branching random walk with deterministic binary branching and standard Gaussian steps, run for $n$ generations.

Extremal statistics of the DGFF on $\mathbb T_n$ bear a strong qualitative resemblance to those of the DGFF on $V_N$, under the correspondence $N\leftrightarrow2^n$. This analogy was mentioned already in~\cite{BDG01} as a source of guidance for the results and arguments in that work. It is already apparent in the typical height of the unconstrained minimum. Indeed, it is known (in fact for general branching random walks, see A\"id\'ekon~\cite{Aid13}) that the minimum of the field over the leaves $\mathbb L_n$ of $\mathbb T_n$, which play the role of the entire domain, obeys
\[
  -\min_{x\in\mathbb L_n}h^{\mathbb T_n}_x-m_n
  \underset{n\to\infty}{\Longrightarrow}
  \frac{G+\log Z}{c_0}\,,
\]
where
\begin{equation}\label{eq:mn-tree}
  m_n\coloneq c_0n-\frac{3}{2c_0}\log n\,,
  \qquad c_0\coloneq\sqrt{2\log2}\,,
\end{equation}
and $G$, $Z$ are again a standard Gumbel random variable and an independent random variable, which is the total mass of an analog of the critical Liouville Quantum Gravity measure.

Letting
\[
  \Omega_n^+\coloneq\bigl\{h^{\mathbb T_n}_x\ge0\text{ for all }x\in\mathbb L_n\bigr\}
\]
denote the event of a hard wall placed at the leaves (which play the role of the entire domain; one can also place the wall under the entire tree, with the results below remaining the same), the analogs of Theorem~\ref{thm:Repulsion-height} and Corollary~\ref{cor:HW-11g} read
\begin{equation}\label{eq:tree-height}
  \E\bigl[h^{\mathbb T_n}_x\bigm|\Omega_n^+\bigr]=m_n-c_0\log_2n+O(1)\,,
  \qquad x\in\mathbb L_n\,,
\end{equation}
and
\begin{equation}\label{eq:tree-HW}
  -\log\P\bigl(\Omega_n^+\bigr)=\frac12\bigl(m_n-c_0\log_2n\bigr)^2+O(n)\,.
\end{equation}
This was shown by Roy~\cite{Roy24} and Fels, Hartung and Louidor~\cite{FHL24a}.

Thus, viewing $\frac12$ as the relative capacity of $\mathbb L_n$ in $\mathbb T_n$, the asymptotics for the hard wall probability are qualitatively the same as in the plane, but the repulsion height is not. On the tree, the field is repelled to a height which is $\Theta(\log n)$ below the typical (negative) height of the unconstrained minimum, so that the two differ already in the second order term of their asymptotics. In the plane, the field lifts to the full extent of its minimum, including the second order term of the latter.

The qualitative difference in the repulsion height reflects different mechanisms, and consequently different probabilistic costs, by which the field rises to make room for its typical minima (see~\cite{FHL24a,FHL24b} for the case of the tree and the next subsection for the case of the plane). Ultimately, however, it is a consequence of the difference in the right tail of the minimum in the two models (which is, in turn, an artifact of the different nature of the underlying graphs).

While in the plane the right tail of the minimum, at deviations of the order of the unconstrained minimum, decays double exponentially (Corollary~\ref{cor:lower-tail}), on the tree the decay is Gaussian. Indeed, as was shown in~\cite{FHL24a}, for all $n\ge1$ and $1\le u\le2^{\sqrt n}$,
\begin{equation}\label{eq:tree-right-tail}
  -\log\P\Bigl(\min_{x\in\mathbb L_n}h^{\mathbb T_n}_x\ge-m_n+u\Bigr)
  =\frac12\bigl(u-c_0\log_2u\bigr)^2+O(u)\,.
\end{equation}
We remark that in the case of the tree, complete asymptotics for the law of the field under the conditioning are available~\cite{FHL24a,FHL24b}.

\subsection{Key arguments}
\label{sec:reduction}
Let us highlight some of the key arguments in the paper.

\paragraph{From the bulk to the full domain: An orthogonal   decomposition.}  
We first introduce some notation.
For $V\subset W\subset\Z^2$ with $V$ nonempty and $W$ finite,
we denote by $\psi_V^W$ and $\mathrm{esc}_V^W$ the
\emph{capacitor} and the \emph{escape probability} of $V$
relative to $W$, respectively, given by
\begin{equation}
\psi_V^W(x)\coloneq\P_x\bigl(\tau_V<\tau_{W^c}\bigr)
\quad\text{and}\quad
\mathrm{esc}_V^W(x)\coloneq
\P_x\bigl(\tau_{W^c}<\tau_V^+\bigr)\ind{x\in V}\,,
\qquad x\in\Z^2\,.
\end{equation}
Here $\P_x$ denotes the law of a simple random walk on $\Z^2$
starting from $x$, and $\tau_V$ and $\tau_V^+$ denote its
first hitting time and first return time to $V$, respectively.
Let $\Delta$ be the discrete Laplacian, namely
$\Delta f(x)\coloneq\frac{1}{4} \sum_{y\sim x}(f(y)-f(x))$.
By a first step analysis of the random walk (see e.g. \eqref{eq:esi-laplace-psi}), we have 
\begin{equation}
  (-\Delta)\psi_V^W(x) =\mathrm{esc}_V^W(x)
  \qquad\text{on }W\,. 
\end{equation}

We define the \emph{equilibrium distribution} of $V$ relative
to $W$ by
\begin{equation}
\overline{\mathrm{esc}}_V^W(x)
\coloneq\frac{\mathrm{esc}_V^W(x)}
{\sum_{y\in V}\mathrm{esc}_V^W(y)}
=\frac{\mathrm{esc}_V^W(x)}
{\langle(-\Delta)\psi_V^W,\psi_V^W\rangle}\,,
\qquad x\in\Z^2\,,
\end{equation}
where the last equality follows from $\psi_V^W\equiv1$ on $V$.
Observe that $\overline{\mathrm{esc}}_V^W$ is a probability
measure supported on the inner vertex boundary
$\partial_{\mathrm{in}}V$.
In particular, for every $f$ vanishing outside $W$,
$
\frac{\langle(-\Delta)\psi_V^W,f\rangle}
{\langle(-\Delta)\psi_V^W,\psi_V^W\rangle}
= \langle f,\overline{\mathrm{esc}}_V^W \rangle\,.$
We refer to Subsection~\ref{sec-orthogonal-decomposition}
for more    details.

Following~\cite{FLW26}, in order to study the hard wall event $\Omega^{W_N}_{V_N,+}$, it is useful to decompose the field $h^{W_N}$ into, its projection onto the span of $\psi_{V_N}\equiv\psi^{W_N}_{V_N}$
\footnote{Here and below, when the outer domain is $W_N$,
we omit the superscript $W_N$ from $\psi^{W_N}_V$,
$\mathrm{esc}^{W_N}_V$ and $\overline{\mathrm{esc}}^{W_N}_V$
whenever no confusion can arise.},
and its projection onto the orthogonal complement thereof
with respect to the Dirichlet inner product
$(f,g)\mapsto\langle(-\Delta)f,g\rangle$, namely the space of all functions $f$ vanishing outside $W_N$ whose equilibrium average $\langle f,\overline{\mathrm{esc}}_{V_N}\rangle$ on $\partial_{\mathrm{in}}V_N$ is zero. 
This gives 
\begin{equation}\label{eq:intro-proj-decomp}
h^{W_N}=    \langle h^{W_N},\overline{\mathrm{esc}}_{V_N}\rangle \,\psi_{V_N}   + \bigl( h^{W_N}-\langle h^{W_N},\overline{\mathrm{esc}}_{V_N}\rangle\,\psi_{V_N}   \bigr) . 
\end{equation} 
Crucially, the two fields on the right-hand side are independent. 
This follows from the orthogonality of the two subspaces
and the fact that $h^{W_N}$ is a standard Gaussian with
respect to the Dirichlet inner product
(see Lemma~\ref{lem:decomposition} below). Moreover, 
\begin{equation}
h^{W_N}-\langle h^{W_N},\overline{\mathrm{esc}}_{V_N}\rangle\,\psi_{V_N} \ \overset{\mathrm{law}}{=} \ 
h^{W_N}\,\bigm|\,\bigl\{\langle h^{W_N},\overline{\mathrm{esc}}_{V_N}\rangle=0\bigr\}\,.
\end{equation}

At the same time, by the Gibbs--Markov decomposition (see Section~\ref{sec:prelim}), we may write
\begin{equation}\label{eq:intro-gibbs-markov}
h^{W_N}=\varphi^{W_N\mid\partial_{\mathrm{in}}V_N}+h^{W_N\setminus\partial_{\mathrm{in}}V_N}\,,
\end{equation}
where $h^{W_N\setminus\partial_{\mathrm{in}}V_N}$ is a DGFF on $W_N\setminus\partial_{\mathrm{in}}V_N$ and the so-called \emph{binding field} is given by 
\begin{equation}
\varphi^{W_N\mid\partial_{\mathrm{in}}V_N}\coloneq
\E\bigl[h^{W_N}\bigm|h^{W_N}|_{\partial_{\mathrm{in}}V_N}\bigr]\,,
\end{equation}
with the two fields on the right hand side of~\eqref{eq:intro-gibbs-markov} being independent of each other.

Combining~\eqref{eq:intro-proj-decomp}
and~\eqref{eq:intro-gibbs-markov}, since $h^{W_N\setminus\partial_{\mathrm{in}}V_N} \equiv 0$ on $\partial_{\mathrm{in}} V_N$,  we obtain
\begin{equation}\label{eq:intro-decomp}
h^{W_N}
=\langle h^{W_N},\overline{\mathrm{esc}}_{V_N}\rangle
\,\psi_{V_N}
+\varphi^\perp
+h^{W_N\setminus\partial_{\mathrm{in}}V_N}\,,
\end{equation}
where
\begin{equation}\label{eq:intro-phi-perp}
\varphi^\perp
\coloneq\varphi^{W_N\mid\partial_{\mathrm{in}}V_N}
-\langle h^{W_N},\overline{\mathrm{esc}}_{V_N}\rangle
\,\psi_{V_N}\,.
\end{equation}
The three fields on the right-hand side of~\eqref{eq:intro-decomp}
are mutually independent. Indeed,  $\langle h^{W_N},\overline{\mathrm{esc}}_{V_N}\rangle
\,\psi_{V_N}
$ and $\varphi^\perp$ are
determined by the boundary values of $h^{W_N}$ and hence jointly
independent of $h^{W_N\setminus\partial_{\mathrm{in}}V_N}$ by the Gibbs--Markov property. The independence between $\langle h^{W_N},\overline{\mathrm{esc}}_{V_N}\rangle
\,\psi_{V_N}
$ and $\varphi^\perp$ follows from~\eqref{eq:intro-proj-decomp},
since $\varphi^\perp$ is the harmonic extension of the boundary
values of the second field therein. 
Moreover, since $\overline{\mathrm{esc}}_{V_N}$ is supported
on $\partial_{\mathrm{in}}V_N$, this independence implies that
\begin{equation}\label{eq:intro-phi-perp-law}
\varphi^\perp
\ \overset{\mathrm{law}}{=}\
\varphi^{W_N\mid\partial_{\mathrm{in}}V_N}\,\bigm|\,
\bigl\{\langle h^{W_N},
\overline{\mathrm{esc}}_{V_N}\rangle=0\bigr\} 
\ \overset{\mathrm{law}}{=}\ \ 
\varphi^{W_N\mid\partial_{\mathrm{in}}V_N}\,\bigm|\,
\bigl\{\bigl\langle\varphi^{W_N\mid\partial_{\mathrm{in}}V_N},\overline{\mathrm{esc}}_{V_N}\bigr\rangle=0\bigr\}.
\end{equation}

In particular, since $\psi_{V_N} \equiv 1$ on $V_N$,  we have the independent decomposition 
\begin{equation}\label{eq:intro-decomp-VN}
h^{W_N}
=\langle h^{W_N},\overline{\mathrm{esc}}_{V_N}\rangle +\varphi^\perp+h^{V_N^\circ}   \quad \text{ on } V_N
\end{equation}
where $h^{V_N^\circ}$ is the DGFF on
$V_N^\circ\coloneq V_N\setminus\partial_{\mathrm{in}}V_N$
and $\langle h^{W_N},\overline{\mathrm{esc}}_{V_N}\rangle$
is a centered Gaussian random variable with variance of order
one, see \eqref{eq:var-equilibrium-avg} below.


The advantage of the decomposition~\eqref{eq:intro-decomp-VN} is that, up to the additional field $\varphi^\perp$, a right tail deviation of the minimum of $h^{W_N}$ in \emph{the bulk}, $V_N$, translates into a right tail deviation for the independent sum of a Gaussian with mean zero and an explicit $\Theta(1)$ variance, and the minimum of the DGFF on $V_N^\circ$ in the \emph{full domain}, $V_N^\circ$.

By studying $\varphi^\perp$, the authors of~\cite{FLW26} show that Ding's double exponential decay for $h^{V_N^\circ}$, namely~\eqref{eq:ding-double-exponential}, holds also for $h^{V_N^\circ}+\varphi^\perp$. In view of~\eqref{eq:intro-decomp-VN}, this renders the desired right tail as that of the ``independent sum'' of a Gaussian and a random variable with a double exponential tail, which implies~\eqref{eq:FLW-right-tail}.

Thus, in order to get the sharp asymptotics of Theorem~\ref{thm:HW-prob}, which are, in turn, essential for controlling the law of the field under the conditioning, namely for Theorem~\ref{thm:Repulsion-height}, it is crucial to obtain a sharper version of~\eqref{eq:ding-double-exponential}, not only for $h^{V_N^\circ}$ but also for $h^{V_N^\circ}+\varphi^\perp$. We therefore, in fact, prove the following generalized version of Theorem~\ref{thm:HWProb-zero}. Below we use $\preceq$ for matrix inequalities in the sense of positive semi-definiteness.

\begin{theorem}
\label{thm:HWProb}
Let $\mathsf V\Subset\mathsf W$ be domains such that $\mathsf V$ has a $C^{1,1}$ boundary. For each $N\ge1$, let $\eta^{V_N}=(\eta^{V_N}_x\colon x\in V_N)$ be a centered Gaussian field which is independent of $h^{V_N^\circ}$ and such that
\begin{equation}\label{eq: eta-dominated-by-phi-perp}
\operatorname{Cov}\bigl(\eta^{V_N}\bigr)\preceq\operatorname{Cov}\bigl(\varphi^\perp\big|_{V_N}\bigr)\,.
\end{equation}
Then there exist constants $0<c<C<\infty$, depending only
on $\mathsf V$ and $\mathsf W$, such that for all sufficiently
large $N$, any $1<L\le\inrad(\mathsf V)\,N/2$ and any $s\in (-\infty, m_N]$,
\begin{align}
c\,\exp\Bigl(-C\,\frac{N}{L_\star(s)}\,
\mathsf H_{N,s}\bigl(L_\star(s)\bigr)^2\Bigr)
&\le
\P\bigl(h^{V_N^\circ}+\eta^{V_N}\ge-m_N+s
\text{ on }V_{N,L}\bigr) \nonumber\\
&\le
C\,\exp\Bigl(-c\,\frac{N}{L_\star(s)}\,
\mathsf H_{N,s}\bigl(L_\star(s)\bigr)^2\Bigr)\,.
\label{eq:HWProb}
\end{align}
The same bounds hold for $L=1$, provided that either
$s\le m_N-1$ or $\eta^{V_N}\equiv0$.
\end{theorem}

The theorem applies both to $h^{V_N^\circ}$ and to
$h^{V_N^\circ}+\varphi^\perp\big|_{V_N}$, providing the key
estimates for the proofs of Theorems~\ref{thm:HWProb-zero}
and~\ref{thm:HW-prob}, respectively. 
We remark that, by harmonicity of $\varphi^\perp$ in $V_N^\circ$, any $\eta^{V_N}$ which satisfies~\eqref{eq: eta-dominated-by-phi-perp} must be harmonic in $V_N^\circ$ as well.

\paragraph{The cost of lifting the field in the $L$-interior of the domain.}
Let us now explain the source of the exponential decay
in~\eqref{eq:HWProb}, focusing on the case
$\eta^{V_N}\equiv0$ and $0\le s\le m_N$,
corresponding to Theorem~\ref{thm:HWProb-zero}
(for the purpose of this heuristic discussion, we suppress
the distinction between $h^{V_N}$ and $h^{V_N^\circ}$).
Controlling the additional field $\eta^{V_N}$ requires a
delicate chaining argument together with sharp estimates
on the covariance of $\eta^{V_N}$ near the boundary
(see Proposition~\ref{prop:annulus-estimate-2} and its proof).

Turning to the field itself, for $U\subset\Z^2$ and $x\in\Z^2$ we define
\begin{equation}
  \rho_U(x)\coloneq\dist(x,U^c) ,
\end{equation}
and for $R\ge1$, we let the \emph{boundary annulus} at scale $R$ be given by
\begin{equation}\label{eq:intro-annulus}
A_{N,R}\coloneq\bigl\{x\in V_N^\circ\colon R\le\rho_{V_N}(x)<2R\bigr\}\,.
\end{equation} 
Next, consider a lattice box $B\subset A_{N,R}$ of side length
$R'=\Theta(R)$ and let $\widehat B$ be the concentric box
of twice its side length, chosen so that
$\dist(\widehat B,(V_N^\circ)^c)\asymp R$.
By the Gibbs--Markov property, on $B$ we may write
$
h^{V_N^\circ}
=h^{\widehat B^\circ}
+\varphi^{V_N^\circ\mid\partial_{\mathrm{in}}\widehat B}$.
The expected supremum of the absolute value of the binding
field on $B$ is uniformly bounded
(see the proof of Proposition~\ref{prop:annulus-estimate-1}).

\begin{figure}[tbp]
  \centering
  \includegraphics[width=\textwidth]{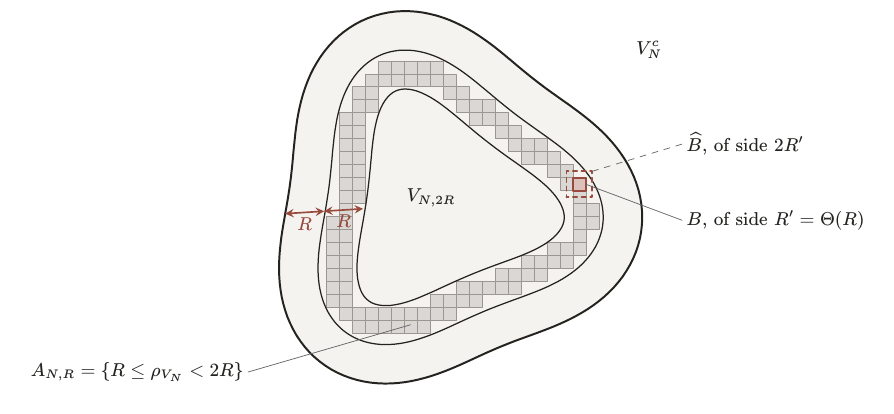}
 \caption{The boundary annulus $A_{N,R}$ and disjoint boxes
of side length $R'=\Theta(R)$ inside it (grey).
There are $\Theta(N/R)$ such boxes.
One box $B$ and its concentric enlargement $\widehat B$
of twice its side length are highlighted in red.}
  \label{fig:intro-annulus}
\end{figure}

Thus, up to a random perturbation of order one, the minimum
of $h^{V_N^\circ}$ on $B$ is given by the minimum of
$h^{\widehat B^\circ}$ on $B$, whose typical value is $-m_R+O(1)$.  
Moreover, for $x,y\in A_{N,R}$ belonging to distinct such boxes,
Lemma~\ref{lem:Green} gives
\[ G_{V_N^\circ}(x,y)\lesssim R^2/|x-y|^2 .\]
Since this decay is summable along the boundary, we may
heuristically treat the restrictions of the field to
disjoint such boxes $B$ as approximately independent.
See Figure~\ref{fig:intro-annulus}.
 

It follows from known asymptotics for both the left and the right tail of the centered minimum of the DGFF that for such $B$,
\begin{equation}\label{eq:intro-one-box}
\P\bigl(h^{V_N^\circ}\ge-m_R+s\text{ on }B\bigr)\approx
\begin{cases}
\exp\bigl\{-(1+s^2)\bigr\}\,, & s\ge1\,,\\[1mm]
\exp\bigl\{-(1+|s|)\,e^{-\sqrt{2\pi}|s|}\bigr\}\,, & s<1\,,
\end{cases}
\end{equation}
where here and in the remainder of this subsection, $\approx$ stands for equality up to multiplicative constants in the exponent. Indeed, the estimate in the first regime follows from (coarse) asymptotics for the right tail of the minimum in the bulk, e.g.~\eqref{eq:FLW-right-tail}, while in the second regime, the estimate follows from the asymptotics for the left tail of the minimum, as in~\eqref{eq:left-tail}. For the latter, one uses that $1-|s|\,e^{-\sqrt{2\pi}|s|}\approx\exp\bigl\{-|s|\,e^{-\sqrt{2\pi}|s|}\bigr\}$.

Since there are $\Theta(N/R)$ many disjoint boxes inside the annulus, the cost of lifting the minimum on $A_{N,R}$ is (see Proposition~\ref{prop:annulus-estimate-1})
\begin{equation}\label{eq:intro-annulus-cost}
\P\bigl(h^{V_N^\circ}\ge-m_R+s\text{ on }A_{N,R}\bigr)\approx
\begin{cases}
\exp\bigl\{-\frac NR\,(1+s^2)\bigr\}\,, & s\ge1\,,\\[1mm]
\exp\bigl\{-\frac NR\,(1+|s|)\,e^{-\sqrt{2\pi}|s|}\bigr\}\,, & s<1\,.
\end{cases}
\end{equation}
Since $-m_N+s=-m_R+\mathsf H_{N,s}(R)$, we obtain
the cost of lifting the field above $-m_N+s$ on $A_{N,R}$
by replacing $s$ with $\mathsf H_{N,s}(R)$
in~\eqref{eq:intro-annulus-cost}.

Covering $V_{N,L}\cap V_N^\circ$ by the annuli $A_{N,R}$
along dyadic scales $R$ starting from $L$, and using the
FKG inequality, we can bound the total cost from above by
the sum of the costs over all dyadic scales and from below by
the cost at the most costly scale.
As we explain below, the sum is dominated, up to constants,
by its largest term. This suggests that
\begin{equation}\label{eq:intro-max-scale}
\begin{aligned}
&-\log\P\Bigl(\min_{x\in V_{N,L}}h^{V_N^\circ}_x
\ge-m_N+s\Bigr)\\
&\qquad\asymp
\max_{R\ge L}\,
\begin{cases}
\frac N{R}\,\bigl(1+\mathsf H_{N,s}(R)^2\bigr)\,,
& \mathsf H_{N,s}(R)\ge1\,,\\[1mm]
\frac N{R}\,\bigl(1+|\mathsf H_{N,s}(R)|\bigr)\,
e^{-\sqrt{2\pi}|\mathsf H_{N,s}(R)|}\,,
& \mathsf H_{N,s}(R)<1\,.
\end{cases}
\end{aligned}
\end{equation}
Indeed, as $R$ is halved, $N/R$ doubles, while
\[
\mathsf H_{N,s}(R)-\mathsf H_{N,s}(R/2)
=m_{R}-m_{R/2}
=2\sqrt g\log2+o(1)\,.
\] 
 which makes the expression in the second regime smaller by a constant factor. In the first regime, the expression decays as $R$ grows, once $\mathsf H_{N,s}(R)$ is larger than a constant. The maximum is therefore attained, up to constants, at the smallest $R\ge L$ for which $\mathsf H_{N,s}(R)\ge1$, namely at $R=L_\star(s)$ from~\eqref{eq:def-Lstar}, and this gives
\begin{equation}\label{eq:intro-conclusion}
-\log\P\Bigl(\min_{x\in V_{N,L}}h^{V_N^\circ}_x
\ge-m_N+s\Bigr)
\asymp\frac{N}{L_\star(s)}\,
\mathsf H_{N,s}\bigl(L_\star(s)\bigr)^2\,.
\end{equation}
This explains the right-hand side of~\eqref{eq:HWProb-zero}
as well as the exponent in~\eqref{eq:HWProb}.


\subsection{Additional background and related works}
\label{sec:background}
We briefly survey additional works on the topic, focusing mainly on Gaussian fields.
Lebowitz and Maes~\cite{LM87} studied entropic repulsion from a soft wall
for a class of lattice interface models  including the DGFF.
In dimensions $d\ge3$, they showed that any fixed positive penalty
per site of negative height suffices to make the height at the origin
tend to infinity as the volume grows.

Turning to the hard wall in higher dimensions, Bolthausen, Deuschel and Zeitouni \cite{BDZ95} considered the
infinite-volume DGFF $h^{\mathbb{Z}^{d}}$ on $\Z^d$ with $d\ge3$, with  a hard wall on a box $D_N =( N \mathsf{D} \cap \mathbb{Z}^{d})$ with $\mathsf{D}=(0,1)^{d}$. Let $\Omega_{D_N,+}=\{h^{\mathbb{Z}^{d}}_x \ge 0, \forall \, x \in D_N \}$.  
They showed that, with $G(0):=\Var(h_{\mathbf{0}}^{\mathbb{Z}^d})$, $ -\log \P(\Omega_{D_N,+})
  \sim 2G(0)\frac{\mathrm{Cap}(\mathsf{D})}{d}\,  N^{d-2}\log N$ where $\mathrm{Cap}$ is the Brownian capacity. Moreover,  
for every $\epsilon>0$ as $N \to \infty$,    uniformly over $x$ in the bulk of $ D_N$, 
\[
  \lim_{N\to\infty}  \P\Bigl(    
  \Bigl| \frac{h_x^{\mathbb{Z}^d}}{\sqrt{4G(0)\log N}} - 1  \Bigr| > \epsilon \,\Bigm|\, \Omega_{D_N,+} \Bigr) = 0  \ \text{ and } \  
\lim_{N\to\infty} 
\Big|
\frac{\mathbb E[h_x^{\mathbb Z^d}\mid\Omega_{D_N,+}]}
     {\sqrt{4G(0)\log N}}-1
\Big|=0 
\] 
Since $\E[\max_{x\in D_N}h_x^{\mathbb Z^d}]
\sim\sqrt{2d\,G(0)\log N}$, the repulsion height $\mathbb E[h_x^{\mathbb Z^d}\mid\Omega_{D_N,+}]$ is asymptotically
$\sqrt{\frac{2}{d}}\, \E[\max_{x\in D_N}h_x^{\mathbb Z^d}]$.
This is in contrast with the planar case: since under the unconditioned law
$\E[\max_{x\in V_N}h_x^{W_N}]\sim2\sqrt g\log N$, by~\eqref{eq:BDG01} the repulsion height
$\E[h_x^{W_N}\mid\Omega^{W_N}_{V_N,+}]$ there agrees with the expected maximum
$\E[\max_{x\in V_N}h_x^{W_N}]$ to leading order. Later,
Deuschel and Giacomin~\cite{DG99} showed that,  the conditioned field, once subtracting the repulsion height, converges weakly to the DGFF: for any $x$ in the bulk of $D_N$
and any fixed finite set $A\subset\Z^d$,
\[
  \operatorname{Law} \Big(
    \bigl(h_{x+z}^{\mathbb Z^d}
      -\E[h_{x+z}^{\mathbb Z^d}\mid\Omega_{D_N,+}]\bigr)_{z\in A}
     \,\Bigm|\, \Omega_{D_N,+}\Big)
  \xrightarrow[N\to\infty]{\mathrm{weakly}}
  \operatorname{Law} \Big((h_z^{\mathbb Z^d})_{z\in A}\Big).
\]

For the finite-volume DGFF $h^{D_N}$ with zero boundary conditions
outside the box $D_N$, Deuschel~\cite{Deu96} proved that, for $d\ge3$,
$
  -\log \P (\min_{x\in D_N} h_x^{D_N}\ge0)
  \asymp N^{d-1}. $ 
Deuschel and
Giacomin~\cite{DG00} treated more general massless gradient fields. 
Very recently, Li and Shi~\cite{LS26} obtained sharp asymptotics
for the hard wall probability of the infinite-volume DGFF
$h^{\mathbb{Z}^{d}}$ when the wall height varies with $N$ within
a critical window.

Entropic repulsion was also studied for related interface models. For the four-dimensional membrane model above a hard wall, Kurt~\cite{Kur09}
proved a lower bound on the average height in a macroscopic box that
matches the unconditioned maximum to leading order.   

For the 2-dimensional integer-valued  Gaussian model above a hard wall,
Lubetzky, Martinelli and Sly~\cite{LMS16} showed that, 
 for every $\varepsilon>0$ and 
 sufficiently large inverse temperature $\beta \ge \beta_{\epsilon}$, with high probability, at least
a fraction $1-\varepsilon$ of the sites   in an $N\times N$
box have one of two consecutive heights, both asymptotic to
$\sqrt{\log N\,\log\log N/(4\pi\beta)}$. 
For the  $(2+1)$-dimensional solid-on-solid (SOS) model
above a hard wall,  an analogous concentration result was proved in \cite{CLMST16}, with
typical height $\lfloor (4\beta)^{-1}\log N\rfloor$ or one less. 
See also~\cite{FY23,CGL24} for entropic repulsion heights of the SOS model
under subcritical and critical   pinning, respectively,  \cite{CMT15} for the probability of staying above the wall,
\cite{CKL24} for level-line fluctuations, and~\cite{GL25} for prewetting
and metastability.

Finally, Feldheim, Feldheim and Muirhead~\cite{FFM26} extended the
hard wall probability asymptotics and entropic repulsion profile
to a class of stationary Gaussian fields with a spectral
singularity at the origin, building on earlier works on persistence of stationary Gaussian processes~\cite{FFN21,FFMu21}.

\paragraph{Organisation}

In Section~\ref{sec:prelim}, we recall the orthogonal
decomposition of the DGFF and state several estimates
on the Green function and the increments of the binding field.
We also collect a few concentration inequalities, and comparison
inequalities for the DGFF  above a hard wall.
In Section~\ref{sec:proof-HWProb}, we prove
Theorems~\ref{thm:HWProb} and~\ref{thm:HWProb-zero}.
In Section~\ref{sec:proof-height}, we use
Theorem~\ref{thm:HWProb} to derive the hard wall probability
asymptotics of Theorem~\ref{thm:HW-prob} and to establish
the bounds on the entropic repulsion height in
Theorem~\ref{thm:Repulsion-height}.

The proofs of the heat kernel and Green function estimates
are deferred to Sections~\ref{sec:hk}
and~\ref{Green-function-difference-estimates}, respectively.
Some standard lemmas are proved in Appendix~\ref{sec:standard}.

 \paragraph{Notation}
 
   We use $\subset$ for inclusion with equality allowed and $\subsetneq$ for strict inclusion.

A (planar) domain is a nonempty bounded connected open subset of $\mathbb R^2$.
We denote planar domains by $\mathsf D,\mathsf V,\mathsf W, \dots$ and write
$D_N=(N\mathsf D)\cap\mathbb Z^2$ for the lattice version of
$\mathsf D$ at scale $N$.
We generally use $u,v$ for points in $\mathbb R^2$ and $x,y$ for lattice sites.  Complements are taken in $\mathbb Z^2$ for lattice sets and in
$\mathbb R^2$ for planar domains. For $x,y\in\mathbb Z^2$,
we write $x\sim y$ if $|x-y|=1$.
We use $|\cdot|$ for the Euclidean norm and $\dist$ for the Euclidean distance. 
For $U \subset \mathbb{Z}^2$ and domain $\mathsf{V}$, we write 
\[ \rho_{U}(x)=\dist(x, U^{c}), \quad  x \in \mathbb{Z}^2, \  \text{ and } \ \rho_{\mathsf V}(u)=\dist(u, \mathsf V^{c}), \quad u \in \mathbb{R}^2.   \] 
For finite $U\subset\mathbb Z^2$, the distance $\rho_U(x)=\dist(x,U^c)$
is $1$-Lipschitz and is at least one on $U$. 

We write $\mathsf D(u,r)=\{v\in\mathbb R^2:|v-u|<r\}$
for the open disk and $D(x,r)=\mathsf D(x,r)\cap\mathbb Z^2$ for the lattice disk.
A lattice box of integer side length $N$ is a translate of $\{0,\ldots,N-1\}^2$. 
For $U\subset\mathbb Z^2$ the inner vertex boundary $\partial_{\mathrm{in}}U$
consists of the sites in $U$ with a neighbour in $U^c$, and the outer vertex
boundary $\partial_{\mathrm{out}}U$ consists of the sites in $U^c$ with a
neighbour in $U$. We put $U^\circ=U\setminus\partial_{\mathrm{in}}U$.

Let $(X_n)_{n\ge0}$ be simple random walk on $\mathbb Z^2$. We write
$\mathbb P_x,\mathbb E_x$ for its law and expectation when $X_0=x$,
and $\mathbb P_\mu$ for its law when $X_0$ has distribution $\mu$.
For $U\subset\mathbb Z^2$, let
\[
  \tau_U=\inf\{n\ge0:X_n\in U\},
  \qquad
  \tau_U^+=\inf\{n\ge1:X_n\in U\}.
\]
The walk exits $U$ at time $\tau_{U^c}$. For finite $U$ and $x,y\in \mathbb{Z}^2$,
its Green function $G_U(x,y)$ is the expected number of visits to $y$
under $\mathbb P_x$ at times $0\le n<\tau_{U^c}$.

For nonnegative quantities $f,g$, we write $f\lesssim g$ or $g\gtrsim f$
if $f\le Cg$ for a constant $C$ uniform over the range in question,
and $f\asymp g$ if both $f\lesssim g$ and $g\lesssim f$.
The constants may depend on the fixed parameters in the statement.
We indicate a dependence by a subscript, as in $C_\delta$ or
$\lesssim_\delta$. Positive constants $c,C$ may change from line to line.
Numbered constants retain their values once chosen.

\section{Preliminaries}
\label{sec:prelim}
  
In Subsection~\ref{sec-orthogonal-decomposition}, we recall the orthogonal decomposition of the DGFF
introduced in~\cite{FLW26} and derive several identities involving
equilibrium averages and capacities.
Subsection~\ref{sec:geometry-capacity} collects geometric estimates near the boundary
and compares discrete and continuum capacities.
In Subsection~\ref{sec:green-binding}, we state our estimates on the Green function
and the increments of the binding field.
Finally, we collect some Gaussian concentration and correlation
inequalities in Subsection~\ref{sec:gaussian-inequalities} and establish stochastic comparison
results for the DGFF under the hard wall conditioning in Subsection~\ref{sec:hard-wall-comparison}.

\subsection{The DGFF and its orthogonal decomposition} 
\label{sec-orthogonal-decomposition}  

\paragraph{The DGFF as a standard Gaussian.}
For a finite set $W\subset\Z^2$, we equip the space
\[
  \mathcal D_D\coloneq
  \{f\colon\Z^2\to\R\colon f=0\text{ on }W^c\}
\]
with the \emph{Dirichlet inner product}
\begin{equation}\label{eq:intro-dirichlet}
  \mathcal E(f,g)\coloneq\langle-\Delta f,g\rangle
  =\frac18\sum_{x\in\Z^2}\sum_{y\sim x}
  \bigl(f(x)-f(y)\bigr)\bigl(g(x)-g(y)\bigr),
\end{equation}
where $\langle\cdot,\cdot\rangle$ denotes the usual inner product
on $\ell^2(\Z^2)$ and
$\Delta f(x)=\frac{1}{4} \sum_{y\sim x}(f(y)-f(x))$.

\begin{definition}\label{def:GFF}
The DGFF $h^W$ on $W$ with zero boundary condition is a standard Gaussian random vector
in $(\mathcal D_D,\mathcal E)$. Equivalently, its law on $\R^W$
has density proportional to $\exp\{-\tfrac12\mathcal E(h,h)\}$
with respect to $\prod_{x\in W}\dif h(x)$.
\end{definition}

This agrees with~\eqref{eq:intro-green}, since $G_W$ is the inverse
of $-\Delta$ on $W$ in $\mathcal{D}_{W}$. 
In particular, the coordinates of $h^W$ in any orthonormal basis
of $(\mathcal D_W,\mathcal E)$ are independent standard Gaussians.
Thus the projections of $h^W$ onto mutually orthogonal subspaces
are independent.
This leads to the following: 

\paragraph{The Gibbs--Markov decomposition.}
For $\Gamma\subset W$, the orthogonal complement of
$\mathcal D_{W\setminus\Gamma}$ in $\mathcal D_W$ consists of
the functions that are harmonic on $W\setminus\Gamma$.
Indeed, $\mathcal E(f,g)=0$ for all $g\in\mathcal D_{W\setminus\Gamma}$
if and only if $\Delta f=0$ on $D\setminus\Gamma$.

This gives the Gibbs--Markov decomposition
(see, e.g.,~\cite{Biskup20})
\begin{equation}\label{eq:gibbs-markov-decomposition}
  h^W=\varphi^{W\mid\Gamma}+h^{W\setminus\Gamma},
\end{equation}
where the is projection of $h^{W}$ onto space of harmonic functions on $W \setminus \Gamma$, and is  called the \emph{binding field}, given by 
\begin{equation}\label{eq:def-binding-field}
  \varphi^{W\mid\Gamma}_x
 : =\E\bigl[h^D_x\mid(h^D_y)_{y\in\Gamma}\bigr] \,,
  \quad x\in\Z^2.
\end{equation}
The second field in \eqref{eq:gibbs-markov-decomposition} is  
the projection of $h^W$ onto this $\mathcal D_{W\setminus\Gamma}$, which is DGFF on  $W \setminus \Gamma$ with zero boundary condition. The two fileds are independent of each other.  Thus   we have
\begin{equation}
  \E\bigl[
    \varphi^{W\mid \Gamma}_x
    \varphi^{W\mid \Gamma}_y
  \bigr]
  =G_W(x,y)-G_{W \setminus \Gamma}(x,y),
  \qquad x,y\in \mathbb{Z}^2. \label{eq-covariance-binding}
\end{equation} 
 
\paragraph{The capacitor and the equilibrium average.}
Let $V\subset W\subset\Z^2$ with $V$ nonempty and $W$ finite. The discrete analog of~\eqref{eq:cap-continuum} is the \emph{capacity} of $V$ relative to $W$, given by
\begin{equation}\label{eq:cap-discrete}
\Cap^{W}(V)\coloneq\frac12\,
\min\Bigl\{\mathcal E(\psi,\psi)\colon
\psi\colon\Z^2\to\R,\ \psi=1\text{ on }V,\ \psi=0\text{ on }W^c\Bigr\}\,.
\end{equation} 
The unique minimizer in~\eqref{eq:cap-discrete} is called the \emph{equilibrium potential} or the \emph{capacitor} of $V$ relative to $W$,  denoted by  $\psi_V^W$. It is the unique solution to 
\begin{equation}\label{eq:intro-capacitor}
\begin{cases}\ 
\Delta\psi^{W}_V=0  \text{ on } W\setminus V\,,\\
\ \psi^{W}_V=1 \text{ on }V\ , \
\psi^{W}_V=0 \text{ on }W^c\,.
\end{cases}
\end{equation}
By the optional stopping theorem, $\psi^{W}_V$ satisfies
\begin{equation}
\psi^{W}_V(x)=\P_x\bigl(\tau_V<\tau_{W^c}\bigr)\,,\qquad x\in\Z^2\,.
\end{equation}
 
Recall that the escape probability
$ \mathrm{esc}_V^W(x)
 =\P_x(\tau_{W^c}<\tau_V^+)\ind{x\in V}$ for $ x\in\Z^2 $,
is supported on $\partial_{\mathrm{in}}V$.
Conditioning on the first step gives, for $x\in V$,
\[
  (-\Delta)\psi_V^W(x)
  =\frac{1}{4} \sum_{y\sim x}\bigl(1-\psi_V^W(y)\bigr)
  =\mathrm{esc}_V^W(x).
\]
Since both sides vanish on $W\setminus V$, this yields 
\begin{equation}
  (-\Delta)\psi_V^W(x)  =\mathrm{esc}_V^W(x)
  \qquad\text{on }W\,. 
  \label{eq:esi-laplace-psi}
\end{equation}
In particular, 
$\mathcal E(f,\psi_V^W)=\langle f,\mathrm{esc}_V^W\rangle$
for every $f\in\mathcal D_W$. Taking $f=\psi_V^W$ gives
\begin{equation}\label{eq:def-Cap}
  2\Cap^W(V)=\sum_{x\in V}\mathrm{esc}_V^W(x)\, , \quad 
  \overline{\mathrm{esc}}_V^W(x)
  =\frac{\mathrm{esc}_V^W(x)}{2\Cap^W(V)}. 
\end{equation}  
Thus the orthogonal projection of $f$ onto
$\operatorname{span}\{\psi_V^W\}$ is given by
$ \frac{\mathcal E(f,\psi_V^W)}{\mathcal E(\psi_V^W,\psi_V^W)} \,\psi_V^W$, where the coefficient is exactly the \emph{equilibrium average} of $f$ on
$\partial_{\mathrm{in}}V$:
\begin{equation}
    \frac{\mathcal E(f,\psi_V^W)}{\mathcal E(\psi_V^W,\psi_V^W)}
    =\langle\overline{\mathrm{esc}}_V^W,f\rangle
    =\sum_{x\in\partial_{\mathrm{in}}V}
      \overline{\mathrm{esc}}_V^W(x)f(x) . \label{eq:projection}
\end{equation} 

\begin{lemma}\label{lem:decomposition}
Then the Dirichlet space $(\mathcal D_W,\mathcal E)$ admits
the orthogonal decomposition
\begin{align}
  \mathcal D_W
  &=\operatorname{span}\{\psi_V^W\}
  \oplus
  \bigl\{f\in\mathcal D_W\colon
  \langle\overline{\mathrm{esc}}_V^W,f\rangle=0\bigr\}.  \\
  f
 & =\langle\overline{\mathrm{esc}}_V^W,f\rangle\psi_V^W
  +\bigl(f-\langle\overline{\mathrm{esc}}_V^W,f\rangle
  \psi_V^W\bigr). \label{eq-orthogonal-decomposition}
\end{align}
Moreover, the projections of $h^W$ onto orthogonal subspaces
are independent, and
\begin{equation}\label{eq:var-equilibrium-avg}
  \Var\bigl(\langle\overline{\mathrm{esc}}_V^W,h^W\rangle\bigr)
  =\frac{1}{\mathcal E(\psi_V^W,\psi_V^W)}
  =\frac{1}{2\Cap^W(V)}.
\end{equation}
\end{lemma}

\begin{proof}
The identity~\eqref{eq:projection} proves the asserted
orthogonal decomposition and~\eqref{eq-orthogonal-decomposition}.

To show the independence, note that for every
$f,g\in\mathcal D_W$, we have
\begin{align}
  \E\bigl[\mathcal E(h^W,f)\mathcal E(h^W,g)\bigr]
  &=\sum_{x,y\in W}(-\Delta f)(x)G_W(x,y)(-\Delta g)(y)
  \nonumber\\
  &=\sum_{x\in W}(-\Delta f)(x)g(x)
  =\mathcal E(f,g),
  \label{eq:dirichlet-covariance}
\end{align}
where we used that $G_W(-\Delta f)=f$
on $W$ for every $f\in\mathcal D_W$.
Since the random variables $\mathcal E(h^W,f)$,
$f\in\mathcal D_W$, are jointly Gaussian, it follows that
the projections of $h^W$ onto any two orthogonal subspaces
of $\mathcal D_W$ are independent.

Finally, taking $f=g=\psi_V^W$
in~\eqref{eq:dirichlet-covariance} and using~\eqref{eq:projection},
we obtain
\[
 \Var\bigl(\langle\overline{\mathrm{esc}}_V^W,h^W\rangle\bigr)
  =\frac{\Var\bigl(\mathcal E(h^W,\psi_V^W)\bigr)}
        {\mathcal E(\psi_V^W,\psi_V^W)^2}
  =\frac{1}{\mathcal E(\psi_V^W,\psi_V^W)}
  =\frac{1}{2\Cap^W(V)}.
\]
This completes the proof. 
\end{proof}

 \paragraph{The decomposition of $h^{W_N}$ on $V_N$.}
We now give a geometric interpretation of the decomposition
\eqref{eq:intro-decomp-VN}.
Since $\psi_{V_N}$ is harmonic on
$W_N\setminus\partial_{\mathrm{in}}V_N$, we have
$\operatorname{span}\{\psi_{V_N}\}
  \subset
  \mathcal D_{W_N\setminus\partial_{\mathrm{in}}V_N}^{\perp}, $
where the orthogonal complement is taken in $\mathcal D_{W_N}$.
Thus, by Lemma~\ref{lem:decomposition}, we have the orthogonal
decomposition
\begin{align}
  \mathcal D_{W_N}
  &=
  \operatorname{span}\{\psi_{V_N}\}
  \oplus
  \Bigl\{
    f\in\mathcal D_{W_N\setminus\partial_{\mathrm{in}}V_N}^{\perp}
    \colon
    \langle\overline{\mathrm{esc}}_{V_N},f\rangle=0
  \Bigr\}  \oplus
  \mathcal D_{W_N\setminus\partial_{\mathrm{in}}V_N}.
\end{align}
The projections of $h^{W_N}$ onto these three subspaces are,
respectively, 
\begin{equation}
\langle\overline{\mathrm{esc}}_{V_N},h^{W_N}\rangle
\psi_{V_N} \ , \quad
    \varphi^\perp \ , \quad
    h^{W_N\setminus\partial_{\mathrm{in}}V_N},
\end{equation} 
where $\varphi^\perp$ is as in~\eqref{eq:intro-phi-perp}.
Restricting these three projections to $V_N$ yields
the independent decomposition~\eqref{eq:intro-decomp-VN}.

\paragraph{Equilibrium averages on subsets.}
We record two identities that allow us to compare equilibrium
averages on nested sets.

\begin{lemma}\label{lem:equilibrium-identities}
Let $K\subset V\subset W\subset\Z^2$ with $K$ nonempty and $W$ finite.
We have the last-exit decomposition
\begin{equation}\label{eq:last-exit-decomposition}
   (G_{W}\,\mathrm{esc}^{W}_{V})(x)= \sum_{y\in V}G_W(x,y)\mathrm{esc}_V^W(y) = \psi_V^W(x) \ , \quad 
    x\in W,
\end{equation}
and
\begin{equation}\label{eq:capacity-ratio}
 \frac{\Cap^W(K)}{\Cap^W(V)} =  \P_{\overline{\mathrm{esc}}_V^W}(\tau_K<\tau_{W^c}) . 
\end{equation}
\end{lemma}

\begin{proof}  
Applying $G_W$ to $(-\Delta)\psi_V^W=\mathrm{esc}_V^W$ on $W$
gives~\eqref{eq:last-exit-decomposition}.
Alternatively, this identity follows directly by observing that,
for every $x\in W$ and $y\in V$,
\[
  \P_x\bigl(\tau_V<\tau_{W^c},\,X_{\sigma_V}=y\bigr)
  =G_W(x,y)\,\mathrm{esc}_V^W(y),
\]
where $\sigma_V=\sup\{0\le n<\tau_{W^c}\colon X_n\in V\}$
is the last visit to $V$ before exiting $W$.

Applying \eqref{eq:def-Cap}, since $\psi_V^W=1$ on $K$ and    $G_W$ is symmetric, and using \eqref{eq:last-exit-decomposition} twice  we have  
 \begin{align}
 2\Cap^W(K) & =\langle \mathbf{1},\mathrm{esc}_K^W\rangle=\langle\psi_V^W,\mathrm{esc}_K^W\rangle  =\langle G_W \mathrm{esc}_V^W ,\mathrm{esc}_K^W\rangle \\
 & =\langle\mathrm{esc}_V^W,G_W\mathrm{esc}_K^W\rangle  = \langle\mathrm{esc}_V^W,\psi_K^W\rangle .
 \end{align}  
Dividing by $2\Cap^W(V)$ gives~\eqref{eq:capacity-ratio}.
\end{proof}

\subsection{Boundaries and capacities}
\label{sec:geometry-capacity}

\paragraph{Boundary regularity.} Although serveal main results are stated for domains with
$C^{1,1}$ boundaries, many estimates below hold
under weaker regularity assumptions. We therefore recall
the following notions of boundary regularity.

\begin{definition}
  \label{def:Lip}
Let $\mathsf{V}\subset\mathbb{R}^2$ be a domain. 
We say $\mathsf{V}$ is a Lipschitz (respectively, $C^{1,1}$)
domain if for every $u\in\partial\mathsf{V}$ there exist
an isometry
$\mathcal{O}_u:\mathbb{R}^2\to\mathbb{R}^2$
with $\mathcal{O}_u(u)=0$, constants $l,l'>0$ and
a Lipschitz (respectively, $C^{1,1}$) function $\gamma$
on $[-l,l]$ with $\gamma(0)=0$,
$l'\ge 2\,\mathrm{Lip}(\gamma)\,l$ such that,
in the coordinates $\tilde{v}:=\mathcal{O}_u(v)$,
the rectangle
\begin{equation}
  \tilde {\mathsf{Q}}
  =\{(\tilde{v}_1,\tilde{v}_2):
      |\tilde{v}_1|<l,\ |\tilde{v}_2|<l'\}
\end{equation}
satisfies
\begin{equation}
  \mathcal{O}_u(\mathsf{V})\cap\tilde {\mathsf{Q}}
  =\{\tilde{v}\in\tilde {\mathsf{Q}}:
      \tilde{v}_2>\gamma(\tilde{v}_1)\},
  \quad
  \mathcal{O}_u(\partial\mathsf{V})\cap\tilde {\mathsf{Q}}
  =\{\tilde{v}\in\tilde {\mathsf{Q}}:
      \tilde{v}_2=\gamma(\tilde{v}_1)\}.
\end{equation}
We refer to the local representation specified by
$(\mathcal O_u,\tilde{\mathsf Q},\gamma)$
as a \emph{local boundary chart}.
\end{definition}

\begin{definition}
  \label{def:ball-cond} We say a domain $\mathsf{V}\subset \mathbb{R}^2$ satisfies  exterior (respectively, interior) ball condition, if for every boundary point $u \in \partial \mathsf{V}$, there  exists $r_u>0$ and $e_{u} \in \mathbb{S}^{1}$ such that and a open ball $ \mathsf{D}(u- r_{u} e_{u},r_u) \subset \mathsf{V}^{c}$ ( respectively, $ \mathsf{D}(u- r_{u} e_{u},r_u) \subset \mathsf{V}$). If  we can take a radius $r>0$ independent of point $u$, we say that $\mathsf{V}$ satisfies the \emph{uniform} exterior (respectively, interior)  ball condition.
\end{definition}

Compactness of $\partial \mathsf{V}$ alone does not imply that the exterior ball
condition is uniform. On the other hand, convex domains satisfy the uniform exterior  ball condition.  
A domain has $C^{1,1}$ boundary if and only if it satisfies both
the uniform interior and exterior ball conditions
(see~\cite[Lemma~2.2]{AKSZ07} or~\cite[Corollary~2]{LP20}).

 \paragraph{Boundary annuli and escape probabilities.}
The following lemma compares discrete and continuum boundary
distances and bounds the number of lattice sites in boundary annuli.
Its proof is given in Appendix~\ref{sec:standard}.

\begin{lemma} 
\label{lem:discrete-continuous-distance}
Let $\mathsf V\subset\mathbb R^2$ be a domain.
\begin{enumerate}[(i)]
  \item Assume $\mathsf V  $   satisfies 
the uniform exterior ball condition.   Then there exist constants $N_0\ge1$ and $c>0$, both depending only on $\mathsf V$,
such that, for every $N\ge N_0$, 
\begin{align}
0\le \rho_{V_N}(x)-N\rho_{\mathsf V}(x/N)\le5,
\qquad x\in V_N, 
\label{eq:disc-cont-additive} \\ 
c\,\rho_{V_N}(x)
\le N\rho_{\mathsf V}(x/N)
\le \rho_{V_N}(x),
\qquad x\in V_N^\circ.
\label{eq:disc-cont-interior}
\end{align} 
\item 
Assume that $\mathsf V$ is a Lipschitz domain. Then there exists a constant 
$C=C(\mathsf V)<\infty$ such that, for all $N\ge1$,  $R_1\ge1$, $R_2\ge R_1+1$  and for every $u\in\mathbb R^2$,
$r\ge1$,  
\begin{align}
    \bigl|D(u,r)\cap(V_{N,R_1}\setminus V_{N,R_2})\bigr| 
  \le C \, r (R_2-R_1). 
  \label{eq:boundary-layer-ball}\\
  |V_{N,R_1}\setminus V_{N,R_2}|
  \le CN(R_2-R_1) , \label{eq:boundary-layer} 
\end{align}   
\end{enumerate} 
\end{lemma}

 The following Lemma is a  variant of Gambles' ruin for planar random walk, whose proof is given in Section \ref{sec:hk}. 
\begin{lemma}\label{escape_prob_estimate} 
Suppose that $\mathsf V\Subset\mathsf W$ and that
$\mathsf V$ satisfies the uniform interior and exterior ball conditions.
There exist constants $\cst{escape-scale}= \cget{escape-scale}(\mathsf{V})>0$  
and $C=C(\mathsf V,\mathsf W)>0$ such that, for all sufficiently large $N$,
all $1\le R\le \cget{escape-scale}N$, and all $y\in V_N\setminus V_{N,R}$,
\begin{equation}
\label{eq-escape-inner-layer}
\P_y\bigl(\tau_{W_N^c}<\tau_{V_{N,R}}\bigr)
\le
C\,\frac{R+1- \rho_{V_N}(y) }{N}.
\end{equation} 
\end{lemma}

\paragraph{Discrete and continuum capacities.}\label{sec:capacity}
Recall the definitions of the discrete and continuum capacities
in~\eqref{eq:cap-discrete} and~\eqref{eq:cap-continuum},
respectively. Let $\mathsf V\Subset\mathsf W$ be two domains.  Recall that $H^1_0(\mathsf W)$ is the closure of $C_c^\infty(\mathsf W)$ in the
Sobolev space $H^1(\R^2)$; its elements vanish a.e. outside $\mathsf W$, and it contains every
Lipschitz function whose support is a compact subset of $\mathsf W$. 
We write
\[
  \mathcal A(\mathsf V,\mathsf W)
  \coloneq
  \bigl\{F\in H^1_0(\mathsf W)\colon
  F=1\text{ a.e.\ on }\mathsf V\bigr\}
\]
for the class of admissible functions in~\eqref{eq:cap-continuum}. Then
 the capacity of $\mathsf V$ relative to $\mathsf W$ is
 \begin{equation}
  \Cap^{\mathsf W}(\mathsf V)\coloneq\frac18\inf_{F\in\mathcal A(\mathsf V,\mathsf W)}\int_{\R^2}|\nabla F(u)|^2\,\dif u \in (0,\infty) . \label{eq:contin-cap}
 \end{equation} 
Here $\nabla F$ is the weak gradient, and the positivity and finiteness of $\Cap^{\mathsf W}(\mathsf V)$ follow  from the Poincar\'e inequality and a standard cutoff argument
(see, e.g., \cite[Lemma~9.3 and Corollary~9.19]{Brezis11}). 
 

The following lemma gives a quantitative comparison
between the discrete and continuum capacities.
Its proof is given in Appendix~\ref{sec:standard}.

\begin{lemma}\label{lem:cap-convergence}
  Let $\mathsf V\Subset\mathsf W$ be domains. Then, for all
sufficiently large $N$,
\[
  \Cap^{W_N}(V_N)\asymp 1.
\]
If, in addition, $\mathsf V$ satisfies the uniform interior
ball condition and $\mathsf W$ satisfies the uniform exterior
ball condition, then there is a constant
$C=C(\mathsf V,\mathsf W)>0$ such that for all   large $N$,
\begin{equation}\label{eq:cap-convergence}
  \bigl|\Cap^{W_N}(V_N)-\Cap^{\mathsf W}(\mathsf V)\bigr|
  \le\frac{C}{N}.
\end{equation}
\end{lemma}

In particular, under the assumptions of
Theorem~\ref{thm:HW-prob}, uniformly in $1\le t\le m_N$,
\[
  \Cap^{W_N}(V_N)\bigl[t-2\sqrt g\log t\bigr]^2
  =
  \Cap^{\mathsf W}(\mathsf V)\bigl[t-2\sqrt g\log t\bigr]^2
  +O \Bigl( \frac{(\log N)^2}{N} \Bigr).
\]
Thus, in proving Theorem~\ref{thm:HW-prob}, it suffices
to establish~\eqref{eq:HW-prob} with the discrete capacity
in place of the continuum capacity.

\subsection{Green function and binding field estimates}
\label{sec:green-binding}

\paragraph{Green function estimates.}
Estimates on the Green function in the bulk are well known
(see, e.g.,~\cite[Theorem~1.17]{Biskup20}).
The following estimate also captures the decay near the boundary,
uniformly over all pairs of lattice sites.
To the best of our knowledge, such an estimate under the uniform
exterior ball condition alone has not appeared in the literature.
Its proof is given in Section~\ref{sec:hk}.

\begin{lemma}\label{lem:Green}
Let $\mathsf V$ be a domain satisfying the uniform exterior
ball condition. Then there exists a constant $C_{\mathsf V}>0$
such that, for all sufficiently large $N$ and all $x,y\in V_N$,
 \begin{equation}
 \left| G_{V_{N}}(x,y) -  \frac{g}{2}  \log  \Bigl( 1+ \frac{\rho_{V_{N}}(x) \rho_{V_{N}}(y)   }{  |x-y|^2 \vee 1}  \Bigr)  \right| \le C_{\mathsf{V}} \min \Bigl\{ 1, \frac{\rho_{V_{N}}(x) \rho_{V_{N}}(y)   }{ |x-y|^2 \vee 1} \Bigr\} . 
 \end{equation}
\end{lemma}

For later use, we note that for any nonempty finite set
$U\subset\mathbb Z^2$, we have
\begin{equation}\label{eq:green-diagonal-general}
  g\log\rho_U(x)-C
  \le G_U(x,x)
  \le g\log(1+\diam(U))+C,
  \qquad x\in U,
\end{equation}
for an absolute constant $C>0$. This follows from
Lemma~\ref{lem:Green} and domain monotonicity of the Green
function, since
$ D(x,\rho_U(x))\subset U\subset D(x,1+\diam(U))$.

\begin{remark}
The continuum analogue of Lemma~\ref{lem:Green} is classical.
For a bounded $C^2$ domain $\mathsf{V}\subset\mathbb R^2$, the Green
function of Brownian motion killed on leaving $\mathsf{V}$ satisfies
\[
G_{\mathsf{V}}^{\rm BM}(x,y)
\asymp
\log\left(1+
\frac{\dist(x,\partial \mathsf{V})\dist(y,\partial \mathsf{V})}{|x-y|^2}\right),
\qquad x\ne y,
\] 
see \cite[Theorem~6.23]{CZ95}.
Varopoulos \cite{Varopoulos2009} establishes a comparison
between discrete and Brownian Green functions in Lipschitz
domains, providing another route to corresponding discrete
bounds in smooth domains.
We  give an entirely discrete, probabilistic proof under
the exterior ball condition alone, allowing boundaries that
need not be Lipschitz. 
\end{remark}

\begin{definition}\label{def:Green-cond}
We say that a nonempty finite set $U\subset\Z^2$
satisfies condition~\eqref{eq-cond-H} with parameter $K>0$
if
\begin{equation}\label{eq-cond-H}
  0\le G_U(x,y)
  \le K\,\frac{\rho_U(x)\rho_U(y)}{1\vee|x-y|^2}
  \qquad\text{for all }x,y\in U.
  \tag{H}
\end{equation}
\end{definition}

 Lemma~\ref{lem:Green} implies that $V_N$
satisfies~\eqref{eq-cond-H} with a constant depending only
on $\mathsf V$.

\paragraph{Binding field increments.}   
Let $U\subset D\subset\Z^2$ be nonempty finite sets.
By~\eqref{eq-covariance-binding}, the variance of an increment of
$\varphi^{D\mid\partial_{\mathrm{in}}U}$, say $\varphi^{D\mid\partial_{\mathrm{in}}U}_{x}
  - \varphi^{D\mid\partial_{\mathrm{in}}U}_{y}$,  can be expressed in terms
of   the Green function.
The following proposition gives estimates on the variance
of individual increments and the covariance between two
increments of the binding field.
Its proof, based on Proposition~\ref{prop:Dif2Bnd},
is given at the end of
Section~\ref{Green-function-difference-estimates}. 
For $x,y\in U$, set
\[
  \ell_U(x,y)\coloneq
  \bigl[(|x-y|^2\vee1)+\rho_U(x)\rho_U(y)\bigr]^{1/2}.
\]

\begin{proposition}\label{prop:L2-norm-phi}  
Let~$U\subset D\subset\mathbb Z^2$ be nonempty finite sets, with $U$ satisfying~\eqref{eq-cond-H} with parameter~$K_U$.  Assume there is a constant $\kappa>0$ such that 
\begin{equation}
\diam(U)\leq \kappa\, \dist(U,D^c)\,.
\end{equation}
There is a constant~$C = C(K_U,\kappa)$  such that, for all~$x,y\in U$,
\begin{align}
&\Bigl|\E\Bigl[
\bigl(\varphi^{D\mid\partial_{\mathrm{in}}U}_{x}
  - \varphi^{D\mid\partial_{\mathrm{in}}U}_{y}\bigr)^2\Bigr]
-g\log\Bigl(1+\frac{|x-y|^2}{\rho_{U}(x)\rho_{U}(y)}\Bigr)\Bigr| \le C\min\Bigl\{1,\frac{|x-y|^2}{\rho_{U}(x)\rho_{U}(y)}\Bigr\}
\,.\label{eq:L2-phi-variance}
\end{align}
Moreover, for all~$x_1,x_2,y_1,y_2\in U$, 
\begin{align}
&\Bigl|\E\Bigl[
\bigl(\varphi^{D\mid\partial_{\mathrm{in}}U}_{x_1}  -\varphi^{D\mid\partial_{\mathrm{in}}U}_{x_2}\bigr)
\bigl(\varphi^{D\mid\partial_{\mathrm{in}}U}_{y_1}
     -\varphi^{D\mid\partial_{\mathrm{in}}U}_{y_2}\bigr)\Bigr]\Bigr| \le 2g\log\Bigl(1+C
\frac{ |x_2-x_1|\,|y_2-y_1|}
{\prod_{i,j=1}^{2} \ell_{U }(x_i,y_j)^{1/2} }
\Bigr)
\,.\label{eq:L2-phi-mixed}
\end{align}
\end{proposition}


\subsection{Concentration and correlation inequalities}
\label{sec:gaussian-inequalities}

\paragraph{Concentration inequalities.}
The increment estimates of the preceding subsection
will allow us to control the fluctuations of the binding
field.
For this purpose, we record the following consequence
of Dudley's entropy bound, the Borell--TIS inequality.
Its proof is given in Appendix~\ref{sec:standard}.

\begin{lemma}
\label{lem:dudley}
Let $D \subset  \mathbb{Z}^2$ be nonempty and finite so that  $1\le \diam(D)<\infty$. 
Let $(\xi_x)_{x \in D}$ be a centered Gaussian process, satisfying that for some  $K>0$ and $\alpha >0$
\begin{equation}
\label{eq:dudley-increment}
  \E \bigl[   |\xi_{x} - \xi_{y}|^2 \bigr]^{1/2} \leq  K \, \Bigl(   \frac{ |x-y|  } { \diam(D)   } \Bigr)^{\alpha}  \text{ for all distinct } x, y \in D .
\end{equation} 
Then the following assertions hold.
\begin{enumerate}[(i)]
  \item  There is a constant $C_\alpha>0$,  depending only on $\alpha$, such that
$
  \E [\max_{x \in D} \xi_x ] \le C_\alpha  K$. 
\item If $\max_{x \in D} \Var(\xi_x) \le M$ for some $M >0$, then for all $t>0$, 
\begin{equation}
 \P\Bigl(\max_{x \in D}  \xi_x  > t\Bigr) \le
\exp\Bigl(-\frac{(t-C_\alpha K)_+^2}{2M}\Bigr)
 \le    e^{C_\alpha^2 K^2/(2M)} \exp\Bigl(-\frac{t^2}{4M}\Bigr). \label{eq:Dudley-Borel-TIS}
\end{equation}
\item If $\max_{x \in D} \Var(\xi_x) \le M>0$, for every $\lambda>0$ there exists
$c(\lambda,\alpha)>0$, depending only on $\lambda$ and $\alpha$, such that
\begin{equation}
  \P\Bigl(\max_{x\in D}|\xi_x|\le\lambda(K+\sqrt M )\Bigr)
  \ge c(\lambda,\alpha) > 0 . 
  \label{eq:dudley-small-ball}
\end{equation}
\end{enumerate} 

\end{lemma}

We will also need a upper bound on the right tail
of the minimum of the GFF.
For this purpose, we use a deviation inequality for convex
functions of Gaussian vectors due to Paouris and Valettas~\cite{PV18},
stated below in its equivalent form for concave functions.
The proof for justifying it application, is given in Appendix~\ref{sec:standard}.

\begin{lemma}
  \label{lem_Gaussian_deviation}
Let $\xi=(\xi_1,\dots,\xi_n)$ be a centered Gaussian vector with arbitrary
covariance matrix. Let $f$ be a concave function such that  $\E[ | f(\xi)| ] < \infty$. Let $\mathrm{Med}[f(\xi)]$ be a median of $f(\xi)$. That is $\P( f(\xi) \ge \mathrm{Med}[f(\xi)]  ) \ge \frac{1}{2} $ and  $\P( f(\xi) \le \mathrm{Med}[f(\xi)]  ) \ge \frac{1}{2} $. Then there is an absolute
constant $c>0$ such that 
\begin{equation}
  \P\Bigl( f(\xi) - \mathrm{Med}[f(\xi)]  > t \, \E  \bigl[   ( \mathrm{Med}[f(\xi)] - f(\xi) )_+  \bigr]   \Bigr)
  \le \frac{1}{2} e^{-ct^2},\quad t > 0 . 
\end{equation} 
Fix $\delta\in(0,1]$ and an integer $N\ge40$.
Let $B_N \subset \mathbb{Z}^2$ be a lattice box of side length $N$.  Let $D_N$ be a subset of $B_N$,   containing a   lattice box of side length $\lfloor \delta N \rfloor$. Then we have, uniformly in $N$, $  \mathrm{Med}[ \min_{x\in D_N}h_x^{B_N}] =-m_N+O_{\delta}(1)$ and $\E (\min_{x\in D_N}h_x^{B_N} )=-m_N+O_{\delta}(1) $.
 Consequently, there are  constants $ c_{\delta}, C_{\delta}>0$ such that 
\begin{equation}
    \P\Bigl(\min_{x\in D_{N}}h_x^{B_N}\ge -m_N+t\Bigr)
    \le C_{\delta} e^{-c_\delta t^2}, \quad t \ge 0 .  \label{eq:prior-estimate}
\end{equation}
 
\end{lemma}
  
\paragraph{Correlation inequalities.}
In the proof of the lower bound in
Theorem~\ref{thm:HWProb}, we will use two correlation
inequalities.   
The following form of Royen's Gaussian correlation
inequality~\cite{Royen14} can be found in
\cite{LM17}. See also Huang~\cite{Huang26} for a supersymmetric
interpretation of Royen's proof.

\begin{lemma}[Gaussian correlation inequality]\label{lem:GCI}
Let $\xi = (\xi_1,\dots,\xi_n)$ be a centered Gaussian  vector with arbitrary covariance matrix. Then for any
$1 \le k < n$,  we have 
\[
  \mathbb{P}\big(  |\xi_i| \le t_i  \,, \ \forall 1 \le i \le n\big)
 \ge 
  \mathbb{P}\big(  |\xi_i| \le t_i \,, \ \forall 1 \le i \le k \big)\,
  \mathbb{P}\big( |\xi_i| \le t_i \ , \ \forall k < i \le n \big).
\]
for every $t_1, \cdots, t_n $ in $(0,\infty)$. 
\end{lemma}

The following Gaussian version of the FKG inequality
is due to Pitt~\cite{Pitt82}. 
\begin{lemma}[FKG inequality] \label{lem:FKG}
Let $X = (X_1, \dots, X_n)$ be a centered Gaussian random vector with covariance matrix $\Sigma = (\Sigma_{ij})$. Suppose that
all covariances are nonnegative, i.e.
\[
  \Sigma_{ij} = \operatorname{Cov}(X_i, X_j) \ge 0 \qquad \text{for all } i, j.
\]
For any two increasing events $A, B \subset  \mathbb{R}^n$
(that is, events whose indicator functions are coordinatewise nondecreasing),
\[
  \mathbb{P}(X \in A \cap B) \ge \mathbb{P}(X \in A)\,\mathbb{P}(X \in B).
\] 
\end{lemma}

 \subsection{Stochastic comparison under  hard wall conditioning} 
\label{sec:hard-wall-comparison}
We collect a few monotonicity properties of the DGFF
under hard wall conditioning that will be used in the
proof of Theorem~\ref{thm:Repulsion-height}.
The proofs of the two lemmas below are given in
Appendix~\ref{sec:standard}.

For a finite set $V\subset\Z^2$ and a deterministic function
$f\colon\Z^2\to\R$, let
\[
  h_x^{V,f}\coloneq h_x^V+\E_x[f(X_{\tau_{V^c}})] \ , \quad   x\in\Z^2
\]
be the DGFF on $V$ with boundary values $f$. 

Inspired by \cite[Lemma~3.1]{Deu96}, the following lemma shows that
raising the hard wall, enlarging the region on which it is imposed,
or raising the boundary values pushes the conditioned field upward,
in the sense of stochastic domination.

\begin{lemma}
\label{lem:monotone-boundary-value}
Let $U\subset V\subset\mathbb Z^2$ with $V$ finite, and let
$F\colon\mathbb R^V\to\mathbb R$ be a coordinatewise increasing
Borel function. The following comparisons hold, whenever the
conditional expectations are well defined.
\begin{enumerate}[(i)]
\item Suppose that $U\subset U'\subset V$. Let
$\ell\colon U\to\mathbb R$ and $\ell'\colon U'\to\mathbb R$
satisfy $\ell\le\ell'$ on $U$. Then
\begin{equation}
  \E\bigl[F(h^V)\bigm|h^V\ge\ell \text{ on }U\bigr]
  \le
  \E\bigl[F(h^V)\bigm|h^V\ge\ell' \text{ on }U'\bigr].
\end{equation}

\item Let
$\ell\colon U\to\mathbb R$. If $f\le g$ on $\partial_{\mathrm{out}}V$, then
\begin{equation}
   \E\bigl[F(h^{V,f})\bigm|h^{V,f}\ge \ell \text{ on }U\bigr] \le
    \E\bigl[F(h^{V,g})\bigm|h^{V,g}\ge \ell  \text{ on }U\bigr].
\end{equation}
\end{enumerate}
\end{lemma}

As a consequence, the repulsion height of the GFF at a fixed site is
a nondecreasing $1$-Lipschitz function of the height
of a constant hard wall.

\begin{corollary} 
\label{cor:wall-height}
Let $U\subset V\subset\mathbb Z^2$ with $V$ finite.
For every $x\in V$ and all real $a\le b$,
\[
  0\le
  \E\bigl[h_x^V\bigm|h^V\ge -a \text{ on }U\bigr]
  -
  \E\bigl[h_x^V\bigm|h^V\ge -b \text{ on }U\bigr]
  \le b-a.
\]
\end{corollary}

\begin{proof}[Proof of Corollary \ref{cor:wall-height}]
The lower bound follows from
Lemma~\ref{lem:monotone-boundary-value}(i), since $-b\le -a$.
For the upper bound, apply part~(ii) with $F(h)=h_x$ and constant
boundary values $f\equiv a$ and $g\equiv b$. Since
$h^{V,f}=h^V+a$ and $h^{V,g}=h^V+b$, this gives
$ a+\E [h_x^V\bigm|h^V\ge -a \text{ on }U ]
 \le
  b+\E [h_x^V\bigm|h^V\ge -b \text{ on }U ]$, as required. 
\end{proof}

We next keep the hard wall fixed at height zero on $U$
and vary the ambient domain. Recall that
$\Omega^V_{U,+}\coloneq
  \{h^V_x\ge0\text{ for all }x\in U\}$. 
The following lemma shows that enlarging the ambient
domain makes the conditioned field on $U$
stochastically higher.

\begin{lemma} 
\label{lem:hard-wall-domain-monotonicity}
Let $U\subset V\subset V'\subset\mathbb Z^2$ with $V'$ finite.
For every coordinatewise increasing Borel function
$F\colon\mathbb R^U\to\mathbb R$ for which both conditional
expectations are well defined,
\[
 \E\bigl[F((h_y^V)_{y\in U})\bigm|\Omega^V_{U,+}\bigr]
  \le
  \E\bigl[F((h_y^{V'})_{y\in U})\bigm|\Omega^{V'}_{U,+}\bigr].
\]
\end{lemma}

\section{The right tail of the minimum}
\label{sec:proof-HWProb}

 We first establish the upper and
lower bounds in Theorem~\ref{thm:HWProb} in
Subsections~\ref{sec:upper} and~\ref{sec:lower}, respectively.
In the final subsection, we adapt these arguments to prove
Theorem~\ref{thm:HWProb-zero}.

For the probability bounds in~\eqref{eq:HWProb}, it suffices
to consider $1\le s\le m_N$.
Indeed, once the lower bound at $s=1$ and $L=1$ is established,
monotonicity gives, for every $s \in (-\infty,1)$ and every admissible $L$, 
\begin{equation}
   \P\bigl(h^{V_N^\circ}+\eta^{V_N}\ge-m_N+s
  \text{ on }V_{N,L}\bigr) \ge
  \P\bigl(h^{V_N^\circ}+\eta^{V_N}\ge-m_N+1
  \text{ on }V_N\bigr)\ge c,\label{eq:taking-care-s-less-1}
\end{equation}  
which implies the lower bound in~\eqref{eq:HWProb} for $s \in (-\infty,1)$.
For the upper bound, we just have to verify that the exponent $\frac{N}{L_\star}\mathsf H_{N,s}(L_\star)^2$ is bounded. 
Since $\mathsf H_{N,s}(N)=s<1$, the definition of $L_\star$ gives
$L_\star \ge N$. Moreover, $L\le\inrad(\mathsf V)\,N/2$ implies
$m_L\le m_N+O_{\mathsf V}(1)$, so
$
  \mathsf H_{N,s}(L_\star)
  =1\vee(m_L-m_N+s)\le C_{\mathsf V}. $
Thus $\frac{N}{L_\star}\mathsf H_{N,s}(L_\star)^2\le C_{\mathsf V}^2$ as required.

For $1\le s\le m_N$, we estimate the hard wall probability
on the boundary annuli $A_{N,R}$ defined below.
 Recall that   $\rho_U(x) = \mathrm{dist}(x, U^{c})$.  
For each $R\ge1$, let
\[
A_{N,R}\coloneq   \{x\in V_N^{\circ}:R\le \rho_{V_N}(x) <2R\} = V_{N}^{\circ} \cap  (V_{N,R} \setminus V_{N,2R})
\]
be the boundary annulus at scale $R$.

\subsection{Proof of the upper bound in Theorem~\ref{thm:HWProb}}\label{sec:upper}


\begin{proposition}
\label{prop:annulus-estimate}
There exist constants $ c,C\in(0,\infty)$   depending only on $\mathsf V$ and $\mathsf W$, such
that the following holds. If $100\le R\le \cget{escape-scale}N/2$ and
$\mathsf{H}_{N,s}(R)\ge1$, then
\begin{equation}
\label{eq:annulus-estimate}
\P  \Bigl(  h^{V^{\circ}_N} +  \eta^{V_N} \ge - m_N + s \text{ on } A_{N,R}  \Bigr)   
\le
C\exp \Bigl\{   -c\frac{N}{R}  \mathsf{H}_{N,s}(R)^2\Bigr\}. 
\end{equation}
\end{proposition}

   \begin{proof}[Proof of the upper bound in Theorem~\ref{thm:HWProb}]
Recall that it suffices to prove for $1 \le s \le m_N$. 

First suppose that $L_\star\le \cget{escape-scale}N/2$. Take
$R=100\vee L_\star$. For all large $N$, we have
$100\le R\le \cget{escape-scale}N/2$. Since $R\ge L_\star\ge L$, we have 
$
A_{N,R}\subset V_{N,L}$ and $
\mathsf H_{N,s}(R)\ge \mathsf H_{N,s}(L_\star)\ge1$. 
Thus by monotonicity and Proposition~\ref{prop:annulus-estimate} we obtain 
\[
\P\bigl(h^{V_N^\circ}+\eta^{V_N}\ge -m_N+s
 \text{ on }V_{N,L}\bigr)
\lesssim \exp\Bigl\{-c\frac{N}{R}\mathsf H_{N,s}(R)^2\Bigr\} \lesssim \exp\Bigl\{-c'\frac{N}{L_{\star}}\mathsf H_{N,s}(L_{\star})^2\Bigr\} 
\]
The last inequality follows from $1\le L_\star\le R\le 100L_\star$ and 
$\mathsf H_{N,s}(R)\ge \mathsf H_{N,s}(L_\star)$.

Now suppose that $L_\star>\cget{escape-scale}N/2$. If $L_\star>L$,
then the continuity of $\mathsf H_{N,s}$ and the definition of
$L_\star$ give $\mathsf H_{N,s}(L_\star)=1$. Thus
\[
\frac{N}{L_\star}\mathsf H_{N,s}(L_\star)^2
\le \frac{2}{\cget{escape-scale}},
\]
and the upper bound in Theorem~\ref{thm:HWProb} follows since the probability
is at most one.

It remains to consider $L_\star=L>\cget{escape-scale}N/2$.
Since $L\asymp N$, it suffices to prove an upper bound of the form
$C\exp\{-c\mathsf H_{N,s}(L)^2\}$ for the probability $\P ( h^{V^{\circ}_N} +  \eta^{V_N} \ge - m_N + s \text{ on } V_{N,L}   ) $. 
 
Choose $u\in\mathsf V$ such that $\dist(u,\mathsf V^c)=\inrad(\mathsf V)$.
Let $B$ be the lattice box of side
$\lfloor L/10\rfloor$ centered at $Nu$, that is,
$
B:= (Nu+\lfloor L/10\rfloor
 [-\tfrac12,\tfrac12 )^2 )\cap\mathbb Z^2$. We claim that 
 \begin{equation}
 B\subset V_{N,L} .
 \end{equation}
Indeed for every $x\in B$, we have $|x-Nu|\le  L/10$. Since
$V_N^c\subset (N\mathsf V)^c$ and $L\le\inrad(\mathsf V)\,N/2$, it follows that
$
\rho_{V_N}(x)
\ge N \rho_{\mathsf{V}}(u) -|x-Nu|
\ge \inrad(\mathsf V)\,N-\frac{L}{10}
\ge L $.

By the Gibbs--Markov decomposition~\eqref{eq:gibbs-markov-decomposition},
for $z\in B$ we write
\[
  h_z^{V_N^\circ}=h_z^B+\phi_z,
  \qquad
  \phi_z\coloneq\varphi_z^{V_N^\circ\mid\partial_{\mathrm{out}}B}.
\]
Here $h^B$ is a zero-boundary DGFF in $B$, independent of $\phi$. 

Let $B^\diamond$ be the central half of $B$, and let $x^\diamond$
be the minimum point of $h^B$ on $B^\diamond$, that is,
\[
B^\diamond
:=\Bigl(Nu+\lfloor L/10\rfloor
 \bigl[-\tfrac14,\tfrac14\bigr)^2\Bigr)\cap\mathbb Z^2 \quad \text{ and } \quad 
x^\diamond:=\arg\min_{z\in B^\diamond}h_z^B.
\] 
Conditional on $h^B$, the point $x^\diamond$ is fixed and
$\phi_{x^\diamond}+\eta_{x^\diamond}^{V_N}$ is centered Gaussian.
Since $\Var(\phi_z)=G_{V_N^\circ}(z,z)-G_B(z,z)$ for $z\in B$,
combining~\eqref{eq: eta-dominated-by-phi-perp}
with~\eqref{eq:intro-decomp-VN} gives 
\begin{equation}
  \Var\bigl(\phi_{x^\diamond}+\eta_{x^\diamond}^{V_N}\mid h^B\bigr)
  \le G_{W_N}(x^\diamond,x^\diamond)-G_B(x^\diamond,x^\diamond)
  \le g\log(N/L)+C\le C'. \label{eq-var-x-dia-1}
\end{equation}  
Here in the second inequality we used~\eqref{eq:green-diagonal-general}.
Whenever $\{ h^{V_N^\circ}+\eta^{V_N}\ge -m_N+s    \text{ on }  V_{N,L} \}$ happens, since $x^\diamond\in B\subset V_{N,L}$, we have 
$
\bigl(h^B_{x^\diamond}+m_L\bigr)
+\bigl(\phi_{x^\diamond}+\eta_{x^\diamond}^{V_N}\bigr)
\ge m_L-m_N+s=\mathsf H_{N,s}(L)$. 
Hence we get 
\begin{align*}
&\P\bigl(h^{V_N^\circ}+\eta^{V_N}\ge -m_N+s
 \text{ on }V_{N,L}\bigr)\\
&\quad\le
\P\bigl(h^B_{x^\diamond}+m_L\ge\tfrac12\mathsf H_{N,s}(L)\bigr)
+\P\bigl(\phi_{x^\diamond}+\eta_{x^\diamond}^{V_N}
 \ge\tfrac12\mathsf H_{N,s}(L)\bigr) \le C e^{-c \, \mathsf H_{N,s}(L)^2 }.
\end{align*}
Here,  for the first probability in the second line, we apply
\eqref{eq:prior-estimate} in Lemma~\ref{lem_Gaussian_deviation},
using $m_{\lfloor L/10\rfloor}=m_L+O(1)$.
For the second, we combine the variance bound
\eqref{eq-var-x-dia-1} with the Gaussian tail inequality. This completes the proof since $L \asymp N$. 
\end{proof}

 \begin{figure}[tbp]
  \centering
  \includegraphics[width=\textwidth]{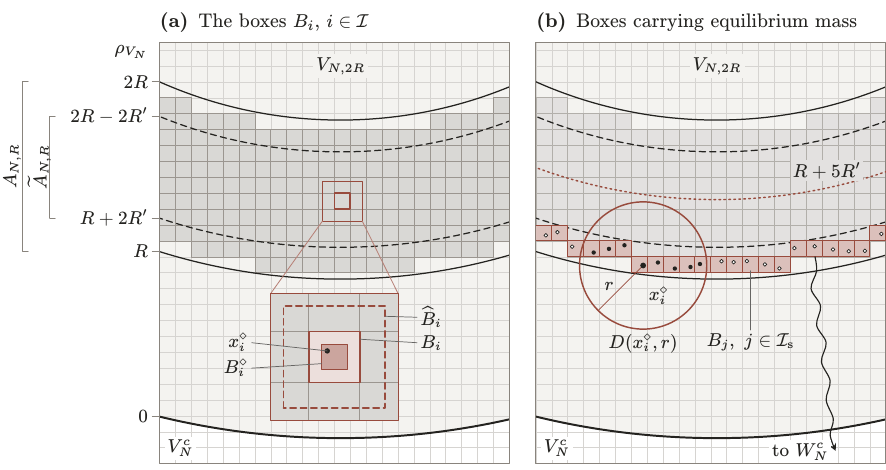}
  \caption{
  (a)~The boxes $B_i$, $i\in\mathcal I$ (grey), lie between the solid curves
  $\rho_{V_N}=R$ and $\rho_{V_N}=2R$, and cover $\widetilde A_{N,R}$, between the
  dashed curves. The inset shows $B_i$, $B_i^\diamond\ni x_i^\diamond$ and $\widehat B_i$.
  (b)~Only the boxes $B_j$, $j\in\mathcal I_{\mathrm s}$, along the outer edge carry
  mass in equilibrium  measure, and they lie below the dotted curve $\rho_{V_N}=R+5R'$. Hence
  $D(x_i^\diamond,r)$ contains only $O(r/R')$ of the points $x_j^\diamond$ (filled dots).}
  \label{fig:annulus-boxes}
\end{figure}

\begin{proof}[Proof of Proposition~\ref{prop:annulus-estimate}] 
For simplicity,  write $\mathsf{H}(R)\coloneq \mathsf{H}_{N,s}(R)$ in this proof. Set
\[
w_R\coloneq 10 \vee \exp \bigl\{  \beta \mathsf{H}(R) /2  \bigr\}\quad  \text{and} \quad  
R'\coloneq  \lfloor R / w_{R}  \rfloor .
\]

We translate the constraint on $h^{V_{N}^{\circ}}+\eta^{V_N}$  to many independent GFFs on smaller boxes in the annulus $A_{N,R}$. To this end, partition $\mathbb Z^2$ into pairwise disjoint lattice boxes of side length $R'$, say $(B_{i})_{i \in \mathbb{Z}^2}$. Precisely,  let $B_i\coloneq \bigl(R' i+[0,R')^2\bigr)\cap\mathbb Z^2 
$ for $ i=(i_1,i_2)\in\mathbb Z^2$.  
Collect all boxes contained in $A_{N,R}$, and denote   
$\mathcal{I}\coloneq
\{i\in\mathbb Z^2:B_i\subset  A_{N,R}\}$. See  Figure~\ref{fig:annulus-boxes}(a) for illustration. Note that we have the inclusion 
\begin{equation}  
\widetilde A_{N,R} 
\coloneqq  V_{N,R+2R'}\setminus V_{N,2R-2R'} \subset B_{\mathcal{I}} :=\bigcup_{i \in \mathcal{I}} B_i  \quad  
\label{eq_annuli_estimate_0}
\end{equation}
Indeed,  since $\rho_{V_N}$ is $1$-Lipschitz and $\diam(B_i)<2R'$, every box intersecting with $\widetilde
A_{N,R}$ is contained in $A_{N,R}$. This gives \eqref{eq_annuli_estimate_0}.

\medskip 
\noindent
\underline{Step 1.}  Recall 
$ B_{\mathcal{I}} \coloneq \bigcup_{i\in\mathcal{I}}B_i$ and denote $\Gamma_{\mathcal{I}} \coloneq \bigcup_{i\in\mathcal{I}}\partial_{\mathrm{in}} B_i$. 
Applying~ the Gibbs--Markov decomposition \eqref{eq:gibbs-markov-decomposition} with
$\Gamma=\Gamma_{\mathcal I}$, we write
\begin{equation}\label{eq:Gibbs-Markov-given-boxes-bnd}
  h^{V_N^\circ}
  =\varphi^{V_N^\circ\mid\Gamma_{\mathcal I}}+\tilde h,
  \qquad
  \tilde h\coloneq h^{V_N^\circ\setminus\Gamma_{\mathcal I}}.
\end{equation}
The fields $\varphi^{V^{\circ}_N \mid \Gamma_{\mathcal{I}}}$ and $\tilde h$ are independent, and the restrictions
$(  \tilde h|_{B_i}: i \in \mathcal{I}) $ are independent   DGFFs on the
boxes $B_i^{\circ}$ with zero boundary condition outside. 
 
For each $i\in\mathcal{I}$, define the central little box 
\begin{equation}\label{eq:annulus-central-box}
 B_i^\diamond\coloneq
\bigl(R'i+[R'/4,3R'/4)^2\bigr)\cap\mathbb Z^2 \subset B_i\,. 
\end{equation}
 The little $B_i^\diamond$ has side length $R'/2$ and satisfies $\dist(B_i^\diamond,\partial B_i)\ge R'/5$. We then define
\begin{equation}
    x_i^{\diamond}  \coloneq  \argmin_{x\in B^{\diamond}_i }\tilde h_x . \label{eq:x-diamond}
\end{equation} 
Then 
$ ( \tilde{h}_{ x_i^{\diamond}} : i \in \mathcal{I} )  $ are independent, with common distribution as $\min_{y \in B_{\mathbf{0}}^{\diamond}} h^{B_{\mathbf{0}}^{\circ}}_y$ where $\mathbf{0}=(0,0)$.  
Recall that $\overline{\mathrm{esc}}_{B_{\mathcal{I}}}$ denote the equilibrium distribution on $B_{\mathcal{I}}$ with respect to $W_N$. We show that there are absolute constants $\Cst{hmin}, c>0$ such that 
\begin{equation}
 \P \Bigl(  \sum_{i \in \mathcal{I}} \overline{\mathrm{esc}}_{B_{\mathcal{I}}}( B_i) \tilde{h}_{ x_i^{\diamond}}  \ge - m_{R'} + \Cget{hmin} + t \Bigr)  \le \frac{1}{c} \,\exp \Bigl\{ - c \, \frac{ t^2}{ \sum_{i \in \mathcal{I}}  \overline{\mathrm{esc}}_{B_{\mathcal{I}}}( B_i) ^2 } \Bigr\} \quad \forall t >0.
 \label{eq_av_h_conc}
\end{equation}
To show this,  applying \eqref{eq:prior-estimate} in Lemma \ref{lem_Gaussian_deviation},    we can therefore find another absolute constant $c'>0$ such that
\begin{equation}
 \P( \tilde{h}_{ x_i^{\diamond} } +  m_{R'} \ge   t ) \le \frac{1}{c } \exp \bigl\{ - c' t^2 \bigr\} \quad t > 0 ,\ i \in \mathcal{I} .  
\end{equation}  
In other words,   $(\tilde{h}_{ x_i^{\diamond}}   +  m_{R'} )_+$ is a sub-Gaussian random variable, with variance parameter $c''>0$. Hence, the independent sum  $\sum_{i \in \mathcal{I}} \overline{\mathrm{esc}}_{B_{\mathcal{I}}}( B_i) (\tilde{h}_{ x_i^{\diamond}}  +  m_{R'} )_+$ is still sub-Gaussian, with variance parameter $c'' \sum_i \overline{\mathrm{esc}}_{B_{\mathcal{I}}}( B_i)^2 $ (see e.g. \cite[Theorem 2.4.9]{Roch24}).  Thus \eqref{eq_av_h_conc} follows from the fact $| \sum_{i \in \mathcal{I}} \overline{\mathrm{esc}}_{B_{\mathcal{I}}}( B_i)  ( \E[ \tilde{h}_{ x_i^{\diamond}} ]    + m_{R'} ) |  \le |  \E[   \max_{y \in B_{\mathbf{0}}^{\diamond}} h^{B_{\mathbf{0}}^{\circ}}_y] - m_{R'} | \le \Cget{hmin}$.  

Integrating the preceding tail bound gives
$\E[(\tilde h_{x_i^\diamond}+m_{R'})_+]\le \Cget{hmin}$ uniformly in $i$ and $R'$.
Since the weights sum to one, applying the concentration bound about the mean
of the weighted sum of the positive parts yields \eqref{eq_av_h_conc}.

Next we show that 
 \begin{equation}
  \label{eq-equilibrium-measure-estimate-1}
    \sum_{i \in \mathcal{I}}  \overline{\mathrm{esc}}_{B_{\mathcal{I}}}( B_i) ^2 \le \max_{i \in \mathcal{I}} \overline{\mathrm{esc}}_{B_{\mathcal{I}}}(B_i)  \lesssim \frac{R'}{N}.
  \end{equation} 
  Indeed, 
for each $i\in\mathcal I$, let
$\widehat{B}_i \coloneq
\bigl(R'i+[-R'/2,3R'/2)^2\bigr)\cap\mathbb{Z}^2 $
be the concentric box of $B_i$ with twice its side length. 
Then, since $\widehat{B}_i \subset W_N $  
\begin{align}
 \mathrm{esc}_{B_{\mathcal{I}}}(B_i) &=  \sum_{x \in B_{i}} \P_{x}( \tau_{W_N^{c}} < \tau^{+}_{B_{\mathcal{I}}}) 
    \le \sum_{x \in B_{i}} \P_{x}( \tau_{\widehat{B}_i^{c}} < \tau^{+}_{B_{i}}) \max_{y \in \partial_{\mathrm{out}} \widehat{B}_{i}} \P_{y} ( \tau_{W_N^{c}} < \tau_{B_{\mathcal{I}}} ) \\
    &  \le 2 \mathrm{Cap}^{\widehat{B}_i}(B_i)  \max_{y \in V_{N,R-2R'} }    \P_{y} ( \tau_{W_N^{c}} < \tau_{ V_{N,R+2R'} } ) \lesssim \frac{R'}{N}  .
\end{align}  
In the last inequality,  we used \eqref{eq-escape-inner-layer} in   Lemma \ref{escape_prob_estimate}, and the fact   $\mathrm{Cap}^{\widehat B_i}(B_i)\lesssim 1$ since
$\widehat B_i$ is the concentric box with twice the side length of $B_i$.

Substituting \eqref{eq-equilibrium-measure-estimate-1} into  \eqref{eq_av_h_conc}, since $N/R'\ge (N/R)w_R $ and $ w_R \ge \exp( \beta/2 \mathsf{H}(R) )$, we get 
\begin{equation}
  \P \Bigl(  \sum_{i \in \mathcal{I}} \overline{\mathrm{esc}}_{B_{\mathcal{I}}}( B_i) \tilde{h}_{ x_i^{\diamond}}  \ge - m_{R'} + 2 \Cget{hmin} \Bigr)  \lesssim \exp \Bigl\{  -  c \frac{N}{R'}  \Bigr\}  \le \exp \Bigl\{  -  c \frac{N}{R} e^{ \beta \mathsf{H}(R) /2 }  \Bigr\} . \label{eq-avg-little-filed}
\end{equation}

\noindent
\underline{Step 2.}
Suppose that $\mathsf H(R)\ge 10\Cget{hmin}+100$. We claim that 
by \eqref{eq-avg-little-filed}, 
\begin{align}
 &  \P\bigl(h^{V_N^\circ}+\eta^{V_N}\ge -m_N+s
 \text{ on } A_{N,R}\bigr) \\
& 
\quad \le   C\exp \Bigl\{  -  c \frac{N}{R} e^{ \beta \mathsf{H}(R) /2 }  \Bigr\}    + 
\P\Bigl(
\sum_{i\in\mathcal I}\overline{\mathrm{esc}}_{B_{\mathcal I}}(B_i)\,
\bigl[ 
 \eta^{V_N}_{x_i^\diamond} + \varphi^{V_N^\circ\mid\Gamma_{\mathcal I}}_{x_i^\diamond} \bigr]  \ge  {\mathsf H(R)}/{4}
\Bigr)   \label{eq:upp-bnd-1} 
\end{align}
Indeed, on the intersection of  events
$\{h^{V_N^\circ}+\eta^{V_N}\ge -m_N+s \text{ on } A_{N,R}\}$ and  $ \{\sum_{i\in\mathcal I}
\overline{\mathrm{esc}}_{B_{\mathcal I}}(B_i)\,
\tilde h_{x_i^\diamond}
\le -m_{R'}+2\Cget{hmin}\}$, we must have  
\begin{align}
  \sum_{i\in\mathcal I}\overline{\mathrm{esc}}_{B_{\mathcal I}}(B_i)\,
\bigl[ 
 \eta^{V_N}_{x_i^\diamond} + \varphi^{V_N^\circ\mid\Gamma_{\mathcal I}}_{x_i^\diamond} \bigr] 
   & \ge -m_N+s+m_{R'}-2\Cget{hmin} \\
   &  = \mathsf{H}(R) -( m_{R} - m_{R'})-2\Cget{hmin}
\ge  {\mathsf H(R)}/{4}.
\end{align} 
In the last inequality, we used $
m_R-m_{R'}
\le 2\sqrt g\log\frac{R}{R'}
\le \frac{1}{2}\mathsf H(R)+2\sqrt g\log 2$ since $w_R= e^{\beta\mathsf H(R)/2}$ and $R'\ge R/(2w_R)$.  Thus at least one of the two weighted sums of $\eta^{V_N}$ and $\varphi^{V_N^{\circ} \mid \Gamma_{\mathcal{I}} }$
 is at least
$\mathsf H(R)/8$, which  proves \eqref{eq:upp-bnd-1}.

Given the filed $\tilde h$, the points $x_i^\diamond$ are determined. Since both $\eta^{V_N}$ and $\varphi^{V_N^{\circ} \mid \Gamma_{\mathcal{I}} }$ are independent of $\tilde h$,
 the two weighted sums in \eqref{eq:upp-bnd-1} are centered Gaussian distribution, conditionally on $\tilde{h}$.  
We shall show, respectively in the next two steps below, that 
\begin{align}
   \Var \Bigl[  \sum_{i\in\mathcal I}\overline{\mathrm{esc}}_{B_{\mathcal I}}(B_i)\,
  \varphi^{V_N^\circ\mid\Gamma_{\mathcal I}}_{x_i^\diamond} \,\Bigm|\, \tilde{h} \Bigr] & \le  C \frac{R}{  N}  \quad   \text{ and }, \label{eq:mean-binding-var} \\
\Var \Bigl[   \sum_{i \in \mathcal{I}  } \overline{\mathrm{esc}}_{B_{\mathcal{I}}}( B_i)  \, \eta^{V_N}_{ x_i^{\diamond}}   \,\Bigm|\, \tilde{h} \Bigr] & \le  C \frac{R}{  N} . \label{eq:mean-eta-var}
\end{align}
Plugging these into \eqref{eq:upp-bnd-1}  and applying the Gaussian tail inequality $\P( \mathcal{N}(0,\sigma^2)>t) \leq C \frac{\sigma}{t} \exp(- \frac{t^2}{2 \sigma^2})$ for all $t,\sigma^{2} >0$, the desired result \eqref{eq:annulus-estimate}.

  Suppose now $1\le \mathsf H(R) \le   10\Cget{hmin}+100$. We can find absolute constant $\Cst{HRsmall}>0$ so that $-m_N+ s \ge - m_{R'} - \Cget{HRsmall}$.   
  For each $i\in\mathcal I$, we apply the orthogonal decomposition
in~\eqref{eq-orthogonal-decomposition} to the DGFF
$\tilde h|_{B_i^\circ}$ and define 
\begin{equation} Z_{i}
=
\sum_{y\in B_i^\diamond}
\overline{\mathrm{esc}}^{B_i^\circ}_{B_i^\diamond}(y)\tilde h_y \quad \text{ and } \quad  \tilde{h}^{i,\perp}   := (\tilde{h}^{i} _x - Z_i )_{x \in B_i^\diamond}
\end{equation}
The variables $(Z_i)_{i\in\mathcal I}$ are mutually independent
and independent of $(\tilde h^{i,\perp})_{i\in\mathcal I}$. Moreover,  $1/\Var(Z_i)=  2\Cap^{B_i^\circ}(B_i^\diamond)\ge c >0$, because the capacities coincide by translation and are bounded  by an absolute constant.  
Moreover, note that $   x_i^{\diamond}  \coloneq  \argmin_{x\in B^{\diamond}_i }\tilde h_x =   \argmin_{x\in B^{\diamond}_i }\tilde \tilde{h}^{i,\perp} _x   $, is measurable with respect to  $\tilde{h}^{i,\perp}$. 

Define $\Psi(t):= - \log \P( \mathcal{N}(0,1) \le t  )$ for $t \in \mathbb{R}$. That is $\P( \mathcal{N}(0,1) \le t  ) = e^{- \Psi(t)} $, so that $\Psi$ is decreasing.
 Since the Gaussian density is log-concave, so is its distribution
function by Pr\'ekopa's theorem~\cite[Theorem~5]{Pre73}.
Then $\Psi$ is convex, and we have  
\begin{align}
& \P\bigl(h^{V_N^\circ}+\eta^{V_N}\ge -m_N+s
 \text{ on } A_{N,R}\bigr)   \\
 &\quad  \le \E \Bigl[   \prod_{i \in \mathcal{I}} \P \Bigl(  Z_i + \tilde{h}^{i,\perp}_{x_i^{\diamond} } + \varphi_{x_i^{\diamond}} + \eta_{x_i^{\diamond}}  \ge  -m_{R'}- \Cget{HRsmall}   \,\Bigm|\, \tilde{h}^{i,\perp} ,\varphi, \eta  \Bigr)  \Bigr] \\
 &\quad  \le  \E \Bigl[ \exp \Bigl\{  - \sum_{i \in \mathcal{I}} \Psi \bigl(   c \,[\,  \tilde{h}^{i,\perp}_{x_i^{\diamond} } + m_{R'} + \varphi_{x_i^{\diamond}} + \eta_{x_i^{\diamond}} + \Cget{HRsmall} \,]\,  \bigr)  \Bigr\} \Bigr] . \label{eq:exp-psi}
\end{align}
Applying Jensen inequality to $\Psi$, we have 
\begin{align}
& \sum_{i \in \mathcal{I}} \Psi \bigl(   c \,[\,  \tilde{h}^{i,\perp}_{x_i^{\diamond} } + m_{R'} + \varphi_{x_i^{\diamond}} + \eta_{x_i^{\diamond}} + \Cget{HRsmall} \,]\,  \bigr) \\
& \ge \sum_{i \in \mathcal{I}} \frac{\overline{\mathrm{esc}}_{B_{\mathcal I}}(B_i)}{ \max_{i \in I}\overline{\mathrm{esc}}_{B_{\mathcal I}}(B_i)  } \Psi \bigl(   c    \,[\,  \tilde{h}^{i,\perp}_{x_i^{\diamond} } + m_{R'} + \varphi_{x_i^{\diamond}} + \eta_{x_i^{\diamond}} + \Cget{HRsmall} \,]\,  \bigr)  \\
& \ge c' \frac{N}{R} \,    \Psi \Bigl(   c    \, \sum_{i \in \mathcal{I}} \overline{\mathrm{esc}}_{B_{\mathcal I}}(B_i)    [\,  \tilde{h}^{i,\perp}_{x_i^{\diamond} } + m_{R'} + \varphi_{x_i^{\diamond}} + \eta_{x_i^{\diamond}} + \Cget{HRsmall} \,]\,  \Bigr) . 
\end{align}
Applying 
\eqref{eq:mean-eta-var} and \eqref{eq:mean-binding-var} again, we get 
\begin{equation}
\P \Bigl(  
\sum_{i\in\mathcal I}\overline{\mathrm{esc}}_{B_{\mathcal I}}(B_i)
\bigl(\varphi^{V_N^\circ\mid\Gamma_{\mathcal I}}_{x_i^\diamond}
     +\eta^{V_N}_{x_i^\diamond}\bigr)
\ge 1   \Bigr)\lesssim e^{-c \frac{N}{R}}\,.
\end{equation}
 On the other hand,   since $\sum_{i\in\mathcal I}\overline{\mathrm{esc}}_{B_{\mathcal I}}(B_i)
 \tilde{h}_{x_i^{\diamond} } $ is the independent sum of $\sum_{i\in\mathcal I}\overline{\mathrm{esc}}_{B_{\mathcal I}}(B_i)
 \tilde{h}^{i,\perp}_{x_i^{\diamond} }$   and $ \sum_{i\in\mathcal I}\overline{\mathrm{esc}}_{B_{\mathcal I}}(B_i) Z_i $, where the later one is a centered Gaussian random variable  It follows from~\eqref{eq_av_h_conc}  that
\begin{align*}
&\P \Bigl(
\sum_{i\in\mathcal I}\overline{\mathrm{esc}}_{B_{\mathcal I}}(B_i)
 \tilde{h}^{i,\perp}_{x_i^{\diamond} }
> -m_{R'}+2\Cget{hmin}
\Bigr) \le
2\P \Bigl(
\sum_{i\in\mathcal I}\overline{\mathrm{esc}}_{B_{\mathcal I}}(B_i)
\tilde h_{x_i^\diamond}>-m_{R'}+2\Cget{hmin}
\Bigr)
\lesssim e^{-c \frac{N}{R}}\,.
\end{align*} 
Using this two estimates,   we thus get   
\begin{equation}
\label{eq:annulus-bounded-height-average}
\E \Bigl[ \exp \Bigl\{  - \sum_{i \in \mathcal{I}} \Psi \bigl(   c \,[\,  \tilde{h}^{i,\perp}_{x_i^{\diamond} } + m_{R'} + \varphi_{x_i^{\diamond}} + \eta_{x_i^{\diamond}} + \Cget{HRsmall} \,]\,  \bigr)  \Bigr\} \Bigr]   \le  e^{- \frac{N}{R} \Psi(C)}    +  e^{-c \frac{N}{R}}   .
\end{equation}
Combining with \eqref{eq:exp-psi},   the desired result \eqref{eq:annulus-estimate} follows.

\medskip  \noindent
\underline{Step 3.}    
 We now   prove \eqref{eq:mean-binding-var}.  By the independence between $\varphi^{V^{\circ}_N \mid \Gamma_{\mathcal{I}}}$ and $\tilde{h}$ we have   
\begin{equation}
\Var \Bigl[  \sum_{i \in \mathcal{I}} \overline{\mathrm{esc}}_{B_{\mathcal{I}}}( B_i)  \, \varphi^{V^{\circ}_N \mid \Gamma_{\mathcal{I}}}_{x_i^{\diamond}}   \,\Bigm|\, \tilde h  \, \Bigr] 
  =
  \sum_{i,j\in  \mathcal{I}}  \overline{\mathrm{esc}}_{B_{\mathcal{I}}}( B_i)\overline{\mathrm{esc}}_{B_{\mathcal{I}}}( B_j)K(x_i^{\diamond},x_j^{\diamond})  \label{eq:mean-binding-var-11}
\end{equation} 
where, for $x,y\in B_{\mathcal I}$, $
K(x,y)\coloneq \E[ \varphi^{V^{\circ}_N \mid \Gamma_{\mathcal{I}}}_x \varphi^{V^{\circ}_N \mid \Gamma_{\mathcal{I}}}_y ] =G_{V_N^{\circ}}(x,y)- \sum_{i\in \mathcal{I}}G_{B_{i}^{\circ}}(x,y)$ is the covariance kernel of $\varphi^{V^{\circ}_N \mid \Gamma_{\mathcal{I}}}$. 
For any pair $(x,y)$ such that $x \in B_i$ and $y \in B_j$, $i \neq j$, we have  $G_{B_{i}}(x,y)=0$ and hence $K(x,y)=G_{V_{N}^{\circ}}(x,y)$. 
  
We begin with showing that the boxes carrying positive equilibrium mass
\begin{equation}
  \mathcal{I}_{\mathrm{s}} := \{ i \in \mathcal{I} : \overline{\mathrm{esc}}_{B_{\mathcal{I}}}( B_i ) > 0 \}  \  \text{ has cardinality } \  |\mathcal{I}_{\mathrm{s}}| \lesssim \frac{N}{R'} . \label{eq-I-supp}
\end{equation}  
Indeed, fix $i\in\mathcal I_{\mathrm{s}}$ and $x\in B_i$ with
$\overline{\mathrm{esc}}_{B_{\mathcal{I}}}(x)>0$. Then there is a nearest-neighbor path, starting from a neighbor of $x$, say $y$,
to $W_N^c$ which does not visit  $\widetilde A_{N,R} \subset B_{\mathcal I} $  by \eqref{eq_annuli_estimate_0}.  Thus  $\rho_{V_N}(y) \le R+2R'$, and hence $\rho_{V_N}(x)\le R+2R'+1$. As
$\diam(B_i)<2R'$ and $R'\ge1$, 
\begin{equation}
  \bigcup_{i\in\mathcal I_{\mathrm{s}}} B_i
 \subset
  V_{N,R}\setminus V_{N,R+5R'}  \label{eq-equilibrium-supp-2}
\end{equation}  
Applying  \eqref{eq:boundary-layer} in  Lemma \ref{lem:discrete-continuous-distance} to the annulus in~\eqref{eq-equilibrium-supp-2},  we see 
there are at most   $CNR'$ sites in $\cup_{i\in\mathcal I_{\mathrm{s}}} B_i$. The boxes $B_i$
are disjoint and each contains $(R')^2$ sites. Thus $(R')^2|\mathcal I_{\mathrm{s}}|\le
CNR'$, proving~\eqref{eq-I-supp}.  Figure~\ref{fig:annulus-boxes}(b) illustrates~\eqref{eq-equilibrium-supp-2}.  

Applying \eqref{eq-equilibrium-measure-estimate-1} and  \eqref{eq-I-supp} to   \eqref{eq:mean-binding-var-11} to  
  we obtain 
\begin{equation} 
\Var \Bigl[  \sum_{i \in \mathcal{I}} \overline{\mathrm{esc}}_{B_{\mathcal{I}}}( B_i)  \, \varphi^{V^{\circ}_N \mid \Gamma_{\mathcal{I}}}_{x_i^{\diamond}}   \,\Bigm|\, \tilde h  \, \Bigr] 
\lesssim 
( \frac{R'}{N})^2 \sum_{i \in    \mathcal{I}_{\mathrm{s}}}  \, \sum_{ j\in    \mathcal{I}_{\mathrm{s}}}   K(x_i^{\diamond},x_j^{\diamond})  
   \label{eq:Var-ePhi}
\end{equation}
 
Lemma~\ref{lem:Green}  yields that, since  $G_{V_N^\circ}\le G_{V_N}$ and  $\rho_{V_{N}^{\circ}(x)} \asymp R $ for every $x \in A_{N,R}$, we have
\begin{equation}
  K(x_i^{\diamond},x_j^{\diamond})   \le  G_{V_N}(x_i^{\diamond},x_j^{\diamond})   \leq C  \log \Bigl( 1 +  \frac{R^2}{|x_i^{\diamond}-x_j^{\diamond}|^2} \Bigr)  \label{eq-K-off-diag-00}
\end{equation}
for all distinct $i,j\in\mathcal I_{\mathrm{s}}$. For the diagonal bound, we also apply
Lemma~\ref{lem:Green} for $B_i^\circ$,  which   gives
\begin{align}
  K(x_i^{\diamond},x_i^{\diamond}) & =  G_{V^{\circ}_N}(x_i^{\diamond},x_i^{\diamond})  - G_{B^{\circ}_i}(x_i^{\diamond},x_i^{\diamond}) \\
  & \le g \log  \rho_{V_{N}^{\circ}}(x_i^{\diamond})   - g \log \rho_{ B^{\circ}_i}(x_i^{\diamond})    + O(1)
  \lesssim  \log ( 1+w_{R}) .\label{eq-K-diag}
\end{align}
 
To estimate  the contribution  to \eqref{eq:Var-ePhi} from the off-diagonal terms,  we fix $i \in \mathcal{I}_{\mathrm{s}}$. We claim that  for each $r\ge R'$, 
\begin{equation} 
 \bigl| \bigl\{j\in\mathcal I_{\mathrm s}:
|x_j^\diamond-x_i^\diamond|<r\bigr\}\bigr| 
\le C\frac r{R'}. \label{eq-dis-x-i-count}
\end{equation} 
 See also Figure~\ref{fig:annulus-boxes}(b).   To show this,  each $j$ counted in~\eqref{eq-dis-x-i-count} satisfies $B_j\subset
D(x_i^\diamond,r+2R')$, since $x_j^\diamond\in B_j$ and $\diam(B_j)<2R'$. Using \eqref{eq-equilibrium-supp-2}, together with    \eqref{eq:boundary-layer-ball}, those boxes $B_j$, with $j\in\mathcal I_{\mathrm s}$ and
$|x_j^\diamond-x_i^\diamond|<r$,  contain at most
$C(r+2R')R'\le 3 C rR'$ lattice sites in total. As the boxes are disjoint and each contains $(R')^2$ sites, \eqref{eq-dis-x-i-count} follows.   

 For $j\ne i$, we have  $|x_j^\diamond-x_i^\diamond|\ge R'/2$. Thus for each $j \in \mathcal{I}_{\mathrm{s}}\setminus\{i\}$ we can find $k \ge 0$ such that 
$2^{k-1}R'\le |x_j^\diamond-x_i^\diamond|<2^kR'$.  Using \eqref{eq-K-off-diag-00}, the fact $R/R' \asymp w_R$, and \eqref{eq-dis-x-i-count}  we get
\begin{align}
  \sum_{ j\in \mathcal{I}_{\mathrm{s}} \setminus \{i\} }
  G_{V_N}(x_i^{\diamond},x_j^{\diamond}) & \lesssim \sum_{k \ge 0 } \sum_{  \substack{j\in\mathcal I_{\mathrm s} \\
R' 2^{k-1} \le |x_j^\diamond-x_i^\diamond| < 2^{k} R'  }}  \log \Bigl( 1 +  \frac{R^2}{ 4^{k-2} (R')^2} \Bigr)
  \\  & \lesssim
   \sum_{k: 2^{k} \le w_R } 2^{k}
  \log \Bigl( 1+\frac{w_R^2}{4^{k}}  \Bigr)
  +
   \sum_{k: 2^{k} > w_R  } 2^k
 \frac{w_R^2}{4^k}
   \lesssim \  w_R .  \label{eq-K-off-diag}
\end{align}  

Plugging \eqref{eq-K-off-diag} and \eqref{eq-K-diag} back into \eqref{eq:Var-ePhi},  we can bound the right-hand side of \eqref{eq:Var-ePhi} from above    by 
\begin{equation}
 C  ( \frac{R'}{N})^2 |\mathcal{I}_{\mathrm{s}}| [w_R  + \log(1+w_R)] \lesssim \frac{R'}{N} w_R  \le  \frac{R}{N},
\end{equation} 
as required in   \eqref{eq:mean-binding-var}. Here we used \eqref{eq-I-supp}.

 \medskip  
 
 \noindent
\underline{Step 4.} It remains to prove \eqref{eq:mean-eta-var}. Since $\eta^{V_N}$ is independent of $\tilde{h}$, 
this follows immediately from the following two claims:
\begin{align}
    \Var \Bigl[   \sum_{i \in \mathcal{I}  } \overline{\mathrm{esc}}_{B_{\mathcal{I}}}( B_i)  \, \eta^{V_N}_{ x_i^{\diamond}}  & -   \sum_{x \in B_{\mathcal{I}}} \overline{\mathrm{esc}}_{B_{\mathcal{I}}}(x)  \, \eta^{V_N}_{x} \,\Bigm|\, \tilde{h} \Bigr]   \le  C\frac{1}{w_R^2}  \frac{R}{  N} \,  ;
    \label{eq_avg_eqlbm_1} \\
    \Var \Bigl[   \sum_{x \in B_{\mathcal{I}}}& \overline{\mathrm{esc}}_{B_{\mathcal{I}}}(x)  \, \eta^{V_N}_{x}  \Bigr]  \le  C \frac{R}{N} \, .
   \label{eq_avg_eqlbm_2}
\end{align} 

 By  assumption
\eqref{eq: eta-dominated-by-phi-perp}, it suffices to prove
\eqref{eq_avg_eqlbm_1} and \eqref{eq_avg_eqlbm_2}
for $\eta^{V_N}=\varphi^\perp$.
For the conditional variance in \eqref{eq_avg_eqlbm_1},
the same comparison applies after conditioning on $\tilde h$:
the sites $x_i^\diamond$ are then fixed, and each of
$\eta^{V_N}$ and $\varphi^\perp$ is independent of $\tilde h$.

We now prove \eqref{eq_avg_eqlbm_1} for $\eta= \varphi^{\perp}$. For $i\in\mathcal I_{\mathrm{s}}$, write 
$\phi_i = \sum_{x \in B_i} \frac{\mathrm{esc}_{B_{\mathcal{I}}}(x)}{\mathrm{esc}_{B_{\mathcal{I}}}(B_i)} \varphi^{\perp}_{x} $.
 Then we can rewrite \eqref{eq_avg_eqlbm_1} with  $\eta= \varphi^{\perp}$ as 
\begin{align} 
&\Var \Bigl[   \sum_{i \in \mathcal{I}_{\mathrm{s}}} \overline{\mathrm{esc}}_{B_{\mathcal{I}}}( B_i)   \bigl(    \varphi^{\perp}_{ x_i^{\diamond}} - \phi_i    \bigr) \,\Bigm|\, \tilde{h} \Bigr] \\
&\qquad= \sum_{i,j \in \mathcal{I}_{\mathrm{s}}} \overline{\mathrm{esc}}_{B_{\mathcal{I}}}( B_i) \overline{\mathrm{esc}}_{B_{\mathcal{I}}}( B_j) \E \bigl[    \bigl(   \varphi^{\perp}_{ x_i^{\diamond}} - \phi_i  \bigr) \bigl(   \varphi^{\perp}_{ x_j^{\diamond}} - \phi_j    \bigr)  \,\bigm|\, \tilde{h} \bigr]. \label{eq_avg_eqlbm_1_01}
\end{align}
For each $i \in \mathcal{I}_{\mathrm{s}}$, we  choose independently at random a site $ y_{i} \in B_{i}  $,  with distribution  $\P(y_i=x)=\frac{\mathrm{esc}_{B_{\mathcal{I}}}(x)}{\mathrm{esc}_{B_{\mathcal{I}}}(B_i)} \ind{x \in B_i}$. Moreover  $\mathcal{Y}=(y_i)_{i \in \mathcal{I}_{\mathrm{s}}}$ is independent of $h^{V^{\circ}_N}$ and $ \eta=\varphi^{\perp}$.  

Conditional on $\tilde h$ and $\varphi^\perp$, each $x_i^\diamond$ is fixed and
$\E[\varphi^\perp_{y_i}\mid\tilde h,\varphi^\perp]=\phi_i$.
Then for all $i,j$,
\[
(\varphi^\perp_{x_i^\diamond}-\phi_i)
(\varphi^\perp_{x_j^\diamond}-\phi_j)
\le
\E\bigl[
(\varphi^\perp_{x_i^\diamond}-\varphi^\perp_{y_i})
(\varphi^\perp_{x_j^\diamond}-\varphi^\perp_{y_j})
\mid \tilde h,\varphi^\perp
\bigr].
\]
(the equality hold when $i \neq j$),  Using the
the tower property and \eqref{eq-equilibrium-measure-estimate-1}, we see that  \eqref{eq_avg_eqlbm_1_01} is bounded from above by
\begin{equation}
 C \Bigl(   \frac{R'}{N} \Bigr) ^2
\E\biggl[ \, 
\sum_{i,j\in\mathcal{I}_{\mathrm{s}}}
 \Bigl| \E\bigl[
(\varphi^\perp_{x_i^\diamond}-\varphi^\perp_{y_i})
(\varphi^\perp_{x_j^\diamond}-\varphi^\perp_{y_j})
\mid \tilde h,\mathcal Y
\bigr] \Bigr| 
\,\biggm|\, \tilde h \,
\biggr].  \label{eq_avg_eqlbm_1_02}
\end{equation} 
  
 The field $\varphi^\perp$ is independent of $(\tilde h,\mathcal Y)$, so after
conditioning on $(\tilde h,\mathcal Y)$  we can treat all sites $x_i^\diamond, y_i$ as fixed. We thus apply \eqref{eq:L2-phi-mixed} in Proposition \ref{prop:L2-norm-phi}   to $\varphi^{\perp}$,  as  by the definition \eqref{eq:intro-phi-perp}, $\varphi^{\perp}_{x}- \varphi^{\perp}_{y} = \varphi_x^{ W_N \mid\, \partial_{\mathrm{in}} V_N }  - \varphi_y^{ W_N \mid\, \partial_{\mathrm{in}} V_N } $.  
Since $R'\le R/10$, each value of $\ell_{V_N^\circ}$ in~\eqref{eq:L2-phi-mixed} is
comparable to $R+|x_i^\diamond-x_j^\diamond|$. Thus it gives
\begin{align} & \sum_{i,j\in\mathcal{I}_{\mathrm{s}}}
 \Bigl| \E\bigl[
(\varphi^\perp_{x_i^\diamond}-\varphi^\perp_{y_i})
(\varphi^\perp_{x_j^\diamond}-\varphi^\perp_{y_j})
\mid \tilde h,\mathcal Y
\bigr] \Bigr|   \lesssim 
   \sum_{i \in \mathcal{I}_{\mathrm{s}}} \sum_{j \in \mathcal{I}_{\mathrm{s}}}    \log \Bigl(  1 + \frac{(R')^2}{ (|x_i^{\diamond}-x_j^{\diamond} | + R )^2}  \Bigr) \\*
 & \qquad \lesssim    \sum_{i \in \mathcal{I}_{\mathrm{s}}} \sum_{k \ge 0} 2^{k}  \log \Bigl(  1 + \frac{1}{ ( 2^{k-1} + w_R )^{2}}  \Bigr) \lesssim  
\frac{|\mathcal I_{\mathrm{s}}|}{w_R^2}\sum_{2^k\le w_R}2^k
+|\mathcal I_{\mathrm{s}}|  \sum_{2^k>w_R}2^{-k} \lesssim  \frac{|\mathcal I_{\mathrm{s}}|}{w_R}. 
\end{align}
Here we used  \eqref{eq-dis-x-i-count}. Combining this with \eqref{eq_avg_eqlbm_1_02} and \eqref{eq-I-supp}  shows \eqref{eq_avg_eqlbm_1}.

We now  prove \eqref{eq_avg_eqlbm_2} for $\eta= \varphi^{\perp}$.  Recall  \eqref{eq:intro-phi-perp}. We can write $
    \sum_{x \in B_{\mathcal{I}}} \overline{\mathrm{esc}}_{B_{\mathcal{I}}}(x)  \, \varphi^{\perp}_{x}  $ as $  \langle \overline{\mathrm{esc}}_{B_{\mathcal{I}}}, \varphi^{ W_N \mid \partial_{\mathrm{in}} V_N } \rangle - \langle \overline{\mathrm{esc}}_{V_N}, \varphi^{W_N \mid \partial_{\mathrm{in}} V_N} \rangle $. 
 By the  decomposition \eqref{eq:intro-decomp-VN}, $ \sum_{x \in B_{\mathcal{I}}} \overline{\mathrm{esc}}_{B_{\mathcal{I}}}(x)  \, \varphi^{\perp}_{x} $  is independent of  $\langle \overline{\mathrm{esc}}_{V_N}, \varphi^{W_N \mid \partial_{\mathrm{in}} V_N} \rangle $. This implies 
 \begin{equation}
\Var \Bigl(  \sum_{x \in B_{\mathcal{I}}} \overline{\mathrm{esc}}_{B_{\mathcal{I}}}(x) \, \varphi^{\perp}_{x}  \Bigr) = \Var(\langle \overline{\mathrm{esc}}_{B_{\mathcal{I}}}, \varphi^{ W_N \mid \partial_{\mathrm{in}} V_N } \rangle) -\Var( \langle \overline{\mathrm{esc}}_{V_N}, \varphi^{W_N \mid \partial_{\mathrm{in}} V_N} \rangle  ).
 \end{equation} 
We claim that, for every $K \subset V_N$,
  letting $\gamma^{*}_K$ denote the first hitting distribution to $\partial_{\mathrm{in}} V_N$ of the sample random walk $X$ with initial distribution    $\overline{\mathrm{esc}_K}$, then  
\begin{equation}
    \Var( \overline{\mathrm{esc}}_{K}, \varphi^{W_N \mid \partial_{\mathrm{in}} V_N} ) =\frac{1}{2 \mathrm{Cap}^{W_N}(K)}  \P_{\gamma^{*}_K}(\tau_K< \tau_{W_N^{c}}) .\label{eq:var-phi-equilibrium}
\end{equation}
This is indeed 
 \cite[(3.39)]{FLW26} and we provide a slightly different proof here. By definition, for $K \subset V^{\circ}_N$, we have 
\begin{equation}
  \Var( \overline{\mathrm{esc}}_{K}, \varphi^{W_N \mid \partial_{\mathrm{in}} V_N} ) = \frac{1}{2 \mathrm{Cap}^{W_N}(K)}  \langle   \overline{\mathrm{esc}}_{K}, (G_{W_N} - G_{V_N^{\circ}})  \mathrm{esc}_{K}  \rangle
\end{equation}
 On the one hand, by strong Markov property we have  for all $x,y \in V_{N} $, 
\begin{equation}
(G_{W_N} - G_{V_N^{\circ}})(x,y) = \E_{x}[ G_{W_N}( X(\tau_{\partial_{\mathrm{in}} V_N}), y ) ].
\end{equation}  
 Combining this with $G_{W_N}\mathrm{esc}_{K} =\psi_K $, the last-exit decomposition \eqref{eq:last-exit-decomposition}, gives
\begin{equation}
 \Var( \overline{\mathrm{esc}}_{K}, \varphi^{W_N \mid \partial_{\mathrm{in}} V_N} ) =\frac{1}{2 \mathrm{Cap}^{W_N}(K)}  \sum_{x \in K }  \overline{\mathrm{esc}}_{K}(x)\E_{x} \bigl[  \psi_K ( X(\tau_{\partial_{\mathrm{in}} V_N}) )   \bigr] ,
\end{equation}
which is exactly \eqref{eq:var-phi-equilibrium}.  

Moreover, by
\eqref{eq:capacity-ratio} in Lemma \ref{lem:equilibrium-identities} (see also \cite[(3.44)]{FLW26}), we have 
\begin{equation}
\frac{1}{2 \mathrm{Cap}^{W_N}(V_N)}  = \frac{1}{2 \mathrm{Cap}^{W_N}(B_{\mathcal{I}})} \P_{ \overline{\mathrm{esc}}_{V_N}}(\tau_{B_{\mathcal{I}}}< \tau_{W_N^{c}}) . 
\end{equation}
Therefore, we get 
\begin{align}
  \Var \Bigl(  \sum_{x \in B_{\mathcal{I}}} \overline{\mathrm{esc}}_{B_{\mathcal{I}}}(x) \, \varphi^{\perp}_{x}  \Bigr) &= \frac{1}{2 \mathrm{Cap}^{W_N}(B_{\mathcal{I}})}  \P_{\gamma^{*}}(\tau_{B_{\mathcal{I}}}< \tau_{W_N^{c}}) - \frac{1}{2 \mathrm{Cap}^{W_N}(V_N)}  \\
 & =\frac{ \P_{\gamma^{*}}(\tau_{B_{\mathcal{I}}}< \tau_{W_N^{c}}) -    \P_{\overline{\mathrm{esc}}_{V_N}}(\tau_{B_{\mathcal{I}}}< \tau_{W_N^{c}})}{2 \mathrm{Cap}^{W_N}(B_{\mathcal{I}})} \\
 & =\frac{\P_{\overline{\mathrm{esc}}_{V_N}}(\tau_{W_N^c}<\tau_{B_{\mathcal I}})   -\P_{\gamma^*}(\tau_{W_N^c}<\tau_{B_{\mathcal I}})} {2\mathrm{Cap}^{W_N}(B_{\mathcal I})}
   \lesssim \P_{\overline{\mathrm{esc}}_{V_N}}(\tau_{W_N^c}<\tau_{B_{\mathcal I}}).
\end{align}
Here we used $\Cap^{W_N}(B_{\mathcal{I}}) \ge \Cap^{W_N}(V_{N, R+2R'}) \ge c$ by \eqref{eq_annuli_estimate_0}. 
Finally, by~\eqref{eq_annuli_estimate_0} and Lemma~\ref{escape_prob_estimate}, we have for every $x\in\partial_{\mathrm{in}}V_N$, 
\begin{equation}
  \P_{x}(  \tau_{B_{\mathcal{I}}}> \tau_{W_N^c} ) \le  \P_{x}(  \tau_{V_{N,2R}}> \tau_{W_N^c} ) \lesssim \frac{R}{N} .  \label{eq-hit-22}
\end{equation} 
This completes the proof of \eqref{eq_avg_eqlbm_2}.  
\end{proof}


\subsection{Proof of the lower bound in Theorem~\ref{thm:HWProb}}\label{sec:lower}

Recall that 
for each $R\ge1$,  
\[
A_{N,R}\coloneq \{x\in V_N^{\circ} : R\le \dist(x,V_N^c)< 2 R\} . 
\]
  Note that $ A_{N,R} \subset V_N^{\circ} $ by our definition.

\begin{proposition}
\label{prop:annulus-estimate-1} 
There exist constants $c,C \in(0,\infty)$, depending only on
$\mathsf{V}$,   such that the following
holds.  For any $R \ge 1$,  we have 
\begin{equation}
\P\bigl( h^{V_N^\circ} \ge -m_R+s \text{ on } A_{N,R} \bigr)
\ge
\begin{cases}
  \exp\bigl\{-C\frac{N}{R}(1+s^2)\bigr\},
& s\ge 1,\\[2mm]
 \exp\bigl\{-C\frac{N}{R}(1+|s|)
  e^{-\sqrt{2\pi}|s|}\bigr\},
& s \in (-\infty,1).
\end{cases}
\label{eq:annulus-estimate-1}
\end{equation} 
\end{proposition}



\begin{proposition} 
  \label{prop:annulus-estimate-2}
  There exist constants $C \in(0,\infty)$, depending only on
$\mathsf{V}$ and $\mathsf{W}$,   such that for every $R \ge 1$  and $s \ge 1$,  we have 
\begin{equation}
  \label{eq:annulus-estimate-2}
  \P \bigl(    |\eta^{V_N}| \le s \text{ on }     V_{N,R}   \bigr) \ge   \exp \Bigl(  -C\frac{N}{R}  e^{- \sqrt{2} \beta s }   \Bigr).
\end{equation}
\end{proposition}

\begin{proof}[Proof of the lower bound in Theorem~\ref{thm:HWProb} assuming Propositions~\ref{prop:annulus-estimate-1}
and~\ref{prop:annulus-estimate-2}]
\quad

The idea of the proof is to control $h^{V_N^\circ}$ and $|\eta^{V_N}|$
separately at each dyadic scale.
We bound $h^{V_N^\circ}$ from below on each dyadic annulus $A_{N,2^j}$
and $|\eta^{V_N}|$ from above on the corresponding set $V_{N,2^j}$.
We apply the FKG inequality to the increasing events for $h^{V_N^\circ}$
and Royen's Gaussian correlation inequality to the symmetric convex
events for $\eta^{V_N}$. Recall that it suffices to prove  \eqref{eq:HWProb} in  Theorem~\ref{thm:HWProb} for $1 \le s \le m_N$.


\medskip\noindent
\underline{Step 1.} We use dyadic annuli to cover $V_{N,L}\cap V_N^\circ$.  
Set
\[
\ell=\lfloor\log_2 L\rfloor,
\qquad
\ell_\star=\lfloor\log_2 L_\star\rfloor.
\]
Since $2^\ell\le L$, we have 
\begin{equation}
  V_{N,L}\cap V_N^\circ
  \subset V_{N,2^\ell}\cap V_N^\circ
  =\bigcup_{j\ge\ell} A_{N,2^j}. \label{eq:dyadic-cover}
\end{equation} 
For fixed $N$, the sets $V_{N,2^j}$ and $A_{N,2^j}$ are empty
for all  large $j$ depending on $N$, $\mathsf{V}$.

We now introduce some good events. Fix    an absolute constant $a$ satisfying $  \frac{1}{\sqrt{2}}<a<\frac{3}{4} $, say  $a := \frac{5}{7}$. Define 
 \[
\varDelta_j:=\max\{1,a(\mathsf{H}_{N,s}(2^j))_{-}\} \ge 1 \quad \text{ for }  j \ge 0 . 
\]   
To control the minimum of $h^{V^{\circ}_N} $ and the fluctuation of $\eta^{V_N}$, we define for every $j \ge 0$  
\begin{align}
  G_{j}(h^{V^{\circ}_N}) &:= \bigl\{   h^{V^{\circ}_N}   \ge - m_N + s+ \varDelta_{j}   \text{ on } A_{N,2^{j}} \bigr\}  \quad  \text{ and }  \\
 G_{j}(\eta^{V_N}) &:=  \bigl\{  |\eta^{V_N}|  \le  \varDelta_{j}   \text{ on } V_{N,2^{j}} \bigr\} .
\end{align} 

We claim that  
\begin{equation}
  \bigcap_{j \ge \ell}  G_{j}(h^{V^{\circ}_N}) \cap G_{j}(\eta^{V_N}) \subset \{ h^{V^{\circ}_N} + \eta^{V_N} \ge - m_N + s \text{ on } V_{N,L} \}. \label{eq:low-sufficient}
\end{equation}
Indeed on $G_j(h^{V_N^\circ})\cap G_j(\eta^{V_N})$, we have
$h^{V_N^\circ}+\eta^{V_N}\ge -m_N+s$ on $A_{N,2^j}$.
For  $L >1$ by \eqref{eq:dyadic-cover}, $V_{N,L}$ is covered by the union of $\cup_{j \ge \ell} A_{N,2^j}$.  
For $L=1$, $\bigcup_{j\ge\ell} A_{N,2^j}=V_N^\circ$.
If $\eta^{V_N}\equiv0$, the desired bound on
$\partial_{\mathrm{in}}V_N$ is immediate since $0\ge-m_N+s$.
Otherwise, $G_0(\eta^{V_N})$
also gives, for every $x\in\partial_{\mathrm{in}}V_N$,
\[
h_x^{V_N^\circ}+\eta_x^{V_N}
=\eta_x^{V_N}\ge-\varDelta_0\ge-m_N+s.
\]
Here, we used the assumption
$m_N-s\ge1$ when $L=1$,  
and hence $\varDelta_0=\max\{1,a(m_N-s)\}\le m_N-s$. 
Since $h^{V^{\circ}_N}$ and $\eta^{V_N}$ are independent, applying FKG inequality (Lemma \ref{lem:FKG}) to $h^{V^{\circ}_N}$ and Gaussian correlation inequality (Lemma \ref{lem:GCI}) to $\eta^{V_N}$, we get 
\begin{align}
  \P \biggl(  \bigcap_{j \ge \ell}  G_{j}(h^{V^{\circ}_N}) \cap G_{j}(\eta^{V_N}) \biggr) &=   \P \biggl(  \bigcap_{j \ge \ell}   G_{j}(\eta^{V_N}) \biggr)   \P \biggl(  \bigcap_{j \ge \ell}  G_{j}(h^{V^{\circ}_N})   \biggr)    \\
& \ge \prod_{j\ge\ell}
\Bigl[\P\bigl(G_j(h^{V_N^\circ})\bigr)\, \P\bigl(G_j(\eta^{V_N})\bigr)\Bigr].  \label{eq:iid-lower-bnd}
\end{align}


\medskip\noindent
\underline{Step 2.} In this step, we shall show that 
\begin{equation}
- \sum_{j \ge \ell}  \log \P \bigl(   G_{j}(h^{V^{\circ}_N}) \bigr)    \lesssim  \frac{N}{L_{\star}}  \mathsf{H}_{N,s}(L_{\star}   )^2 .\label{eq:low-bnd-h-1}
\end{equation}

For $j\ge\ell_\star$,  in the definition of $G_{j}(h^{V^{\circ}_N})$, we have    $-m_N+s+\varDelta_j=-m_{2^j}+\mathsf{H}_{N,s}(2^j)+\varDelta_j$  and  
$\mathsf H_{N,s}(2^j)+\varDelta_j\le 1+|\mathsf H_{N,s}(2^j)|$.
Applying the first line of \eqref{eq:annulus-estimate-1}
in Proposition~\ref{prop:annulus-estimate-1} at height $1+|\mathsf H_{N,s}(2^j)|$ gives 
\begin{align}
-\log \P \bigl(G_j(h^{V_N^\circ})\bigr) &\le -\log \P\bigl( h^{V_N^\circ} \ge -m_{2^{j}}+ 1+|\mathsf H_{N,s}(2^j)| \text{ on } A_{N,2^{j}} \bigr) \\
& \le C N2^{-j}[1+|\mathsf{H}_{N,s}(2^j)|]^2.
\label{eq:h-lar-s}
\end{align} 
From 
 the definition of $R \mapsto m_{R}$, we get 
for every $R\ge1$ and every  $j\ge0$,
\begin{equation}
\label{eq:H-dyadic-growth-lower}
|\mathsf{H}_{N,s}  (2^{j} R)|\lesssim   |\mathsf{H}_{N,s}(R)|+j+1 .
\end{equation}  
 Applying  \eqref{eq:H-dyadic-growth-lower}  and \eqref{eq:h-lar-s} we deduce 
\begin{align} 
 - \sum_{j=\ell_{\star}}^{\infty} \log \P \bigl(   G_{j}(h^{V^{\circ}_N}) \bigr)  &\lesssim \sum_{j=\ell_{\star}}^{\infty} {N}{2^{-j}} [1+|\mathsf{H}_{N,s}(2^{j})|]^2   \lesssim 
   {N}{ 2^{-\ell_{\star}} }
  \sum_{j=0}^{\infty}
  2^{-j}\bigl[ |\mathsf{H}_{N,s}(2^{\ell_{\star}})|+j+1\bigr]^2  \\
 &  \lesssim 
    {N}{2^{-\ell_{\star}}} [1+|\mathsf{H}_{N,s}(2^{\ell_{\star}})|]^2   \lesssim \frac{N}{L_{\star}} \mathsf H_{N,s}(L_\star)^2.   \label{eq:above-trhd}
\end{align}
For the last inequality, note that $2^{\ell_\star}\le L_\star<2^{\ell_\star+1}$
gives $2^{-\ell_\star}\le 2/L_\star$ and
$0\le m_{L_\star}-m_{2^{\ell_\star}}\le 2\sqrt g\log 2$.
The latter bound, together with $\mathsf H_{N,s}(L_\star)\ge1$, yields
$1+|\mathsf H_{N,s}(2^{\ell_\star})|\lesssim\mathsf H_{N,s}(L_\star)$.

Suppose $\ell<\ell_\star$,  otherwise the proof for   \eqref{eq:low-bnd-h-1} is done.
Then $L<L_\star$, so $\mathsf H_{N,s}(L_\star)=1$ and
$\mathsf H_{N,s}(2^j)<1$ for $\ell\le j<\ell_\star$.

Recall 
 the identity $-m_N+s+\varDelta_j =-m_{2^{j}}+ \mathsf{H}_{N,s}(2^{j}) +\varDelta_j $. 
If $0\le\mathsf H_{N,s}(2^j)<1$, then $\varDelta_j=1$ and  $\mathsf{H}_{N,s}(2^{j}) +\varDelta_j \in [1,2)$, so the first line in \eqref{eq:annulus-estimate-1} gives
$-\log\P(G_j(h^{V_N^\circ}))\lesssim N2^{-j}$.
If $\mathsf H_{N,s}(2^j)<0$,  the second line of
\eqref{eq:annulus-estimate-1} yields 
\begin{align}
& -\log \P \bigl(G_j(h^{V_N^\circ})\bigr)
\lesssim N2^{-j}[1+|\mathsf{H}_{N,s}(2^j)+\varDelta_j|]e^{-\sqrt{2\pi} |\mathsf{H}_{N,s}(2^j)+\varDelta_j|} \\
&\quad  \lesssim N2^{-j}[1+|\mathsf{H}_{N,s}(2^j)|]e^{\sqrt{2\pi} (\mathsf{H}_{N,s}(2^j)+\varDelta_j)} \lesssim N2^{-j}[1+|\mathsf{H}_{N,s}(2^j)|] e^{\sqrt{2\pi} (1-a)\mathsf{H}_{N,s}(2^j) } 
\label{eq:h-small-s}
\end{align}
Here we used that, since $\mathsf{H}_{N,s}(2^j)<0$, $\mathsf{H}_{N,s}(2^{j}) +\varDelta_j\le1+(1-a)\mathsf{H}_{N,s}(2^j)<1$.   
 
Moreover, since $a <3/4$, $ (1-a)\sqrt{2 \pi} >   \frac{\sqrt{2 \pi}}{4} = \beta$,  
we can find $\beta<b<(1-a)\sqrt{2 \pi} $,  and a constant $\Cst{cexp}$
such that $(1+|x|)e^{(1-a)\sqrt{2 \pi} x } \le \Cget{cexp}\,  e^{ b x }$ for all $x \le 1$. Therefore,    
using again  $ \mathsf{H}_{N,s}(2^{j}) = m_{2^{j}}- m_N +s$ in, we get     
\begin{align} 
 - \sum_{\ell\le j<\ell_{\star}} \log \P \bigl(   G_{j}(h^{V^{\circ}_N}) \bigr)
 &\lesssim 
 \sum_{\ell\le j<\ell_{\star}  }    N 2^{-j}[1+ |\mathsf{H}_{N,s}(2^{j})|] e^{ (1-a)\sqrt{2 \pi} \mathsf{H}_{N,s}(2^{j})} \\
 &  \lesssim \sum_{\ell\le j<\ell_{\star}  }    N 2^{-j}  e^{ b \mathsf{H}_{N,s}(2^{j})}    =N  \sum_{\ell\le j<\ell_{\star}  }  2^{-j} e^{ b ( m_{2^{j}}- m_N +s) }  \\
 & \lesssim N 2^{-\ell_{\star}} e^{b \mathsf{H}_{N,s}(2^{\ell_{\star}})} \lesssim   N 2^{-\ell_{\star}}.   \label{eq:below-trhd}
\end{align}
Here,  we used $2^{-j} e^{b m_{2^{j}}} =  2^{ (2\sqrt{g} b -1) j + O(\log j)} $ and $2\sqrt{g} b > 2\sqrt{g} \beta =1$. In the last inequality we used  
$\mathsf H_{N,s}(2^{\ell_\star}) \le \mathsf H_{N,s}(L_\star)=1$. 

Combining \eqref{eq:above-trhd} and \eqref{eq:below-trhd}, the required inequality \eqref{eq:low-bnd-h-1} follows immediately.

\medskip\noindent
\underline{Step 3.} In this step, we shall show that 
\begin{equation}
 -   \sum_{ j \ge \ell}  \log \P \bigl(   G_{j}(\eta^{V_N}) \bigr)   \lesssim  N 2^{-\ell_{\star}} \lesssim \frac{N}{L_{\star}} . \label{eq:low-bnd-eta-2}
\end{equation} 
Indeed, since $\varDelta_j\ge1$, Proposition~\ref{prop:annulus-estimate-2}
gives, for $j \ge \ell$, 
\begin{equation}
  -\log\P\bigl(G_j(\eta^{V_N})\bigr)
  \lesssim N2^{-j}e^{-\sqrt{2}\beta\varDelta_j}. \label{eq:eta-bnd-D1}
\end{equation} 
Summing \eqref{eq:eta-bnd-D1} over $j\ge\ell_\star$ gives
\[
-\sum_{j\ge\ell_\star}\log\P\bigl(G_j(\eta^{V_N})\bigr)
\lesssim N\sum_{j\ge\ell_\star}2^{-j}
=2N2^{-\ell_\star} 
\]

It remains to consider $\ell<\ell_\star$. In this case $L<L_\star$, so
$\mathsf H_{N,s}(2^{\ell_\star})\le\mathsf H_{N,s}(L_\star)=1$.
Moreover since
$\varDelta_j\ge-a\mathsf H_{N,s}(2^j)$ for $\ell\le j<\ell_\star$,  we can bound the right-hand side in \eqref{eq:eta-bnd-D1} from above by   
$  N2^{-j}e^{\sqrt{2}\beta a\mathsf H_{N,s}(2^j)}$. 
Similarly to the previous calculation in \eqref{eq:below-trhd}, since $\sqrt{2} a \beta > \beta$, 
\begin{align}
 -\sum_{\ell \le j < \ell_{\star}}\log  \P( G_{j}(\eta^{V_N}))  & \lesssim  \sum_{\ell \le j < \ell_{\star}}   N 2^{-j} e^{ \sqrt{2} \beta a \mathsf{H}_{N,s}(2^{j}) } \\
 &  =  N  \sum_{\ell \le j < \ell_{\star}} 2^{-j} e^{ \sqrt{2} \beta a  (m_{2^{j}}-m_N+s) }   \lesssim N 2^{-\ell_{\star}} e^{\sqrt{2}\beta a \mathsf{H}_{N,s}(2^{\ell_{\star}})} \lesssim  N 2^{-\ell_{\star}}. 
\end{align}
  All together, the required inequality \eqref{eq:low-bnd-eta-2} follows.

\medskip\noindent
\underline{Step 4.}
Combining \eqref{eq:iid-lower-bnd} and \eqref{eq:low-sufficient} in Step~1 with
\eqref{eq:low-bnd-h-1} and \eqref{eq:low-bnd-eta-2}, we obtain
\[
-\log \P\bigl(
h^{V_N^\circ}+\eta^{V_N}\ge -m_N+s
\text{ on }V_{N,L}
\bigr)
\lesssim \frac{N}{L_\star}\mathsf H_{N,s}(L_\star)^2. 
\] 
This yields the required lower bound in \eqref{eq:HWProb}. 

Lastly, to verify~\eqref{eq:asymp-L-star} for every $s\le m_N$, note that the unique
solution $L_{N,s} $ of $m_{L_{N,s}} = 1+m_N-s$ satisfies $\frac{L_{N,s}}{(\log(L_{N,s}\vee e))^{3/8}} = e^{\beta(1+ m_N-s)}$. Noting that  
$
\frac{5}{8}\log R 
\le \beta m_R
=\log R-\frac{3}{8}\log\log(R\vee e)
\le \log R$, we must have 
 $\log L_{N,s}\asymp1+m_N-s$.  Consequently we obtain  
\begin{equation}
  L_{N,s}=e^{\beta(1+m_N-s)}(\log(L_{N,s}\vee e))^{3/8}
  \asymp
  N e^{-\beta s}
   \Bigl(\frac{1+m_N-s}{\log N} \Bigr)^{3/8}. \label{eq:L-nondecreasing-asy}
\end{equation} 
By the strict monotonicity of $\mathsf H_{N,s}$, we have
$L_\star=L\vee L_{N,s}$ and
$\mathsf H_{N,s}(L_\star)=1\vee\mathsf H_{N,s}(L)$,
which proves~\eqref{eq:asymp-L-star}. This completes the proof of Theorem \ref{thm:HWProb}. 
\end{proof}

The remaining part of this section is to show Propositions \ref{prop:annulus-estimate-1} and \ref{prop:annulus-estimate-2}. We start with the first one.

\begin{proof}[Proof of Proposition \ref{prop:annulus-estimate-1}]

\medskip\noindent
 \underline{Step 1.} Firstly, assume  $R \ge 100$.  
 We cover $A_{N,R}$ by small boxes and use the FKG inequality
to reduce \eqref{eq:annulus-estimate-1} to a uniform estimate on each box.

 To this end, partition $\mathbb Z^2$ into pairwise disjoint lattice
boxes of side length $\lfloor R/4\rfloor$, say
$(B_i)_{i\in\mathbb Z^2}$. Precisely, let
$B_i\coloneq
\bigl(\lfloor R/4\rfloor\,i+[0,\lfloor R/4\rfloor)^2\bigr)
\cap\mathbb Z^2$
for $i=(i_1,i_2)\in\mathbb Z^2$.
Collect all boxes intersecting with $A_{N,R}$, and denote
$\mathcal C\coloneq
\{i\in\mathbb Z^2:B_i\cap A_{N,R}\ne\varnothing\}$. (cf.\ Figure~\ref{fig:annulus-boxes}(a), now with boxes of side $\lfloor R/4\rfloor$
meeting $A_{N,R}$ rather than contained in it, and without the inner boxes $B_i^\diamond$.)
Note that we have the inclusion 
\begin{equation}
  A_{N,R}\subset\bigcup_{i\in\mathcal C}B_i
  \subset V_{N,R/2}\setminus V_{N,3R}. \label{eq:covering-A-N-R}
\end{equation} 
Indeed, since $\rho_{V_N}$ is $1$-Lipschitz and
$\diam(B_i)<R/2$, every box intersecting with $A_{N,R}$
is contained in $V_{N,R/2}\setminus V_{N,3R}$. Moreover, there exists $C=C(\mathsf{V})$ such that 
\[ |\mathcal C|   \le C \frac{N}{R} . \] 
Because  by \eqref{eq:boundary-layer} we have 
$
|\mathcal C|\cdot (\lfloor R/4\rfloor)^2
=\left|\bigcup_{i\in\mathcal C}B_i\right|
\le |V_{N,R/2}\setminus V_{N,3R}|
\le CNR.$  
  
Using \eqref{eq:covering-A-N-R} and  the FKG inequality, since  the hard wall events are increasing,  we get 
\begin{equation}
\label{eq:lower-prop-fkg-boxes}
\P\bigl( h^{V_N^\circ} \ge -m_R+s \text{ on } A_{N,R} \bigr)
\ge
\prod_{i\in \mathcal{C}}\P\bigl( h^{V_N^\circ} \ge -m_R+s \text{ on } B_{i} \bigr).
\end{equation}
We claim that  there exists an absolute constant $c>0$ such that,  uniformly over all boxes $B \in (B_i:i\in \mathcal{C})$, we have 
\begin{equation}
\label{eq:one-box-lower}
\P\bigl( h^{V_N^\circ} \ge -m_R+s \text{ on } B_{i} \bigr)
\ge
\begin{cases}
  \exp\bigl\{-c (1+s^2)\bigr\},
& s\ge 1,\\[2mm]
 \exp\bigl\{-c (1+|s|)
  e^{-\sqrt{2\pi}|s|}\bigr\},
& s<1.
\end{cases}
\end{equation}
Together with \eqref{eq:lower-prop-fkg-boxes} and $|\mathcal{C}|\lesssim  N/R$, this proves
\eqref{eq:annulus-estimate-1} for all $R \ge 100$.

\medskip\noindent
 \underline{Step 2.}
 We now fix $i\in\mathcal C$ and write $B=B_i$. Let
$\widehat B$ be the concentric box of $B$ with twice its side length. Precisely set $\widehat B \coloneq
\bigl(\lfloor R/4\rfloor\,i+
[-\tfrac12\lfloor R/4\rfloor,\tfrac32\lfloor R/4\rfloor)^2\bigr)
\cap\mathbb Z^2$.  
This ensures that
$B\subset\widehat B\subset V_N^\circ$,
$R/10\le\dist(B,\partial\widehat B)\le R$,
and $R/4\le\dist(\widehat B,V_N^c)\le3R$.

By the Gibbs--Markov decomposition~\eqref{eq:gibbs-markov-decomposition},
for $x\in\widehat B$ we write
\[
  h_x^{V_N^\circ}=\phi_x+h_x^{\widehat B},
  \qquad
  \phi_x\coloneq\varphi_x^{V_N^\circ\mid\partial_{\mathrm{out}}\widehat B}.
\]
Here $h^{\widehat B}$ is a DGFF in $\widehat B$ with zero boundary
conditions outside, and is independent of $\phi$.  
Let $o$ denote the point in $B$ has longest distance to $\partial_{\mathrm{out}} B$,  and set 
\[
\phi_x=f(x)\phi_o+\chi_x,
\qquad
f(x)\coloneq \frac{\E[\phi_x\phi_o]}{\E[\phi_o^2]},
\qquad x\in B .
\]
Note that $f$ is a positive harmonic function on $\widehat B$ since $\phi$ is harmonic on $\widehat B$.
By Harnack's inequality (see e.g., \cite[Lemma 6.3.7]{LL10}), since $f(o)=1$, there exists a constant $\Cst{phi-harnack}\ge1$ such that $\Cget{phi-harnack}^{-1}\le f(x)\le\Cget{phi-harnack}$ for all $x\in B$. Moreover, applying Lemma \ref{lem:Green}  $\Var(\phi_o) = G_{V_N^{\circ}}(o,o) -G_{\widehat{B}}(o,o)  \in [\frac{1}{C}, C]$. 
 
The Gaussian field $\chi$ is independent of $\phi_o$. Thus by  
\eqref{eq:L2-phi-variance} in Proposition~\ref{prop:L2-norm-phi}. we get 
$\E[(\chi_x-\chi_y)^2]\le\E[(\phi_x-\phi_y)^2]
\le C|x-y|^2/R^2$ for all $x,y\in B$. Since $\chi_o=0$, 
applying Lemma~\ref{lem:dudley} to $-\chi$ gives
\begin{equation}
\label{eq:chi-tail}
\P\bigl( \min_{x \in B} \chi_x  \le-\lambda  \bigr)
\le Ce^{-c\lambda^2},
\qquad \lambda\ge0.
\end{equation} 
Consequently, if $t\ge0$, then
$\{ \min_{x \in B} \phi_{x}\in[t,t+1]\}\subset\{\phi_o\ge t\}$.
If $t\le-2$, then we have 
\[
\big\{\min_{x \in B} \phi_{x}\in[t,t+1]  \big\}
\subset
\Bigl\{ \min_{x \in B} \chi_x \le\frac{t+1}{2}\Bigr\}
\cup
\Bigl\{|\phi_o|\ge\frac{|t+1|}{2\Cget{phi-harnack}}\Bigr\}.
\]
Indeed, outside the event on the right,
$\min_{x \in B} \phi_{x} \ge\min_{x \in B} \chi_{x}-\Cget{phi-harnack}|\phi_o|>t+1$,
which is a contradiction. Thus, by \eqref{eq:chi-tail} and the Gaussian
tail bound for $\phi_o$, we get 
\begin{equation}
\label{eq:phi-interval-tail}
\P\bigl(  \min_{x \in B} \phi_{x} \in[t,t+1]\bigr)
\le C e^{-ct^2},
\qquad t\in\mathbb R .
\end{equation}

We also use two standard estimates for the minimum of a two-dimensional DGFF in
a box of side comparable to $R$. By the weak convergence of the centered minimum (see \cite[Theorems 1.1 and 2.5]{BDZ16}), we have 
\begin{equation}
\label{eq:box-min-positive}
\P\bigl(\min_{x\in B} h_x^{\widehat B}\ge -m_R\bigr)\ge c > 0 
\end{equation}
Moreover, the right-tail estimate for the maximum applied to $-h^{\widehat B}$ (see 
\cite[Lemma 3.8]{BDZ16}) gives 
\begin{equation}
\label{eq:box-min-tail}
\P\bigl(\min_{x\in B} h_x^{\widehat B}\le -m_R-k\bigr)
\le C(1+k) e^{-\sqrt{2 \pi} k},
\qquad k\ge0 .
\end{equation}

\medskip\noindent
 \underline{Step 3.}
 It remains to prove \eqref{eq:one-box-lower}.
Assume first that $s\ge1$. The independence gives 
\begin{align}
\P\bigl( h^{V_N^\circ} \ge -m_R+s \text{ on } B \bigr)  & \ge \P\bigl( \min_{x\in B} h_x^{\widehat B} + \min_{x\in B} \phi_x \ge - m_R + s \bigr)
   \\
   & \ge
  \P\bigl(\min_{x\in B} h_x^{\widehat B}\ge -m_R\bigr)
  \P\bigl(\min_{x\in B} \phi_x \ge s\bigr)  .  
\end{align} 
Note that for any $\lambda>0$, $\{ \phi_o\ge \Cget{phi-harnack}(s+\lambda) ,\min_{x\in B} \chi_x\ge-\lambda   \} \subset \{ \min_{x\in B} \phi_x \ge s \}$. By \eqref{eq:chi-tail}, we can choose a constant $\lambda_0>0$ with $\P( \min_{x\in B} \chi_x\ge-\lambda_0) \ge 1/2$. Then this gives  the
first line of \eqref{eq:one-box-lower}:
\[ \P\bigl(h^{V_N^\circ} \ge -m_R+s \text{ on } B_i\bigr)   \ge
  \frac{c}{2} \P\bigl(\phi_o\ge \Cget{phi-harnack}(s+\lambda_0)\bigr) \ge 
\exp\{-C[1+s]^2\}. \] 

Now assume $s \le 1$. We have 
\begin{align}
&1-\P\bigl(h^{V_N^\circ} \ge -m_R+s \text{ on } B\bigr)
\le
\P\bigl(\min_{x\in B} \phi_x+\min_{x\in B} h_x^{\widehat B}<-m_R+s\bigr)\\
&\le
\P\bigl(\min_{x\in B} \phi_x\le s\bigr)
+\sum_{k\ge0}
\P\bigl(\min_{x\in B} \phi_x-s\in(k,k+1]\bigr)
\P\bigl(\min_{x\in B} h_x^{\widehat B}\le -m_R-k\bigr).
\end{align}
Applying \eqref{eq:phi-interval-tail} and \eqref{eq:box-min-tail} to bound   the last
series we get  
\begin{align}
  1-\P\bigl(h^{V_N^\circ} \ge -m_R+s \text{ on } B\bigr) & \le C \bigg[ e^{-c s^2}
  + \sum_{k\ge0}e^{-c(k+ s)^2}(1+k)e^{-\sqrt{2 \pi} k} \bigg] \\[1mm]
  &  \leq 
  C(1+| s|)e^{\sqrt{2 \pi} \,  s}.
\end{align}
 When $ C(1+| s|)e^{\sqrt{2 \pi} \,  s} < \frac{1}{2} $,  this
gives $ \P(h^{V_N^\circ} \ge -m_R+s \text{ on } B)   \ge \exp( - C'(1+| s|)e^{\sqrt{2 \pi} s}  ) $.
For the remaining values of $s\le1$, the bound at $s=1$
and monotonicity give
\[
\P\bigl(h^{V_N^\circ}\ge-m_R+s\text{ on }B\bigr)
\ge
\P\bigl(h^{V_N^\circ}\ge-m_R+1\text{ on }B\bigr)
\ge e^{-C}.
\]
Since $(1+|s|)e^{\sqrt{2\pi}s}$ is bounded below
in this case, enlarging $C'$ yields the second line of
\eqref{eq:one-box-lower}, with the case $0<s<1$
absorbed into the constant. 

\medskip\noindent
 \underline{Step 4.} Finally, we deal with the case $1\le R\le100$.
By the FKG inequality,
\begin{equation}
\P\bigl(h^{V_N^\circ}\ge-m_R+s\text{ on }A_{N,R}\bigr)
\ge\prod_{x\in A_{N,R}}
\P\bigl(h_x^{V_N^\circ}\ge-m_R+s\bigr).
\end{equation}

By the Green-function estimate Lemma \ref{lem:Green},  we have $\Var(h_x^{V_N^\circ})\asymp1$
uniformly for $x\in A_{N,R}$. Also, $0\le m_R\le C$ and
$|A_{N,R}|\le CN$ in this range of $R$.
For $s\ge0$, the standard  Gaussian tail probability estimate gives
\begin{equation}
-\log\P\bigl(h^{V_N^\circ}\ge-m_R+s\text{ on }A_{N,R}\bigr)
\lesssim N(1+s^2).
\end{equation}
For $s<0$, the Gaussian  tail probability and
$-\log(1-x)\le2x$ for $0\le x\le1/2$ give
\begin{equation} 
-\log\P\bigl(h^{V_N^\circ}\ge-m_R+s\text{ on }A_{N,R}\bigr)
 \lesssim N e^{-c(m_R-s)^2} \lesssim N(1+|s|)e^{-\sqrt{2\pi}|s|}. 
\end{equation}
Since $R\le100$, these estimates imply \eqref{eq:annulus-estimate-1},
with the case $0\le s<1$ following from the first estimate after
adjusting the constant. This completes the proof.
\end{proof}

\smallskip

\begin{figure}[tbp]
\centering
 \includegraphics[width=\textwidth]{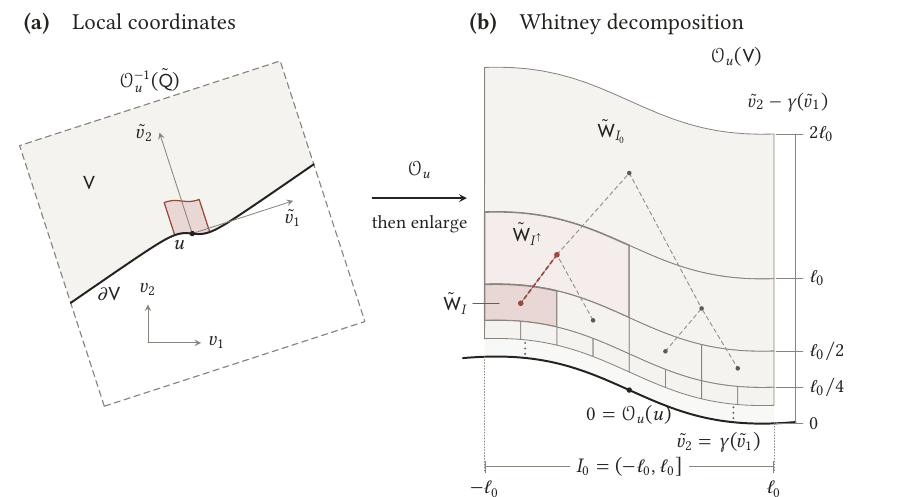}
  \caption{Local coordinates and Whitney decomposition (schematic).} \label{fig:Whitney}
\end{figure}

\begin{proof}[Proof of Proposition \ref{prop:annulus-estimate-2}]     
As noted after Theorem~\ref{thm:HWProb}, the condition \eqref{eq: eta-dominated-by-phi-perp} implies that  
$\eta^{V_N}$ is harmonic in $V_N^\circ$.
By the maximum principle, it   suffices to control
$|\eta^{V_N}|$ on $\partial_{\mathrm{in}}V_{N,R}$.

Without loss of generality, we can assume $1 \le R \le 2^{-a} N$ where $a$ is a large integer chosen below. Indeed 
we have
$V_{N,R}\subset V_{N,2^{-a}N}$ for $R>2^{-a}N$, 
If $V_{N,R}$ is nonempty, then $R \le C N$,
so the inequality  \eqref{eq:annulus-estimate-2} at $2^{-a}N$ gives 
\begin{align}
  \P\bigl(|\eta^{V_N}|\le s\text{ on }V_{N,R}\bigr)
   & \ge
  \P\bigl(|\eta^{V_N}|\le s\text{ on }V_{N,2^{-a}N}\bigr)\\
   &\ge \exp\bigl(-C2^a e^{-\sqrt2\beta s}\bigr)
  \ge \exp\bigl(-C'\tfrac NR e^{-\sqrt2\beta s}\bigr). 
\end{align}

Furthermore, it suffices to prove the same bound on
$\partial_{\mathrm{in}}V_{N,R}\cap N\mathsf D(u,\delta)$
for each $u\in\partial\mathsf V$ and some fixed $\delta>0$
depending only on the local boundary chart at $u$ (see Definition~\ref{def:Lip}). 
Indeed, by compactness, there exist
$u_1,\ldots,u_m\in\partial\mathsf V$ and corresponding
radii $\delta_1,\ldots,\delta_m>0$ such that
$\partial\mathsf V
\subset \cup_{i=1}^m\mathsf D(u_i,\delta_i/2)$.
For $y\in\partial_{\mathrm{in}}V_{N,R}$, we have
$\rho_{V_N}(y)<R+1$, and hence
\[
\dist(y/N,\partial\mathsf V)
\le \frac{\rho_{V_N}(y)}{N}
<\frac{R+1}{N}
\le 2^{-a}+\frac1N.
\]
Taking $a$ and then $N$ sufficiently large that
$2^{-a}+N^{-1}<\frac12\min_{1\le i\le m}\delta_i$,
we obtain
$ \partial_{\mathrm{in}}V_{N,R}
\subset \cup_{i=1}^m N\mathsf D(u_i,\delta_i)$.
By the Gaussian correlation inequality, we get 
\begin{align*}
\P\bigl(|\eta^{V_N}|\le s\text{ on }V_{N,R}\bigr)
&\ge
\prod_{i=1}^m
\P\bigl(
|\eta^{V_N}|\le s
\text{ on }\partial_{\mathrm{in}}V_{N,R}
\cap N\mathsf D(u_i,\delta_i)
\bigr) \ge 
\exp\Bigl(-C m\frac NR e^{-\sqrt2\beta s}\Bigr) .
\end{align*}

We will combine the changing method with Royen's Gaussian correlation inequality, as in the proof of \cite[Eq. (3.39)]{CLMS26},   to control $\max|\eta^{V_N}_x|$ on $\partial_{\mathrm{in}}V_{N,R}\cap N\mathsf D(u,\delta)$.  Here we reveal a tree structure using the Whitney decomposition, which is inspired  by \cite{Huang23} (see Section 3.1 and Figure 2 there).   

\medskip 
\noindent \underline{Step 1.}
Fix $u\in\partial\mathsf{V}$ and choose
$\tilde{v}=\mathcal{O}_u(v)$, $\gamma$, $l$, $l'$ and
$\tilde{\mathsf{Q}}$ as in Definition~\ref{def:Lip}.
Set
$\ell_0=\frac18\min\{l,l'\}$ and  $\mathscr{I}_0=\{ I_0 = (-\ell_0,\ell_0] \}$.
For each $k\ge0$, let
$\mathscr{I}_{k+1}$ consist of the two halves
$(a,(a+b)/2]$ and $((a+b)/2,b]$ of every interval
$(a,b]\in\mathscr{I}_k$.
Let $\mathscr{I} :=\bigcup_{k\ge0}\mathscr{I}_k$.  
For each $I\in \mathscr{I}_k$, denote by $I^{\uparrow,j}$ its parent interval in $\mathscr{I}_{k-j}$, that is, the unique interval $J\in \mathscr{I}_{k-j}$ satisfying $I \subset J$.
    Write $I^{\uparrow}=I^{\uparrow,1}$ for short. 
We assign each $I\in\mathscr{I}$ a Whitney block $\tilde{\mathsf{W}}_I$, defined as 
\[
  \tilde{\mathsf{W}}_I
  :=\Bigl\{
    \tilde{v}=(\tilde{v}_1,\tilde{v}_2):
    \tilde{v}_1\in I , \
    \tilde{v}_2  \in \gamma(\tilde{v}_1)+ (|I|/2,|I|]
  \Bigr\}
  \subset\mathcal{O}_u(\mathsf{V}) \cap \tilde{\mathsf{Q}}.
\]
Here the inclusion relation follows from the choice of $\ell_0$. 

The blocks $(\tilde{\mathsf{W}}_I:I\in\mathscr{I})$ are pairwise disjoint, and their union 
$  \bigcup_{I\in\mathscr{I}}\tilde{\mathsf{W}}_I
 $ equals $ \{
    \tilde{v}\in\tilde{\mathsf{Q}}:
    \tilde{v}_1\in I_0 ,  
    0<\tilde{v}_2-\gamma(\tilde{v}_1)\le 2\ell_0
 \}$. In particular, there is $\delta>0$ so that 
 \begin{equation}
\mathsf{V} \cap \mathsf D(u,2\delta)  \subset \mathcal{O}_u^{-1} \Bigl( \bigcup_{I\in\mathscr{I}}\tilde{\mathsf{W}}_I    \Bigr) =    \bigcup_{I\in\mathscr{I}} \mathsf{W}_I    . \label{eq-W-covering}   
 \end{equation} 
Here $\mathsf{W}_I  := \mathcal{O}_{u}^{-1} ( \tilde{\mathsf{W}}_I ) $. 
Moreover, since $\gamma$ is Lipschitz on $[-l,l]$, we have 
\begin{equation}
    \diam(\tilde{\mathsf{W}}_I)
    \asymp_{\mathsf{V}} |I| \ , \quad 
    \dist 
    \bigl(\tilde{\mathsf{W}}_I,\mathcal{O}_u(\partial\mathsf{V})\bigr)
    \asymp_{\mathsf{V}} |I|. \label{eq:W-diam-dist}
\end{equation}  
We make these blocks into a rooted binary tree by viewing
each $\tilde{\mathsf{W}}_I$ as a vertex, taking $\tilde W_{I_0}$ as
the root, and joining each $\tilde{\mathsf{W}}_I$, $I\ne I_0$,
to $\tilde W_{I^{\uparrow}}$. See Figure \ref{fig:Whitney}.

 Next we assign each   Whitney block a lattice site in $\frac{1}{N} \mathbb{Z}^2$ as its representative. 
First, let $\tilde{w}_I$ denote the center of $\tilde{\mathsf{W}}_I$. Precisely, write $\tilde{s}_I$  the midpoint of $I$,  then set    
$
\tilde{w}_I
:= (
\tilde{s}_I,\,
\gamma(\tilde{s}_I)+\frac{3}{4} |I| 
 )$. 
These points satisfy 
\begin{equation}
  \dist(\tilde{w}_I,\partial \tilde{\mathsf{W}}_I) \asymp_{\mathsf{V }} |I| \ , \quad  \dist(\tilde{w}_I,\mathcal{O}_u(\partial \mathsf{V}) ) \asymp_{\mathsf{V }} |I| \ , \quad 
  |\tilde{w}_I-\tilde{w}_{I^{\uparrow}}|\le  \Cst{W-center}  |I| .
   \label{eq-W-center}
\end{equation}  
Let $w_I := \mathcal{O}_{u}^{-1} (\tilde{w}_I) \in\mathsf V$ be the point whose local coordinates are
$\tilde w_I$.  
Let $w^{(N)}_I$  be a nearest lattice site in $ \mathbb{Z}^2$  to $  N w_I$, so that 
$ |  w^{(N)}_I -  N w_I |\le 1$.   
Combining this  with \eqref{eq-W-center}, it yields that  there are large constants $K $, $\cst{w1}$ and $\Cst{w1}$, depending only on $\mathsf{V}$, such  that  for all $I \in \mathscr{I}$ with $N |I| \ge K$, 
\begin{equation}
    \frac{1}{N} w^{(N)}_I \in \mathsf{V} \cap \mathsf{W}_I, \quad  \dist 
\bigl(   w_I^{(N)}, \mathsf{V}_{N}^{c} \bigr)  \ge \cget{w1}  N |I| , \quad |w_I^{(N)}-w_{I^{\uparrow}}^{(N)}|  
\le \Cget{w1}  N  |I|   \label{eq-ref-w}
\end{equation}
where the last inequality applies to $I\ne I_0$.  

Lastly, for each $I \in \mathscr{I}$, we define  
 \[
\varDelta_I:=
\begin{cases}
\eta_{w_{I_0}^{(N)}},&I=I_0,\\
\eta_{w_I^{(N)}}-\eta_{w_{I^\uparrow}^{(N)}},&I\ne I_0.
\end{cases}
\]
\medskip 
\noindent \underline{Step 2.}   
We assign a slightly  enlarged White block associated to $I$, namely $\mathsf{W}^{(\ell)}_I$, defined as the union of $\mathsf{W}_I$ and
all its descendant blocks in the next $\ell$ generations. Precisely, 
 for every $I \in \mathscr{I}_k$, and $\ell \ge 0$, define 
\begin{equation}
  \mathsf{W}^{(\ell)}_I:=
  \bigcup_{j=0}^{\ell}
  \ \bigcup_{ J\in\mathscr{I}_{k+j}, J\subset  I }
 \mathsf{W}_J .  
\end{equation} 

Set $q:=\lfloor\log_2(N/R)\rfloor-a$, where $a$ is a large integer determined below. We claim that  for every $1 \le R \le 2^{-a} N$ and 
every $0\le\ell\le q$, 
\begin{equation}
  \partial_{\mathrm{in}}V_{N,R}\cap N\mathsf D(u,\delta)
  \subset
  \bigcup_{I\in\mathscr I_\ell}
  \bigl\{
  z\in V_N:
  \dist(z,N\mathsf W_I^{(q-\ell+2a)})\le1
  \bigr\}. \label{eq-cover-whitney}
\end{equation} 
Indeed, for every  $y \in  N (\mathsf V  \cap  \mathsf D(u,\delta))$ it follows from  \eqref{eq-W-covering}, 
that there exists the unique $I=I(y) \in \mathscr{I}_{k(y)}$ with $k(y) \ge 0$ such that $ \frac{1}{N}y \in \mathsf{W}_{I(y)}$.  
If in addition $y \in \partial_{\mathrm{in}}V_{N,R}$ and also $y \in V_N^{\circ}$,   
Lemma~\ref{lem:discrete-continuous-distance}
and \eqref{eq:W-diam-dist} give
\[
N\dist(y/N,\partial\mathsf V)\asymp_{\mathsf V}R,
\qquad
\bigl|k(y)-\log_2(N/R)\bigr|\le a
\]
provided $a$ is sufficiently large (depending only on $\mathsf{V}$). 

\begin{itemize}
  \item If  $R>1$ we have $y \in  \partial_{\mathrm{in}}V_{N,R} \subset  V_N^{\circ}$. We then get   $k(y) \in [q,q+2a]$. This implies    $\frac{y}{N} \in \cup_{ I \in \mathscr{I}_{q}}   \mathsf{W}_I^{(2a)}  \subset  \cup_{ I \in \mathscr{I}_{\ell}}   \mathsf{W}_I^{(q-\ell+ 2a)}$ for all $\ell \le q$. In particular \eqref{eq-cover-whitney} follows. Moreover for every $k \le k(y)$,  we have 
\begin{equation}
  \eta^{V_N}_y = \eta^{V_N}_{y}  - \eta^{V_N} (w^{(N)}_{I(y)^{\uparrow,k}}) +       \sum_{j=k}^{k(y)}  \   \varDelta_{I(y)^{\uparrow,j}}  .\label{eq-chaining-R>1}
\end{equation}

\item 
For $R=1$ and $y \in  \partial_{\mathrm{in}}V_{N,R}$, we only have
$ \dist( \frac{y}{N},\partial\mathsf V)\le \frac{1}{N}$. 
By \eqref{eq:W-diam-dist},   this gives
$
k(y)\ge q= \lfloor\log_2 N \rfloor- a$.  We then consider the     point $\frac{y'}{N} \in \mathbb{R}^2$ who has the same fist local coordinate as $\frac{y}{N}$, and has the second local coordinate $1/N$ above that of $y/N$. Precisely let
$
y':=
N\mathcal O_u^{-1}(\mathcal O_u(y/N)+(0,1/N) ) 
$. 
For  large $N$, we have
$y'/N\in\mathsf V\cap\mathsf D(u,2\delta)$.
Since $\gamma$ is Lipschitz we get   
\[
|y-y'|=1,
\qquad
 \dist( \frac{y'}{N},\partial\mathsf V)\asymp_{\mathsf V} \frac{1}{N}.
\]
 Then $k(y') \in [q,q+2a]$ and hence $\frac{y'}{N} \in \cup_{ I \in \mathscr{I}_{\ell}}   \mathsf{W}_I^{(q-\ell+ 2a)}$. This implies  \eqref{eq-cover-whitney}.
 Moreover,  for every integer $0\le k\le k(y')$, we have
\begin{equation}
\eta^{V_N}_y
=
\eta^{V_N}_y
-\eta^{V_N}_{w^{(N)}_{I(y')^{\uparrow,k}}}
+\sum_{j=k}^{k(y')}
\varDelta_{I(y')^{\uparrow,j}}. \label{eq-chaining-R=1}
\end{equation} 
 
\end{itemize}   

Finally, we define the maximal absolute increment of $\eta$
from its value at $w_I^{(N)}$ over the unit neighborhood of
$N\mathsf W_I^{(\ell)}$ by
\begin{equation} 
M^{(\ell)}_I:=\max_{z\in V_N: \mathrm{dist}(z, N\mathsf{W}^{(\ell)}_I ) \le 1} \, 
 \bigl|  \eta_z-\eta_{w_I^{(N)}} \bigr|. 
\end{equation}  
From \eqref{eq-chaining-R>1} and  \eqref{eq-chaining-R=1}, we therefore get for every $0\le \ell \le q$ 
\begin{equation}
  \max_{y \in \partial_{\mathrm{in}} V_{N,R} \cap N\mathsf D(u,\delta)} |\eta^{V_N}_{y}  |  \le \sum_{k=0}^{\ell} \max_{I \in \mathscr{I}_{k}}   |  \varDelta_I  | 
  +
  \max_{I \in \mathscr{I}_{\ell} } M_I^{(q-\ell+2a)} \label{eq:max-eta} . 
\end{equation}

\medskip 
\noindent \underline{Step 3.} We first prove the inequality \eqref{eq:annulus-estimate-2} for the case $s =1$. 
To this end, we introduce the following events: set   
\begin{equation}
  G_{q,k} := \Bigl\{   \max_{I \in \mathscr{I}_{k}}  \bigl| \varDelta_{I} \bigr| \le \frac{1}{4} \,  \frac{1}{2^{q-k}}\Bigr\} , \ \quad   0 \le k \le q . 
\end{equation}  
On $\cap_{k=0}^qG_{q,k}$, we have
$\sum_{k=0}^q\max_{I\in\mathscr I_k}|\varDelta_I|
\le \frac{1}{4} \sum_{k=0}^q2^{-(q-k)}\le \frac{1}{2}$. Thus using \eqref{eq:max-eta} with $\ell=q$,   by the Gaussian correlation
inequality,  we obtain
\begin{equation}
\P\Bigl(
\max_{y\in\partial_{\mathrm{in}}V_{N,R}\cap N\mathsf D(u,\delta)}
|\eta^{V_N}_y|\le 1 \Bigr)
\ge   \P \Bigl(  \bigcap_{k=0}^{q} G_{q,k}\Bigr) \P\Bigl(\max_{I\in\mathscr I_q}M_I^{(2a)}\le\tfrac12\Bigr). \label{eq-eta-less-1}
\end{equation}

We now show $\P (  \cap_{k=0}^{q} G_{q,k} ) \ge \exp ( - c \frac{N}{R} )$.  
Combining the assumption \eqref{eq: eta-dominated-by-phi-perp}  with \eqref{eq-ref-w} and Proposition \ref{prop:L2-norm-phi}, we get for every $I \in \mathscr{I}_k$, $k \ge 1$ and $|I| \ge K/N$
 \begin{equation}
  \E \bigl[  |\varDelta_I|^2 \bigr]  = \E \bigl[   | \eta^{ V_{N} } (w^{(N)}_I) - \eta^{ V_{N} }( w^{(N)}_{I^{\uparrow}} ) |^2 \bigr] \lesssim \log \bigl( 1+  \frac{|w^{(N)}_I- w^{(N)}_{I^{\uparrow}} |^2}{ N^2 |I|^2 }\bigr) \le C
 \end{equation}
For the root $I_0$, we use the following pointwise variance
bound. By~\eqref{eq: eta-dominated-by-phi-perp},
\eqref{eq:intro-decomp-VN} and~\eqref{eq:green-diagonal-general},
we have, for every $x\in V_N$,
\begin{equation}\label{eq:eta-pointwise-variance}
  \Var(\eta_x^{V_N})
  \le \Var(\varphi_x^\perp)
  \le G_{W_N}(x,x)-G_{V_N^\circ}(x,x)
  \le g\log\frac{N}{\rho_{V_N}(x)}+C.
\end{equation}
Here we used that $\diam(W_N)\lesssim N$ and
$\rho_{V_N^\circ}(x)\asymp\rho_{V_N}(x)$ for $x\in V_N^\circ$,
while $\rho_{V_N}(x)=1$ on $\partial_{\mathrm{in}}V_N$.
Since $\rho_{V_N}(w_{I_0}^{(N)})\asymp N$, this gives 
\[
  \E\bigl[|\varDelta_{I_0}|^2\bigr]
  =\Var\bigl(\eta^{V_N}_{w_{I_0}^{(N)}}\bigr)
  \le C.
\] 
The Gaussian correlation inequality, together with the fact  $\P( |\mathcal{N}(0,1) | \le t ) \ge c t$ for all $ t \in [0,1]$, implies that 
\begin{align}
  \P \Bigl(  \bigcap_{k=0}^{q} G_{q,k}\Bigr) &  \ge \prod_{k=0}^{q}\prod_{I \in \mathscr{I}_k} \P \Bigl( |\varDelta_I| \le \frac{1}{2^{q-k+2}}   \Bigr) \\
  &    \ge  \exp \Bigl( - c \sum_{k=0}^{q} (1+q-k) 2^{k}  \Bigr) \ge  \exp \bigl( - c \frac{N}{R}\bigr)    .\label{eq:edge-incr-1}
\end{align}
Here we used $|I| \ge K/N$ for $I \in \mathscr{I}_q$ by our choice of $q$.

 We next show  $  \P (\max_{I\in\mathscr I_q}M_I^{(2a)}\le\tfrac12 ) \ge \exp ( - c \frac{N}{R} )$. Fix $I\in\mathscr I_q$. For all 
$z,z'\in V_N$ with
$\dist(z,N\mathsf W_I^{(2a)}),
\dist(z',N\mathsf W_I^{(2a)})\le1$, by~\eqref{eq:W-diam-dist} 
we have, 
\[
\rho_{V_N}(z)
\ge \max\bigl\{1,cN2^{-(q+2a)}-1\bigr\}
\gtrsim N2^{-(q+2a)},
\]
and the same bound holds for $z'$.
Thus the assumption~\eqref{eq: eta-dominated-by-phi-perp}
and Proposition \ref{prop:L2-norm-phi}     give
\begin{equation}
\E\bigl[|\eta^{V_N}_z-\eta^{V_N}_{z'}|^2\bigr] \lesssim  \log\Bigl(1+\frac{|z-z'|^2}{ [N2^{-(q+2a)}]^2 } \Bigr)  \lesssim
 \Bigl(\frac{|z-z'|}{N2^{-(q+2a)}}\Bigr)^2. \label{eq-incre-eta-1}
\end{equation} 
Since $\diam(N\mathsf W_I^{(2a)})\lesssim N2^{-q}$,
$w_I^{(N)}\in N\mathsf W_I^{(2a)}\cap V_N$,
and $N2^{-q}\ge2^aR\ge1$,
\eqref{eq-incre-eta-1} also gives
$
\Var\bigl(\eta^{V_N}_z-\eta^{V_N}_{w_I^{(N)}}\bigr)\le C $
for every $z\in V_N$ with
$\dist(z,N\mathsf W_I^{(2a)})\le1$. 
Thus applying part (iii) of Lemma~\ref{lem:dudley} with $\alpha=1$ y ields
\[
\P\bigl(M_I^{(2a)}\le\tfrac12\bigr)\ge c>0,
\]
uniformly in $I,N,R$. Then 
by  the Gaussian correlation inequality, we obtain 
\begin{equation}
\P\Bigl(\max_{I\in\mathscr I_q}M_I^{(2a)}\le\tfrac12\Bigr)
\ge
\prod_{I\in\mathscr I_q}
\P\bigl(M_I^{(2a)}\le\tfrac12\bigr)
\ge c^{2^q}
\ge\exp\Bigl(-C\frac NR\Bigr).
\label{eq:term-incr-1}
\end{equation}
Plugging \eqref{eq:edge-incr-1} and  \eqref{eq:term-incr-1} back into \eqref{eq-eta-less-1}  we obtain
\begin{equation}
\P\Bigl(
\max_{y\in\partial_{\mathrm{in}}V_{N,R}\cap N\mathsf D(u,\delta)}
|\eta^{V_N}_y|\le 1 \Bigr)
\ge\exp\Bigl(-C \frac{N}{R}  \Bigr).
\end{equation}

\medskip
\noindent \underline{Step 4.} By monotonicity,
it remains  to prove \eqref{eq:annulus-estimate-2} for all sufficiently large  $s$. We choose a constant $A>0$  (depending only on $\mathsf V$) sufficiently large, and set
\[
R_*:=Re^{\sqrt{2}\beta s-A},
\qquad
q_*:=\lfloor\log_2(N/R_*)\rfloor-a.
\]
First we assume   $
s\ge 10 A  $, which ensures $R_* \ge R$. Suppose $q_*\ge0$, then $q_*\le q$.
Applying \eqref{eq:max-eta} with $\ell=q_*$ and
$\sum_{k=0}^{q_*}2^{-(q_*-k)}\le2$, we obtain
\begin{equation} 
\bigcap_{k=0}^{q_*}G_{q_*,k}
\cap\Bigl\{\max_{I\in\mathscr I_{q_*}}
M_I^{(q-q_*+2a)}\le s-2\Bigr\} \subset
\Bigl\{\max_{y\in\partial_{\mathrm{in}}V_{N,R}\cap N\mathsf D(u,\delta)}
|\eta^{V_N}_y|\le s\Bigr\}. 
\end{equation}
The argument for \eqref{eq:edge-incr-1}, with $q$ replaced by $q_*$, gives
 $
\P (\bigcap_{k=0}^{q_*}G_{q_*,k} )
\ge\exp (-C\frac{N}{R_*} )$. It suffices to show that 
\begin{equation}
\P\Bigl(\max_{I\in\mathscr I_{q_*}}
M_I^{(q-q_*+2a)}\le s-2\Bigr) 
\ge\exp\Bigl(-C\frac{N}{R_*}\Bigr).\label{-claim-s-large}
\end{equation}
 Then the Gaussian correlation
inequality gives the required result.

For $I\in\mathscr I_{q_*}$ and
$z\in V_N$ with
$\dist(z,N\mathsf W_I^{(q-q_*+2a)})\le1$
the assumption \eqref{eq: eta-dominated-by-phi-perp}
and Proposition~\ref{prop:L2-norm-phi} give
\[\E\bigl[|\eta^{V_N}_{w_I^{(N)}}-\eta^{V_N}_z|^2\bigr]
\le g\log\Bigl(1+\frac{N2^{-q_*}}{N2^{-(q+2a)}}\Bigr)+C
\le\sqrt{2}\beta gs+C.\]
For every $J\subset I$ with $J\in\mathscr I_j$ and
$q_*\le j\le q+2a$ such that
$\{z\in V_N:\dist(z,N\mathsf W_J)\le1\}$ is nonempty,
Repeating the argument for~\eqref{eq-incre-eta-1}
at scale $N2^{-j}$ and applying Lemma~\ref{lem:dudley}  to both signs of
$(\eta^{V_N}_z-\eta^{V_N}_{w_I^{(N)}}:
z\in V_N,\ \dist(z,N\mathsf W_J)\le1 )$ gives
\[
\P\Bigl(
\max_{z\in V_N,\ \dist(z,N\mathsf W_J)\le1 }
|\eta^{V_N}_z-\eta^{V_N}_{w_I^{(N)}}|>s-2
\Bigr)
\le
2\exp\Bigl(-\frac{(s-C)^2}{2\sqrt{2}\beta gs+C}\Bigr)
\] 
provided $s$ is sufficiently large (depending on $\mathsf{V}$ only). 
There are at most $C2^{q-q_*}$ such blocks $\mathsf{W}_J$ contained in $\mathsf{W}^{(q-q_*+2a)}_I$. Hence a union bound gives
\begin{align}
\P\bigl(M_I^{(q-q_*+2a)}>s-2\bigr)
&\le C2^{q-q_*}
\exp\Bigl(-\frac{(s-C)^2}{2\sqrt{2}\beta gs+C}\Bigr)\\
&\le C e^{\sqrt{2}\beta s-A}
\exp\Bigl(-\frac{(s-C)^2}{2\sqrt{2}\beta gs+C}\Bigr)
\le C e^{-A}\le\frac12.
\label{eq:eta-large-s-remainder}
\end{align}
Here we used $1/(2\sqrt{2}\beta g)=\sqrt{2}\beta$ and chose
$A$ sufficiently large. 
The Gaussian correlation inequality again now gives
\begin{equation}
\P\Bigl(\max_{I\in\mathscr I_{q_*}}
M_I^{(q-q_*+2a)}\le s-2\Bigr)
\ge2^{-2^{q_*}}
\ge\exp\Bigl(-C\frac{N}{R_*}\Bigr).
\end{equation}
 as required in \eqref{-claim-s-large}.

\medskip
\noindent \underline{Step 5.}  
Finally, suppose $q_*<0$. In this case, 
$N/R<2^a e^{\sqrt{2}\beta s-A}$, and hence the rate $\frac{N}{R} e^{-\sqrt{2}\beta s}$ in \eqref{eq:annulus-estimate-2} is bounded by $2^{a} e^{-A}$. It suffices to verify that for some constant $C>0$,  
\begin{equation}
  \P\Bigl(\max_{y\in\partial_{\mathrm{in}}V_{N,R}\cap N\mathsf D(u,\delta)}
|\eta^{V_N}_y|>s\Bigr) \le C \frac{N}{R}   e^{-\sqrt{2}\beta s}.
\end{equation} 
Then using $-\log(1-x) \le 2x$ for $x \in (0,1/2)$,  the required result follows proved $A$ is large.

By \eqref{eq-cover-whitney} with $\ell=0$, the unit neighborhoods of
the blocks $N\mathsf W_J$, with $J\in\mathscr I_j$ and
$0\le j\le q+2a$, cover
$\partial_{\mathrm{in}}V_{N,R}\cap N\mathsf D(u,\delta)$.
For every $z$ in this  set, we have  $\rho_{V_N}(z)\ge R$, so  
\eqref{eq:eta-pointwise-variance} gives 
\[
\Var(\eta^{V_N}_z)\le g\log(N/R)+C
\le\sqrt{2}\beta gs  .
\]
where we used $N/R<2^a e^{\sqrt{2}\beta s-A}$ and we choose $A$ sufficiently large.
As in Step 4, applying Lemma~\ref{lem:dudley} (ii) to both signs of
$(\eta^{V_N}_z:
  z\in\partial_{\mathrm{in}}V_{N,R}\cap N\mathsf D(u,\delta),\
  \dist(z,N\mathsf W_J)\le1)$
for each $J\in\mathscr I_j$, $0\le j\le q+2a$.  A union bound then gives
\begin{align}
\P\Bigl(\max_{y\in\partial_{\mathrm{in}}V_{N,R}\cap N\mathsf D(u,\delta)}
|\eta^{V_N}_y|>s\Bigr)
  \le C 2^{q+2a}
\exp\Bigl(-\frac{(s-C)^2}{2\sqrt{2}\beta gs+C}\Bigr)  \le C \frac{N}{R}   e^{-\sqrt{2}\beta s} 
\end{align}
provided $A$ was chosen sufficiently large. Here we used $ \sum_{j \le q+2a} |\mathscr{I}_j| \le C 2^{q+2a}$.  
This completes the proof. 
\end{proof}

\subsection{Proof of Theorem~\ref{thm:HWProb-zero}}

\begin{proof}
We first show that
\begin{equation}\label{eq:HWProb-VN}
c e^{-C\frac{N}{L_\star}\mathsf H_{N,s}(L_\star)^2}
\le \P\bigl(h^{V_N}\ge-m_N+s\text{ on }V_{N,L}\bigr)
\le C e^{-c\frac{N}{L_\star}\mathsf H_{N,s}(L_\star)^2}.
\end{equation}
as in~\eqref{eq:HWProb} for $h^{V_N}$
by repeating the proof of Theorem~\ref{thm:HWProb} with
$\eta^{V_N}\equiv0$ and $h^{V_N^\circ}$ replaced by $h^{V_N}$.
We take $\mathsf W$ to be a fixed disk containing the closure of
$\mathsf V$ in its interior.

  For the upper bound, the proof of
Proposition~\ref{prop:annulus-estimate} applies verbatim,
with $G_{V_N^\circ}$ replaced by $G_{V_N}$ in the
definition of the covariance kernel $K$ immediately
following~\eqref{eq:mean-binding-var-11}.

For the lower bound, recall that
$
A_{N,2^j}
=V_N^\circ\cap
(V_{N,2^j}\setminus V_{N,2^{j+1}} )$.
We now use the   dyadic covering $V_{N,2^j}\setminus V_{N,2^{j+1}}$ of $V_N$ as
in~\eqref{eq:dyadic-cover}, just omitting the intersection
with $V_N^\circ$.
This only affects the scale $j=0$, where the annulus
is enlarged by $\partial_{\mathrm{in}}V_N$.
Since $|\partial_{\mathrm{in}}V_N|\lesssim N$ by
\eqref{eq:boundary-layer} and $G_{V_N}(x,x)\asymp1$
uniformly on $\partial_{\mathrm{in}}V_N$ by
Lemma~\ref{lem:Green}, the argument in Step~4 of the
proof of Proposition~\ref{prop:annulus-estimate-1}
applies without change.
 The rest of the proof proceeds as before.

 It remains to deduce~\eqref{eq:HWProb-zero}
from~\eqref{eq:HWProb-VN}.
By~\eqref{eq:asymp-L-star}, for $s\ge0$ we have
$L_\star\lesssim N$ and $\mathsf H_{N,s}(L_\star)\ge1$.
Hence, to absorb the prefactors in~\eqref{eq:HWProb-VN},
it suffices to show that
\[
\P\bigl(h^{V_N}\ge-m_N+s\text{ on }V_{N,L}\bigr)
\le 1-c
\]
for some $c>0$, uniformly in $N$, $L$ and $s$. 
Since $L\le\inrad(\mathsf V)N/2$, we can put a lattice box
$B$ of side length comparable to $N$ inside $V_{N,L}$.
Write $h^{V_N} = h^{B}+ \varphi^{V_N\mid\partial_{\mathrm{out}}B}$ by the Gibbs--Markov decomposition~\eqref{eq:gibbs-markov-decomposition}.
Let $x_{*}:=\argmin_{x\in B}h_x^B$. By independence we have
\[
\P\bigl(h^{V_N}_{x_{*}}\le h^B_{x_{*}}\mid h^B\bigr)
=
\P\bigl(\varphi^{V_N\mid\partial_{\mathrm{out}}B}_{x_{*}}
\le0\mid h^B\bigr)
\ge\frac12.
\]
Hence, for $s\ge0$,
$ \P (\min_{x\in V_{N,L}}h_x^{V_N}<-m_N+s ) \ge \frac12\,\P (\min_{x\in B}h_x^B<-m_N )
  \ge c>0. $
The last inequality follows from~\eqref{eq:BDZ-weak-convergence}. This completes the proof. 
\end{proof}

\section{Hard wall probabilities and the entropic repulsion height}
\label{sec:proof-height}

\subsection{Proof of Theorem~\ref{thm:HW-prob}}
We shall prove~\eqref{eq:HW-prob} with the discrete capacity
$\Cap^{W_N}(V_N)$ in place of the continuum capacity
$\Cap^{\mathsf W}(\mathsf V)$. In this more general formulation,
no regularity assumption on the boundary of $\mathsf W$ is needed.
Theorem~\ref{thm:HW-prob} then follows from
Lemma~\ref{lem:cap-convergence}.

The argument we will use also yields a concentration
inequality for the equilibrium average, which we shall use
to prove the lower bound in Theorem~\ref{thm:Repulsion-height}.

\begin{lemma} 
\label{lem:equilibrium-average-concentration}
Let $\mathsf V\Subset\mathsf W$ be as in Theorem~\ref{thm:HWProb}.
There exist constants $c,C,K_0>0$, depending only on
$\mathsf V$ and $\mathsf W$, such that for all  large $N$,
all $t\in (-\infty, m_N]$ and all $K\ge K_0$,
\begin{equation} 
 \P\Bigl(
  \bigl|
  \langle\overline{\mathrm{esc}}_{V_N},h^{W_N}\rangle
  -(t \vee 1) +2\sqrt g\log ( t\vee 1)
  \bigr|>K  \bigm|  
  h^{W_N}\ge-m_N+t \text{ on }V_N
\Bigr) \le C e^{-c[K^2+K(t \vee 1)]} \,. 
\end{equation}
Consequently, uniformly for all sufficiently large $N$
and all $t\le m_N$, we have 
  \begin{align}
 \mathbb E \Bigl[
\bigl|\langle\overline{\mathrm{esc}}_{V_N},h^{W_N}\rangle
- (t \vee 1) +2\sqrt g\log ( t\vee 1) \bigr|
 \,\Bigm|\, 
h^{W_N}\ge-m_N+t\text{ on }V_N
\Bigr] \le  C.
  \end{align} 
\end{lemma}

\begin{proof}[Proof of Theorem~\ref{thm:HW-prob}
and Lemma~\ref{lem:equilibrium-average-concentration}]
Throughout this proof, write $\mathcal C_N=\Cap^{W_N}(V_N)$.
By Lemma~\ref{lem:cap-convergence}, we have $\mathcal C_N\asymp1$.
 Moreover, it suffices to consider $1\le t\le m_N$.   
 For $t \in (-\infty,1)$, by the independent decomposition
\eqref{eq:intro-decomp-VN}, we have
\begin{align*}
&\P\bigl(h^{W_N}\ge-m_N+t\text{ on }V_N\bigr) \ge \frac12
\P\bigl(h^{V_N^\circ}+\varphi^\perp\ge-m_N+1
\text{ on }V_N\bigr)\ge c.
\end{align*}
The last inequality follows from Theorem~\ref{thm:HWProb}
with $L=s=1$, since $L_\star(1)=N$.
Together with
\eqref{eq:var-equilibrium-avg} and Gaussian tail inequality,
this implies  Lemma~\ref{lem:equilibrium-average-concentration} for $t \in (-\infty,1)$.

Henceforth, we assume $1\le t\le m_N$.

\medskip
\noindent \underline{Step 1.}  
By \eqref{eq:intro-decomp-VN} in Subsection~\ref{sec:reduction},  we decompose $h^{W_N} |_{V_N}$ as the independent sum of three fields $h^{V_{N}^{\circ}}$, $\varphi^{\perp}$ and $ \langle\overline{\mathrm{esc}}_{V_N},h^{W_N}\rangle$. Conditioning on  $\langle\overline{\mathrm{esc}}_{V_N},h^{W_N}\rangle=t-2\sqrt{g} \log t - u$, since by \eqref{eq:var-equilibrium-avg} $\Var( \langle\overline{\mathrm{esc}}_{V_N},h^{W_N}\rangle) = \frac{1}{2 \mathcal{C}_N} $ , it  gives
\begin{align}
&\P\bigl(h^{W_N}\ge -m_N+t\text{ on }V_N\bigr) \\
&   = \sqrt{\frac{\mathcal{C}_N}{\pi}}
\int_{\mathbb R}
e^{-\mathcal{C}_N(t-2\sqrt{g} \log t - u)^2}  \P\bigl(h^{V_N^\circ}+\varphi^\perp\ge -m_N+2\sqrt{g}\log t +u\text{ on }V_N\bigr)\,\dif u .\label{eq:improved-FLW-integral}
\end{align} 

We claim that, uniformly for $1\le t\le m_N$ and
$|u|\le\sqrt g\log N$,
\begin{equation}\label{eq:improved-FLW-residual}
c e^{-Ct e^{\beta u}}
\le
\P\bigl(
h^{V_N^\circ}+\varphi^\perp
\ge-m_N+2\sqrt g\log t+u
\text{ on }V_N
\bigr)
\le C e^{-ct e^{\beta u}},
\end{equation}
and that the upper bound holds for every $u\in\mathbb R$.

 For $|u|\le\sqrt g\log N$, \eqref{eq:asymp-L-star},
applied with $L=1$ and $s=2\sqrt g\log t+u$, gives
\[
L_\star\asymp Nt^{-1}e^{-\beta u} \quad \text{ and } \quad 
\mathsf H_{N,2\sqrt g\log t+u}(L_\star)=1.
\]
Theorem~\ref{thm:HWProb}, with $\eta^{V_N}=\varphi^\perp$,
therefore proves both bounds in~\eqref{eq:improved-FLW-residual}. 

To extend the upper bound to all $u\in\mathbb R$, set
$s=2\sqrt g\log t+u$, so $te^{\beta u}=e^{\beta s}$.
For $s<1$, we have $te^{\beta u}<e^\beta$, so the bound follows
from the probability being at most one after increasing $C$.
For $1\le s\le m_N-1$, \eqref{eq:asymp-L-star} gives
$L_\star\lesssim Ne^{-\beta s}$, and the upper bound follows
from Theorem~\ref{thm:HWProb}. 
For $m_N-1<s\le m_N$, monotonicity bounds the probability in \eqref{eq:improved-FLW-residual} by its value
at $s=m_N-1$. Since $e^{\beta(m_N-1)}\ge e^{-\beta}e^{\beta s}$,
the same upper bound holds after adjusting $c$.
For $s>m_N$, the event in \eqref{eq:improved-FLW-residual} would force the equilibrium average of
$h^{V_N^\circ}+\varphi^\perp$ on $\partial_{\mathrm{in}}V_N$
to be at least $s-m_N>0$. The average is zero, so this is impossible.
 
\medskip
\noindent \underline{Step 2.}
To obtain a lower bound on the probability in~\eqref{eq:HW-prob},
we restrict the integral in~\eqref{eq:improved-FLW-integral}
to $[0,1]$. The lower bound in~\eqref{eq:improved-FLW-residual}
then gives 
\begin{equation}
   \P\bigl(h^{W_N}\ge -m_N+t\text{ on }V_N\bigr)
    \ge \exp\bigl\{- \mathcal{C}_N (t-2\sqrt{g} \log t)^2-Ct\bigr\}. \label{eq:improved-FLW-lower-bnd-1}
\end{equation}
as required.  
For the matching upper bound on this probability, we use
the global upper bound in~\eqref{eq:improved-FLW-residual}.
It follows from~\eqref{eq:improved-FLW-integral} that
$\P(h^{W_N}\ge-m_N+t\text{ on }V_N)$ is at most 
\begin{equation}
  C e^{-\mathcal{C}_N (t- 2\sqrt{g} \log t)^2}  
  \int_{\mathbb R}
  e^{-\mathcal{C}_N u^2}
  \exp\bigl\{ 2\mathcal{C}_N (t- 2\sqrt{g} \log t)u -ct e^{\beta u}
  \bigr\}\,\dif u. \label{eq:improved-FLW-upper-bnd-1}
\end{equation} 
For $t\ge1$, we have
$
0<
(1-2\sqrt g/e)t
\le t- 2\sqrt{g} \log t
\le t$. 
Consequently, for all $u\in\mathbb R$,
\begin{equation}  
2\mathcal C_N(t-2\sqrt g\log t)u-ct e^{\beta u}
\le
\begin{cases}
-c't|u|, & u\le0,\\
Ct-c't e^{\beta u}, & u\ge0,
\end{cases}
\le Ct-c''t|u|. 
\label{eq:improved-FLW-integrand}
\end{equation}
For $u\le0$, this follows from
$t-2\sqrt{g} \log t\asymp t$.
For $u\ge0$, it follows from
$Cu-ce^{\beta u}\le C-c'u$.

Plugging \eqref{eq:improved-FLW-integrand} back into \eqref{eq:improved-FLW-upper-bnd-1}  now yields
\[
\P\bigl(h^{W_N}\ge-m_N+t\text{ on }V_N\bigr)
\le
\exp\bigl\{
-\Cap^{W_N}(V_N)(t-2\sqrt{g} \log t)^2+Ct
\bigr\}.
\] 
Together with~\eqref{eq:improved-FLW-lower-bnd-1}, this gives,
uniformly for $1\le t\le m_N$,
\begin{equation}\label{eq:HW-prob-discrete}
  -\log\P\bigl(h^{W_N}\ge-m_N+t\text{ on }V_N\bigr)
  =\Cap^{W_N}(V_N)\bigl(t-2\sqrt g\log t\bigr)^2+O(t).
\end{equation}
Under the assumptions of Theorem~\ref{thm:HW-prob},
Lemma~\ref{lem:cap-convergence} allows us to replace
$\Cap^{W_N}(V_N)$ by $\Cap^{\mathsf W}(\mathsf V)$
at a cost of $O(t^2/N)=O(t)$. This proves~\eqref{eq:HW-prob}.

\medskip
\noindent \underline{Step 3.}
To prove Lemma~\ref{lem:equilibrium-average-concentration},
recall that the integration variable $u$ comes from the condition $ 
\langle\overline{\mathrm{esc}}_{V_N},h^{W_N}\rangle
=t-2\sqrt g\log t-u$. 
The deviation event in Lemma~\ref{lem:equilibrium-average-concentration} thus corresponds to $|u|>K$.
Restricting the integral in~\eqref{eq:improved-FLW-upper-bnd-1}
to $|u|>K$, applying~\eqref{eq:improved-FLW-upper-bnd-1} and \eqref{eq:improved-FLW-integrand},
and dividing by the lower bound
in~\eqref{eq:improved-FLW-lower-bnd-1}, we obtain
\begin{align*}
&\P\left(
\left|
\langle\overline{\mathrm{esc}}_{V_N},h^{W_N}\rangle
-t+2\sqrt{g} \log t
\right|>K
\;\middle|\;
h^{W_N}\ge-m_N+t\text{ on }V_N
\right)\\
&\quad\le
Ce^{Ct}\int_{|u|>K}e^{-cu^2-ct|u|}\,\dif u \le
C\exp\bigl\{Ct-c(tK+K^2)\bigr\}.
\end{align*}
Choosing $K_0$ sufficiently large absorbs $Ct$ into $ctK$
for every $K\ge K_0$, proving the first assertion in Lemma~\ref{lem:equilibrium-average-concentration}. The second one follows immediately by using $\E[|Y|]= \int^{\infty}_{0} \P(|Y|>K) \dif K$ for every random variable $Y$. 
\end{proof}

\subsection{Proof of the upper bound in Theorem \ref{thm:Repulsion-height}}
 
We first record a consequence of the relative entropy inequality that bounds
the conditional mean of a centered Gaussian random variable. Bolthausen,  Deuschel, and  Zeitouni used this estimate to bound the entropic repulsion height 
\cite[Lemma 4.7]{BDZ95}. See also \cite[proof of 3.9]{Deu96}.

\begin{lemma} 
  \label{lem:Cond-exp-Gauss}
Suppose $Y$ is a centered Gaussian random variable,  and $A$ is an event with $\P(A) > 0$ (which is not necessary measurable to $Y$). Then  we have 
\[
 | \E[ Y | A ] |^2 \le 2 \Var[Y]  \,  \log \frac{1}{\P(A)}.
\] 
\end{lemma}

\begin{proof} Assume $\Var[Y] \neq 0$.
By the Gibbs variational principle~\cite[Proposition~4.7]{PW25}, any random variable~$Z$ with~$\E[e^Z] < \infty$ satisfies
\[
\log \E[ e^{Z} ]
=
\sup_{ \hat{\P} \ll \P}
\Bigl\{
 \hat{\E}[ Z  ]-H \bigl(  \hat{\P} \mid \P \bigr) 
\Bigr\},
\]
where $H (  \hat{\P} \mid \P  ) = \hat{\E}[ \log (\frac{\dif \hat{\P}}{\dif \P}) ; \frac{\dif \hat{\P}}{\dif \P} > 0 ]$ is the relative entropy. Taking an arbitrary $\theta \in \mathbb{R}$, $Z= \theta Y$, and $\hat{\P} = \P( \cdot \mid A) \ll \P$, since $H (  \P( \cdot \mid A) \mid \P  )= \log \frac{1}{\P(A)} $   we obtain 
\begin{equation}
   \frac{\theta^2}{2} \Var[Y] \ge  \theta \, \E[Y \mid A] - \log \frac{1}{\P(A)} . 
\end{equation}
 Now  taking $\theta =  \frac{\E[Y \mid A]}{\Var[Y]} $ gives 
 \begin{equation}
   \frac{|\E[Y \mid A]|^2}{2\Var[Y]}  \ge   \frac{|\E[Y \mid A]|^2}{\Var[Y]} - \log \frac{1}{\P(A)} . 
\end{equation}
Simplifying this expression gives the desired result.
\end{proof}

 We now provided the proof for the upper bound in Theorem \ref{thm:Repulsion-height}.

\begin{proof}[Proof of the upper bound in Theorem  \ref{thm:Repulsion-height}]
 Fix a  constant $a= 1+ \diam(\mathsf{W})$.   Take $M= N \log N$.  In this proof we take $\mathsf{D}=\mathsf{D}(\mathbf{0},1)$ so that $D_{M}=D(\mathbf{0},M)$ by our notation convention.  
 
  Fix any $x\in V_N$. We show that for every  $z\in\partial_{\mathrm{in}} D_{M-a N}$, we have 
\begin{equation}
  \E\bigl[ h^{W_N}_x  \bigm|\Omega^{W_N}_{V_N,+}\bigr]  \le \E\bigl[ h^{ D_{2M} }_z \bigm|\Omega^{ D_{2M} }_{D_{M},+}\bigr].
\end{equation}
Indeed, let $y=z-x$. Since the law of GFF is translation invariant, we have $ \E\bigl[ h^{W_N}_x  \bigm|\Omega^{W_N}_{V_N,+}\bigr]= \E\bigl[ h^{y+W_N}_z  \bigm|\Omega^{y+W_N}_{y+V_N,+}\bigr]$. Since $y+W_N \subset D_{M} \subset D_{2M}$ by our chose of $a$ (see Figure~\ref{fig:repulsion-height-upper-bound}),  using Lemma \ref{lem:hard-wall-domain-monotonicity} first and then Lemma~\ref{lem:monotone-boundary-value}(i), we get
\[ \E\bigl[ h^{y+W_N}_z  \bigm|\Omega^{y+W_N}_{y+V_N,+}\bigr] \le \E\bigl[ h^{D_{2M}}_z  \bigm|\Omega^{D_{2M}}_{y+V_N,+}\bigr]  \le \E\bigl[ h^{D_{2M}}_z  \bigm|\Omega^{D_{2M}}_{D_M,+}\bigr] . \]
 as claimed. 
Integrating the tail bound and averaging over $z$ against any probability
measure $\nu$ on $\partial_{\mathrm{in}} D_{M-aN}$ gives
\begin{align}
 \E\bigl[h^{W_N}_x\bigm|\Omega^{W_N}_{V_N,+}\bigr]  \le \E\Bigl[\sum_{z\in\partial_{\mathrm{in}} D_{M-aN}}
  \nu(z)h^{D_{2M}}_z\Bigm|\Omega^{D_{2M}}_{D_{M},+}\Bigr].
\end{align}

\begin{figure}[tbp]
  \centering
  \includegraphics[width=\textwidth]{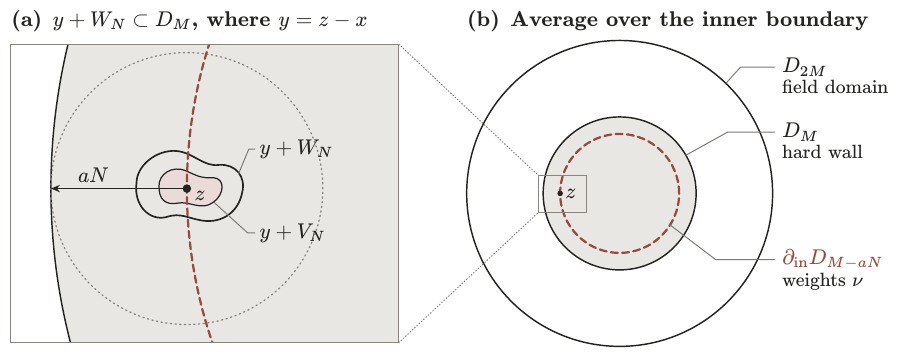}
  \caption{Upper bound on the repulsion height (schematic).}
  \label{fig:repulsion-height-upper-bound}
\end{figure}

Now we take $\nu = \overline{\mathrm{esc}}^{D_{2M}}_{D_{M-a N}} $ to be the equilibrium distribution of $D_{M-a N}$ relative to $D_{2M}$ (see Section \ref{sec-orthogonal-decomposition}). 
Applying Lemma~\ref{lem:Cond-exp-Gauss} to $Y= \langle\overline{\mathrm{esc}}^{D_{2M}}_{D_{M-a N}} ,h^{D_{2M}}  \rangle$ and using \eqref{eq:var-equilibrium-avg}, we obtain 
\begin{align}
 & \Bigl| \E\bigl[ \langle\overline{\mathrm{esc}}^{D_{2M}}_{D_{M-a N}} ,h^{D_{2M}}  \rangle \bigm|\Omega^{D_{2M}}_{D_M,+}\bigr]\Bigr|^2
  \le \frac{1}{\Cap^{D_{2M}}(D_{M-a N})}
  \log\frac{1}{\P(\Omega^{D_{2M}}_{D_{M},+})} \\
  &\qquad \le \frac{\Cap^{D_{2M}}(D_{M})}{\Cap^{D_{2M}}(D_{M-a N})}
  (m_M-2\sqrt g\log\log M)^2+O(\log M).
  \label{eq:upper-height-mean-square}
\end{align}
Here the   second inequality follows from~\eqref{eq:HW-prob-discrete}
at scale $M$ with $t=m_M$, since $\log m_M=\log\log M+O(1)$.
Here $\Cap^{D_{2M}}(D_{M-aN})\asymp1$ by monotonicity and
Lemma~\ref{lem:cap-convergence}.

Applying~\eqref{eq:capacity-ratio} with $K=D_{M-aN}$,
$V=D_M$ and $W=D_{2M}$, we obtain 
\begin{align}
  1-\frac{\Cap^{D_{2M}}(D_{M-a N})}{\Cap^{D_{2M}}(D_{M})}
   & =\P_{\overline{\mathrm{esc}}^{D_{2M}}_{D_{M}}}\bigl(\tau_{D_{2M}^c}<\tau_{D_{M-a N}}\bigr) \\
   & \le \sup_{x \in \partial_{\mathrm{in}}D_{M}} \P_{x}\bigl(\tau_{D_{2M}^c}<\tau_{D_{M-a N}}\bigr) \lesssim \frac{ a N }{ M } . 
\end{align}
Here in the last inequality we used Lemma \ref{escape_prob_estimate}. Consequently, we get 
\begin{align}
  \frac{\Cap^{D_{2M}}(D_{M})}{\Cap^{D_{2M}}(D_{M-a N})}
  = 1+O\Bigl(\frac{N}{M}\Bigr).
  \label{eq:upper-height-capacity-ratio}
\end{align}
 
Since $M=N\log N$, the definition \eqref{eq:center_max} gives
$ m_M-2\sqrt{g} \log\log M
  =  m_N+O (\frac{\log\log N}{\log N} )$. 
Combining the preceding comparison of conditional means with
\eqref{eq:upper-height-mean-square} and
\eqref{eq:upper-height-capacity-ratio}, we obtain, uniformly
for $x\in V_N$,
\begin{align} 
  \E\bigl[h^{W_N}_x\bigm|\Omega^{W_N}_{V_N,+}\bigr] 
  &\le
  \left[
    \Bigl(1+O\Bigl(\frac{N}{M}\Bigr)\Bigr)
    \bigl(m_M-2\sqrt g\log\log M\bigr)^2
    +O(\log M)
  \right]^{1/2}
  \\
  &=
   [ m_N^2+O(\log N) ]^{1/2}
  =
  m_N+O(1). \label{uniform-upper-bound}
\end{align}
Here we used $m_N\asymp\log N$,
$\log M\asymp\log N$, and
$(N/M)m_N^2=O(\log N)$.
This completes the proof of the upper bound. 
\end{proof}
 
\subsection{Proof of the Lower bound in Theorem \ref{thm:Repulsion-height} }

We begin with a concentration bound for $\varphi^\perp$ in the bulk.

\begin{lemma}\label{lem:phi-abs-norm-bulk-concentration}
Let $\mathsf{D}= \mathsf{D}(\mathbf{0},1)$. Set $\mathsf{V}= \mathsf{D}$ and $\mathsf{W}= 2\mathsf{D}$. Fix $\delta \in (0,1/2)$.  There exists constants $K_0=K_0(\delta)>0$, $c=c_{\delta}>0$  and $C=C_{\delta}>0$  such that for all $K \ge K_0$, for all large $N$ and  $  s \le m_N-1$  with $L_{N,s}$ denoting the solution of $m_{R}=1+m_N-s$,  
  \begin{equation}
    \P \bigl(  \max_{x \in D_{N}^{\delta}} |\varphi^{\perp}_{x} | > K  \,\bigm|\,   h^{D^{\circ}_N} + \varphi^\perp \ge - m_N + s \text{ on } D_{N}  \bigr) \le  \exp \Bigl\{ - c_{\delta}   \frac{N}{L_{N,s} \wedge N} K^2 \Bigr\} .
    \label{eq:phi-abs-norm-bulk-concentration}
  \end{equation}
  Especially for the origin, we have $\mathbb E [
|\varphi_{\mathbf0}^{\perp}|
 \mid 
h^{D_N^\circ}+\varphi^\perp\ge-m_N+s
\text{ on }D_N
 ] \le  \frac{C }{ \sqrt{L_{N,s} \wedge N}}  $. 
\end{lemma}




\begin{proof}[Proof of Lemma \ref{lem:phi-abs-norm-bulk-concentration}]  Constants in the proof may depends on $\delta>0$. First of all, using 
the lower bound in Theorem~\ref{thm:HWProb}, with $L=1$, we have 
\begin{equation}
\P\bigl(h^{D_N^\circ}+\varphi^\perp\ge-m_N+s
\text{ on }D_N\bigr)
\ge c\exp\Bigl\{-C\frac{N}{L_{N,s}}\Bigr\}.
\label{eq:perp-wall-lower}
\end{equation}   

We first dispose of the   case $L_{N,s}\ge \frac{\delta}{800} N$. It is easy, since the right-hand side in \eqref{eq:perp-wall-lower} is bounded below by a positive constant. 
By~\eqref{eq:eta-pointwise-variance} and~\eqref{eq:L2-phi-variance},
we have   
$
\sup_{x\in D_N^\delta}\Var(\varphi_x^\perp)\le C$, and for all $x,y\in D_N^\delta$, $
\E\bigl[(\varphi_x^\perp-\varphi_y^\perp)^2\bigr]
\le C\frac{1}{N^2}|x-y|^2$.  Thus Lemma \ref{lem:dudley} (ii),  applied to both signs
of $\varphi^\perp$,   gives 
\[
\P\Bigl(\max_{x\in D_N^\delta}|\varphi_x^\perp|>K\Bigr)
\le C e^{-cK^2}
\]
 for all  large $K$. 
Using \eqref{eq:perp-wall-lower} and   $\frac{N}{L_{N,s}\wedge N}\asymp_\delta1$,
 we obtain \eqref{eq:phi-abs-norm-bulk-concentration}
 after adjusting $c_\delta$ and $K_0$. Moreover,
as we show in~\eqref{eq:perp-origin-variance} below,
$\Var(\varphi_{\mathbf0}^\perp)\le C/N$. Hence, we  have  
$ \E [
|\varphi_{\mathbf0}^\perp|
 \mid 
h^{D_N^\circ}+\varphi^\perp\ge-m_N+s
\text{ on }D_N
 ] \le C\E[|\varphi_{\mathbf0}^\perp|]
\le \frac{C}{\sqrt N}
\le \frac{C}{\sqrt{L_{N,s}\wedge N}}$. 
Thus both assertions hold when $L_{N,s}\ge\delta N/800$. 

Henceforth, we assume $L_{N,s}<\delta N/800$. Set
\[
R=100L_{N,s} \quad \text{ and } \quad 
R'=\lfloor R/10\rfloor.
\]
Then $100\le R<\delta N/8$, $R'\asymp R$, and
\begin{equation}
1\le m_{R'}-m_N+s
=1+m_{R'}-m_{L_{N,s}} \le C  
\label{eq:perp-box-height}
\end{equation}
We first control the negative part of $\varphi^{\perp}$ on $D_N^{\delta/2}$, by adapting the argument in Proposition~\ref{prop:annulus-estimate}.
We then employ Harnack's inequality  
to control the positive part on $D_N^\delta$.

\medskip
\noindent\underline{Step 1.}  As in the proof of Proposition~\ref{prop:annulus-estimate}, we 
take the partition $(B_i)_{i\in\mathbb Z^2}$ into boxes of side
length $R'$. The difference here is that we take the index set to be
\[
\mathcal I
=
\{i\in\mathbb Z^2:
B_i\cap\partial_{\mathrm{out}}D_{N,R}\ne\varnothing\}.
\]
Then $B_i \subset D_N^\circ$  and  $\dist(B_i, D_N^{c}) \asymp R$  for all $i \in \mathcal{I}$. 
For each $i\in\mathcal I$, let $B_i^\diamond$ be the central
subbox of $B_i$ defined in \eqref{eq:annulus-central-box}.
Set $\Gamma_{\mathcal I}=\bigcup_{i\in\mathcal I}
\partial_{\mathrm{in}}B_i$.  As in \eqref{eq:Gibbs-Markov-given-boxes-bnd} and \eqref{eq:x-diamond}, write
\[
h^{D_N^\circ}
=\varphi^{D_N^\circ\mid\Gamma_{\mathcal I}}+\tilde h \quad \text{ and } \quad 
x_i^\diamond=\argmin_{y\in B_i^\diamond}\tilde h_y \ \text{ for }  i\in\mathcal I.
\]
The restrictions $(\tilde h|_{B_i})_{i\in\mathcal I}$ are
independent DGFFs on $B_i^\circ$ with zero boundary condition outside,   and are independent of both
$\varphi^{D_N^\circ\mid\Gamma_{\mathcal I}}$ and $\varphi^\perp$.
Moreover  on the  event $\{h^{D^{\circ}_N} + \varphi^\perp \ge - m_N + s \text{ on } D_{N}\}$, using \eqref{eq:perp-box-height}   we have 
\begin{equation}
     \varphi_{x_i^\diamond}^\perp
  +\varphi^{D_N^\circ\mid\Gamma_{\mathcal I}}_{x_i^\diamond}
  +(\tilde h_{x_i^\diamond} + m_{R'})  \ge 0 .  \label{eq-constraint-x-diamond}
\end{equation}
  
For $x\in D_{N,R}$ and $y\in\mathbb Z^2$, and $i \in \mathcal{I}$, write
\[
H(x,y)=\P_x\bigl(X_{\tau_{D_{N,R}^c}}=y\bigr),
 \quad 
H(x,B_i)=\sum_{y\in B_i}H(x,y) \text{ so that } \sum_{i \in \mathcal I} H(x,B_i) =1 . 
\]
Since $\varphi^\perp$ is harmonic in $D_N^\circ$, we have $ 
\varphi_x^\perp
=\sum_{i\in\mathcal I}\sum_{y\in B_i}
H(x,y)\varphi_y^\perp $ for all $x\in D_{N,R}$. This average should be close to
$\sum_i H(x,B_i)\varphi_{x_i^\diamond}^\perp$. To this end,  by    
 multiplying \eqref{eq-constraint-x-diamond} by $H(x,B_i)$, summing over $i$, and we obtain that  on   $\{h^{D^{\circ}_N} + \varphi^\perp \ge - m_N + s \text{ on } D_{N}\}$,  
\begin{align} 
 \varphi_x^\perp & + \Bigl|\sum_{i\in\mathcal I}
H(x,B_i)\varphi_{x_i^\diamond}^\perp - \sum_{i\in\mathcal I}\sum_{y\in B_i}
H(x,y)\varphi_y^\perp
 \Bigr|   \\
&+
\sum_{i\in\mathcal I}H(x,B_i)
\varphi^{D_N^\circ\mid\Gamma_{\mathcal I}}_{x_i^\diamond}
+\sum_{i\in\mathcal I}H(x,B_i)
(\tilde h_{x_i^\diamond}+m_{R'}) \ge 0 
\ \text{ for all }\  x\in D_N^{\delta/2}.
\label{eq:perp-wall-reduction}
\end{align} 
Thus, if~$\varphi_x^\perp<-K$, at least one of the other three terms in~\eqref{eq:perp-wall-reduction} exceeds~$K/3$.

\medskip 
\noindent\underline{Step 2.} 
To control the absolute difference and the binding-field average in~\eqref{eq:perp-wall-reduction}, we claim the following conditional variance bounds, uniformly for~$x\in D_N^{\delta/4}$:
\begin{align}
  \Var\Bigl( 
\sum_{i\in\mathcal I}H(x  &,B_i)
\varphi^{D_N^\circ\mid\Gamma_{\mathcal I}}_{x_i^\diamond}
\,\Bigm|\,\tilde h\Bigr)
 \le C\frac{R}{N}.
\label{eq:perp-two-variances-1} \\
\Var\Bigl(\, 
\sum_{i\in\mathcal I}
H(x,B_i)\varphi_{x_i^\diamond}^\perp
&-\sum_{i\in\mathcal I}\sum_{y\in B_i}H(x,y)\varphi_y^\perp
\,\Bigm|\,\tilde h \Bigr)
 \le C \frac{(R')^2}{NR} \le C \frac{R}{N}  \ ;   \label{eq:perp-two-variances-2}
\end{align}
Indeed, we can  adapt  the  covariance calculations for \eqref{eq:mean-binding-var} and \eqref{eq_avg_eqlbm_1}  in Step 3 and Step 4 of the proof of Proposition~\ref{prop:annulus-estimate}  respectively,  
 with harmonic measure in place of
the equilibrium measure, in order to prove  \eqref{eq:perp-two-variances-1} and \eqref{eq:perp-two-variances-2}   respectively.  
It therefore suffices to verify that 
\begin{equation} 
\max_{i\in\mathcal I}H(x,B_i)\le C\frac{R'}{N} \quad \text{ for } \quad  x\in D_N^{\delta/4},
\label{eq:perp-harmonic-weights}
\end{equation}
and the box counts
\begin{equation}
|\mathcal I|\le C\frac{N}{R'} \ , \quad 
| \{j\in\mathcal I:|x_j^\diamond-x_i^\diamond|<r\} | 
\le C\frac{r}{R'} \ 
 \text{ for } \  i\in\mathcal I \,, \ r\ge R'.
\label{eq:perp-box-count}
\end{equation}

 To verify \eqref{eq:perp-harmonic-weights}, fix
$x\in D_N^{\delta/4}$ and $i\in\mathcal I$. Since $
H(x,B_i)
=\sum_{y\in B_i\cap\partial_{\mathrm{out}}D_{N,R}}H(x,y)$, 
Applying~\eqref{eq:boundary-layer-ball} in a disk of radius $2R'$
containing $B_i$, we see that $|B_i\cap\partial_{\mathrm{out}}D_{N,R}| \le C R' $.  Moreover, by the standard Harmonic measure estimate (see e.g.  \cite[Lemma~6.3.7]{LL10}), we have   $H(x,y)\le C/N$ for every 
$y\in\partial_{\mathrm{out}}D_{N,R}$.  Thus \eqref{eq:perp-harmonic-weights} holds.

To prove~\eqref{eq:perp-box-count}, note that each $B_i$ with
$i\in\mathcal I$ meets $\partial_{\mathrm{out}}D_{N,R}$ and has
diameter less than $2R'$. Hence all these boxes lie in
$D_{N,R-2R'-1}\setminus D_{N,R+2R'}$. Since these boxes are disjoint,
\eqref{eq:boundary-layer} gives
$ |\mathcal I|(R')^2
= |\cup_{i\in\mathcal I}B_i |
\le CNR'$
so that $|\mathcal I|\le CN/R'$. 
Now fix $i\in\mathcal I$ and $r\ge R'$. Every $B_j$ with
$j\in\mathcal I$ and $|x_j^\diamond-x_i^\diamond|<r$ lies both
in $(D_{N,R-2R'-1}\setminus D_{N,R+2R'}) \cap D(x_i^\diamond,r+2R')$.
Using \eqref{eq:boundary-layer-ball}, this intersection contains at most
$CrR'$ sites. Thus
$ | \{j\in\mathcal I:|x_j^\diamond-x_i^\diamond|<r\}|
\le \frac{CrR'}{(R')^2}
= C\frac{r}{R'}$
which proves~\eqref{eq:perp-box-count}.

\medskip
\noindent\underline{Step 3.}
We apply Lemma~\ref{lem:dudley}, conditionally on $\tilde h$, to each
of the two fields with 
 \begin{equation}
  \xi_x =  \sum_{i\in\mathcal I}H(x,B_i)
     \varphi^{D_N^\circ\mid\Gamma_{\mathcal I}}_{x_i^\diamond}  \quad \text{ or } \quad 
    \xi_x =  
   \varphi_x^\perp
     -\sum_{i\in\mathcal I}H(x,B_i)\varphi_{x_i^\diamond}^\perp .\label{eq:perp-xi-def}
 \end{equation}
 
For either choice of $\xi_x$, the field is conditionally centered
Gaussian, and harmonic in $x$ on $D_{N,R}$. In particular, take $\delta' =  \delta/3$ so that $ D_{N,R} \supset D^{\delta'}_N \supset D^{\delta/2}_N  $ and
\begin{equation}
   \xi_x  = \sum_{y \in \partial_{\mathrm{out}} D^{\delta'}_N } \P_{x} \Bigl(  X_{\tau_{ (D^{\delta'}_N)^{c} }} = y \Bigr) \xi_{y} .
\end{equation}
To   bound  $\max_{x}  |\xi_x| ^2$, we employ Jensen's inequality, and get, for any $\lambda >0$,  
\begin{align}
 \max_{x\in D_N^{\delta/2}}
    \exp \bigl(    \lambda \xi^2_x  \bigr)
    & \le \, \max_{x\in D_N^{\delta/2}} \sum_{y \in \partial_{\mathrm{out}} D^{\delta'}_N } \P_{x} \Bigl(  X_{\tau_{ (D^{\delta'}_N)^{c} }} = y \Bigr)
     \exp \bigl(    \lambda \xi^2_y  \bigr) \\  & \le C_\delta  \sum_{y \in \partial_{\mathrm{out}} D^{\delta'}_N } \P_{\mathbf{0}} \Bigl(  X_{\tau_{ (D^{\delta'}_N)^{c} }} = y \Bigr)
     \exp \bigl(    \lambda \xi^2_y  \bigr) . 
\end{align}
 Here in the secnond inequality we used Harnack's inequality (see \cite[Theorem 6.3.9]{LL10}).  
 By \eqref{eq:perp-two-variances-1} and \eqref{eq:perp-two-variances-2} we have  $\Var(\xi_y\mid\tilde h)\le CR/N$ for all $y \in D^{\delta/4}_{N}$.
Choosing $c >0$ sufficiently small, we obtain
\[
\E \Bigl[   \max_{x\in D_N^{\delta/2}}
    \exp \Bigl(  c \frac{N}{R} \xi^2_x  \Bigr) \,\Bigm|\, \tilde{h}  \Bigr] \le C_{\delta}  \max_{y\in D_N^{\delta/4}}  \E \Bigl[
    \exp \Bigl(  c \frac{N}{R} \xi^2_y  \Bigr) \,\Bigm|\, \tilde{h}  \Bigr]   \le 100 C_{\delta}
\]
 Applying Markov's inequality and decreasing $c$ if necessary,
we obtain 
\begin{equation}
    \P\Bigl(
      \max_{x\in D_N^{\delta/2}}|\xi_x|>K/3
      \,\Bigm|\,\tilde h
    \Bigr)
    \le   C_\delta \exp \Bigl\{   - c \frac{N}{R} K^2  \Bigr\} .\label{eq:perp-xi-supremum}
\end{equation}

\medskip 
\noindent\underline{Step 4.}  
For the sum of  local minima in \eqref{eq:perp-wall-reduction}, by \eqref{eq:perp-harmonic-weights} we have 
\[
\max_{x\in D_N^{\delta/2}}
\sum_{i\in\mathcal I}H(x,B_i)
(\tilde h_{x_i^\diamond}+m_{R'})
\le C\frac{R'}{N}
\sum_{i\in\mathcal I}(\tilde h_{x_i^\diamond}+m_{R'})_+.
\]
Since $|\mathcal I|\le CN/R'$, repeating the  argument used to prove the concentration inequality
 \eqref{eq_av_h_conc}, we obtain 
\begin{equation}
\P\Bigl(
\max_{x\in D_N^{\delta/2}}
\sum_{i\in\mathcal I}H(x,B_i)
(\tilde h_{x_i^\diamond}+m_{R'})>\frac{K}{3} \Bigr)
\le C\exp\Bigl\{-c\frac{N}{R}K^2\Bigr\}
\label{eq:perp-minima-supremum}
\end{equation}
for all  large $K$.

Now putting 
  \eqref{eq:perp-wall-reduction} with   \eqref{eq:perp-xi-def}, 
\eqref{eq:perp-xi-supremum}, 
  \eqref{eq:perp-minima-supremum} together, and using  
\eqref{eq:perp-wall-lower} therefore gives
\begin{align}
&\P\Bigl(
\min_{x\in D_N^{\delta/2}}\varphi_x^\perp<-K
\,\Bigm|\,
h^{D_N^\circ}+\varphi^\perp\ge-m_N+s
\text{ on }D_N\Bigr) \\
&\qquad\le
C\exp\Bigl\{-c\frac{N}{R}K^2
+C\frac{N}{L_{N,s}}\Bigr\}
\le\exp\Bigl\{-c\frac{N}{L_{N,s}}K^2\Bigr\}
\label{eq:perp-negative-tail}
\end{align}
for all sufficiently large $K$.

\medskip
\noindent\underline{Step 5.}
To turn the lower bound on $\varphi^\perp$ into a bound on its
positive part, we just need to control $\varphi_{\mathbf0}^\perp$. Indeed  on the event 
$\{ \varphi_x^\perp\ge-K : x\in D_N^{\delta/2}  \}$, the function $\varphi^\perp+K$ is nonnegative and harmonic on
$D_N^{\delta/2}$. Harnack's inequality (see \cite[Theorem 6.3.9]{LL10}) therefore yields
\begin{equation}
  \max_{x\in D_N^\delta}(\varphi_x^\perp+K)
  \le C(\varphi_{\mathbf0}^\perp+K) . \label{eq:Harnack-contol-max}
\end{equation}

It suffices to control $\varphi_{\mathbf0}^\perp$. 
According to the independent decomposition \eqref{eq:intro-decomp-VN} and the identity 
\eqref{eq:var-equilibrium-avg}, we claim 
\begin{equation}
\Var(\varphi_{\mathbf0}^\perp)
=G_{D_{2N}}(\mathbf0,\mathbf0)
-G_{D_N^\circ}(\mathbf0,\mathbf0)
-\frac{1}{2\Cap^{D_{2N}}(D_N)} \le \frac{C}{N}. 
\label{eq:perp-origin-variance}
\end{equation}  
Indeed, by the potential-kernel representation \eqref{eq_exit_rep} for Green function, 
and the asymptotic~\eqref{eq_poten_asp}, we obtain 
\begin{equation}
  G_{D_{2N}}(\mathbf0,\mathbf0)
  -G_{D_N^\circ}(\mathbf0,\mathbf0)
  =g\log2+O(N^{-1}). \label{eq:perp-origin-variance-2}
\end{equation} 
Moreover, by last-exit decomposition  \eqref{eq:last-exit-decomposition}, since $\mathbf{0}\in D_N$ we have 
\[  
 \sum_{y\in\partial_{\mathrm{in}}D_N}
 {\mathrm{esc}}_{D_N}(y)
G_{D_{2N}}(\mathbf0,y) = 1 . 
\]
We claim that
$
G_{D_{2N}}(y,\mathbf0)=g\log 2+O(N^{-1})
$ uniformly for $ y\in\partial_{\mathrm{in}}D_N.$ 
Indeed, by the potential-kernel representation~\eqref{eq_exit_rep},
$G_{D_{2N}}(y,\mathbf0)
=\E_y [\mathfrak a(X_{\tau_{D_{2N}^c}})-\mathfrak a(y) ]$. Since $|y|=N+O(1)$, and $|z|= 2N + O(1)$ for every 
$z\in\partial_{\mathrm{out}}D_{2N}$,    by~\eqref{eq_poten_asp}, we have 
$
\mathfrak a(z)-\mathfrak a(y) 
=g\log 2+O(N^{-1})$  uniformly in $y$ and $z$. 
This proves  the claim. Consequently, we get 
\begin{align}
 2\Cap^{D_{2N}}(D_N)  =  \sum_{y\in\partial_{\mathrm{in}}D_N}
 {\mathrm{esc}}_{D_N}(y)&\leq \frac{\sum_{y\in\partial_{\mathrm{in}}D_N}
 {\mathrm{esc}}_{D_N}(y)
G_{D_{2N}}(\mathbf0,y) }{g \log 2  + O(N^{-1})}  \\
 &= \frac{1}{g\log 2} + O(N^{-1}) \label{eq:perp-origin-variance-3}
\end{align} 
The   equality in  \eqref{eq:perp-origin-variance}, togerther with \eqref{eq:perp-origin-variance-2} and \eqref{eq:perp-origin-variance-3}, yields   $\Var(\varphi_{\mathbf0}^\perp) \leq \frac{C}{N}$ as desired.

Using 
the Gaussian tail inequality and \eqref{eq:perp-wall-lower}, we get  for every $\kappa >0$
\begin{align}
 \P\Bigl( |\varphi_{\mathbf0}^\perp| >\kappa
\,\Bigm|\,
h^{D_N^\circ}+\varphi^\perp\ge-m_N+s
\text{ on }D_N\Bigr) \le    
C e^{ -cN \kappa^2+C\frac{N}{L_{N,s}}}    \ .
\label{eq:perp-origin-tail}
\end{align} 
Combining \eqref{eq:Harnack-contol-max} with \eqref{eq:perp-negative-tail} and
\eqref{eq:perp-origin-tail}, and adjusting $c$ and $K_0$, proves
\[
\P\Bigl(
\max_{x\in D_N^\delta} \varphi_x^\perp >K
\,\Bigm|\,
h^{D_N^\circ}+\varphi^\perp\ge-m_N+s
\text{ on }D_N\Bigr)
\le\exp\Bigl\{-c\frac{N}{L_{N,s}}K^2\Bigr\}.
\]

 To bound the conditional expectation of $|\varphi^\perp_{\mathbf0}|$,
we use \eqref{eq:perp-origin-tail} for $\kappa \ge C/\sqrt{L_{N,s}}$.
Integrating and using $L_{N,s}\le N$, we obtain
\begin{align*}
 \E\Bigl[|\varphi_{\mathbf0}^\perp|
\,\Bigm|\,
h^{D_N^\circ}+\varphi^\perp\ge-m_N+s
\text{ on }D_N\Bigr] \le \frac{C}{\sqrt{L_{N,s}}}
 +\int_{ C/\sqrt{L_{N,s}}}^{\infty}e^{-c'N\kappa^2}\,\dif \kappa
 \le\frac{C'}{\sqrt{L_{N,s}}} .
\end{align*}
This completes the proof. 
\end{proof}

 \begin{proposition}\label{prop:lower-bnd-ball}
  Let $\mathsf{D}=\mathsf{D}(\mathbf{0},1)$. Define for $n \ge 2$ and $t \in (-\infty, m_{2^{n} }]$,
  \begin{equation}
    \mathfrak{H}_{n}(t) = \E  \bigl[  h^{D^{\circ}_{2^{n}}}_{\mathbf{0}} \,\bigm|\, h^{D^{\circ}_{2^{n}}}   \ge - m_{2^{n}} + t \text{ on }  D_{2^{n-1}} \bigr] 
  \end{equation}
  Then there is an absolute constrant $C>0$ such that for $n \ge 5$ and $t \in  [1, m_{2^{n}}]$,  
  \begin{equation} 
\mathfrak H_n(t)\ge
\max\big\{(t\vee1)-C\bigl[ 1+\log^{\star}(t\vee1)\bigr],\,0\big\}.
  \end{equation}
 \end{proposition}

 \begin{proof} 
  By FKG $ \mathfrak{H}_{n}(t) \ge 0$ for all $t \le m_{2^{n}}$. Thus it suffices to prove 
  \[ \mathfrak H_n(t)\ge t- C\bigl(1+\log^{\star}(t) \bigr) \quad \text{ for } 1 \le t \le m_{2^{n}}.    \] 
  Moreover, by Corollary~\ref{cor:wall-height}, we have
  \begin{equation}
  0\le   \mathfrak{H}_{n}(t+ s )- \mathfrak{H}_{n}(t) \le    s  \quad \text{ for all } \ t \le t+ s \le m_{2^{n}} .  
  \end{equation}
Thus for $t \in (-\infty, m_{2^{n}}]$,  both  $\mathfrak{H}_{n}(t)$ and  $t-\mathfrak{H}_{n}(t) $ are  nondecreasing $1$-Lipschitz functions.

  \medskip
\noindent\underline{Step 1.}
The decomposition \eqref{eq:intro-decomp-VN} gives
  \begin{equation}
    h^{D^{\circ}_{2^{n}}} =  h^{D^{\circ}_{2^{n-1}}} + \varphi^{\perp} + \mathcal{Z}_n \quad \text{ on }  D_{2^{n-1}} .
  \end{equation}
  Here $\mathcal{Z}_{n} := \langle \overline{\mathrm{esc}}^{D^{\circ}_{2^n}}_{D_{2^{n-1}}}, h^{D^{\circ}_{2^n}} \rangle$ is the equilibrium average on $\partial_{\mathrm{in}}D_{2^{n-1}}$, and the three terms are independent.  Since almost surely there is $x\in \partial_{\mathrm{in}}D_{2^{n-1}}$ such that  $h^{D^{\circ}_{2^{n}}}_x < \mathcal{Z}_n $, we have  
  \begin{equation}
    \mathcal{Z}_n > - m_{2^n} + t \quad \text{ on the event  } \  \Omega_n(t):= \bigl\{  h^{D^{\circ}_{2^{n}}}  \ge - m_{2^{n}} + t \text{ on }  D_{2^{n-1}} \bigr\} . \label{eq-Z-n-1}
  \end{equation}

Conditionally on $\varphi^{\perp}$ and $\mathcal{Z}_n$, we restrict the hard wall to $D_{2^{n-2}}$ and lower it there by replacing $\varphi^{\perp}$ by $\|\varphi^{\perp}\|_{D_{2^{n-2}}}$. By Lemma~\ref{lem:monotone-boundary-value}(i), we get 
\begin{align}
 & \E \bigl[ h^{D^{\circ}_{2^{n-1}}}_{\mathbf{0}} \,\bigm|\, h^{D^{\circ}_{2^{n-1}}} + \varphi^{\perp} \ge -m_{2^{n}}+ t- \mathcal{Z}_n \text{ on } D_{2^{n-1}}, \varphi^{\perp}, \mathcal{Z}_n \bigr] \\
  &\quad \ge \E \bigl[ h^{D^{\circ}_{2^{n-1}}}_{\mathbf{0}} \,\bigm|\, h^{D^{\circ}_{2^{n-1}}} \ge -m_{2^{n}}+ t- \mathcal{Z}_n - \|\varphi^{\perp}\|_{D_{2^{n-2}}} \text{ on } D_{2^{n-2}}, \varphi^{\perp}, \mathcal{Z}_n \bigr] \\
  &\quad = \mathfrak{H}_{n-1}\bigl(t-\mathcal{Z}_n-\|\varphi^{\perp}\|_{D_{2^{n-2}}} - [m_{2^{n}}-m_{2^{n-1}}]\bigr)\\
  & \quad \ge \mathfrak{H}_{n-1}\bigl(t-\mathcal{Z}_n - [m_{2^{n}}-m_{2^{n-1}}]\bigr)-\|\varphi^{\perp}\|_{D_{2^{n-2}}}.
\end{align}
Here, we used that, by \eqref{eq-Z-n-1}, the argument of $\mathfrak{H}_{n-1}$ is at most $m_{2^{n-1}}$ on the hard wall event $\Omega_n(t)$. Now,
taking the conditional expectation under  $\Omega_n(t)$ we get 
\begin{equation}
  \mathfrak{H}_{n}(t)  \ge \E\Bigl[ \mathcal{Z}_n + \varphi^{\perp}_{\mathbf{0}}
  + \mathfrak{H}_{n-1}\bigl(t-\mathcal{Z}_n - [m_{2^{n}}-m_{2^{n-1}}]\bigr) -\|\varphi^{\perp}\|_{D_{2^{n-2}}} \Bigm|\, \Omega_n(t) \Bigr]. \label{eq:h-iteration}
\end{equation}

  \medskip
\noindent\underline{Step 2.}
We claim that, uniformly in $n\ge 5$ and $t\in (-\infty, m_{2^n}]$, 
\begin{equation}
   \E\Bigl[
    \|\varphi^\perp\|_{  D_{2^{n-2}}}
      \,\Bigm|\,
     \Omega_n(t)
    \Bigr]\le  C  \label{eq:norm-bound}
\end{equation} 
We write $ \Omega_n(t)=\{
  h^{D_{2^{n-1}}^\circ}+\varphi^\perp
  \ge-m_{2^n}+t-\mathcal Z_n
  \text{ on }D_{2^{n-1}}\}$ again.
If inaddition,  
$t-\mathcal Z_n \le  m_{2^n}-1$,  Lemma~\ref{lem:phi-abs-norm-bulk-concentration} applies by conditioning on $\mathcal{Z}_n$. This gives 
\[
  \E\Bigl[
    \|\varphi^\perp\|_{ D_{2^{n-2}}}\, \ind{ -m_{2^n}+t-\mathcal{Z}_n \le -1 }
    \,\Bigm|\,
    h^{D_{2^{n-1}}^\circ}+\varphi^\perp\ge  -m_{2^n}+t-\mathcal{Z}_n
    \text{ on } D_{2^{n-1}} , \mathcal{Z}_n
  \Bigr]  \le C .
\]

By   \eqref{eq-Z-n-1}, it remains to treat   $ \{ -m_{2^n}+ t- \mathcal Z_n \in (-1,0)\} \cap \Omega_n(t)$. On this event, since 
$h^{D^{\circ}_{2^{n-1}}}$ vanishes on $\partial_{\mathrm{in}}D_{2^{n-1}}$, we have $\varphi^\perp\ge -m_{2^n}+t-\mathcal Z_n>-1$.  
Since $\varphi^\perp+1$ is harmonic in $D_{2^{n-1}}^\circ$ and
nonnegative on $\partial_{\mathrm{in}}D_{2^{n-1}}$, the minimum
principle gives $\varphi^\perp+1\ge0$ throughout $D_{2^{n-1}}$. Harnack's inequality (see \cite[Theorem 6.3.9]{LL10}) thus yields 
\[
  \max_{x\in  D_{2^{n-2}}}(\varphi^\perp_x+1)
  \le C(\varphi^\perp_{\mathbf0}+1) \text{ and hence }
  \|\varphi^\perp\|_{  D_{2^{n-2}}}
  \le C\bigl(1+|\varphi^\perp_{\mathbf0}|\bigr).
\]
Therefore we conclude 
\begin{align}
  & \E\Bigl[
    \|\varphi^\perp\|_{ D_{2^{n-2}}}\, \ind{  -m_{2^n}+t-\mathcal{Z}_n \in (-1,0)  }
    \,\Bigm|\,
   \Omega_n(t) , \mathcal{Z}_n
  \Bigr]  \\
  & \quad \leq C \, \E\Bigl[
     (|\varphi^\perp_{\mathbf0}|+1) \ind{  -m_{2^n}+t-\mathcal{Z}_n \in (-1,0) }
    \,\Bigm|\, \Omega_n(t), \mathcal{Z}_n
  \Bigr] .
\end{align} 
Recall that from \eqref{eq:perp-origin-variance} we have shown 
$\Var(\varphi^\perp_{\mathbf0})\le C2^{-n}$. 
Since $t\le m_{2^n}$, applying the lower bound in 
Theorem~\ref{thm:HWProb} with $L=2^{n-1}$  
yields
$\P\bigl( \Omega_n(t) \bigr)
  \ge
  \P\bigl(h^{D^{\circ}_{2^n}}\ge0\text{ on }D_{ 2^{n-1}}\bigr)
  \ge e^{-Cn^2}$. Combining with the Gaussian tail inequality, we obatin for every $u>0$, 
$ \P\bigl(|\varphi^\perp_{\mathbf0}|>u \mid \Omega_n(t)\bigr)
  \le 2\exp\{Cn^2-c2^{n }u^2\}$. 
Choose $K$ so that $cK^2\ge 2C$. Integrating the tail bound gives
\begin{align*}
  \E\bigl[|\varphi^\perp_{\mathbf0}| \mid \Omega_n(t)\bigr]
  \le \frac{K n}{\sqrt{2^{n-1}}}
    +2\int_{Kn/\sqrt{2^{n-1}}}^{\infty}
 \exp\bigl\{-\tfrac c2\,2^{n-1}u^2\bigr\}  \dif u  \le \frac{C'n}{\sqrt{2^{n-1}}}.
\end{align*}
Hence the Harnack bound gives
\[
  \E\Bigl[
    \|\varphi^\perp\|_{D_{2^{n-2}}}
    \ind{t-m_{2^n}\le\mathcal Z_n<t-m_{2^n}+1}
    \,\Bigm|\,
    \Omega_n(t)
  \Bigr]\le C .
\]
All togerther, the claim \eqref{eq:norm-bound} follows.

  \medskip
\noindent\underline{Step 3.} Let $ a = \sup_{n \ge 1}  [m_{2^{n}}-m_{2^{n-1}}] \le 2\sqrt g\log 2$.
Now combining \eqref{eq:h-iteration} and \eqref{eq:norm-bound} we obtain for all $t \in (-\infty , m_{2^{n}}]$:
 \begin{equation}
   \mathfrak{H}_{n}(t)  \ge \E\Bigl[ \mathcal{Z}_n  
  + \mathfrak{H}_{n-1}\bigl(t-\mathcal{Z}_n - a \bigr)    \Bigm|\, \Omega_n(t) \Bigr] -  C . 
 \end{equation} 
For convenience, set  $\tilde{\mathfrak{H}}_{n} (t) = t- \mathfrak{H}_{n}(t) $. Using the $1$-Lipschitz property of $\tilde{\mathfrak{H}}_{n}$,  we get, for every  $1 \le t \le m_{2^{n}}$, 
  \begin{align}
  \tilde{\mathfrak{H}}_{n}(t)  & \le \E\Bigl[  \tilde{\mathfrak{H}}_{n-1}\bigl(t-\mathcal{Z}_n - a \bigr)    \Bigm|\, \Omega_n(t) \Bigr] +  C \\
   & \le \tilde{\mathfrak H}_{n-1}(2\sqrt g\log t)
    +\E\Bigl[
      \bigl|t-\mathcal Z_n-a-2\sqrt g\log t\bigr|
      \,\Bigm|\,\Omega_n(t)
    \Bigr]+C.
 \end{align}
 Here we verify the argument  $2\sqrt g\log t $ of  $\tilde{\mathfrak H}_{n-1}$ lies in its domain. Indeed, since  $m_{2^n}\ge4$ for $n\ge5$ and $2\sqrt g\log s\le s-a$
for $s\ge4$, we get  
$ 2\sqrt g\log t\le 2\sqrt g\log m_{2^n}
  \le m_{2^n}-a\le m_{2^{n-1}}$. 
Moreover,
Lemma~\ref{lem:equilibrium-average-concentration} with
$N=2^n$ and $\mathsf V=\frac12\mathsf D$
yields, for $1\le t\le m_{2^n}$,   
\begin{equation}
    \E  \bigl[       |\mathcal{Z}_n - t + 2 \sqrt{g} \log t | \mid \Omega_n(t) \bigr] \le C'
\end{equation}
 All together we obtain  for all $t$
  \begin{equation}     \tilde{\mathfrak{H}}_{n}(t) \le \tilde{\mathfrak{H}}_{n-1}\bigl( 2\sqrt{g} \log t \bigr)  +  \Cst{rcs}  \quad n\ge5,\quad 1\le t\le m_{2^n}. \label{eq-h-recursion}
  \end{equation}
  
Let $\exp^{(k)}$ define the iterated exp function for $k$ times.  
We claim that there exists an absolute constant $\Cst{kcoe} := \max\bigl\{m_{32},\,\Cget{rcs}+2\sqrt g\log(2\sqrt g)\bigr\} $ such that,
for every integer $k\ge1$,
\begin{equation}
  \tilde{\mathfrak H}_n(t)
  \le 2\sqrt g\,\log^{(k)}t+\Cget{kcoe} k \quad \text{ for } n\ge 5, \   \exp^{(k)}(1) < t\le m_{2^n} .
  \label{eq:k-th-iteration}
\end{equation}
Note first that  
for $n=5$, the claim follows automatically from
$\tilde{\mathfrak H}_5(t)\le t\le m_{32}$, since we may take
$\Cget{kcoe} \ge m_{32}$ and $\log^{(k)}t>1$ whenever $t>\exp^{(k)}(1)$.  

We now prove \eqref{eq:k-th-iteration} by induction on $k$.     
For $k=1$, the recursion \eqref{eq-h-recursion}, togerther with  $\tilde{\mathfrak H}_{n-1}(s)\le s$,
gives, for $n \ge 6$, and $e<t\le m_{2^{n}}$, 
\[
  \tilde{\mathfrak H}_n(t) \le \tilde{\mathfrak{H}}_{n-1}\bigl( 2\sqrt{g} \log t \bigr)  +  \Cget{kcoe}  \le   2\sqrt{g} \log t + \Cget{kcoe}  . 
\]

Suppose now that the assertion \eqref{eq:k-th-iteration} holds for $k$.
We verify it for $k+1$. Take $n \ge 6$, $\exp^{(k+1)}(1) \le t \le m_{2^{n}}$. Then since $2 \sqrt{g}=\sqrt{8/\pi}>1$, $2\sqrt{g} \log t \in (\exp^{(k)}(1), m_{2^{n-1}} ]$.  Hence, applying \eqref{eq-h-recursion} followed by the induction hypothesis gives 
 \begin{align}
 \tilde{\mathfrak H}_n(t) & \le \tilde{\mathfrak H}_{n-1}(2\sqrt g\log t)  + \Cget{rcs} 
   \le 2\sqrt g\,\log^{(k)}(2\sqrt g\log t)+ \Cget{kcoe} k + \Cget{rcs}  \\
   &\le   2\sqrt g\,\log^{(k+1)} t + \Cget{kcoe} k + 2\sqrt g\log(2\sqrt g)+\Cget{rcs}  \le  2\sqrt g\,\log^{(k+1)}t+ \Cget{kcoe} (k+1). 
 \end{align}  
 Here in the second inequality, we used $ 
  \log^{(k)}(2\sqrt g\log t)
  \le \log^{(k+1)}t+\log(2\sqrt g)  $, because  $\log$ is a
$1$-Lipschitz function on $[1,\infty)$.  
This completes the induction.

For $n\ge5$ and $e<t\le m_{2^n}$, take $k=\log^\star t-1$.
Then $1<\log^{(k)}t\le e$, so \eqref{eq:k-th-iteration} gives
$
  t-\mathfrak H_n(t)\le 2\sqrt g\,e+C(\log^\star t-1).$ This completes the proof. 
\end{proof}

\begin{proof}[Proof of the lower bound in Theorem~\ref{thm:Repulsion-height}]
For every $x\in V_N$, we show that 
\begin{equation}
    \E\bigl[h_x^{W_N}\bigm|\Omega^{W_N}_{V_N,+}\bigr]
  \ge m_{\rho_{V_N}(x)}-C\bigl[ 1+\log^\star \rho_{V_N}(x)\bigr] \label{eq:low-bnd-all-point}
\end{equation} 
for an absolute constant $C$. 

If $\rho_{V_N}(x)<32$, the conditional mean is
nonnegative and $m_{\rho_{V_N}(x)}$ is bounded, so the estimate holds after
increasing $C$. Otherwise, choose $n$ so that
$2^n\le\rho_{V_N}(x)<2^{n+1}$. Then $n\ge5$ and
$D(x,2^{n-1})  \subset  D(x,2^n)^{\circ}\subset V_N\subset W_N$. Using  Lemma~\ref{lem:monotone-boundary-value}(i) first, then Lemma~\ref{lem:hard-wall-domain-monotonicity},  we may restrict the wall to
$D(x,2^{n-1})$ followed by  shrinking the outer domain to
$D(x,2^n)^{\circ}$ for a lower bound of the repulsion height, and  obtaining
\begin{equation}
  \E\bigl[h_x^{W_N}\bigm|\Omega^{W_N}_{V_N,+}\bigr] \ge   \E\bigl[h_x^{W_N}\bigm|\Omega^{W_N}_{D(x,2^{n-1}),+} \bigr] \ge  \E\bigl[h_x^{D(x,2^n)^{\circ}}\bigm|\Omega^{D(x,2^n)^{\circ}}_{D(x,2^{n-1}),+} \bigr] 
\end{equation}  
By translation invariance and Proposition~\ref{prop:lower-bnd-ball}
applied at $t=m_{2^n}$, we obtain
\begin{align}  
  & \E\bigl[h_x^{D(x,2^n)^{\circ}}\bigm|\Omega^{D(x,2^n)^{\circ}}_{D(x,2^{n-1}),+} \bigr]   =  \E\bigl[h_{\mathbf{0}}^{D(\mathbf{0},2^n)^{\circ}}\bigm|\Omega^{D(\mathbf{0},2^n)^{\circ}}_{D(\mathbf{0},2^{n-1}),+} \bigr] \\
 & \qquad =\mathfrak H_n(m_{2^n})
    \ge m_{2^n}-C\bigl(1+\log^\star(m_{2^n})\bigr). 
\end{align}  
By the choice of $n$ and \eqref{eq:center_max}, we have 
$m_{2^n}=m_{\rho_{V_N}(x)}+O(1)$ and $1\le m_{2^n}\le\rho_{V_N}(x)$. Combining this with the preceeding inequalities proves \eqref{eq:low-bnd-all-point}.

For $x\in V_N^\delta$, we have $\delta N \le \rho_{V_N}(x)\le \mathrm{diam}(\mathsf{V}) N$.  Thus
$m_{\rho_{V_N}(x)}=m_N+O_{\delta,\mathsf V}(1)$ and
$\log^\star\rho_{V_N}(x)\le\log^\star N+O_{\mathsf V}(1)$, yielding the
lower bound in Theorem~\ref{thm:Repulsion-height}.
\end{proof}

\smallskip

\begin{proof}[Proof of Corollary~\ref{cor:mean height}]

By the exponential form of the Brascamp--Lieb inequality
(see, e.g., \cite[Eq.~(B.20)]{Gia03}), for any linear functional
$Y$ of $h^{W_N}$ and any $\lambda\in\R$,
\[
  \E\Bigl[\exp\bigl\{\lambda
    (Y-\E[Y\mid\Omega^{W_N}_{V_N,+}])\bigr\}
    \,\Bigm|\,\Omega^{W_N}_{V_N,+}\Bigr]
  \le e^{\lambda^2\Var(Y)/2}.
\]
We apply this inequality to the spatial average
$Y=|V_N|^{-1}\sum_{x\in V_N}h_x^{W_N}$.
Note that 
\[
  \Var \Bigl(  \frac{1}{|V_N|}\sum_{x\in V_N}h_x^{W_N}\Bigr)  
  =\frac{1}{|V_N|^2}\sum_{x,y\in V_N}G_{W_N}(x,y)
  \lesssim \frac{N^2}{|V_N|}
  \lesssim 1.
\]
Here we used that, by the potential kernel representation \eqref{eq_exit_rep} for Green fucntion  and potential kernel asymptotics \eqref{eq_poten_asp}, 
\[
  G_{W_N}(x,y)
  =g\log\frac{N}{1\vee|x-y|}+O(1)
  \lesssim \frac{N}{1\vee|x-y|},
  \qquad x,y\in V_N.
\] 

We next estimate the conditional mean of $Y$, and claim that 
\[
  m_N-C\log^\star N
  \le \E\Bigl[\frac{1}{|V_N|}\sum_{x\in V_N}h_x^{W_N}
       \,\Bigm|\,\Omega^{W_N}_{V_N,+}\Bigr]
  \le m_N+C.
\]
The upper bound follows directly from \eqref{uniform-upper-bound}. 
For the lower bound, we average~\eqref{eq:low-bnd-all-point} over $V_N$.
Since $\log^\star\rho_{V_N}(x)\le\log^\star N+O(1)$ uniformly on $V_N$,
we obtain
\begin{equation}
  \E[Y\mid\Omega^{W_N}_{V_N,+}]
  \ge \frac{1}{|V_N|}\sum_{x\in V_N}m_{\rho_{V_N}(x)}-C\log^\star N.
\end{equation}
By~\eqref{eq:center_max}, we have
\begin{align}
  & \frac{1}{|V_N|}\sum_{x\in V_N}\bigl[m_N-m_{\rho_{V_N}(x)}\bigr]
  \le \frac{2\sqrt g}{|V_N|}\sum_{x\in V_N}
       \log\frac{N}{\rho_{V_N}(x)\wedge N}\\
  &\qquad = \frac{2\sqrt g}{|V_N|}\int_1^N
       \sum_{x\in V_N}\ind{\rho_{V_N}(x)<r}\,\frac{\dif r}{r}
     = \frac{2\sqrt g}{|V_N|}\int_1^N
       |V_N\setminus V_{N,r}|\,\frac{\dif r}{r}
  \le C.
\end{align}
In the last inequality, we used $|V_N|\asymp N^2$ and the bound
$|V_N\setminus V_{N,r}|\le CNr$ for $r\ge1$, which follows
from~\eqref{eq:boundary-layer} with $R_1=1$ and $R_2=r\vee2$.
This proves the lower bound on the conditional mean.

Applying the exponential Markov inequality to both tails of
$Y-\E[Y\mid\Omega^{W_N}_{V_N,+}]$ under the conditional law  proves the claim.
\end{proof}

\section {Heat kernel upper bounds with boundary decay}\label{sec:hk}

The uniform heat kernel estimate for Brownian motion killed upon exiting a domain is well-known,   see e.g. \cite{Davies87,Zhang02}.  The following lemma provides analogues for the simple random walk.

\begin{lemma}\label{lem:boundary-sensitive-hk}
Let $\mathsf{V} \subset  \mathbb{R}^2$ be a non-empty bounded domain satisfying uniform  exterior ball condition. Set
$ V_N \coloneq  N \mathsf{V}\cap  \mathbb{Z}^2 $, 
 and define
\[
\tau_{V^{c}_N}\coloneq \inf\{n\ge 0:X_n\notin V_N\}.
\]
For $x,y\in V_N$, write
$
P_n^{V_N}(x,y)
\coloneq  \P_x(X_n=y,\ n<\tau_{V^{c}_N})
$
for the killed transition kernel. 
Then there exist constants $C,c\in(0,\infty)$, depending only on $\mathsf V$, such that  
\[
P_n^{V_N}(x,y)
\le \frac{C}{n}  
\exp\Bigl\{-c\frac{|x-y|^2}{n}\Bigr\}
\Bigl(1\wedge \frac{\dist(x,V_{N}^{c})}{\sqrt n}\Bigr)
\Bigl(1\wedge \frac{\dist(y,V_{N}^{c})}{\sqrt n}\Bigr),
\]
for all $x,y \in V_N$ and $N, n \ge 1$.
\end{lemma}

Lemma~\ref{lem:boundary-sensitive-hk} should, in principle, be obtainable
from the general theory of Diaconis, Houston-Edwards and Saloff-Coste
\cite[Corollary~8.23 and Theorem~8.13]{DHESC2020} 
 Here
we give a direct probabilistic
proof, based on probability estimates for the walk avoiding
 a disk.  For related kernel bounds in terms of
survival probabilities on globally Lipschitz graph domains, see Varopoulos
\cite[(0.15) and Section~8.1]{Varopoulos2001}.

\begin{proof}[Proof of Lemma \ref{lem:Green} admitting Lemma \ref{lem:boundary-sensitive-hk}]   
Recall that $G_{V_{N}}(x,y)=\sum_{n \ge 0} P_n^{V_N}(x,y) $. 

We first deal with the term $n=0$.    This term is present only when $x=y$. Since  $\rho_{V_{N}}(x) \ge 1$, and therefore
\[ P^{V_{N}}_{0}(x,x)= 1\le C\log(1+\rho_{V_{N}}(x)^2). \]

It remains to estimate the contribution from
$n\ge 1$.  
By Lemma~\ref{lem:boundary-sensitive-hk}, and since $n\ge1$, after
adjusting the constants we have
\begin{align}
\sum_{n\ge1}P_n^{V_N}(x,y)
&\lesssim
\sum_{n\ge1}\frac1n
\exp\left\{-c\frac{|x-y|^2\vee1}{n}\right\}
\left(1\wedge\frac{\rho_{V_{N}}(x)\rho_{V_{N}}(y)}{n}\right)
\\
&\lesssim_{\mathsf{V}}
\int_0^\infty\frac1t
\exp\left\{-c\frac{|x-y|^2\vee1}{t}\right\}
\left(1\wedge\frac{\rho_{V_{N}}(x)\rho_{V_{N}}(y)}{t}\right)\dif t
\\
&=
\int_0^\infty e^{-c s}
\left(
1\wedge
\frac{\rho_{V_{N}}(x)\rho_{V_{N}}(y)}{|x-y|^2\vee1}\,s
\right)
\frac{\dif s}{s}.
\end{align}
In the last line, we made a change of variable
$s=(|x-y|^2\vee1)/t$. 
Now set
\[
\chi = \chi_{V_N}(x,y) \coloneq
\frac{\rho_{V_{N}}(x)\rho_{V_{N}}(y)}{|x-y|^2\vee1}.
\]
    If $\chi  < 1$, then we have 
\[
\int_0^\infty e^{-cs}(1\wedge \chi s)\frac{\dif s}{s}
\le
\chi \int_0^\infty e^{-cs}\dif s
\lesssim \chi 
\lesssim \log(1+\chi ).
\]
If $\chi  \ge 1$, then splitting the integral at $s=\chi ^{-1}$ gives
\[
\int_0^\infty e^{-cs}(1\wedge \chi s)\frac{\dif s}{s}
\lesssim
1+\int_{\chi ^{-1}}^\infty e^{-cs}\frac{\dif s}{s}
\lesssim
1+\log \chi 
\lesssim
\log(1+\chi ).
\]

Combining all the estimates, we conclude that for some $C= C_{\mathsf{V}}$
\[
G_{V_N}(x,y) = \sum_{n \ge 0} P_n^{V_N}(x,y)
\le
C\log\left(1+\frac{\rho_{V_{N}}(x)\rho_{V_{N}}(y)}{|x-y|^2 \vee 1 }\right),
\]
which implies that $V_N$ satisfy \eqref{eq-cond-H}. then Proposition \ref{prop:GreenBnd} gives the required result. 
\end{proof}

\subsection{Proof of Lemma~\ref{lem:boundary-sensitive-hk}}

 The proof of Lemma \ref{lem:boundary-sensitive-hk} relies on the following estimate for the heat kernel estimate of simple random walk avoiding a compact set.  
\[
\tau_{D(\mathbf{0},N)}\coloneq \inf\{n\ge0:X_n\in D(\mathbf{0},N)\}.
\]

\begin{lemma} 
\label{lem:disk-avoidance}
There exist constants $C \in(0,\infty)$ with the following property.
Let $N \ge1$,    for every $x \in \mathbb{Z}^2$ with $\delta_N(x)\coloneq  \dist(x, D(\mathbf{0},N))$ and every $n\ge 1$ and  for every $y\in\mathbb Z^2$
\[
\mathbb P_x \left(\tau_{D(\mathbf{0},N)}>n , X_{n} = y \right)
\lesssim 
\frac{\log \left(1+{\delta_N(x)}/{N}\right)}
{\log \left(1+{[\delta_N(x)+\sqrt n}]/   {N}\right)} \, \frac{1}{n} e^{-c|x-y|^2/n} 
\]
\end{lemma}

In the proof we also need the following well-known fact. Since bounded random variable are sub Gaussian and $|X_{n}| \le \sum_{j=1}^{n} |X_{j}|$, there exists absolute an constant $c>0$ such that  for any $n \ge 1$ and $u >0$
\begin{equation}
  \label{eq:norm}
\P_{0}( |X_n| >u ) \leq 2 \,    
\exp\Bigl\{-c\frac{u^2}{n}\Bigr\}
\end{equation}
Then by  \cite[Proposition 2.4.6]{LL10}, there exists $C>0$ such that for any $n \ge 1$ and $x,y \in \mathbb{Z}^2$
   \begin{equation}
  \label{eq:llt}
\P_{x}( X_n = y ) \leq \frac{C}{n}  
\exp\Bigl\{-c\frac{|x-y|^2}{n}\Bigr\} .
\end{equation} 
  
 \begin{proof}[Proof of Lemma \ref{lem:boundary-sensitive-hk} admitting Lemma \ref{lem:disk-avoidance}]   
 
We first employ the  estimate   from
Lemma \ref{lem:disk-avoidance} to establish a weaker   bound:  for every  $N  \ge 1$,  $\sqrt{m} \le N$ and every $z,w$ in $V_N$  
\begin{equation}
  \label{eq:one-sided-domain}
  P^{V_N}_{m}(z,w) 
  \le
  \frac{C}{m}
  \exp\Bigl\{-c\frac{|z-w|^2}{m}\Bigr\}
  \Bigl(1\wedge \frac{\rho_{V_N}(z)}{\sqrt m}\Bigr).
\end{equation} 
Indeed, by the uniform exterior ball condition, there exists
$a>0$, depending only on $\mathsf V$, such that, for all sufficiently
large $N$ and every $z\in V_N$, one can find $u_z\in\mathbb Z^2$ with
$
D(u_z,aN)\subset V_N^c$, and $
\dist\bigl(z,D(u_z,aN)\bigr)\asymp \rho_{V_N}(z)$. 
Consequently, for every $m\ge1$ and $w\in\mathbb Z^2$,
\[
\P_z(X_m=w,\ m<\tau_{V_N^c})
\le
\P_z(X_m=w,\ m<\tau_{D(u_z,aN)}).
\]
Since $\sqrt m\le N$ and $\rho_{V_N}(z)=O(N)$,   
the claim \eqref{eq:one-sided-domain} follows directly from Lemma \ref{lem:disk-avoidance} and the following inequality 
\begin{equation}
  \label{eq:-get-rid-of-log}
  \frac{\log(1+\rho_{V_N}(z)/N)}
       {\log(1+[\rho_{V_N}(z)+\sqrt m]/N)}
  \le C\,\frac{\rho_{V_N}(z)}{\rho_{V_N}(z)+\sqrt m}
  \le C\Bigl(1\wedge\frac{\rho_{V_N}(z)}{\sqrt m}\Bigr).
\end{equation} 
  
We next use the Markov property to extract the two boundary factors. The case $1\le n\le100$ follows from \eqref{eq:llt} after enlarging
$C$, since $\rho_{V_N}(x),\rho_{V_N}(y)\ge1$ and hence both boundary
factors are at least $1/10$. We may therefore assume $n>100$. We choose $m\ge1$ satisfies $\sqrt m\le N$, and $\ell=n-2m\asymp n$: Precisely, let
\[
  m\coloneq \max\Big\{1, \Big\lfloor \frac{1}{4}  (N^2\wedge n) \Big\rfloor\Big\}  \quad \text{ and } \quad 
  \ell \coloneq n-2m \asymp n .
\]
 The Markov
property gives
\begin{equation}
  \label{eq:hk-three-pieces}
  P_n^{V_N}(x,y)
  =
  \sum_{z,w\in V_N}
  P_m^{V_N}(x,z)\,
  P_{\ell}^{V_N}(z,w)\,
  P_m^{V_N}(w,y).
\end{equation}
 
\smallskip\noindent
\underline{\textit{Case I.}}
First suppose that $n\le 2 N^2$. Then $m\asymp n$, $\ell\asymp n$. Applying  \eqref{eq:one-sided-domain} to the first and last probabilities $P_m^{V_N}(x,z)$  $  P_m^{V_N}(w,y)$ in \eqref{eq:hk-three-pieces}, and using   the heat kernel bound \eqref{eq:llt} to  the 
the middle term $P_{\ell}^{V_N}(z,w)$ in \eqref{eq:hk-three-pieces}, we obtain  
\begin{align} 
  P_n^{V_N}(x,y) & \lesssim  C \Bigl( 1\wedge\frac{\rho_{V_N}(x)}{\sqrt n}  \Bigr)\Bigl( 1\wedge\frac{\rho_{V_N}(y)}{\sqrt n}  \Bigr)  \times
  \sum_{z,w\in\mathbb Z^2}
  \frac1m e^{-c|x-z|^2/m}
  \frac1\ell e^{-c|z-w|^2/\ell}
  \frac1m e^{-c|w-y|^2/m} \\
  & \lesssim  C \Bigl( 1\wedge\frac{\rho_{V_N}(x)}{\sqrt n}  \Bigr)\Bigl( 1\wedge\frac{\rho_{V_N}(y)}{\sqrt n}  \Bigr)  \frac{1}{n} e^{-c|x-y|^2/n} .\label{eq-Gaussian-convolution}
\end{align} 
Here we justify the second inequality carefully. 
Completing the square in $z$ gives
$
\frac{|x-z|^2}{m}+\frac{|z-w|^2}{\ell}
=
\frac{m+\ell}{m\ell}
 |z-\frac{\ell x+mw}{m+\ell} |^2
+\frac{|x-w|^2}{m+\ell}$. 
Since $m,\ell\ge1$, the sum over $z\in\mathbb Z^2$ gives 
\[
\sum_{z\in\mathbb Z^2}
  e^{-c|x-z|^2/m}
  e^{-c|z-w|^2/\ell}
\le
\frac{C m \ell }{m+\ell}e^{-c|x-w|^2/(m+\ell)}.
\]
Next, using $2m+\ell=n$, we complete the square in $w$:
$
\frac{|x-w|^2}{m+\ell}+\frac{|w-y|^2}{m}
=
\frac{n}{m(m+\ell)}
 |w-\frac{mx+(m+\ell)y}{n} |^2
+\frac{|x-y|^2}{n}$. 
The sum over $w\in\mathbb Z^2$ gives   
\begin{equation}
  \label{eq:three-gaussian-convolution} 
   \sum_{w\in\mathbb Z^2}
  e^{-c|x-w|^2/(m+\ell)}
 e^{-c|w-y|^2/m} 
 \le  \frac{C m (m+\ell)}{n}e^{-c|x-y|^2/n}. 
\end{equation} 
Combining the two estimates and using
$
\frac{1}{m^2\ell}\,
\frac{m\ell}{m+\ell}\,
\frac{m(m+\ell)}{n}
=\frac1n$, 
we obtain the required  heat kernel estimate in \eqref{eq-Gaussian-convolution}.  

\smallskip\noindent
\underline{\textit{Case II.}}
It remains to treat $n > 2 N^2$. In this regime we have  $m\asymp N^2$ and
$\ell\asymp n$. We   bound the middle factor $P_\ell^{V_N}(z,w)$
in \eqref{eq:hk-three-pieces}:
\begin{equation}
  \label{eq:long-time-killed-kernel}
 \sup_{z,w \in V_N} P_{\ell}^{V_N}(z,w)
  \le
  \frac{C}{\ell}\exp\Bigl\{-c\frac{\ell}{N^2}\Bigr\}  .
\end{equation}
Indeed, by using the Markov property we have  
\begin{align}
  \label{eq:geometric-domination}
  P_t^{V_N}(z,w)
  &\le
  \P_z( \tau_{V_N^c}> t/2)
  \sup_{u\in\mathbb Z^2}
  \P_u(X_{t-\lfloor t/2\rfloor}=w).
\end{align} 
The usual heat kernel bound \eqref{eq:llt} gives
$  \sup_z\P_z(X_{t-\lfloor t/2\rfloor}=w)\le  C/t$.
Since $\mathsf V$ is bounded, $V_N$ has diameter $O(N)$.
By the central limit theorem, for all sufficiently large $N$,
$
\P_z(\tau_{V_N^c}\le N^2)
\ge \P_0\bigl(|X_{N^2}|>\diam(V_N)\bigr)
\ge c>0 $  
uniformly in $z\in V_N$. By iteration and the Markov property,  
$ \frac{1}{N^2}\tau_{V_N^c}$ is stochastically dominated by a Geometric distribution, i.e., $\sup_{z \in V_N} \P_z( \tau_{V_N^c}> t/2) \le C e^{-c t/N^2}$.  
This proves \eqref{eq:long-time-killed-kernel}. 
 
Now, substituting  \eqref{eq:long-time-killed-kernel} into \eqref{eq:hk-three-pieces}, and applying  \eqref{eq:one-sided-domain}, and note that $m \asymp N^2$ yields
\begin{align}
  P_n^{V_N}(x,y)
  \le
    C\frac{\rho_{V_N}(x)\rho_{V_N}(y)}{N^2} \frac{1}{n}
  \exp\Bigl\{-c\frac{n}{N^2}\Bigr\}  
  \le
  C\frac{\rho_{V_N}(x)\rho_{V_N}(y)}{n^2} 
  \label{eq:long-time-rough}
\end{align} 
In the second line we used  
$  (n/N^2)e^{-c n/N^2} \le \sup_{t >1} t e^{-ct}<\infty $. Since 
$ \rho_{V_N}(x),\rho_{V_N}(y) = O(N)$ and $|x-y|=O(N)$ and $n>2N^2$, \eqref{eq:long-time-rough} implies the desired result.  

The two cases together complete the proof.
\end{proof}

\subsection{Avoiding a disk}

 Before presenting the proof of  Lemma \ref{lem:disk-avoidance},  we first state  an  estimate for the survival
probability of  the random walk killed upon exiting an annulus. Let us define  
  \begin{equation}
  \sigma_{N,r}
  \coloneq \tau_{D(\mathbf{0},N)}\wedge\tau_{D(\mathbf{0},N+r)^c} \quad  \text{ for } N \ge 1 , r \ge 1 . 
  \end{equation}

\begin{lemma}\label{lem:annulus-sur}
There exist absolute constants $c,C>0$ such that the following
estimates hold for every $N\ge1$. Let $\delta_N(x)=\dist(x,D(\mathbf{0},N))$. 
\begin{enumerate}[(i)] 
  \item For $1\le r\le N$, $x\in D(0,N+r)\setminus D(\mathbf{0},N)$
and $n\ge1$,
\[
  \P_x(\sigma_{N,r}>n)
  \le C\Big(1\wedge\frac{\delta_N(x)}{\sqrt n}\Big) \exp \Bigl( - c \frac{n}{r^2} \Bigr) . 
\]

  \item For $x\notin D(\mathbf{0},N)$ and $n\ge1$,
\begin{equation}\label{eq:ext-ball-sur-1}
  \P_x\bigl(\tau_{D(\mathbf{0},N)}>n\bigr)
  \le C   \frac{\log(1+\delta_N(x)/N)}
       {\log(1+(\delta_N(x)+\sqrt n)/N)}.
\end{equation}

\item For $x\notin D(\mathbf{0},N)$ and $ L\ge 1$,
\begin{equation}\label{eq:avoiding_ball}
  \P_x\bigl(\tau_{D(x,L)^{c}}
 <\tau_{D(\mathbf{0},N)}\bigr)
  \le \min \Bigl\{  1, C\,\frac{\delta_N(x)}{N\log(1+L/N)}  \Bigr\} .  
\end{equation}
\end{enumerate}
\end{lemma}

\begin{proof}[Proof of Lemma \ref{lem:annulus-sur}]
 We start from the  standard Gamble's ruin estimate, obtained from  optional stopping argument, applied tho the martingale $((\mathfrak{a}(X_{n \wedge \sigma_{N,R} }))_{n \ge 0}  \P_{x})$  (see  e.g.    \cite[Proposition 6.4.1]{LL10}). For every $R \ge 1$ we have  
\begin{equation}\label{eq:gumbler's ruin}
   \mathbb P_x(\tau_{ D(\mathbf{0},N+R)^{c}}<\tau_{D(\mathbf{0},N)})
  =
  \frac{\log(|x|/N)+O(N^{-1})}{\log(1+R/N)} 
\end{equation}
 
\smallskip
\noindent \underline{Proof of assertion (i).}
  Set $J:=\lfloor\log_2 r\rfloor$, and 
\[ 
r_j:= \frac{1}{2^{j} } r \ \text{ for } \ 0 \le j\le J \, , \ r_{J+1}:=0 \quad   \text{ and } \quad   t_j:= \frac{1}{2^{j} } n  \ \text{ for } \ 0\le j\le J+1. 
\]
Then we have  $1\le r_J<2$.  
Define 
\[ \zeta \coloneq  \max\{ 0 \le j \le J : \tau_{ D(0,N+r_{j})^{c}} > t_{j}  \}.
\]
See Figure~\ref{fig:annulus-sur-zeta}. Note  that on $\{\sigma_{N,r}>n\}$,    $\zeta \in \{0,1,\dots J\}$ is well-defined. Indeed, we have $\tau_{  D(0,N+r_{0})^c} \ge \sigma_{N,r} > t_{0}$ and $\tau_{  D(0,N+r_{J+1})^{c}} = 0 \le t_{J+1}$ since $x \notin D(\mathbf{0},N)$. Thus we  obtain  
\begin{equation}
    \mathbb{P}(  \sigma_{N,r}>n )  \le \sum_{j=0}^{J} \P(  \sigma_{N,r}>n,  \zeta = j )
\end{equation}

\begin{figure}[tbp]
  \centering
  \includegraphics{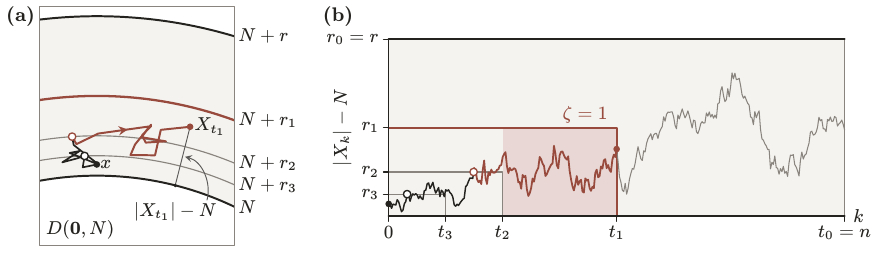}
  \caption{Illustration of $\zeta$ in the proof of Lemma~\ref{lem:annulus-sur}\,(i).
  (a)~A random walk path up to time $t_1$. (b)~The same path, with $|X_k|-N$ plotted
  against $k$. Here $\zeta=1$. The shaded region is $[t_2,t_1]\times[0,r_1)$.}
  \label{fig:annulus-sur-zeta}
\end{figure}

Since on $ \{\sigma_{N,r}>n,  \zeta = j \}$, the walk reaches  
$  D(0,N+r_{j+1})^{c}$ before hitting $D(\mathbf{0},N)$ within time window $[0,t_{j+1}]$, 
and then stays in the annulus $D(0,N+r_{j}) \setminus D(\mathbf{0},N)$ for time longer than $t_{j}-t_{j+1}=t_{j+1}$, we obtain 
\begin{align}
 \P_x(\sigma_{N,r}>n, \zeta = j )
  &\le
  \P_x( \tau_{  D(0,N+r_{j+1})^c }<\tau_{D(\mathbf{0},N)})
  \sup_{y\in D(0,N+r_j)\setminus D(\mathbf{0},N)}
  \P_y\bigl( \sigma_{N,r_{j}}
    >t_{j+1}
  \bigr)  \\
  &\lesssim
   \frac{\delta_N(x)}{r_{j}}
  \exp \Bigl(-c \, \frac{t_{j+1}}{r_j^2}  \Bigr) = \frac{\delta_N(x)}{r} \,  2^{j} \, 
  \exp \Bigl(- c\, 2^{j} \frac{n}{r^2}  \Bigr) .
\end{align} 
In the second inequality, we have applied \eqref{eq:gumbler's ruin} (and using  $\delta_N(x) \asymp 1+|x|-N \lesssim r \le N$) to get the prefactor $\delta_N(x)/r_{j}$
, and employed  the stochastic domination argument in  \eqref{eq:geometric-domination} to get the exponential term.  
Now summing over $j$, since $n/r^2 \ge 1$,  we obtain
\begin{align} 
  \P_x(\sigma_{N,r}>n)
  \lesssim 
   \frac{\delta_N(x)}{r} 
  \exp\left(-c \frac{n}{r^2}\right)  \lesssim \frac{\delta_N(x)}{\sqrt{n}} 
  \exp\left(-c' \frac{n}{r^2}\right). 
\end{align} 
This proves the desired estimate in the case  $r \le \sqrt{n}$. 

 When $r \ge \sqrt{n}$, the exponential penalty $e^{-c n/r^2}$ has a positive lower bound so it suffices to show $ \P_{x}(\sigma_{N,r} > n)
  \lesssim   1 \wedge \frac{\delta_N(x)}{\sqrt{n}} $. Moreover we can assume  $|x| \le  N+\sqrt{n}$. Otherwise $\sqrt{n} \lesssim \delta_N(x)$.   
  Then the desired estimate follows immediately from 
  \[ \P_{x}(\sigma_{N,r} > n) \le \P_{x}(\sigma_{N,\sqrt{n}} > n) + \P_{x} (  \tau_{  D(\mathbf{0},N+\sqrt{n})^{c}} < \tau_{  D(\mathbf{0},N)} ) , \]
  the result  obtained in Step 1 and \eqref{eq:gumbler's ruin}. This completes the proof of part (i). 

\smallskip 
\noindent \underline{Proof of assertion (ii).} 
It suffices to prove \eqref{eq:ext-ball-sur-1} for the case  $  \delta_N(x) \le \sqrt{n}$. Otherwise $\delta_N(x) \ge \sqrt{n}$ and the right-hand side in \eqref{eq:ext-ball-sur-1} exceeds $1/4$.
   
Note that for every $R \ge 1$, 
we have  
\begin{equation}
  \label{eq:ext-ball-sur-2}
   \P_x(\tau_{D(\mathbf{0},N)}>n)
  \le
  \P_x(\tau_{D(\mathbf{0},N+R)^{c}}<\tau_{D(\mathbf{0},N)})
  +
  \P_x(\sigma_{N,R} >n). 
\end{equation}
Choose $R=\sqrt n$ if $\sqrt n\le N$ and $R=\delta_N(x)+\sqrt n$ if $\sqrt n>N$. Since $\delta_N(x)\le\sqrt n$, in both cases $R\le\delta_N(x)+\sqrt n\le 2R$, so $\log(1+R/N)\asymp\log(1+(\delta_N(x)+\sqrt n)/N)$. We apply \eqref{eq:gumbler's ruin}. As $|x| \le \delta_N(x)+ N$, and $\delta_N(x) \ge 1$, it gives 
\begin{equation}
\mathbb P_x(\tau_{ D(\mathbf{0},N+R)^{c}}<\tau_{D(\mathbf{0},N)}) \lesssim \frac{\log(1+\delta_N(x)/N)}  {\log(1+(\delta_N(x)+\sqrt n)/N)}. \label{eq:Gambles-ruin-22}
\end{equation}  
We next estimate the 
 second probability on the right-hand side of \eqref{eq:ext-ball-sur-2}. 
 \begin{itemize}[left=\parindent]
  \item 
If $\delta_N(x)\le\sqrt n\le N$, then $1\le R=\sqrt n\le N$. Applying assertion (i) in Lemma \ref{lem:annulus-sur} gives 
\begin{equation}
  \label{eq:annulus-surival}
\P_x(\sigma_{N,R} >n) \lesssim \frac{ \delta_N(x)} { \sqrt{n} } \asymp  \frac{\log(1+\delta_N(x)/N)}  {\log(1+(\delta_N(x)+\sqrt n)/N)}.  
\end{equation}
Plugging \eqref{eq:Gambles-ruin-22}  \eqref{eq:annulus-surival} back into \eqref{eq:ext-ball-sur-2}, we obtain the claim  \eqref{eq:ext-ball-sur-1}.  
 
\item 
When $N < \sqrt{n}$, we use  Markov's inequality and get $
  \P_x(\sigma_{N,R}>n) \leq   \mathbb E_x[\sigma_{N,R}] /n $.
Applying the  optional stopping theorem  to 
the martingale $(|X_n|^2-n)$   gives
\[
\mathbb E_x[\sigma_{N,R}]=\mathbb E_x[|X_{\sigma_{N,R}}|^2]-|x|^2 \le
\mathbb E_x  \bigl[ 
(|X_{\sigma_{N,R}}|^2-|x|^2)\mathbf 1_{\{\tau_{D(\mathbf{0},N+R)^{c}}<\tau_{D(\mathbf{0},N)}\}}
 \bigr] .
\] 
Here the inequality follows since when $\tau_{D(\mathbf{0},N)}<\tau_{ D(\mathbf{0},N+R)^{c}}$, we have $|X_{\sigma_{N,R}}| \le  |x|$.  
Moreover, on $\{\tau_{D(\mathbf{0},N+R)^{c}}<\tau_{D(\mathbf{0},N)}\}$, we have  $|X_{\sigma_{N,R}}|\le N+R+1$ and hence $\mathbb E_x[\sigma_{N,R}] \lesssim (N+R)^2 \mathbb P_x(\tau_{ D(\mathbf{0},N+R)^{c}}<\tau_{D(\mathbf{0},N)}).$  Since now  $(N+R)^2 \lesssim n$, we derive 
\[
\P_x(\sigma_{N,R}>n) \lesssim \frac{1}{n}
\mathbb E_x[\sigma_{N,R}]
\lesssim \mathbb P_x(\tau_{ D(\mathbf{0},N+R)^{c}}<\tau_{D(\mathbf{0},N)}) . 
\] 
Combining this with \eqref{eq:Gambles-ruin-22} and \eqref{eq:ext-ball-sur-2},  the claim \eqref{eq:ext-ball-sur-1} follows. 
 \end{itemize}

\smallskip 
\noindent \underline{Proof of assertion (iii).} Without loss generality, we  assume $L$ is an integer. 
We split the event
in \eqref{eq:avoiding_ball} according to whether the walk reaches
$D(x,L)^{c}$ by time $L^2$.

If $\tau_{D(x,L)^{c}}\le L^2\wedge\tau_{D(\mathbf{0},N)}$,  we apply the optional stopping to the martingale 
$(|X_n-x|^2-n)_{n \ge 0}$ at
$L^2\wedge\tau_{D(\mathbf{0},N)} \wedge \tau_{D(x,L)^{c}} $
therefore gives  
\begin{align}
  \E_x\bigl[ L^2\wedge\tau_{D(\mathbf{0},N)} \wedge \tau_{D(x,L)^{c}} \bigr]& = \E \bigl[  |X_{ L^2\wedge\tau_{D(\mathbf{0},N)} \wedge \tau_{D(x,L)^{c}} }-x|^2  \bigr] \\
& \ge L^2\,
     \P_x\bigl(\tau_{D(x,L)^{c}}\le L^2\wedge\tau_{D(\mathbf{0},N)} \bigr) .
\end{align} 
 If   $\tau_{D(\mathbf{0},N)} \ge  \tau_{ D(x,L)^{c}} >L^2$.
We then get 
\[  \P_x( \tau_{D(\mathbf{0},N)} \ge  \tau_{ D(x,L)^{c}} >L^2 ) \le   \P_x(\tau_{D(\mathbf{0},N)}>L^2)
\le \frac{1}{L^2} \E_x[L^2\wedge\tau_{D(\mathbf{0},N)}] \] 
Combining the two cases yields 
 \begin{equation}
   \P_x\bigl(\tau_{ D(x,L)^{c}}<\tau_{D(\mathbf{0},N)}\bigr)
   \le  \frac{1}{L^2}\,
  \E_x\bigl[L^2\wedge\tau_{D(\mathbf{0},N)}\bigr]  \lesssim \frac{1}{L^2}
   \sum_{n=0}^{L^2-1}\P_x\bigl(\tau_{D(\mathbf{0},N)}>n\bigr). \label{eq-exp-stop}
 \end{equation}
 
For $1\le n<L^2$, assertion~(ii) gives 
\begin{align}
  &\sum_{n=1}^{L^2}  \P_x\bigl(\tau_{D(\mathbf{0},N)}>n\bigr)
   \lesssim \sum_{n=1}^{L^2}    \frac{\log(1+\delta_N(x)/N)}
  {\log(1+(\delta_N(x)+\sqrt n)/N)} \\
  &\lesssim \frac{\delta_N(x)}{N}\sum_{n=1}^{L^2} \frac{1}
 { \log(1+\sqrt n/N)} \lesssim  \frac{\delta_N(x)}{N} \frac{1}{\log (1+ L/N )} \sum_{n=1}^{L^2} \frac{L}{\sqrt{n}}  \lesssim  \frac{\delta_N(x)L^2}{N\log (1+ L/N )} .
\end{align}
 Here we used $
\log (1+\frac{\sqrt n}{N} )
=\log (1+\frac{\sqrt n}{L}\frac{L}{N} )
\ge \frac{\sqrt n}{L}\log (1+\frac LN )$ by the concavity of the function $t \mapsto \log(1+t)$
  Together with $\P_x (\tau_{D(\mathbf{0},N)}>0) =1 $ and \eqref{eq-exp-stop}, 
this proves \eqref{eq:avoiding_ball}.
\end{proof}

\begin{proof}[Proof of Lemma \ref{lem:disk-avoidance}]  
We first consider the near-diagonal case 
$
|x-y|^2\le n$. 
By the Markov property and using the standard heat kernel estimate \eqref{eq:llt}, we get  
\begin{align}
\P_x(\tau_{D(\mathbf{0},N)}>n,\ X_n=y)
&\le
\P_x(\tau_{D(\mathbf{0},N)}>\lfloor n/2\rfloor)
\sup_{z\in\Z^2}\P_z(X_{n-\lfloor n/2\rfloor}=y) \\
&\lesssim \frac{\log(1+\delta_N(x)/N)}
       {\log(1+(\delta_N(x)+\sqrt n)/N)} \,  \frac{1}{n} . 
\end{align}
Since $|x-y|^2\le n$, the Gaussian factor $e^{- c|x-y|^2/n} \ge e^{-c}$ is bounded from below. This yields the desired bound.
 
It remains to consider the off-diagonal case $
 |x-y|^2> n$. We use a similar idea as in the proof of Lemma \ref{lem:annulus-sur} (i). 
Let $m=\lfloor\log_2 n\rfloor \ge 1$ and set
\[
  t_0=n \quad  ; \quad t_j=2^{m-j} \ , \  1\le j\le m \quad  ; \quad 
  b_j=(3/4)^j|x-y| \ , \  0\le j\le m.
\]
On the event $\{X_n=y\}$   the random index
\[
  \zeta=\max\{0\le j<m: |X_{t_j}-x|\ge b_j\}
\]
is well defined. Indeed on this event  we have $|X_{t_0}-x|=b_0$, whereas $t_m=1$ and
$
 b_m>(3/4)^m\sqrt n \ge (3\sqrt{2}/4)^m>1=|X_{t_m}-x|$. 

 Moreover, on $\{\zeta=j\}$, we have
$|X_{t_{j+1}}-x|<b_{j+1}$, and hence
\[
 |X_{t_j}-X_{t_{j+1}}|>b_j-b_{j+1}
  =\tfrac14(3/4)^j|x-y|.
\]  

\begin{itemize}[left=\parindent]
\item
For $1\le j<m$, the Markov property at times $t_{j+1}$ and $t_j$ gives
\begin{align}
  &\P_x\bigl(\tau_{D(\mathbf{0},N)}>n,\,X_n=y,\,\zeta=j\bigr) \\
  &\quad\le
  \P_x\bigl(\tau_{D(\mathbf{0},N)}>t_{j+1}\bigr)
  \P \bigl(|X_{t_j-t_{j+1}}|>b_j-b_{j+1}\bigr)
  \sup_{z\in\mathbb Z^2}\P_z\bigl(X_{n-t_j}=y\bigr) \\
  & \quad \lesssim   \P_x\bigl(\tau_{D(\mathbf{0},N)}>t_{j+1}\bigr)  \frac{1}{n}
  \exp \Bigl(   -c(9/8)^j\frac{|x-y|^2}{n}  \Bigr) .
\end{align}
Here in the last inequality, we used \eqref{eq:norm} and \eqref{eq:llt} to  bound the last two factors, and the facts $t_j-t_{j+1}=t_{j+1}\asymp 2^{-j}n$ and $n-t_j\ge n/2$. 

\item
For $j=0$, on $\{\zeta=0\}$ we have
$|X_{t_1}-x|<3|x-y|/4$, and hence $|X_{t_1}-y|>|x-y|/4$.
By the Markov property at time $t_1$ and \eqref{eq:llt},
\begin{align}
  &\P_x\bigl(\tau_{D(\mathbf{0},N)}>n,\,X_n=y,\,\zeta=0\bigr) \\
  &\quad\le
  \P_x\bigl(\tau_{D(\mathbf{0},N)}>t_1\bigr)
  \sup_{z:\,|z-y|>|x-y|/4}\P_z\bigl(X_{n-t_1}=y\bigr) \\
  &\quad\lesssim
  \P_x\bigl(\tau_{D(\mathbf{0},N)}>t_1\bigr) \, 
  \frac{1}{n}\exp \Bigl(  -c\frac{|x-y|^2}{n}\Bigr)  ,
\end{align}
\end{itemize} 
For every $0\le j<m$, applying \eqref{eq:ext-ball-sur-1} at time
$t_{j+1}$ gives
\[ 
  \P_x\bigl(\tau_{D(\mathbf{0},N)}>t_{j+1}\bigr)
  \lesssim
  \frac{\log(1+\delta_N(x)/N)}
       {\log(1+(\delta_N(x)+\sqrt{t_{j+1}})/N)}  
  \lesssim 2^{j/2}
  \frac{\log(1+\delta_N(x)/N)}
       {\log(1+(\delta_N(x)+\sqrt n)/N)}. 
\]
Here the second inequality follows from $t_{j+1}\asymp 2^{-j}n$
and the concavity of $s\mapsto\log(1+(\delta_N(x)+s)/N)$.
Summing over $j$, we obtain
\[ 
 \P_x\bigl(\tau_{D(\mathbf{0},N)}>n,\,X_n=y\bigr) 
  \lesssim
  \frac{\log(1+\delta_N(x)/N)}
       {\log(1+(\delta_N(x)+\sqrt n)/N)}
  \,\frac{1}{n}
  \sum_{j=0}^{m-1}2^{j/2} e^{- c (9/8)^j {|x-y|^2}/{n} }  
\]
Since $|x-y|^2/n>1$, we can factor
$\exp(-c|x-y|^2/(2n))$ out of the sum and bound the remaining sum by
$\sum_{j\ge0}2^{j/2}\exp(-c(9/8)^j/2)<\infty$.
This completes the proof.
\end{proof}

\begin{proof}[Proof of Lemma \ref{escape_prob_estimate}]
Fix $y\in V_N\setminus V_{N,R}$. The idea is to use Lemma \ref{lem:annulus-sur} (iii),
by constructing a disk in $V_{N,R}$ of radius   $\Theta(N)$ and at distance at most $R-\rho_{V_N}(y)+O(1)$ from $y$.

Choose $u\in\partial(N\mathsf V)$ such that
$  |y-u|=\dist\bigl(y,\partial(N\mathsf V)\bigr)  =N\rho_{\mathsf V}(y/N)$. 
Since $u$ is a nearest boundary point to $y$, the segment from $u$ to $y$
is perpendicular to the tangent line of $\partial (N \mathsf{V})$ at $u$.
So $(y-u)/|y-u|$ is the inward unit normal at $u$. By the uniform
interior ball condition, we may choose $a =a_{ {\mathsf{V}}}>0$  such that
\[
  \mathsf D(z_0,a N)\subset N\mathsf V \quad \text{ where }\quad  z_0 \coloneq u+a N \frac{y-u}{|y-u|} .
\]
Let $z\in\mathbb Z^2$ be a nearest lattice point to $z_0$, so that
$|z-z_0|\le 1$. Since $R\le\cget{escape-scale}N$, taking
$\cget{escape-scale}< a/4$, we have $a N-R-2\asymp N$. We claim that 
\begin{equation}
   D(z,a  N-R-2)\subset V_{N,R}  \ \text{ and } \   \dist\bigl(y,D(z,a N-R-2)\bigr) \le R-\rho_{V_N}(y)+O(1)  . \label{eq-contain-and-dist}
\end{equation}  
Indeed, for every $w\in D(z,a N-R-2)$, we have
$ |w-z_0|\le |w-z|+|z-z_0|
  \le a N-R-2+1<a N-R. $
Thus $\rho_{V_N}(w)\ge a N-|w-z_0|\ge R$ and   the preceding inclusion in \eqref{eq-contain-and-dist} follows. 

 To show the second one, note that 
 \[
  \dist\bigl(y,D(z,a N-R-2)\bigr)
  \le 1+\dist\bigl(y,\mathsf D(z_0,a N-R-4)\bigr),
\]
since for every $w \in \mathsf D(z_0,a N-R-4)$,  a nearest lattice point of $w$
lies in $D(z,a N-R-2)$.   As $|y-u|\le\rho_{V_N}(y)<R<aN/4$, we have
$|y-z_0|=a N-|y-u|$. Hence 
  \begin{align}
    \dist\bigl(y,\mathsf D(z_0,a N-R-4)\bigr)
  & = |y-z_0|- aN+ R+4 \\
  & =  R-|y-u|+4  \le R+10-\rho_{V_N}(y) .
  \end{align} 
Above in the   inequality we used $|y-u| =  N\rho_{\mathsf V}(y/N)$ and  $ 
0\le \rho_{V_N}(y)-N\rho_{\mathsf V}(y/N) \le 5$ by \eqref{eq:disc-cont-additive}.  

Since $\mathsf V\Subset\mathsf W$, we may fix $c=c(\mathsf{V},\mathsf{W})>0$ such that
$D(y,c N)\subset W_N$ for every $y\in V_N$. By \eqref{eq-contain-and-dist}, whenever  
$\tau_{W_N^c}<\tau_{V_{N,R}}$, the walk must  reach
$ D(y,cN)^{c}$ before hitting $D(z,a N-R-2)$.
Applying \eqref{eq:avoiding_ball} in Lemma \ref{lem:annulus-sur},  using
$a N-R-2\asymp N$ and \eqref{eq-contain-and-dist}, we obtain
\[
\begin{aligned}
  \P_y\bigl(\tau_{W_N^c}<\tau_{V_{N,R}}\bigr)
  &\le
  \P_y\bigl(\tau_{\partial_{\mathrm{in}}D(y,c N)}
             <\tau_{D(z,a N-R-2)}\bigr) \\
  &\lesssim \frac{\dist\bigl(y,D(z,a N-R-2)\bigr)}{N}
   \lesssim \frac{R+1-\rho_{V_N}(y)}{N}.
\end{aligned}
\]
This proves \eqref{eq-escape-inner-layer}.
\end{proof}

\section{Unified estimates for the Green function and its discrete differences}
\label{Green-function-difference-estimates}
We use $|\cdot|$ for the usual $\ell_2$ norm.  
In this section we work on a general finite set $U \subset \mathbb{Z}^2$.
We do not direct assume any condition on $U$, but a prior bound of the Green function: 
\begin{equation}
 0 \le  G_U(x,y) \le K_U  \, \frac{\rho_U(x) \rho_U(y)}{1 \vee |x-y|^2} \quad \text{ for all } x, y \in U. \label{eq_Green_asp}
\end{equation}

Let $\mathfrak{a}$ denote the potential kernel. 
 Define for all $x,y$ in $U$,
\begin{equation}
    R_{U}(x,y) = G_{U}(x,y) + \mathfrak{a}(x-y) = \E_{x}  [ \mathfrak{a} ( X_{\tau_{U^{c}}} - y ) ] . \label{eq_exit_rep}
\end{equation} 
Then $R_{U}(x,y) $ is harmonic function   for both arguments in $U$.
It is well-known, see e.g. \cite{KS04}, that 
\begin{equation}
 \mathfrak{a}(x) = g \log (1 \vee |x|)  + C_{\mathfrak{a}} + O(\frac{1}{1\vee |x|^2}) \label{eq_poten_asp}
\end{equation}

Recall that 
$  \ell_{U}(x,y) :=  \bigl[  |x-y|^2 \vee 1 + \rho_U(x)\rho_U(y)  \bigr] ^{1/2} $ for $   x, y $ in $ U$, and    $ \rho_U(x) \le \ell_{U}(x,x) \le 1+\rho_U(x) $. Note that uniformly of $x,y$ in $U$, since $\rho_U$ is $1$-Lipschitz, we have 
\begin{equation}
  \frac{1}{2} \bigl[   |x-y|\vee 1+  \rho_U(x)  \vee\rho_U(y) \bigr] \le   \ell_U(x,y)  \le|x-y| \vee 1+  \rho_U(x) \wedge \rho_U(y)    \label{eq_ell} .
\end{equation}

Our first proposition gives a uniform estimate of Green function. 

 \begin{proposition}\label{prop:GreenBnd}
Let~$C_{\mathfrak{a}}$ be the constant in~\eqref{eq_poten_asp}. There is a constant~$C$ depending only on~$K_U$ in~\eqref{eq_Green_asp} such that, for all~$x,y\in U$,
\begin{align}
   \Bigl|  G_U(x,y)-g\log \Bigl(  \frac{\ell_U(x,y)}{1\vee|x-y|} \Bigr)\Bigr|
 &\le C\frac{\rho_U(x)\rho_U(y)}{\ell_U(x,y)^2}
 \,,\label{eq_GU-bnd-l}\\
 \bigl| R_U(x,y)-g\log\ell_U(x,y)-C_{\mathfrak{a}}\bigr|
 &\le C\frac{\rho_U(x)\rho_U(y)}{\ell_U(x,y)^2}
 \,. \label{eq_RU-bnd}
\end{align}
Moreover, the error term $\frac{\rho_U(x)\rho_U(y)}{\ell_U(x,y)^2}$ can be replaced by $\min  \{  1,\frac{\rho_U(x) \rho_U(y)}{ |x-y|^2\vee 1}  \} $ in both bounds. 
\end{proposition}

 Define for all $x,y$ in $U$, 
\begin{align} 
\widetilde R_U(x,y)
&:=R_U(x,y)-g\log\ell_U(x,y)  \\
&\, = G_U(x,y) + \mathfrak{a}(x-y)-g\log\ell_U(x,y) \label{eq_tilde_R_G}
\end{align}
In the following, for a function $K(x,y)$ we write 
\[  \nabla_{w}^{x} K (x,y) = K (x+w,y) - K(x,y) .  \]
 
\begin{proposition}
  \label{prop:DifBnd} 
  There is a constant $C$ depending only on $K_U$ in~\eqref{eq_Green_asp} such that for every $x,y_1 \neq y_2\in U$, 
\begin{equation} 
 \bigl|  \widetilde{R}_U(x,y_2) -\widetilde{R}_U(x,y_1)  \bigr| 
 \leq C  \sum_{i=1}^{2} \rho_U(x) \,\frac{|y_2-y_1| \wedge \rho_{U}(y_i)}{\ell_U(x,y_i)^2}
 \label{eq_Dif_R_Bnd} 
\end{equation}  
\end{proposition}




The next proposition controls the mixed difference of the error in~\eqref{eq_RU-bnd}. Each displacement is truncated at the corresponding distance to the boundary.

\begin{proposition}\label{prop:Dif2Bnd}
There is a constant~$C$, depending only on~$K_U$ in~\eqref{eq_Green_asp}, such that, for all~$x_1,x_2,y_1,y_2\in U$,
\begin{equation}\label{eq_Dif2_centered}
\Bigl| 
\nabla_{x_2-x_1}^{x}\nabla_{y_2-y_1}^{y}
 \widetilde{R}_U(x_1,y_1)\Bigr| 
\le C\sum_{i,j=1}^{2}
\frac{\bigl(|x_2-x_1|\wedge\rho_U(x_i)\bigr)
      \bigl(|y_2-y_1|\wedge\rho_U(y_j)\bigr)}
     {\ell_U(x_i,y_j)^2}
\,.
\end{equation}
\end{proposition}

\begin{remark}
\label{rem:inner-boundary-estimates}
The estimates in Propositions~\ref{prop:GreenBnd},
\ref{prop:DifBnd}, \ref{prop:Dif2Bnd}
and Lemmas~\ref{lem_Dif_local}, \ref{lem_2Dif_local}
also hold with
\[
(G_U,R_U,\widetilde R_U)
\quad\text{replaced by}\quad
(G_{U^\circ},R_{U^\circ},R_{U^\circ}-g\log\ell_U),
\]
while all points still range over $U$, and $\rho_U,\ell_U$
remain unchanged. We justify these replacements in the proofs of the respective
propositions and lemmas.
\end{remark}

Proposition~\ref{prop:Dif2Bnd} also gives covariance estimates for binding fields increments and DGFF increments, since for $x_1,x_2,y_1,y_2$ in $U$
\[
\E\Bigl[\bigl(h^U_{x_1}-h^U_{x_2}\bigr)
         \bigl(h^U_{y_1}-h^U_{y_2}\bigr)\Bigr]
=\nabla_{x_2-x_1}^x\nabla_{y_2-y_1}^yG_U(x_1,y_1) 
\]
and  for $U \subset D \subset \mathbb{Z}^2$ and $x_1,x_2,y_1,y_2$ in $U^{\circ}$ 
\[
 \mathbb E \bigl[   (\varphi^{D\mid \partial_{\mathrm{in}} U}_{x_1} - \varphi^{D\mid \partial_{\mathrm{in}} U}_{x_2} )(\varphi^{D\mid \partial_{\mathrm{in}} U}_{y_1} - \varphi^{D\mid \partial_{\mathrm{in}} U}_{y_2} )\bigr]    
  = \nabla_{x_2-x_1}^{x}\nabla^y_{y_2-y_1} (R_D-R_{U^{\circ}})(x_1,y_1). 
\] 
 Then using \eqref{eq_tilde_R_G}, we thus have 
 \begin{align}
   \nabla^x\nabla^y R_{U^{\circ}} & = \nabla^x\nabla^y [g\log\ell_{U^{\circ}}(x,y) ] + O(|\nabla^x\nabla^y  \widetilde R_{U^{\circ}} | ) \label{eq-nablaxy-R} \\
   \nabla^x\nabla^y G_U & = \nabla^x\nabla^y [g\log\ell_U(x,y)-\mathfrak a(x-y)] + O(|\nabla^x\nabla^y  \widetilde R_U | ) \label{eq-nablaxy-G}
 \end{align} 
 Proposition~\ref{prop:Dif2Bnd} controls the mixed differences of $\widetilde R_{U^\circ}$ in~\eqref{eq-nablaxy-R} and of $\widetilde R_U$ in~\eqref{eq-nablaxy-G}. The motivation for Remark \ref{rem:inner-boundary-estimates} is to guarantee that one can replace $\ell_{U^{\circ}}$ in  \eqref{eq-nablaxy-R} with $\ell_{U}$.

 The  the mixed second difference of $\log\ell_U$ is not hard to estimate. One can take partial derivative formally to guess the answer, and make it rigorous as done in Lemma~\ref{lem:ell-elementary} below.  

Thanks to \cite{KS04}, a very precise expansion of 
the potential kernel $\mathfrak{a}$ has been known.  
\cite[Eq.~(4)]{KS04} gives an   expansion of $\widetilde{\mathfrak{a}}(x) := \mathfrak a(x)-g\log (1 \vee |x|)$.  From there, one can deduce  for all~$x\in\mathbb Z^2$ and unit lattice vectors~$e,f$,
\begin{equation}
\bigl|\nabla_e \widetilde{\mathfrak{a}}(x)\bigr|
 \lesssim\frac{1}{ 1\vee|x|^3  } \  \text{ and }  \ 
\bigl|\nabla_e\nabla_f \widetilde{\mathfrak{a}}(x)\bigr|
 \lesssim\frac{1}{ 1\vee|x| ^4}
\,.\label{eq:potential-remainder-local}
\end{equation}
Write $g\log\ell_U(x,y)-\mathfrak a(x-y)$ as $g\log \frac{\ell_U(x,y)}{1 \vee |x-y|}   - \widetilde{\mathfrak{a}}(x-y)$, to get a good control of \eqref{eq-nablaxy-G}, we also provide  an estimate for the mixed difference of $\log \frac{\ell_U(x,y)}{1 \vee |x-y|}$ in Lemma \ref{lem:ell-elementary} below.

\begin{remark} The choice of~$\ell_U$ requires some care: comparability of scales
alone does not ensure the precision needed simultaneously for
the zeroth-, first-, and mixed second-order estimates. Replacing~$\ell_U$ by a comparable scale satisfying \eqref{eq_ell}, e.g.  $\ell_U''(x,y):=|x-y|+\rho_U(x)+\rho_U(y)$ or $\ell_U'(x,y):=|x-y|+(\rho_U(x)\wedge\rho_U(y))$  
 introduces a bigger error and make the differences estimates harder.  For example:
 \begin{itemize}
  \item  In~\eqref{eq_GU-bnd-l}, when~$\rho_U(x)=\rho_U(y)=1$, the error is 
$O(
\frac{\rho_U(x)\rho_U(y)}{\ell_U(x,y)^2})
=O(\frac{1}{|x-y|^2})$ while replacing $\ell_U(x,y)$ by $\ell_U'(x,y)$ giving a error $
\log\frac{\ell'_U(x,y)}{\ell_U(x,y)}
=\Theta(\frac{1}{|x-y|})$. 
\item  In   Proposition~\ref{prop:Dif2Bnd},   let~$x,x+e\in U$ with~$|e|=1$,
$\rho_U(x+e)=\rho_U(x)$.
Then we have $\nabla_e^x\nabla_e^y\log\ell_U(x,x)=0$, whereas
$
\nabla_e^x\nabla_e^y\log\ell_U''(x,x)
=-2\log (1+\frac{1}{2\rho_U(x)} )
\sim-\frac{1}{\rho_U(x)} $. 
Thus replacing~$\ell_U$ by~$\ell_U''$ increases the  error from~$O(\rho_U(x)^{-2})$
to~$\Theta(\rho_U(x)^{-1})$.
 \end{itemize}   
\end{remark}

We summarize some elementary properties of $\ell_U$ here, which are used in the proof of Propositions \ref{prop:DifBnd} and  \ref{prop:Dif2Bnd}, awe well as their consequences.

 \begin{lemma}\label{lem:ell-elementary}
Let $U\subset\mathbb Z^2$ be finite. There is an absolute constant
$C>0$ such that, for all $x,x_1,x_2,y_1,y_2\in U$,
\begin{align}
\bigl|\ell_U(x,y_2)-\ell_U(x,y_1)\bigr|
&\le 2|y_2-y_1|, \label{eq_ell_Lip}\\
\bigl|\ell_U(x_1,y_1)\ell_U(x_2,y_2)
      -\ell_U(x_1,y_2)\ell_U(x_2,y_1)\bigr|
&\le C|x_2-x_1|\,|y_2-y_1|. \label{eq_ell_mLip}
\end{align}
Moreover, the following estimates hold:
\begin{enumerate}[(i)]
\item For all $x,y_1,y_2\in U$, we have 
\begin{align*}
\textstyle
\bigl|\nabla_{y_2-y_1}^{y}\log\ell_U(x,y_1)\bigr|
&\textstyle\le 2\log\Bigl(
  1+C\frac{|y_2-y_1|}
  {[\ell_U(x,y_1) \ell_U(x,y_2)]^{1/2}}
\Bigr),\\
\textstyle
\Bigl|\nabla_{y_2-y_1}^{y}
  \log\frac{\ell_U(x,y_1)}{1\vee|x-y_1|}\Bigr|
&\textstyle\le 2\log\Bigl(
  1+C\frac{ |y_2-y_1|}
  {[  (1\vee|x-y_1|)(1\vee|x-y_2|) ]^{1/2}  } \frac{\rho_U(x) }
  {[ \ell_U(x,y_1)\ell_U(x,y_2)
 ]^{1/2}  }
\Bigr).
\end{align*}

\item For all $x_1,x_2,y_1,y_2\in U$, let
$ A:=\frac{\ell_U(x_1,y_1)\ell_U(x_2,y_2)} {\ell_U(x_1,y_2)\ell_U(x_2,y_1)}$. 
Then, we have 
\begin{equation}\label{eq_dif_log_ell}
\begin{aligned}
\textstyle
\bigl|\nabla_{y_2-y_1}^{y}\nabla_{x_2-x_1}^{x}
  \log\ell_U(x_1,y_1)\bigr|
&\textstyle\le 2\log\Bigl(
  1+C\frac{|x_2-x_1|\,|y_2-y_1|}
  { \prod_{i,j=1}^{2}\ell_U(x_i,y_j)^{1/2}}
\Bigr),\\
\textstyle
\Bigl|\nabla_{y_2-y_1}^{y}\nabla_{x_2-x_1}^{x}
  \log\frac{\ell_U(x_1,y_1)}{1\vee|x_1-y_1|}\Bigr|
&\textstyle\le 2\log\Bigl(
  1+C\frac{|x_2-x_1|\,|y_2-y_1|}
  { \prod_{i,j=1}^{2}(1\vee|x_i-y_j|) ^{1/2}} 
 (A \wedge A ^{-1} )^{1/2}
\Bigr).
\end{aligned}
\end{equation}
\end{enumerate}
\end{lemma}

\subsection{Covariance estimates for DGFF and binding-field increments}

 In this subsection we show the main consequence of the Propositions in the last subsection.



\begin{corollary}\label{prop:L2-nprm-phi:old}
Let~$U\subset D\subset\mathbb Z^2$ be nonempty finite sets, with $U$ satisfying~\eqref{eq-cond-H} with parameter$K_U$.  Assume that~$\diam(U)\le\kappa\,\dist(U,D^c)$ for some   $\kappa>0$.
There is a constant~$C=C(K_U,\kappa)$ such that,  
for all~$x_1,x_2,y_1,y_2\in U $,  
\begin{align}
&\Bigl|\E\Bigl[
\bigl(\varphi^{D\mid\partial_{\mathrm{in}}U}_{x_1}
     -\varphi^{D\mid\partial_{\mathrm{in}}U}_{x_2}\bigr)
\bigl(\varphi^{D\mid\partial_{\mathrm{in}}U}_{y_1}
     -\varphi^{D\mid\partial_{\mathrm{in}}U}_{y_2}\bigr)\Bigr]
-g\log\frac{\ell_{U}(x_1,y_2)\ell_{U}(x_2,y_1)}
  {\ell_{U}(x_1,y_1)\ell_{U}(x_2,y_2)}\Bigr|\notag\\
&\quad\le C\Bigl(1\wedge
\frac{|x_2-x_1|\,|y_2-y_1|}
{\prod_{i,j=1}^{2}\ell_{U }(x_i,y_j)^{1/2}}
\Bigr)\,.\label{eq:L2-phi-mixed:old}
\end{align} 
\end{corollary}

Although we do not need the following estimate in this paper, we think it might be useful somewhere else we record it here.

\begin{corollary}\label{cor:label}
Let~$h^U$ be the DGFF in a nonempty finite set~$U\subset\mathbb Z^2$ satisfying~\eqref{eq-cond-H} with parameter~$K_U$. There is a constant~$C=C(K_U)$ for which the following bounds hold.

For distinct~$x,y\in U$, with~$C_{\mathfrak a}$ as in~\eqref{eq_poten_asp},
\begin{align}
 \Bigl|\E\bigl[(h^U_x-h^U_y)^2\bigr]
-g\log\Bigl( |x-y|^2\frac{\rho_U(x)\rho_U(y)}{\ell_U(x,y)^2}  \Bigr)
-2C_{\mathfrak a}\Bigr| \le C\Bigl[
\frac{1}{|x-y|^2}
+ \frac{|x-y|^2}{\ell_U(x,y)^2}
\Bigr]\,. \label{eq:L2-h-variance}
\end{align}
For all~$x_1,x_2,y_1,y_2\in U$, with~$A$ as in Lemma~\ref{lem:ell-elementary}(ii), we also have
\begin{align}
&\Bigl|\E\Bigl[
\bigl(h^U_{x_1}-h^U_{x_2}\bigr)
\bigl(h^U_{y_1}-h^U_{y_2}\bigr)\Bigr] - g\nabla_{y_2-y_1}^{y}\nabla_{x_2-x_1}^{x}
  \log\frac{\ell_U(x_1,y_1)}{1\vee|x_1-y_1|}    \Bigr|\\
  &\qquad \le  C \Bigl( 1 \wedge  \frac{|x_2-x_1|\,|y_2-y_1|}
{\prod_{i,j=1}^{2}(1\vee|x_i-y_j|)^{1/2}}
\sqrt{A\wedge A^{-1}}
\Bigr).  \label{eq:L2-h-mixed}
\end{align}
In particular, $ |\E [
 (h^U_{x_1}-h^U_{x_2} )
 (h^U_{y_1}-h^U_{y_2} ) ] | \le 2 g   \log (
  1+C\frac{|x_2-x_1|\,|y_2-y_1|}
  { \prod_{i,j=1}^{2}(1\vee|x_i-y_j|) ^{1/2}} 
 (A \wedge A ^{-1} )^{1/2}
 ). $
\end{corollary}

\subsection{Uniform bound of Green function and its regular part}

Before giving the proof, we first explain  the   input \eqref{eq_Green_asp}.  Note that since $\rho_U$ is $1$-Lipschitz, given any $x,y$ in $U$, at least one of the following holds:
\begin{equation}
\begin{aligned} 
   \max\{ \rho_U(x) ,  \rho_U(y) \} \le    5 (|x-y| \vee 1)  \Longleftrightarrow  |x-y| \vee 1 \ge  \frac{1}{5}  \max\{ \rho_U(x) ,  \rho_U(y) \} \\
   \min\{ \rho_U(x), \rho_U(y) \} > 4 (|x-y| \vee 1)    \Longleftrightarrow  |x-y| \vee 1 <  \frac{1}{4}  \min\{ \rho_U(x) ,  \rho_U(y) \}.   
\label{eq:two-cases}
\end{aligned}
\end{equation}
In the first case, the input \eqref{eq_Green_asp} gives
$G_U(x,y)=O_U(1)$. In the second case, let $D=D(x,\rho_U(x)/2)$. We approximate $G_U(x,y)$ by the Green function $G_D(x,y)$ of this disk. The error $G_U(x,y)-G_D(x,y)$ is exactly $\E_x[G_U(X_{\tau_{D^c}},y)]$, which by the input \eqref{eq_Green_asp} again is of order $1$. Now we give the proof following this idea:

\begin{proof}[Proof of Proposition \ref{prop:GreenBnd}]
We first prove \eqref{eq_GU-bnd-l}, and then deduce
\eqref{eq_RU-bnd} from \eqref{eq_exit_rep} and
\eqref{eq_poten_asp}. All implicit constants below depend only
on $K_U$. 
  
\medskip
\noindent
\underline{Step 1.}
Assume  $|x-y| \vee 1< \frac{1}{4}[ \rho_U(x) \wedge \rho_U(y)]$.
We compare $G_U(x,y)$ with the Green function of a ball. 
Put $D=D(x,\rho_U(x)/2)$.
Since $\rho_U(x)>4$, we have $x,y\in D$ and
$\partial_{\mathrm{out}}D\subset U$.
Moreover, uniformly in $z \in \partial_{\mathrm{out}} D$, we have
\begin{equation}
  |z-y|\asymp\rho_U(x),
   \text{ and }
  \rho_U(z)
  \asymp\rho_U(y)\asymp\rho_U(x). \label{eq:bnd-comp}
\end{equation}
Thus \eqref{eq_Green_asp} yields
$G_U(X_{\tau_{D^c}},y)= O_U(1)$.
The strong Markov property yields
\begin{equation}
  G_U(x,y)
  =G_D(x,y)+\E_x[G_U(X_{\tau_{D^c}},y)]
  =G_D(x,y)+O_U(1).
\end{equation}
The   representation \eqref{eq_exit_rep} and the
potential-kernel asymptotic \eqref{eq_poten_asp} give
\begin{align}
  G_D(x,y)
  &=\E_x[\mathfrak{a} (X_{\tau_{D^c}}-y)]
    -\mathfrak{a} (x-y) \\
  &=g\log\rho_U(x)+C_{\mathfrak{a} }
    - g \log( 1 \vee |x-y|) +O(1).
\end{align}
Here in the second equality we used \eqref{eq:bnd-comp} and \eqref{eq_poten_asp}.
Moreover, by \eqref{eq_ell} and \eqref{eq:bnd-comp}, 
we have 
$\ell_U(x,y)\asymp\rho_U(x)$. We thus obtain
\begin{equation}
  G_U(x,y)
  =g\log\frac{\ell_U(x,y)}{1\vee|x-y|}+O_U(1) = \frac{g}{2}\log  \Bigl(  
    1+\frac{\rho_U(x)\rho_U(y)}{1\vee|x-y|^2}\Bigr)
  +O_U(1) . 
\end{equation}
In this range,   by \eqref{eq_ell}, 
we have $
  \frac{\rho_U(x)\rho_U(y)}{\ell_U(x,y)^2}\asymp1$. 
Hence \eqref{eq_GU-bnd-l} follows, for the case  $x,y\in U$ and $|x-y| \vee 1< \frac{1}{4}[ \rho_U(x) \wedge \rho_U(y)]$.

\medskip
\noindent
\underline{Step 2.} By \eqref{eq:two-cases}, it is sufficient to consider 
the case $1\vee|x-y|\geq \frac{1}{5} [\rho_U(x) \vee \rho_U(y)]$.
In this case,  we have 
$\ell_U(x,y)^2\asymp 1\vee|x-y|^2$.
The input \eqref{eq_Green_asp} and the definition
 of $\ell_U$ give
\begin{align}
  \left|
    G_U(x,y)
    -g\log\frac{\ell_U(x,y)}{1\vee|x-y|}
  \right|
  &\leq
  G_U(x,y)
  +\frac g2\log\left(
    1+\frac{\rho_U(x)\rho_U(y)}{1\vee|x-y|^2}
  \right) \\
  &\lesssim
  \frac{\rho_U(x)\rho_U(y)}{1\vee|x-y|^2}
  \asymp
  \frac{\rho_U(x)\rho_U(y)}{\ell_U(x,y)^2}.
\end{align}
This proves \eqref{eq_GU-bnd-l}  and completing its proof for all $x,y \in U$.

\medskip
\noindent
\underline{Step 3.}
Finally, we prove \eqref{eq_RU-bnd}, using the identify $R_U(x,y)= G_U(x,y)+ \mathfrak{a}(x-y)$. By using \eqref{eq_poten_asp}, we get 
\begin{align}
  \bigl| \mathfrak{a} (x-y)-g\log(1\vee|x-y|)-C_{\mathfrak{a} }
 \bigr| \lesssim \frac{1}{1\vee|x-y|^2} \lesssim 
   \frac{\rho_U(x)\rho_U(y)}{\ell_U(x,y)^2},
\end{align}
where in the last inequality we used  $\frac{\rho_U(x)\rho_U(y)}{\ell_U(x,y)^2} = \frac{\rho_U(x)\rho_U(y)}{\rho_U(x)\rho_U(y)+|x-y|^2 \vee 1}$ and 
$\rho_U(x)\rho_U(y)\geq1$. 
Together with $R_U=G_U+\mathfrak{a} $ and
\eqref{eq_GU-bnd-l}, this proves \eqref{eq_RU-bnd}.  
The last assertion follows from
$ \frac{\rho_U(x)\rho_U(y)}{\ell_U(x,y)^2}
  \asymp
  \min \{
    1,\frac{\rho_U(x)\rho_U(y)}{1\vee|x-y|^2}
 \}. $ This completes the proof of Proposition \ref{prop:GreenBnd}.
 
\medskip
\noindent
\underline{Step 4.} The version Proposition \ref{prop:GreenBnd} stated in Remark~\ref{rem:inner-boundary-estimates}
follows from the same argument.
Indeed, since $
0\le G_{U^\circ} \le G_U $, $ G_{U^\circ}$ satisfy   \eqref{eq_Green_asp}.
Moreover, the ball $D=D(x,\rho_U(x)/2)$ in Step~1 satisfies
$D\cup\partial_{\mathrm{out}}D\subset U^\circ$,
since $\rho_U(x)>4$.
Thus the comparison of $G_U $ with $G_D$ in Step~1 remains valid
for $G_{U^\circ}$. Step~2,3 remains the same, using   $G_{U^\circ} \le G_U $ and 
$R_{U^\circ}(x,y)=G_{U^\circ}(x,y)+\mathfrak a(x-y)$.
This justify Remark~\ref{rem:inner-boundary-estimates}. 
\end{proof}
 
\smallskip 

\begin{proof}[Proof of Lemma \ref{lem:ell-elementary}]
Since $\rho_U$ and $y\mapsto 1\vee|x-y|$ are $1$-Lipschitz,
\begin{align}
&\bigl|\ell_U(x,y_2)-\ell_U(x,y_1)\bigr|
=\frac{\bigl|\ell_U(x,y_2)^2-\ell_U(x,y_1)^2\bigr|}
        {\ell_U(x,y_2)+\ell_U(x,y_1)}\\
&\quad \le |y_2-y_1|\,
  \frac{(1\vee|x-y_2|)+(1\vee|x-y_1|)+\rho_U(x)}
       {\ell_U(x,y_2)+\ell_U(x,y_1)} \le 2|y_2-y_1|\,. \label{eq-to-square}
\end{align}
For the last inequality, use $1\vee|x-y_i|\le\ell_U(x,y_i)$ and
$\rho_U(x)\le\ell_U(x,y_2)+\ell_U(x,y_1)$ by~\eqref{eq_ell}.

\medskip
\noindent
\underline{Step 1.}
 By swapping $x_1$ and $x_2$, or swapping $y_1$ and $y_2$ in \eqref{eq_ell_mLip},   we may  assume without loss of generality that
$
\ell_U(x_1,y_1)=\min_{i,j=1,2}\ell_U(x_i,y_j)$. 
As in~\eqref{eq-to-square}, we first estimate the difference of the
squared products   
\begin{equation} 
 \ell_U(x_1,y_1)^2\ell_U(x_2,y_2)^2
 -\ell_U(x_1,y_2)^2\ell_U(x_2,y_1)^2 . 
 \end{equation}  
Adding and subtracting  $
\ell_U(x_1,y_1)^2\ell_U(x_1,y_2)^2$ in the middle, we rewrite the difference as 
 \begin{equation} 
 \ell_U(x_1,y_1)^2\,\nabla_{x_2-x_1}^x\ell_U^2(x_1,y_2)
 -\ell_U(x_1,y_2)^2\,\nabla_{x_2-x_1}^x\ell_U^2(x_1,y_1)\,. \label{eq_tmp_ell2_1dif-1}
\end{equation} 
If we stop here,   and use the Lipschitz property \eqref{eq_ell_Lip} for
$\ell_U$, gives a factor of $|x_2-x_1|$. Observe that the two terms in \eqref{eq_tmp_ell2_1dif-1} cancel when $y_2=y_1$. To capture this, we subtract their common value at $y_2=y_1$ from each term.
This allows us to write \eqref{eq_tmp_ell2_1dif-1} as  
\begin{equation} 
  \ell_U(x_1,y_1)^2
  \nabla_{x_2-x_1}^x\nabla_{y_2-y_1}^y\ell_U^2(x_1,y_1)- \bigl[\nabla_{x_2-x_1}^x\ell_U^2(x_1,y_1)\bigr]
  \bigl[\nabla_{y_2-y_1}^y\ell_U^2(x_1,y_1)\bigr]. \label{eq_tmp_ell2_1dif-2}
\end{equation}

Recall $
\ell_U(x_i,y_j)^2
=|x_i-y_j|^2+\rho_U(x_i)\rho_U(y_j)+\mathbf{1}_{\{x_i=y_j\}} $. 
Thus we  get 
\begin{align*}
\nabla_{x_2-x_1}^x\nabla_{y_2-y_1}^y\ell_U^2(x_1,y_1)
&=-2(x_2-x_1)\cdot(y_2-y_1)+ \bigl[\rho_U(x_2)-\rho_U(x_1)\bigr]
       \bigl[\rho_U(y_2)-\rho_U(y_1)\bigr]  \\
       &\quad +\mathbf{1}_{\{x_2=y_2\}}+\mathbf{1}_{\{x_1=y_1\}}
       -\mathbf{1}_{\{x_2=y_1\}}-\mathbf{1}_{\{x_1=y_2\}}.  
\end{align*}
The indicator terms have absolute sum at most $2 \le 2|x_2-x_1|\,|y_2-y_1|$. Since $\rho_U$ is
$1$-Lipschitz,   we obtain
\begin{equation}
    |\nabla_{x_2-x_1}^x\nabla_{y_2-y_1}^y\ell_U^2(x_1,y_1) | 
  \le 5|x_2-x_1|\,|y_2-y_1| . \label{eq_tmp_ell2_1dif-3} 
\end{equation}
 From \eqref{eq-to-square} and using $
\ell_U(x_1,y_1)=\min_{i,j=1,2}\ell_U(x_i,y_j)$, we get 
\begin{align*}
\bigl|\nabla_{x_2-x_1}^x\ell_U^2(x_1,y_1)\bigr|
&\le  C|x_2-x_1|\,[ \ell_U(x_2,y_1) +\ell_U(x_1,y_1) ] \le 2 C |x_2-x_1|\ell_U(x_2,y_1) ,\\
\bigl|\nabla_{y_2-y_1}^y\ell_U^2(x_1,y_1)\bigr|
&\le  C|y_2-y_1| \,[ \ell_U(x_1,y_2) +\ell_U(x_1,y_1) ] \le 2 C |y_2-y_1|\ell_U(x_1,y_2) . 
\end{align*}
 Combining this with \eqref{eq_tmp_ell2_1dif-3} and     \eqref{eq_tmp_ell2_1dif-2},   we get 
  \begin{equation}
\frac{|\ell_U(x_1,y_1)^2\ell_U(x_2,y_2)^2
 -\ell_U(x_1,y_2)^2\ell_U(x_2,y_1)^2 | }{|x_2-x_1||y_2-y_1|  }  \lesssim \ell_U(x_1,y_1)^2+ \ell_U(x_1,y_2) \ell_U(x_2,y_1) . 
  \end{equation}
  The required inequality \eqref{eq_ell_mLip} then follows directly, since its left-hand side equals  
  \begin{equation}
  \frac{|\ell_U(x_1,y_1)^2\ell_U(x_2,y_2)^2
 -\ell_U(x_1,y_2)^2\ell_U(x_2,y_1)^2 | }{ \ell_U(x_1,y_1)\ell_U(x_2,y_2)
 +\ell_U(x_1,y_2)\ell_U(x_2,y_1)   } \ ,
  \end{equation}
  and $\ell_U(x_1,y_1)\ell_U(x_2,y_2) \ge \ell_U(x_1,y_1)^2$.

\medskip
\noindent
\underline{Step 2.}  It remains to prove (i) and (ii).  The main tool is the following inequality: for any positive reals $a,b$, 
 \begin{equation}
  \Bigl|  \log\frac{a}{b} \Bigr|
=2\operatorname{arsinh} \Bigl(  \frac{|a-b|}{2\sqrt{a b}}\Bigr)  
\le 2\log \Bigl(  
1+\frac{|a-b|}{\sqrt{ab}}\Bigr), \label{eq_log-dif}
 \end{equation}  
where $\operatorname{arcsinh} (t) = \log (t + \sqrt{1+t^2} )$.

We show the second inequality in (i), since the first one follows from \eqref{eq_log-dif} and \eqref{eq_ell_Lip} directly.  By the definition of $\ell_U$,   we estimate  
$\log \frac{\ell_U(x,y_2)(1\vee|x-y_1|)}{\ell_U(x,y_1)(1\vee|x-y_2|)}$. to apply \eqref{eq_log-dif}, we shall show that,
\begin{align}
&\bigl|\ell_U(x,y_2)(1\vee|x-y_1|)-\ell_U(x,y_1)(1\vee|x-y_2|)\bigr|\\
&\quad=\rho_U(x)\,
\frac{\bigl|\rho_U(y_2)(1\vee|x-y_1|^2)-\rho_U(y_1)(1\vee|x-y_2|^2)\bigr|}
{\ell_U(x,y_2)(1\vee|x-y_1|)+\ell_U(x,y_1)(1\vee|x-y_2|)} \lesssim \rho_U(x)|y_2-y_1|. \label{eq-l-abs-1}
\end{align} 
By exchanging $y_1,y_2$, we may assume $|x-y_1|\le |x-y_2|$.
Since $\rho_U$ and $y\mapsto 1\vee|x-y|$ are $1$-Lipschitz, \eqref{eq_ell} gives
\begin{align*}
&\bigl|\rho_U(y_2)(1\vee|x-y_1|^2)-\rho_U(y_1)(1\vee|x-y_2|^2)\bigr|\\
&\quad\le |y_2-y_1|\bigl[(1\vee|x-y_1|)^2
  +\rho_U(y_1)\bigl((1\vee|x-y_1|)+(1\vee|x-y_2|)\bigr)\bigr]\\
&\quad\le |y_2-y_1|\bigl[(1\vee|x-y_1|)+2\rho_U(y_1)\bigr](1\vee|x-y_2|)\\
&\quad\lesssim |y_2-y_1|\ell_U(x,y_1)(1\vee|x-y_2|).
\end{align*}
Plugging this bound proves \eqref{eq-l-abs-1}. Substituting \eqref{eq-l-abs-1} \eqref{eq_log-dif} into  proves the required bound. 
 
\medskip
\noindent
\underline{Step 3.} We now prove assertion (ii).
The absolute mixed difference of~$\log\ell_U$ is~$|\log A|$. Applying~\eqref{eq_log-dif} to the numerator and denominator of~$A$ and then using~\eqref{eq_ell_mLip} gives the first inequality in (ii).

For the second inequality, we will use
\begin{equation}\label{eq-mixed-abs}
\textstyle
\Bigl|(1\vee|x_1-y_1|)(1\vee|x_2-y_2|)
     -(1\vee|x_1-y_2|)(1\vee|x_2-y_1|)\Bigr|
\le |x_2-x_1|\,|y_2-y_1|.
\end{equation}
The bound is trivial if $x_1=x_2$ or $y_1=y_2$.
If $x_i\ne y_j$ for all $i,j$, identify $\mathbb Z^2$ with a subset
of $\mathbb C$ and use the reverse triangle inequality together with
\[
(x_1-y_1)(x_2-y_2)-(x_1-y_2)(x_2-y_1)
=(x_1-x_2)(y_1-y_2).
\]
Otherwise, relabel the points so that~$x_1=y_1$. Since both displacements are nonzero, the second product in~\eqref{eq-mixed-abs} equals~$|x_2-x_1|\,|y_2-y_1|$, and the first satisfies
\begin{equation}
1\vee|x_2-y_2|
\le |x_2-x_1|+|y_2-y_1|
\le 2|x_2-x_1|\,|y_2-y_1|\,.
\end{equation}
The absolute difference of the two products is therefore at most~$|x_2-x_1|\,|y_2-y_1|$.

Let $ B: =\frac{(1\vee|x_1-y_1|)(1\vee|x_2-y_2|)} {(1\vee|x_1-y_2|)(1\vee|x_2-y_1|)}$. 
The left-hand side of the second inequality in (ii) is
$|\log( A/B )|$. Exchanging $y_1$ and $y_2$ if necessary,
we may assume $A\le 1$.
By \eqref{eq_ell_mLip} and \eqref{eq-mixed-abs},
\begin{align*} 
|A -B|
& \le A |1-B|+B|A -1|\\
& \lesssim |x_2-x_1|\,|y_2-y_1|
\Bigl[
\frac{A }{(1\vee|x_1-y_2|)(1\vee|x_2-y_1|)}
+\frac{B}{\ell_U(x_1,y_2)\ell_U(x_2,y_1)}
\Bigr] \\
&\lesssim
\frac{ |x_2-x_1|\,|y_2-y_1|}
     {(1\vee|x_1-y_2|)(1\vee|x_2-y_1|)} \, A.
\end{align*}
For the last bound, the second term in brackets is at most the first,
since $\ell_U(x_i,y_i)\ge 1\vee|x_i-y_i|$ for $i=1,2$.
Dividing by $\sqrt{A B}$ and using the definition of $B$ gives
\[ 
\frac{|A -B|}{\sqrt{A B}}
\lesssim
\frac{|x_2-x_1|\,|y_2-y_1|}
     {\prod_{i,j=1}^{2}(1\vee|x_i-y_j|)^{1/2}} \, 
 A   ^{1/2}.
\]
The second inequality in (ii) now follows from \eqref{eq_log-dif}. This completes the proof. 
\end{proof}

  \subsection{First order differences}

We present the main lemma first.

Note that from   \eqref{eq_poten_asp} it follows that for all $e,f$ in $\mathbb{Z}^2$ with $|e|=|f|=1$,
\begin{equation}
 | \nabla_{e}\, \mathfrak{a}(x) | = O \Bigl(   \frac{1}{1+|x|}  \Bigr) \quad \text{ and }  \quad   | \nabla_{e}\nabla_{f}\, \mathfrak{a}(x) | = O \Bigl( \frac{1}{1+|x|^2}  \Bigr) . \label{eq_Dif_a}
\end{equation}

Our first Lemma gives  estimates for the  unit gradients. 
\begin{lemma}\label{lem_Dif_local}
  Unit gradients of the two kernels
 Whenever $x,y,y+e\in U$, with $|e|=1$,
 \begin{align}
   |\nabla_e ^{y}G_U(x,y)|
&\lesssim   \frac1{1\vee |x-y|}  \frac{\rho_U(x)}{\ell_U(x,y)}  ,\label{eq_Dif_G_local} \\
     |\nabla_e^{y}R_U(x,y)|
 &\lesssim \frac{1}{ \ell_U(x,y) }   \ , \quad    |\nabla_e^{y} \widetilde{R}_U (x,y)   |
  \lesssim \frac{\rho_U(x)}{ \ell_U(x,y)^2 } . \label{eq_Dif_R_local}  
\end{align} 
\end{lemma} 

The bounds in Lemma~\ref{lem_Dif_local} can be anticipated
by formally differentiating the leading terms and error scales
in Proposition~\ref{prop:GreenBnd}. The Lipschitz property
of $\rho_U$ and $\ell_U$ should give formally $|\nabla_{y} \rho_U(y)| \lesssim 1$ and $|\nabla_{y} \ell_U(x,y)| \lesssim 1$. Then for  \eqref{eq_Dif_G_local} follows,  differentiating formally the main term in \eqref{eq_GU-bnd-l}, we have 
\begin{equation} 
\begin{aligned}
\Bigl|\nabla_{y}\log
\frac{\ell_U(x,y)^2}{1\vee|x-y|^2}\Bigr|
&=
\Bigl|\nabla_{y}\log\Bigl(
1+\frac{\rho_U(x)\rho_U(y)}{1\vee|x-y|^2}
\Bigr)\Bigr|\\
&=
\frac{\rho_U(x)}{\ell_U(x,y)^2}
\Bigl|
\nabla_{y}\rho_U(y)
-\frac{\rho_U(y)}{1\vee|x-y|^2}
\nabla_{y}(1\vee|x-y|^2)
\Bigr|\\
&\le
\frac{\rho_U(x)}{\ell_U(x,y)^2}
\Bigl(1+\frac{2\rho_U(y)}{1\vee|x-y|}\Bigr) \lesssim
\frac{\rho_U(x)}
{(1\vee|x-y|)\ell_U(x,y)} 
\end{aligned} \end{equation}
and  differentiating formally the error term in \eqref{eq_GU-bnd-l},  we get 
\[ 
\left|\nabla_{y}\frac{\rho_U(x)\rho_U(y)}{\ell_U(x,y)^2}\right|
 \le \frac{\rho_U(x)}{\ell_U(x,y)^2}
 \Bigl[  |\nabla_{y}\rho_U(y)|
+ \frac{2\rho_U(y)}{\ell_U(x,y)}|\nabla_{y}\ell_U(x,y)|  \Bigr]  \lesssim \frac{\rho_U(x)}{\ell_U(x,y)^2}. 
\]
However, even this formal differentiation holds, the proof is not rigorous because the error control in Proposition \ref{prop:GreenBnd} is just a up to constant and not sharp. To over come this difficulty, we do need to use that $R_U$ is harmonic.

\begin{lemma}[Lawler–Limic, Theorem 6.3.8]\label{eq_harmonic_gradient_estimate}
  Let $D=D(x,L)$ with $L\geq 4$. If $F$ is defined on $D\cup\partial_{\mathrm{out}}D$ and harmonic in $D$, then
\begin{equation}
  |\nabla_e F(x)|\lesssim \frac{1}{L}  \bigl[  F(x) - \inf_{z \in D\cup\partial_{\mathrm{out}}D} F(z)  \bigr] \le \frac{2}{L}   \sup_{z \in D\cup\partial_{\mathrm{out}}D} | F(z) |
\end{equation} 
\end{lemma}

Now we are ready to present the proof of Proposition \ref{prop:DifBnd}.

 \begin{proof} [Proof of Proposition \ref{prop:DifBnd}]   
 A natural proof idea for control the difference $F(y_2)-F(y_1)$ is to choose a path  $(z_j)_{j=0}^{m}$   from  $y_1 =z_0$ to $y_2 =z_m$,   write the difference by telescoping 
\begin{equation}
   F(y_2)-F(y_1)= \sum_{j=0}^{m-1} F(z_{j+1}) - F(z_j) , \label{eq-telescoping}
\end{equation}
and then apply the unit gradient estimate to each $|F(z_{j+1}) - F(z_j)|$. Our  Lemma \ref{lem_Dif_local}  require the path  $(z_j)_{j=0}^{m}$ lies in $U$. We thus divide the proof into two cases, according to \eqref{eq:two-cases}:
\begin{itemize}
  \item If $|y_2-y_1|\le \frac{1}{4}[\rho_U(y_1) \wedge \rho_U(y_2) ]$, the shortest path from $y_1$ to $y_2$ in $\mathbb{Z}^2$ lies in $U$.
  \item If $|y_2-y_1|> \frac{1}{5}[\rho_U(y_1) \vee \rho_U(y_2) ]$, we just apply \eqref{eq_RU-bnd}  for $R_U(x,y_1)$ and $R_U(x,y_2)$, giving 
\begin{equation}
   \bigl|  \widetilde{R}_U(x,y_2)-\widetilde{R}_U(x,y_1) \bigr| 
 \lesssim   \,  \sum_{i=1}^{2} \frac{ \rho_U(x)  \rho_{U}(y_i)}{\ell_U(x,y_i)^2} . 
\end{equation}
This yields \eqref{eq_Dif_R_Bnd}.
\end{itemize}
   
 Thus it remains to treat the first case. 
Choose a  path $(z_j)_{j=0}^{m}$ from  $y_1=z_0 $ to $y_2=z_m$ that has the shortest length in $\mathbb{Z}^2$.   
It has
$m\leq 2|y_2-y_1|$ steps, and every vertex satisfies
$|z_j-y_1|\leq| y_2-y_1|  \le \rho_U(y_1) /4  $. In particular $z_j \in U$, $\rho_U(z_j) \asymp \rho_U(y_1) $ and  \eqref{eq_ell} gives 
\[     \ell_U(x,z_j) \asymp \ell_U(x,y_1) \quad \text{ uniformly in } 0\le j \le m.  \]  
By telescoping and using the gradient estimate for $R_U- g \log \ell_U$ in  Lemma \ref{lem_Dif_local}, we obtain  
\begin{align}
   \bigl|  \widetilde{R}_U(x,y_2)-\widetilde{R}_U(x,y_1) \bigr| 
     &\leq
    \sum_{j=0}^{m-1}
    \bigl|
        \nabla_{z_{j+1}-z_j}^{y} \widetilde{R} _U(x,z_j)    
    \bigr| \\
    &   \lesssim
     \sum_{j=0}^{m-1}  \frac{\rho_U(x)}{ \ell_U(x,z_j)^2} \lesssim \frac{|y_2-y_1| \rho_U(x)}
    { \ell_U(x,y_1)^2}   
\end{align}
This proves \eqref{eq_Dif_R_Bnd}. 

The exactly same argument gives the version for $R_{U^{\circ}}- g \log \ell_U$ in
Remark~\ref{rem:inner-boundary-estimates},
using the corresponding versions of
Proposition~\ref{prop:GreenBnd} and Lemma~\ref{lem_Dif_local}.
\end{proof}

We now give the rigorous proof of Lemma \ref{lem_Dif_local}. 

\begin{proof} [Proof of Lemma \ref{lem_Dif_local}] First of all, the second inequality in \eqref{eq_Dif_R_local}  implies the first one, because  Lemma \ref{lem:ell-elementary} (i) gives 
  \begin{equation} 
\bigl|\nabla_{e}^{y}\log\ell_U(x,y )\bigr| \lesssim 
   \frac{1}
  {[\ell_U(x,y ) \ell_U(x,y+e)]^{1/2}} \lesssim \frac{1}{\ell_U(x,y)}.
  \end{equation}
 Here we used $\ell_U(x,y ) \asymp \ell_U(x,y+e)$  since $|\ell_U(x,y )- \ell_U(x,y )| \le 2$ and both of them is greater than $1$.

 We complete the proof in four steps. First, we derive a preliminary upper bound
on $|\nabla_f^y R_U(x,y)|$ from the representation \eqref{eq_exit_rep}.
In Step~2, we prove both \eqref{eq_Dif_G_local} and \eqref{eq_Dif_R_local}
in the near-diagonal case of \eqref{eq:two-cases}.
In the other case, we prove the two estimates separately.

\medskip
\noindent
\underline{Step 1.} We first prove a weaker version of \eqref{eq_Dif_R_local}. If we directly apply Lemma \ref{eq_harmonic_gradient_estimate} and Proposition \ref{prop:GreenBnd} we do get certain control like  $|\nabla_e^{y}R_U(x,y)| \lesssim \frac{1}{\rho_U(y)} \log (\rho_U(y)+ |x-y|)$. However, the   representation \eqref{eq_exit_rep} gives a better control:
\[ |\nabla_e^{y}R_U(x,y)|
 \leq\mathbb E_x\bigl[ \bigl|\mathfrak{a}(X_{\tau_{U^{c}}}-y-e)-\mathfrak{a}(X_{\tau_{U^{c}}}-y)\bigr|\bigr] .\]
Applying \eqref{eq_Dif_a} at $x=X_{\tau_{U^{c}}}-y$, together with the fact $|X_{\tau_{U^{c}}}-y| \ge \rho_U (y) $, we obtain
\begin{equation}
  |\nabla_e^{y}R_U(x,y)|
   \lesssim\mathbb E_x \Bigl[ \frac1{1+|X_{\tau_{U^{c}}}-y|} \Bigr]
  \lesssim \frac{1}{ \rho_U(y)}.\label{eq-grad-R-weak}
\end{equation}

\medskip
\noindent
\underline{Step 2.} We now prove \eqref{eq_Dif_G_local}, and \eqref{eq_Dif_R_local}   for  the near-diagonal case $|x-y| \vee 1< \frac{1}{4}[ \rho_U(x) \wedge \rho_U(y)]$. 
Since $G_U=R_U-\mathfrak{a}$, Step 1, and \eqref{eq_Dif_a}, imply  
\begin{align}
  |\nabla_f^{y}G_U(x,y)|
 & \leq|\nabla_f^{y}R_U(x,y)|+| \nabla_{f} a(y-x)| \\
  &  \lesssim\frac1{\rho_U(y)}+\frac1{1\vee |x-y|}
  \lesssim\frac1{1\vee |x-y|} .\label{eq:grad-G-1}
\end{align} 
This shows \eqref{eq_Dif_G_local}, since we have $\ell_U(x,y) \asymp  \rho_U(y) \asymp \rho_U(x)$ which implies  $\frac{\rho_U(x)}{ \ell_U(x,y) }=\Theta(1)$.

By \eqref{eq-grad-R-weak}, we have $ |\nabla_e^{y}R_U(x,y)|\lesssim \frac{1}{\rho_U(y)} \lesssim \frac{1}{\ell_U (x,y)} $. 
Using assertion (i) in Lemma  \ref{lem:ell-elementary}, as well as $\ell_U(x,y) \asymp \ell_U(x,y+e)$, gives 
\[ |\nabla_e^{y} \widetilde{R}  _U(x,y) | \lesssim |\nabla_e^{y}  R_U(x,y) |+|\nabla_e^{y}  \log  \ell_U(x,y)   | \lesssim  \frac{1}{\ell_U(x,y)} \]
 This implies    \eqref{eq_Dif_R_local} since we have again $\frac{\rho_U(x)}{ \ell_U(x,y) }=\Theta(1)$. 

 \medskip
\noindent
\underline{Step 3.}
By \eqref{eq:two-cases}, it suffices to treat the case $|x-y| \vee 1 \ge \frac{1}{5}[ \rho_U(x) \vee \rho_U(y)]$.  

We  now prove \eqref{eq_Dif_G_local}. 
If $\rho_U(y)>100$, and $|x-y| \ge {\rho_U(y)}/{5} $,  
  the ball $D(y,\rho_U(y)/10)$ avoids $x$. So $G_U(x,\cdot)$ is harmonic in $D(y,\rho_U(y)/10)$, and we can
apply the gradient estimate Lemma \ref{eq_harmonic_gradient_estimate}. Together with \eqref{eq_Green_asp},  this yields 
\begin{equation}
    |\nabla_e^{y}G_U(x,y)|
   \lesssim \frac1{\rho_U(y)}   G_U(x,y)   \lesssim \frac1{\rho_U(y)}
  \frac{\rho_U(x)\rho_U(y)}{ 1\vee |x-y| ^2}
  \lesssim  \frac1{1\vee |x-y|}  \frac{\rho_U(x)}{\ell_U(x,y)}  
\end{equation}
Here we used $\ell_U(x,y) \asymp 1\vee |x-y|$.    

If $\rho_U(y)\le 100$   then $\rho_U(y+e)\leq 110$. The trivial bound and   \eqref{eq_Green_asp} imply 
\begin{equation}
  |\nabla_e^{y}G_U(x,y)|
   \leq G_U(x,y+e)+G_U(x,y) 
   \lesssim\frac{\rho_U(x) }{(1+|x-y|)^2}  \lesssim  \frac1{1\vee |x-y|}  \frac{\rho_U(x)}{\ell_U(x,y)}  
\end{equation}
 This completes the proof of \eqref{eq_Dif_G_local} for all $x,y,y+e$ in $U$.

 \medskip
\noindent
\underline{Step 4.} It remains to show the second inequality in   \eqref{eq_Dif_R_local}  for  the case $|x-y| \vee 1 \ge \frac{1}{5}[ \rho_U(x) \vee \rho_U(y)]$. We claim that 
\begin{equation}
| \nabla_e^{y}(\mathfrak{a}(x-y) - g \log \ell_U (x,y)) | \lesssim  \frac1{1\vee |x-y|}  \frac{\rho_U(x)}{\ell_U(x,y)} . \label{eq:grad-a-l-1}
\end{equation}  
Combining   
 with the identity $R_U - g \log \ell_U = (\mathfrak{a} - g \log \ell_U ) + G_U$   and  \eqref{eq_Dif_G_local}, we obtain 
\begin{align}
|\nabla_e^{y} \widetilde{R}_U(x,y) |  \lesssim   \frac1{1\vee |x-y|}  \frac{\rho_U(x)}{\ell_U(x,y)}    \lesssim \frac{ \rho_U(x)}{\ell_U(x,y)^2}  
\end{align}
because $1 \vee |x-y| \asymp \ell_U(x,y)$. 
 
To prove \eqref{eq:grad-a-l-1}  
 note that $
\mathfrak{a} (x-y)-g\log\ell_U(x,y)
= \mathfrak{a} (x-y)-g \log(1\vee|x-y|) 
 - g \log \frac{\ell_U(x,y)}{1 \vee |x-y|}$. 
From \eqref{eq_poten_asp},  it follows that 
\begin{equation}
    \bigl| \nabla_e^y\bigl(\mathfrak{a} (x-y)-g\log (1\vee |x-y|)\bigr) \bigr| \lesssim \frac{1}{1 \vee |x-y|^2}   \label{eq-grad-a-l-1}
\end{equation}
From Lemma \ref{lem:ell-elementary} (i), since $ \ell_U(x,y) \asymp \ell_U(x,y+e)$, it follows that  
\begin{equation} 
\Bigl|
\nabla_e^y   \log \frac{\ell_U(x,y)}{1 \vee |x-y|}
\Bigr|   \lesssim
\frac{1}{1\vee|x-y| } \frac{\rho_U(x)}{\ell_U(x,y)}  \label{eq-grad-a-l-2} 
\end{equation}  Thus \eqref{eq:grad-a-l-1} follows from \eqref{eq-grad-a-l-1} and  \eqref{eq-grad-a-l-2}. This completes  the proof of Lemma \ref{lem_Dif_local}.

 \medskip
\noindent
\underline{Step 5.} 
For the version in Remark~\ref{rem:inner-boundary-estimates},
Step~1 uses
$\rho_U(y)\le1+\dist(y,(U^\circ)^c)$
to obtain $|\nabla_e^yR_{U^\circ}(x,y)|
\lesssim \E_x [\frac{1}{1+|X_{\tau_{(U^\circ)^c}}-y|}]
\lesssim \frac{1}{\rho_U(y)},$
which is the same as in \eqref{eq-grad-R-weak}.
In Step~3, when $\rho_U(y)>100$, the ball $D(y,\rho_U(y)/10)$
and its external boundary lie in $U^\circ$. Since
$G_{U^\circ}\le G_U$ and~\eqref{eq_Green_asp},  so
Lemma~\ref{eq_harmonic_gradient_estimate} still applies. 
Steps~2 and~4 apply with the same replacements.
\end{proof}

\subsection{Second order differences}

We first estimate mixed second differences for unit lattice vectors.

\begin{lemma}\label{lem_2Dif_local}
Whenever~$x,x+e,y,y+f\in U$ and~$e,f$ are unit lattice vectors,
\begin{align}
\bigl|\nabla_e^x\nabla_f^y R_U(x,y)\bigr|
&\le \frac{C}{\ell_U(x,y)^2}  \ ,\label{eq_2Dif_centered_local}\\
\bigl|\nabla_e^x\nabla_f^y G_U(x,y)\bigr|
&\le \frac{C}{1\vee|x-y|^2}\,.\label{eq_2Dif_G_local}
\end{align}
where~$C$ depends only on~$K_U$.
\end{lemma}

Not as in Lemma \ref{lem_Dif_local},  the mixed second differences of~$R_U$ and~$g\log\ell_U$ each satisfy the required~$O(\ell_U(x,y)^{-2})$ bound, so they are   estimated separately here.

\begin{proof}[Proof of Proposition~\ref{prop:Dif2Bnd}]
The claim is immediate if either $|x_2-x_1|$ or $|y_2-y_1|$ vanishes.

Consider the near-diagonal case
$|x_2-x_1|\le\rho_U(x_1)/4$ and~$|y_2-y_1|\le\rho_U(y_1)/4$ first. 
 Choose shortest nearest-neighbor paths~$(z_i)_{i=0}^k$ and~$(w_j)_{j=0}^m$ from~$x_1$ to~$x_2$ and from~$y_1$ to~$y_2$. Their lengths satisfy~$k\le2|x_2-x_1|$ and~$m\le2|y_2-y_1|$, and their vertices satisfy~$|z_i-x_1|\le|x_2-x_1|$ and~$|w_j-y_1|\le|y_2-y_1|$. Thus both paths lie in~$U$, the boundary distances along each path are comparable to their endpoint values, and~\eqref{eq_ell} gives~$\ell_U(z_i,w_j)\asymp\ell_U(x_1,y_1)$ uniformly in~$i,j$. By   telescoping as in \eqref{eq-telescoping} twice and using~\eqref{eq_2Dif_centered_local}, we get 
\begin{align*}
 \Bigl| \nabla_{x_2-x_1}^x\nabla_{y_2-y_1}^y
 \widetilde{R}_U (x_1,y_1) \Bigr|  
&\lesssim \sum_{i=0}^{k-1}\sum_{j=0}^{m-1}
\left|\nabla_{z_{i+1}-z_i}^x\nabla_{w_{j+1}-w_j}^y
 \widetilde{R}_U(z_i,w_j)\right|\\
&\lesssim  \sum_{i=0}^{k-1}\sum_{j=0}^{m-1} \frac{1}{\ell_U(z_i,w_j)^2}   \lesssim\frac{|x_2-x_1||y_2-y_1|}{\ell_U(x_1,y_1)^2}
\,.
\end{align*}
In this range, neither displacement $|x_2-x_1|$ or $|y_2-y_1|$ is truncated at any endpoint in~\eqref{eq_Dif2_centered}, so the last bound proves \eqref{eq_Dif2_centered}. 

It remains to consider the case 
$|x_2-x_1|> \frac{1}{5}[\rho_U(x_1) \vee \rho_U(x_2)]$ by \eqref{eq:two-cases}. The other case $|y_2-y_1|> \frac{1}{5}[\rho_U(y_1) \vee \rho_U(y_2)]$ is symmetry.  Just
 applying~\eqref{eq_Dif_R_Bnd} separately at~$x_1,x_2$ yields 
\[  \bigl| \nabla_{x_2-x_1}^x\nabla_{y_2-y_1}^y
 \widetilde{R}_U(x_1,y_1)\bigr|   \lesssim\sum_{i,j=1}^2
\frac{\rho_U(x_i)\bigl(|y_2-y_1|\wedge\rho_U(y_j)\bigr)}
     {\ell_U(x_i,y_j)^2}
\,,\] 
which proves~\eqref{eq_Dif2_centered} in this case. This concludes Proposition~\ref{prop:Dif2Bnd}.  

The proof also gives the version in
Remark~\ref{rem:inner-boundary-estimates},
using the version of \eqref{eq_2Dif_centered_local} for $R_{U^\circ}$
and the version of \eqref{eq_Dif_R_Bnd} for $R_{U^\circ}-g\log\ell_U$.
The estimates for $\log\ell_U$ remain unchanged.
\end{proof}

\smallskip

\begin{proof}[Proof of Lemma \ref{lem_2Dif_local}]
First of all, we state an immediate consequence of  Lemma \ref{lem:ell-elementary} (ii): 
\begin{equation} 
\bigl|\nabla_e^x\nabla_f^y\log\ell_U(x,y)\bigr|
 \lesssim \frac{1}{\ell_U(x,y)^2}
\end{equation}
Since $\ell_U(x,y) \asymp \ell_U(x+e,y+f)$ for all $e,f$ with $|e| \le 1, |f| \le 1$. 

  We then prove a weaker form of the first inequality in~\eqref{eq_2Dif_centered_local}, as in the proof of Lemma~\ref{lem_Dif_local}. 
Since $R_U(z,y)$ in harmonic in $U$ for both $z$ and $y$,
the  gradient $z\mapsto\nabla_f^yR_U(z,y)$ is   harmonic in~$U$. If~$\rho_U(x)\ge10$, let $D=D(x,\rho_U(x)/2)$. Applying Lemma~\ref{eq_harmonic_gradient_estimate} in $D$ and using~\eqref{eq-grad-R-weak}, we get
\begin{equation}
   \bigl|\nabla_e^x\nabla_f^yR_U(x,y)\bigr| \lesssim \frac{1}{\rho_U(x)}  \sup_{z\in D\cup\partial_{\mathrm{out}}D} |\nabla_f^yR_U(z,y)|
  \lesssim\frac{1}{\rho_U(x)\rho_U(y)}  .
  \label{eq:2diff-R-weak}
\end{equation}
If~$\rho_U(x)\le 10$, using $|\nabla_e F(x)| \le | F(x+e)| + |F(x)|$ and applying \eqref{eq-grad-R-weak} yield  the same bound.

  \medskip
\noindent
\underline{Step 1.}
Consider the near-diagonal case 
 $|x-y| \vee 1 <  \frac{1}{4}   [\rho_U(x) \wedge  \rho_U(y) ] $.  Then we have $\ell_U(x,y) \asymp \rho_U(x) \asymp \rho_U(y)$. Consequently, \eqref{eq:2diff-R-weak} implies   \eqref{eq_2Dif_centered_local}. Moreover,  since 
 \[ \bigl|\nabla_e^x\nabla_f^y G_U(x,y)\bigr| \le \bigl|\nabla_e^x\nabla_f^y R_U(x,y)\bigr| + \bigl|\nabla_e^x\nabla_f^y \mathfrak{a}(x-y)\bigr| \]
\eqref{eq:2diff-R-weak} and \eqref{eq_Dif_a} imply the   bound~\eqref{eq_2Dif_G_local}. 

\medskip
\noindent
\underline{Step 2.}
By \eqref{eq:two-cases}, it remains to treat the case  $|x-y| \vee 1 \ge \frac{1}{5}   [\rho_U(x) \vee \rho_U(y) ] $.

Suppose first that $\rho_U(x)\ge100$. Hence $|x-y| \ge  \frac{1}{5} \rho_U(x) \ge 20$.  Then the function~$z\mapsto\nabla_f^yG_U(z,y)$ is harmonic in~$D=D(x,\rho_U(x)/10)$. Lemma~\ref{eq_harmonic_gradient_estimate} and~\eqref{eq_Dif_G_local} yield
\begin{align}
\bigl|\nabla_e^x\nabla_f^yG_U(x,y)\bigr| &\lesssim \frac{1}{\rho_U(x)}
\sup_{z\in D\cup\partial_{\mathrm{out}}D} \bigl|\nabla_f^yG_U(z,y) \bigr|\\
&
\lesssim\frac{1}{\rho_U(x)}
\sup_{z\in D\cup\partial_{\mathrm{out}}D}
\frac{\rho_U(z)}{(1\vee|z-y|)\ell_U(z,y)}
\lesssim\frac{1}{|x-y|^2}
\,, \label{eq:2diff-G-11}
\end{align}
since~$\rho_U(z)\asymp\rho_U(x)$ and~$|z-y|\asymp|x-y|$ on~$D\cup\partial_{\mathrm{out}}D$.
For~$\rho_U(x)<100$, using $|\nabla_e F(x)| \le |F(x+e)| + |F(x)|$ and applying~\eqref{eq_Dif_G_local} at~$x,x+e$ and \eqref{eq_ell} gives the same bound.

Finally, since $R_U=G_U+\mathfrak a$,   \eqref{eq_Dif_a} and \eqref{eq:2diff-G-11} give  the bound for~$R_U$ in~\eqref{eq_2Dif_centered_local}, because~$\ell_U(x,y)^2\asymp|x-y|^2$ in this case.

\medskip
\noindent
\underline{Step 3.}
For the version in Remark~\ref{rem:inner-boundary-estimates},
the balls $D(x,\rho_U(x)/2)$ with $\rho_U(x)\ge10$
and $D(x,\rho_U(x)/10)$ with $\rho_U(x)\ge100$,
together with their external  boundaries, lie in $U^\circ$.
Thus Lemma~\ref{eq_harmonic_gradient_estimate} still applies.
As shown in the proof of Lemma~\ref{lem_Dif_local},
\eqref{eq-grad-R-weak} holds for $R_{U^\circ}$
and~\eqref{eq_Dif_G_local} holds for $G_{U^\circ}$.
We use these bounds in the derivations of
\eqref{eq:2diff-R-weak} and~\eqref{eq:2diff-G-11},
respectively, keeping $\rho_U$ and $\ell_U$ unchanged. 
The remaining arguments are unchanged.
\end{proof}

\subsection{Proof of the corollaries}

Only in this subsection, we write 
\begin{equation}
\widetilde R_{U^\circ; U}(x,y)
:=R_{U^\circ}(x,y)-g\log\ell_U(x,y),
\qquad x,y\in U.
\end{equation}

\begin{proof}[Proof of Corollary~\ref{prop:L2-nprm-phi:old}]
All implicit constants depend only on $K_U,\kappa$.
For $x,y\in U$, the covariance formula \eqref{eq-covariance-binding} and
\eqref{eq_exit_rep} give
\[
\E\bigl[\varphi^{D\mid\partial_{\mathrm{in}}U}_{x}
        \varphi^{D\mid\partial_{\mathrm{in}}U}_{y}\bigr]
=G_D(x,y)-G_{U^\circ}(x,y)
=R_D(x,y)-R_{U^\circ}(x,y).
\]
Fix $x_1,x_2,y_1,y_2\in U$. Taking the mixed second difference and using
\eqref{eq_tilde_R_G}, we obtain
\begin{align}
&\E\Bigl[
  \bigl(\varphi^{D\mid\partial_{\mathrm{in}}U}_{x_1}
 -\varphi^{D\mid\partial_{\mathrm{in}}U}_{x_2}\bigr)
  \bigl(\varphi^{D\mid\partial_{\mathrm{in}}U}_{y_1}
  -\varphi^{D\mid\partial_{\mathrm{in}}U}_{y_2}\bigr)\Bigr]
-g\log\frac{\ell_{U}(x_1,y_2)\ell_{U}(x_2,y_1)}
  {\ell_{U}(x_1,y_1)\ell_{U}(x_2,y_2)}\\
&\qquad=
\nabla_{x_2-x_1}^{x}\nabla_{y_2-y_1}^{y}
  (R_D-\widetilde R_{U^\circ;U})(x_1,y_1). 
\label{eq-four-points-Phi}
\end{align}

\medskip
\noindent
\underline{Step 1.}  We claim that by  Proposition \ref{prop:Dif2Bnd} we have   
\begin{equation}
  \bigl|\nabla_{x_2-x_1}^{x}\nabla_{y_2-y_1}^{y}
\widetilde R_{U^\circ;U}(x_1,y_1) \bigr|
  \lesssim 1\wedge
 \frac{|x_2-x_1|\,|y_2-y_1|}
 {\prod_{i,j=1}^{2}\ell_{U}(x_i,y_j)^{1/2}}. \label{eq-desired-r}
\end{equation}
 By Remark~\ref{rem:inner-boundary-estimates},
\eqref{eq_Dif2_centered} applies to
$\widetilde R_{U^\circ;U}$, with $\rho_U$ and $\ell_U$
on the right-hand side.

We then verify the error term in \eqref{eq_Dif2_centered} is dominated by the right-hand side in \eqref{eq-desired-r}. Using 
$\rho_{U}(x_i)\vee\rho_{U}(y_j)\lesssim\ell_{U}(x_i,y_j)$
from~\eqref{eq_ell}, we estimate each summand in~\eqref{eq_Dif2_centered}:
\begin{align}
&\frac{\bigl(|x_2-x_1|\wedge\rho_{U}(x_i)\bigr)
 \bigl(|y_2-y_1|\wedge\rho_{U}(y_j)\bigr)}
 {\ell_{U}(x_i,y_j)^2} \lesssim
\Bigl( 1\wedge\frac{|x_2-x_1|}{\ell_{U}(x_i,y_j)} \Bigr)  \Bigl(  
 1\wedge\frac{|y_2-y_1|}{\ell_{U}(x_i,y_j)} \Bigr) \\
&\quad\lesssim  \frac{|x_2-x_1| } { \ell_{U}(x_i,y_j)+2|x_2-x_1| } 
  \frac{ |y_2-y_1|}
  {  \ell_{U}(x_i,y_j)+2|y_2-y_1| } \lesssim  1\wedge
 \frac{|x_2-x_1|\,|y_2-y_1|}
 {\prod_{i,j=1}^{2}\ell_{U}(x_i,y_j)^{1/2}}.   \label{eq-desired-r-1}
\end{align} 
Here we used $\min\{1,t\} \asymp \frac{t}{2+t}$ for $t>0$; and to justify the last inequality, note that the Lipschitz property~\eqref{eq_ell_Lip}   gives
\begin{align}
\prod_{k,l=1}^{2}\ell_{U}(x_k,y_l)
&\le \ell_{U}(x_i,y_j)
     \bigl[\ell_{U}(x_i,y_j)+2|x_2-x_1|+2|y_2-y_1|\bigr]\\
&\qquad{}\times
     \bigl[\ell_{U}(x_i,y_j)+2|x_2-x_1|\bigr]
     \bigl[\ell_{U}(x_i,y_j)+2|y_2-y_1|\bigr]\\
&\le \bigl[\ell_{U}(x_i,y_j)+2|x_2-x_1|\bigr]^2
     \bigl[\ell_{U}(x_i,y_j)+2|y_2-y_1|\bigr]^2. \label{eq-desired-r-2}
\end{align}  
Combining~\eqref{eq-desired-r-1} with~\eqref{eq_Dif2_centered},
as extended in Remark~\ref{rem:inner-boundary-estimates},
gives~\eqref{eq-desired-r}.

\medskip
\noindent
\underline{Step 2.} Since we do not assume condition \eqref{eq-cond-H} on $D$, we  estimate the contribution of $R_D$ in \eqref{eq-four-points-Phi} directly. 
As in the proof of \eqref{eq-grad-R-weak}, the potential-kernel representation
\eqref{eq_exit_rep} and the potential-kernel estimates give
\[
\sup_{z\in D}|R_D(z,y_2)-R_D(z,y_1)|
=\sup_{z\in D}\left|\E_z\!\left[
  \mathfrak a(X_{\tau_{D^c}}-y_2)-\mathfrak a(X_{\tau_{D^c}}-y_1)
\right]\right|
\lesssim\frac{|y_2-y_1|}{\dist(U,D^c)}.
\]
In the inequality we used
 \eqref{eq_poten_asp}, and the inequality that $|\log(1+a)-\log(1+b)| \lesssim \frac{|b-a|}{1+\min\{a,b\}}$ for all  $a,b>0$.  We then claim that  
\begin{equation}
  \bigl|\nabla_{x_2-x_1}^{x}\nabla_{y_2-y_1}^{y}R_D(x_1,y_1)\bigr|
  \lesssim
  \frac{|x_2-x_1|\,|y_2-y_1|}{\dist(U,D^c)^2} \lesssim 
  1\wedge
  \frac{|x_2-x_1|\,|y_2-y_1|}
  {\prod_{i,j=1}^{2}\ell_U(x_i,y_j)^{1/2}}. \label{eq-2diff-R-D}
\end{equation} 
Here in the second inequality, we used $\ell_U(x_i,y_j)\lesssim\diam(U) \le\kappa\,\dist(U,D^c)$. 

To show the first inequality in \eqref{eq-2diff-R-D}, suppose first that
$0<|x_2-x_1|\le\dist(U,D^c)/16$.
Choose a shortest lattice path $(z_j)_{j=0}^{m}$ from
$x_1=z_0$ to $x_2=z_m$.
Then $m\le2|x_2-x_1|$ and
$|z_j-x_1|\le|x_2-x_1|$, so the ball $D(z_j, \dist(U,D^c)/4)$ lies in $D$ for each $j$. 
The function $R_D(\cdot,y_2)-R_D(\cdot,y_1)$ is harmonic in $D$. As in the proof of \eqref{eq:2diff-R-weak},
applying Lemma~\ref{eq_harmonic_gradient_estimate}     gives 
\begin{align}
 &|
\nabla_{z_{j+1}-z_j}^{x}
\bigl(R_D( z_{j},y_2)-R_D(z_{j},y_1)\bigr) 
 |\\
&\qquad\lesssim
\frac{1}{\dist(U,D^c)}
\sup_{z\in D}|R_D(z,y_2)-R_D(z,y_1)|
\lesssim
\frac{|y_2-y_1|}{\dist(U,D^c)^2}.
\end{align} 
Telescoping along $(z_j)_{j=0}^{m}$ as in \eqref{eq-telescoping} and using $m \le 2 |x_1-x_2|$ yields \eqref{eq-2diff-R-D} for this case.
If $|x_2-x_1|>\dist(U,D^c)/16$, the same bound follows directly
by bounding the mixed second difference by
$2\sup_{z\in D}|R_D(z,y_2)-R_D(z,y_1)|$. This justify  \eqref{eq-2diff-R-D}.

In the end, combining \eqref{eq-2diff-R-D} and \eqref{eq-desired-r}
with \eqref{eq-four-points-Phi} proves
\eqref{eq:L2-phi-mixed:old}.
\end{proof}

\smallskip

\begin{proof}[Proof of Proposition~\ref{prop:L2-norm-phi}]
All constants below depend only on $K_U,\kappa$.
 
The second assertion follows immediately. Note that   
the logarithm
in~\eqref{eq:L2-phi-mixed:old} equals
$-\nabla_{x_2-x_1}^x\nabla_{y_2-y_1}^y\log\ell_U(x_1,y_1)$.
Combining~\eqref{eq:L2-phi-mixed:old} with the  
Lemma~\ref{lem:ell-elementary}(ii) on $U$ gives
\begin{align*}
&\Bigl|\E\Bigl[
 \bigl(\varphi_{x_1}^{D\mid\partial_{\mathrm{in}}U}  -\varphi_{x_2}^{D\mid\partial_{\mathrm{in}}U}\bigr)
 \bigl(\varphi_{y_1}^{D\mid\partial_{\mathrm{in}}U}
      -\varphi_{y_2}^{D\mid\partial_{\mathrm{in}}U}\bigr)\Bigr]\Bigr|\\
&\qquad\le
2g\log\Bigl(1+C\frac{|x_2-x_1|\,|y_2-y_1|} {\prod_{i,j=1}^{2}\ell_U(x_i,y_j)^{1/2}}\Bigr) 
 +2gC\Bigl(1\wedge\frac{|x_2-x_1|\,|y_2-y_1|}  {\prod_{i,j=1}^{2}\ell_U(x_i,y_j)^{1/2}}\Bigr).
\end{align*}
Combining with the fact $\log(1 + Cx) + C  \min\{1, x\} \le \log(1 + C'  x) $ where $ C'  = (1 + C)e^{C } - 1 $, the required inequality
 \eqref{eq:L2-phi-mixed} follows.

For~\eqref{eq:L2-phi-variance}, the case $x=y$ is immediate.
For distinct $x,y\in U$, take $(x_1,x_2,y_1,y_2)=(x,y,x,y)$
in~\eqref{eq:L2-phi-mixed:old}.  
Since $\ell_U(x,y)^2=|x-y|^2+
\rho_U(x)\rho_U(y)$,
Corollary~\ref{prop:L2-nprm-phi:old} gives
\begin{align*}
&\Big|\E\Bigl[
  \bigl(\varphi_x^{D\mid\partial_{\mathrm{in}}U}
  - \varphi_y^{D\mid\partial_{\mathrm{in}}U}\bigr)^2\Bigr]
 -g\log\frac{|x-y|^2+\rho_U(x)\rho_U(y)}
  {\ell_U(x,x)\ell_U(y,y)}\Big| \le C\Big(1\wedge
    \frac{|x-y|^2}{\rho_U(x)\rho_U(y)}\Big).
\end{align*}
Here we used 
$ \ell_U(x,y)
 \bigl[\ell_U(x,x)\ell_U(y,y)\bigr]^{1/2}
\ge \rho_U(x)\rho_U(y)$. 

To replace $\ell_U(x,x)$ by $\rho_U(x)$, we calculate  
\begin{align}
2\log\frac{\ell_U(x,x)\ell_U(y,y)}
         {\rho_U(x)\rho_U(y)}
 &= \sum_{z\in\{x,y\}}
       \log\bigl(1+\rho_U(z)^{-2}\bigr) \le  \frac{1}{\rho_U(x)^2}  +\frac{1}{\rho_U(y)^2} \\
 & \lesssim  \frac{|x-y|^2}{\ell_U(x,y)^2} \asymp  1\wedge
\frac{|x-y|^2}{\rho_U(x)\rho_U(y)} .\label{eq_ell-to-rho}
\end{align}
The triangle inequality yields~\eqref{eq:L2-phi-variance}. Here in the first inequality \eqref{eq_ell-to-rho}, we used that   
 for $x \in U$, $\ell_U(x,y)^2 \lesssim \rho_U(x)^2|x-y|^2$ and $\ell_U(x,y)^2 \lesssim \rho_U(y)^2|x-y|^2$,, because  $\rho_U(x) \rho_U(y) \le \rho_U(x)^2 +\rho_U(x) |x-y| $ and  $\rho_U(x) \ge 1 $, $|x-y|\ge 1$.  This completes the proof.
\end{proof}

\smallskip 
\begin{proof}[Proof of Corollary~\ref{cor:label}]
All implicit constants depend only on $K_U$.
For $x_1,x_2,y_1,y_2\in U$, the DGFF covariance identity and
\eqref{eq_tilde_R_G} give
\begin{align}
&\E\bigl[(h^U_{x_1}-h^U_{x_2})(h^U_{y_1}-h^U_{y_2})\bigr] - 
g\nabla_{x_2-x_1}^{x}\nabla_{y_2-y_1}^{y}
  \log\frac{\ell_U(x_1,y_1)}{1\vee|x_1-y_1|}\notag\\
&\qquad = \nabla_{x_2-x_1}^{x}\nabla_{y_2-y_1}^{y}\widetilde R_U(x_1,y_1)
-\nabla_{x_2-x_1}^{x}\nabla_{y_2-y_1}^{y}
  \widetilde{\mathfrak a}(x_1-y_1).
\label{eq-four-points-h}
\end{align}

\medskip
\noindent
\underline{Step 1.}
For~\eqref{eq:L2-h-mixed}, the covariance is zero if $x_1=x_2$ or
$y_1=y_2$. Assume both displacements are nonzero. 
The summand estimate~\eqref{eq-desired-r-1} applies with $U$ in place
of $U^\circ$, and it gives
\begin{equation}\label{eq:L2-h-regular-part}
\bigl|\nabla_{x_2-x_1}^{x}\nabla_{y_2-y_1}^{y}
       \widetilde R_U(x_1,y_1)\bigr|
\lesssim 1\wedge
\frac{|x_2-x_1|\,|y_2-y_1|}
     {\prod_{i,j=1}^{2}\ell_U(x_i,y_j)^{1/2}}.
\end{equation}
Thus the potential-kernel expansion~\eqref{eq_poten_asp} gives
\begin{align*}
\bigl|\nabla_{x_2-x_1}^{x}\nabla_{y_2-y_1}^{y}
 \widetilde{\mathfrak a}(x_1-y_1)\bigr| 
 \lesssim \sum_{i,j=1}^{2}\frac{1}{(1\vee|x_i-y_j|)^2}
\lesssim
1\wedge\frac{|x_2-x_1|\,|y_2-y_1|}
  {\prod_{i,j=1}^{2}(1\vee|x_i-y_j|)^{1/2}}.
\end{align*}
Here to justify the last inequality,  the  
calculation in~\eqref{eq-desired-r-2} gives,  for each $i,j\in\{1,2\}$,
\begin{align*}
\prod_{k,l=1}^{2}(1\vee|x_k-y_l|)^{1/2}
&\le \bigl[(1\vee|x_i-y_j|)+|x_2-x_1|\bigr]
     \bigl[(1\vee|x_i-y_j|)+|y_2-y_1|\bigr]\\
&\le 4(1\vee|x_i-y_j|)^2\,|x_2-x_1|\,|y_2-y_1|.
\end{align*}
All together we can bound
$|\nabla_{x_2-x_1}^{x}\nabla_{y_2-y_1}^{y}
\bigl[\widetilde R_U(x_1,y_1)-\widetilde{\mathfrak a}(x_1-y_1)\bigr]|$
by, up to a multiplicative constant,
\begin{align}
  1\wedge\frac{|x_2-x_1|\,|y_2-y_1|}{\prod_{i,j=1}^{2}(1\vee|x_i-y_j|)^{1/2}}
  \asymp \frac{|x_2-x_1|\,|y_2-y_1|}
  {\prod_{i,j=1}^{2}(1\vee|x_i-y_j|)^{1/2}+ |x_2-x_1|\,|y_2-y_1|}.
\label{eq:L2-h-mixed-remainder}
\end{align}

\medskip
\noindent
\underline{Step 2.} 
 To conclude \eqref{eq:L2-h-mixed}, by \eqref{eq-four-points-h} and \eqref{eq:L2-h-mixed-remainder},
it suffices to verify that   
\begin{equation}
  \frac{\sqrt{A\wedge A^{-1}}}{\prod_{i,j=1}^{2}(1\vee|x_i-y_j|)^{1/2}}
  \gtrsim \frac{1}{\prod_{i,j=1}^{2}(1\vee|x_i-y_j|)^{1/2}+ |x_2-x_1|\,|y_2-y_1|}. \label{eq:L2-h-mixed-remainder-2}
\end{equation} 
Because this implies the error in \eqref{eq:L2-h-mixed-remainder} is dominated by that in \eqref{eq:L2-h-mixed}.

Using the fact  $(\frac{a}{b} \wedge \frac{b}{a})^{-1/2}= \frac{a }{\sqrt{ab}} =   \frac{a }{\sqrt{ab}} = 1+ \frac{a - \sqrt{ab}}{\sqrt{ab}} \le 1+\frac{a-b}{\sqrt{ab}}$ for $a>b>0$, we get  
\begin{align*}
\frac{1}{\sqrt{A\wedge A^{-1}}} 
 \le 1+\frac{\bigl|\ell_U(x_1,y_1)\ell_U(x_2,y_2)  -\ell_U(x_1,y_2)\ell_U(x_2,y_1)\bigr|} {\prod_{i,j=1}^{2}\ell_U(x_i,y_j)^{1/2}} \le 1+C\frac{|x_2-x_1|\,|y_2-y_1|}  {\prod_{i,j=1}^{2}\ell_U(x_i,y_j)^{1/2}}.
\end{align*}
Here we used the estimate in \eqref{eq_ell_mLip}. Thus  
\[
\frac{\prod_{i,j=1}^{2}(1\vee|x_i-y_j|)^{1/2}}{\sqrt{A\wedge A^{-1}}}
\le  {\prod_{i,j=1}^{2}(1\vee|x_i-y_j|)^{1/2}+ C |x_2-x_1|\,|y_2-y_1|}. 
\] 
This proves \eqref{eq:L2-h-mixed-remainder-2}, and hence \eqref{eq:L2-h-mixed}.

\medskip
\noindent
\underline{Step 3.}
For distinct $x,y\in U$, take $(x_1,x_2,y_1,y_2)=(x,y,x,y)$
in~\eqref{eq-four-points-h}. Since $\widetilde{\mathfrak a}$ is even
and $\widetilde{\mathfrak a}(0)=0$, we can write $\E\bigl[(h_x^U-h_y^U)^2\bigr]
$ as
\begin{equation}\label{eq:L2-h-diagonal-identity}
g\log\frac{|x-y|^2\ell_U(x,x)\ell_U(y,y)}{\ell_U(x,y)^2}
 +2\widetilde{\mathfrak a}(x-y)
 +\nabla_{y-x}^{x}\nabla_{y-x}^{y}\widetilde R_U(x,x).
\end{equation}

From~\eqref{eq_poten_asp}, we have 
$\widetilde{\mathfrak a}(x-y)=C_{\mathfrak a}+O(|x-y|^{-2})$.  
Using 
\eqref{eq:L2-h-regular-part}, we get 
\begin{align*}
\bigl|\nabla_{y-x}^{x}\nabla_{y-x}^{y}\widetilde R_U(x,x)\bigr|
 \lesssim 1\wedge
\frac{|x-y|^2}{\ell_U(x,y)\sqrt{\ell_U(x,x)\ell_U(y,y)}} 
 \le 1\wedge\frac{|x-y|^2}{\rho_U(x)\rho_U(y)}
\le\frac{2|x-y|^2}{\ell_U(x,y)^2}.
\end{align*} 
The  estimate \eqref{eq_ell-to-rho} in the proof of~\eqref{eq:L2-phi-variance} gives
$
0\le \log\frac{\ell_U(x,x)\ell_U(y,y)}{\rho_U(x)\rho_U(y)}
\lesssim  \frac{ |x-y|^2}{\ell_U(x,y)^2}$. Plugging all these bounds  
into \eqref{eq:L2-h-diagonal-identity} proves~\eqref{eq:L2-h-variance}.
\end{proof}

\appendix

\section{Proof of the remaining lemmas in Section \ref{sec:prelim}}
\label{sec:standard}

\begin{proof}[Proof of Lemma~\ref{lem:discrete-continuous-distance}]
  We first prove (i). 
Fix $x\in V_N$ and choose $w\in\partial \mathsf V$ with $|\frac{x}{N}-w|= \rho_{\mathsf V}(x/N)$.
For all large $N$, the uniform exterior ball radius of $\mathsf V$ is at least
$4/N$, so there is an open disk $\mathsf D(v,4/N)\subset \mathsf{V}^c$ and  $|w-v|=4/N$.
Let $\frac{y}{N}$ be the site in the lattice $\frac{1}{N} \mathbb{Z}^2$ closest to $v$. Then we have  $|\frac{y}{N}-v| < \frac{1}{N}$. Thus $y\in V_N^c$ and $|\frac{y}{N}-w|< \frac{5}{N}$. Since
$V_N^c\subset(N\mathsf V)^c$, we obtain
\[
 N\rho_{\mathsf V}(x/N)\le\rho_{V_N}(x)\le |x-y| \le |x-Nw|+|y-Nw| 
  \le N\rho_{\mathsf V}(x/N)+5, 
\]
as required in \eqref{eq:disc-cont-additive}. 

To prove  \eqref{eq:disc-cont-interior}, since we have \eqref{eq:disc-cont-additive} and  $\min_{x \in {V}_N^{\circ}} \rho_{V_{N}}(x)\ge \sqrt{2}$,  it suffices to verify that $ N\rho_{\mathsf V}(x/N) \ge c>0$ for all $x \in {V}_N^{\circ}$.  
Now we choose the unit vector $e \in \{(\pm1,0),(0,\pm1)\}$ closest to $\frac{v-w}{|v-w|}$. Since $x\in V_N^\circ$,  we have  $x+e \in V_N$  
so that $\frac{x+e}{N} \notin \mathsf D(v,\frac{4}{N})$. The triangle inequality gives
\[
 \rho_{\mathsf V}(x/N) 
  = \Big|\frac{x}{N}-w\Big|= \Big|\frac{x+e}{N}-v-\Big(w+\frac{e}{N}-v\Big)\Big|
  \ge  \frac{4}{N} -  \Bigl|w+\frac{e}{N}-v\Bigr|.
\]
Since $|v-w|=4/N$,  by the choice of $e$, we must have
$e\cdot(v-w)\ge |v-w|/\sqrt{2}\ge 2/N$. Thus we get 
\[
 \Big|w+\frac{e}{N}-v\Big|^2
  = |v-w|^2+\frac{1}{N^2}-\frac{2}{N}\,e\cdot(v-w)
  \le \frac{13}{N^2}.
\]
This gives  $ N\rho_{\mathsf V}(x/N) \ge c$.
By~\eqref{eq:disc-cont-additive}, we get 
$\rho_{V_N}(x)\le N\rho_{\mathsf V}(x/N)+5
\le C N\rho_{\mathsf V}(x/N)$, which implies \eqref{eq:disc-cont-interior}.

\medskip
\noindent
\underline{Step 1.} 
  We now prove (ii). 
We first prove that, for all $u\in\mathbb R^2$ and $r,s\ge1$,
\begin{equation}
  |D(u,r)\cap(V_{N,s}\setminus V_{N,s+1})|
  \le Cr.
  \label{eq:layer-width-one}
\end{equation} 
For each of the four directions $e \in\{(\pm1,0),(0,\pm1)\}$,
the disk $\mathsf D(u,r)$ meets at most $2r+1$ lattice lines
parallel to $e$. We thus begin with bounding the number of sites lines in $I \cap (V_{N,s}\setminus V_{N,s+1})$,  where $I$ is a segment on a lattice line pointing
towards  $V_{N}^{c}$.

 For each $x\in V_{N,s}\setminus V_{N,s+1}$, put
$y_x\in V_N^c$ satisfying $|x-y_x|=\rho_{V_N}(x)$. Choose
$e_x\in\{(\pm1,0),(0,\pm1)\}$ pointing as closely as possible
towards $y_x$. Then
$  (y_x-x)\cdot e_x
  \ge \frac{|y_x-x|}{\sqrt2}
  \ge \frac{s}{2}.$ 
We claim that for $I=\{x,x+e_{x},\dots,x+ \lfloor \frac{s}{2} \rfloor e_{x}\}$, we have  $| I \cap (V_{N,s}\setminus V_{N,s+1}) | \le 8 $. 
To see this, let $x+m e_{x}$ be the last site in $V_{N,s} \setminus V_{N,s+1}$.  On the one hand, we have  $  |x-y_x|<s+1 $, $ |x+me_{x}-y_x|\ge\rho_{V_N}(x+me_{x})\ge s$ so that 
\[  |x-y_x|^2-|x+me-y_x|^2 \le 2s+1.
\]
On the other hand, moving towards $y_x$ decreases the squared
distance by at least $ms/2$:
\[ 
  |x-y_x|^2-|x+me_{x}-y_x|^2 = m\bigl(2(y_x-x)\cdot e_{x}-m\bigr) \ge m (s-m) \ge {ms}/{2} .
\]
Thus $m\le 4+2/s\le6$. This proves  $| I \cap (V_{N,s}\setminus V_{N,s+1}) | \le 8 $.

\begin{figure}[tbp]
  \centering
  \includegraphics{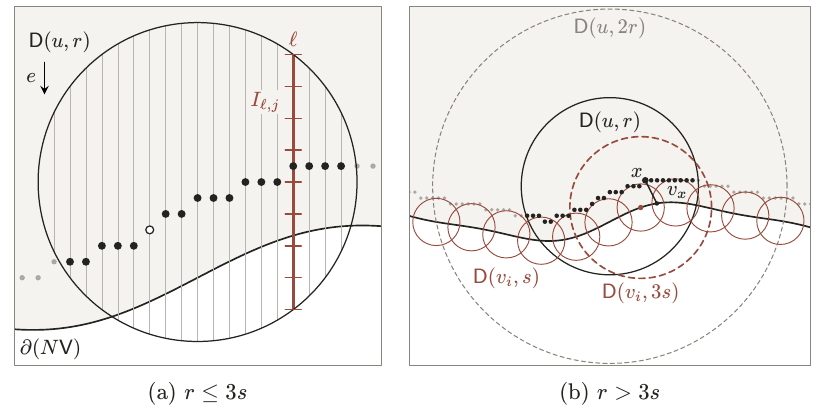}
  \caption{The two cases in the proof of~\eqref{eq:layer-width-one}; dots are sites of
  $V_{N,s}\setminus V_{N,s+1}$.
  (a)~$r\le3s$: segments $I_{\ell,j}$ of length $s/2$ on a line $\ell\parallel e$;
  filled dots have $e_x=e$.
  (b)~$r>3s$: the disks $\mathsf D(v_i,s)$ cover the boundary, so the disks
  $\mathsf D(v_i,3s)$ cover the layer.}
  \label{fig:layer-cover}
\end{figure}

Suppose first that $r\le3s$ (Figure~\ref{fig:layer-cover}(a)). Fix
$e\in\{(\pm1,0),(0,\pm1)\}$. There are at most $2r+1$
lattice lines $\ell$ parallel to $e$ intersecting with $\mathsf D(u,r)$.
For each such line, since
$ |\ell\cap\mathsf D(u,r)|\le2r\le6s$, 
we can choose segments $I_{\ell,1},\dots,I_{\ell,12}\subset\ell$
such that
$  \ell\cap\mathsf D(u,r)
  \subset\bigcup_{j=1}^{12}I_{\ell,j}$ and $|I_{\ell,j}|\le s/2$. 
The preceding bound on each segment gives
 \begin{align}
 & |\{x\in D(u,r)\cap(V_{N,s}\setminus V_{N,s+1}):e_x=e\}|\\
  & \le
 \sum_{\substack{\ell\parallel e\\
 \ell\cap\mathsf D(u,r)\ne\varnothing}}
    \sum_{j \le 12 }
  | \{x\in I_{\ell,j}\cap(V_{N,s}\setminus V_{N,s+1}):e_x=e\} |  \le(2r+1)\cdot12\cdot 8, 
 \end{align}  
where the outer sum runs over lattice lines. Hence $  |D(u,r)\cap(V_{N,s}\setminus V_{N,s+1})| \le   Cr$.

\medskip
\noindent
\underline{Step 2.} 
Now suppose that $r>3s$ (Figure~\ref{fig:layer-cover}(b)). We reduce this to the preceding case, by claiming that there exists points $(v_{i} : i \le K)$ such that $\cup_{i=1}^{K} D(v_i,3s)$ covers
$D(u,r)\cap(V_{N,s}\setminus V_{N,s+1})$ and $K \le C \frac{r}{s}$.   
Applying the preceding conclusion then gives
\[ 
 |D(u,r)\cap(V_{N,s}\setminus V_{N,s+1})|
  \le
 \sum_{i=1}^K
  |D(v_i,3s)\cap(V_{N,s}\setminus V_{N,s+1})| \le KCs \lesssim r. 
\]

 It remains to construct the covering. For each $x\in D(u,r)\cap(V_{N,s}\setminus V_{N,s+1})$, there is  $v_x\in  \partial(N\mathsf V)$ lying on the segment $[x,y_x]$ in $\mathbb{R}^2$. Then
$ |x-v_x|\le|x-y_x|\le s+1\le2s$, and $|v_{x}-u| \le |v_x-x|+|x-u| \le r+2s \le 2r$. 
In other words, $x$ is contained in $\mathsf{D}(v, 2s)$ with some $v \in \partial(N \mathsf{V}) \cap \mathsf{D}(u,2r)$.  
It therefore suffices to find points $v_1,\dots,v_K$ such that 
\begin{equation}
    \partial(N\mathsf V)\cap\mathsf D(u,2r)
    \subset\bigcup_{i=1}^K\mathsf D(v_i,s),
    \qquad K\le Cr/s . \label{eq:bnd-cover}
\end{equation} 
Then, for that $v_{x}$ we can find $v_i$ with  $|v_x-v_i|<s$, which  implies
$|x-v_i|\le|x-v_x|+|v_x-v_i|<3s$, gives the required covering.

We construct  \eqref{eq:bnd-cover}. 
 By compactness, choose
finitely many local graph charts
$(\mathcal O_w,\tilde{\mathsf Q},\gamma)$
from Definition~\ref{def:Lip} whose neighborhoods cover
$\partial\mathsf V$. 
Fix one such representation.
For $t,t'\in(-l,l)$, with $ C_{\gamma}:=\sqrt{1+\mathrm{Lip}(\gamma)^2}$ we have  
\begin{equation}
   \bigl| 
       \mathcal O_w^{-1}(t,\gamma(t))
      - \mathcal O_w^{-1}(t',\gamma(t'))
   \bigr|
    \le C_{\gamma} \,|t-t'|. \label{eq-lip-apdx-1}
\end{equation} 
For every 
$z\in\partial(N\mathsf V)\cap
N\mathcal O_w^{-1}(\tilde{\mathsf Q})\cap\mathsf D(u,2r)$, the first local coordinate of $\frac{z}{N}$ satisfies 
$  |(\mathcal O_w(z/N))_1-(\mathcal O_w(u/N))_1 |
  \le\frac{|z-u|}{N}<\frac{2r}{N}.$  
  We thus  partition this interval 
$ (  (\mathcal O_w(u/N))_1-\frac{2r}{N}, (\mathcal O_w(u/N))_1+\frac{2r}{N} )\cap(-l,l)$, with length at most $\frac{4r}{N}$,    into at most $C' \frac{r}{s}$ 
subintervals of length at most
$ \frac{1}{2C_{\gamma}}\frac{s}{N}$. 
Choose one point $t_i$ in each subinterval and set
\[
  v_i=N\mathcal O_w^{-1}(t_i,\gamma(t_i)).
\]
For each $z\in\partial(N\mathsf V)\cap
N\mathcal O_w^{-1}(\tilde{\mathsf Q})\cap\mathsf D(u,2r)$, choose $t_i$ in the
subinterval containing $(\mathcal O_w(z/N))_1$, the first local coordinate of $\frac{z}{N}$.  From \eqref{eq-lip-apdx-1} we get  
\[
  |z-v_i|
  \le N C_{\gamma} \,
       |(\mathcal O_w(z/N))_1-t_i|
  \le s/2.
\]
Therefore, collecting the points from the finitely many local boundary charts 
and relabelling them proves \eqref{eq:bnd-cover}, and completes the proof of \eqref{eq:layer-width-one}. 

\medskip
\noindent
\underline{Step 3.} We now prove \eqref{eq:boundary-layer-ball} and \eqref{eq:boundary-layer}  using \eqref{eq:layer-width-one}. 
Let $k=\lceil R_2-R_1\rceil$ and use the inclusion
$
  V_{N,R_1}\setminus V_{N,R_2}
  \subset
  \bigcup_{j=0}^{k-1}
  \bigl(V_{N,R_1+j}\setminus V_{N,R_1+j+1}\bigr)$. 
Applying~\eqref{eq:layer-width-one} to each unit-width layer yields
\[ 
    |D(u,r)\cap(V_{N,R_1}\setminus V_{N,R_2})|
 \le C\, r \, k  \le 2 C r (R_2 -R_1),
\]
which proves~\eqref{eq:boundary-layer-ball}. Since $\mathsf V$
is bounded, $V_N\subset D(0,C N)$ for some
$C =C (\mathsf V)\ge1$. Taking $u=0$ and $r=C (\mathsf V) N$ in
\eqref{eq:boundary-layer-ball} proves~\eqref{eq:boundary-layer}.
\end{proof}

\medskip
\begin{proof}[Proof of Lemma~\ref{lem:cap-convergence}]

It suffices to prove~\eqref{eq:cap-convergence}.
Indeed, to bound $\Cap^{W_N}(V_N)$ uniformly from above,
we may, by monotonicity, enlarge $\mathsf V$ and shrink
$\mathsf W$ so that both domains are smooth.
A uniform positive lower bound follows similarly.

For large $N$, we shrink $N\mathsf V$ and enlarge $N\mathsf W$
by two lattice units.
Set
\[
  U\coloneq\{x\in\Z^2\colon\dist(x,(N\mathsf V)^c)>2\} \subset V_N \ , \
   D\coloneq\{x\in\Z^2\colon\dist(x,N\mathsf W)<2\} \supset W_N \,.
\]
We show that  
\begin{equation}
   \Cap^D(U)  \le   \Cap^{W_N}(V_N) \ ,\ \Cap^{\mathsf W}(\mathsf V) \le (1-2\delta_{N})^{-2}\Cap^D(U) \label{eq:app-cap-dc}
\end{equation}
where $\delta_{N}=C/N \in (0,1/2)$
for a suitable $C=C(\mathsf V,\mathsf W)$.  Thus the difference in~\eqref{eq:cap-convergence} is at most
$\bigl((1-2\delta_{N})^{-2}-1\bigr)\Cap^D(U)=O(N^{-1})$,
since $\Cap^D(U)\le\Cap^{\mathsf W}(\mathsf V)<\infty$.

 For the lower bound in \eqref{eq:app-cap-dc}, since $U\subset V_N\subset W_N\subset D$, \eqref{eq:cap-discrete} gives
$\Cap^{W_N}(V_N) \ge \Cap^D(U)$.
For the continuum capacity, take any $F\in\mathcal A(\mathsf V,\mathsf W)$ and set
\[
  f(x)\coloneq\int_{[0,1)^2} F\bigl((x+\theta)/N\bigr)\,\dif\theta \ , \quad  x \in \mathbb{Z}^2. 
\]
Since $|\theta|<2$, we have $f=1$ on $U$ and $f=0$ on $D^c$.
Let $e_1,e_2$ be the standard basis vectors of $\R^2$.
Applying Jensen's inequality to $f(x+e_i)-f(x)$ we get 
\[
\begin{aligned}
|f(x+e_i)-f(x)|^2
&\le\int_{[0,1)^2}
\Bigl|
F\Bigl(\frac{x+\theta+e_i}{N}\Bigr)
-F\Bigl(\frac{x+\theta}{N}\Bigr)
\Bigr|^2\dif \theta\\
&=N^2\int_{(x+[0,1)^2)/N}
|F(u+e_i/N)-F(u)|^2\,\mathrm du.
\end{aligned}
\]
Together with $
F(u+e_i/N)-F(u)
=\frac1N\int_0^1
\partial_iF(u+te_i/N) \dif t$, it yields 
\[
  8\,\Cap^D(U)\le 4\,\mathcal E(f,f)
  \le N^2\sum_{i=1}^2\int_{\R^2}|F(u+e_i/N)-F(u)|^2\,\dif u
  \le\int_{\R^2}|\nabla F|^2\,\dif u\,.
\]
Taking the infimum over $F$ gives $\Cap^D(U)\le\Cap^{\mathsf W}(\mathsf V)$.

We now prove the upper bound in \eqref{eq:app-cap-dc}. 
We need a lattice test function whose piecewise linear interpolant
is also admissible. We prove below that
\begin{equation}\label{eq:potential-boundary} 
    1-\psi^D_U(x) \le \delta_N  \text{ if }\dist(x,N\mathsf V)\le2\quad ,\quad  
    \psi^D_U(x) \le\delta_N  \text{ if }\dist(x,(N\mathsf W)^c)\le2\,. 
\end{equation}
Truncating $\psi^D_U$ to $[\delta_N,1-\delta_N]$ and rescaling to $[0,1]$, we put 
\[
  f(x)\coloneq\min\Bigl\{1,\frac{(\psi^D_U(x)-\delta_N)_+}{1-2\delta_N}\Bigr\}\,.
\]
By~\eqref{eq:potential-boundary}, we have
\[
  f(x)=1 \quad\text{if }\dist(x,N\mathsf V)\le 2 \ , \quad 
  f(x)=0 \quad\text{if }\dist(x,(N\mathsf W)^c)\le 2.
\]
In particular, $f=1$ on $V_N$ and $f=0$ on $W_N^c$. 
We extend $f$ to a continuous function $F$ on $\R^2$ by
piecewise linear interpolation. More precisely, we split each
square of $N^{-1}\Z^2$ along a diagonal and let $F$ be affine
on each resulting triangle, with $F(x/N)=f(x)$. Precisely
for $x\in\Z^2$ and $\theta\in[0,1]^2$,  
\[
  F\Bigl(\frac{x+\theta}{N}\Bigr)
  \coloneq
  (1-\theta_i)f(x)
  +(\theta_i-\theta_j)f(x+e_i)
  +\theta_j f(x+e_1+e_2),
\]
where $(i,j)=(1,2)$ if $\theta_1\ge\theta_2$
and $(i,j)=(2,1)$ otherwise.

To see that $F\in\mathcal A(\mathsf V,\mathsf W)$, note that
for any $u\in\R^2$ and any vertex $x/N$ of a square containing $u$,
we have $|x/N-u|\le\sqrt2/N$. Hence, if $u\in\mathsf V$, then
$ \dist(x,N\mathsf V)\le |x-Nu|\le\sqrt2<2$,
so that  $F=1$ at all four vertices of the square containing $u$,
and thus $F(u)=1$ by linear interpolation.
Similarly, if $\dist(u,\mathsf W^c)\le(2-\sqrt2)/N$, then  $F(u)=0$. Thus $F$ is Lipschitz with compact support
in $\mathsf W$, and hence belongs to $\mathcal A(\mathsf V,\mathsf W)$.

On each triangle, the two components of $\nabla F$ are $N$
times the increments of $f$ along its horizontal and vertical
sides.  This gives 
\[
  \int_{\R^2}|\nabla F|^2\,\dif u
  =\sum_{x\in\Z^2}\sum_{i=1}^2
  |f(x+e_i)-f(x)|^2
  =4\,\mathcal E(f,f).
\]
Since $f$ and $F$ are admissible for the discrete and continuum
capacities, respectively, and truncation does not increase
absolute increments, we obtain
\begin{align*}
  &8\max\bigl\{\Cap^{W_N}(V_N),\Cap^{\mathsf W}(\mathsf V)\bigr\}
  \le 4\,\mathcal E(f,f)\\
  &\qquad \le (1-2\delta_N)^{-2}\,4\,\mathcal E(\psi^D_U,\psi^D_U)=(1-2\delta_N)^{-2}\,8\,\Cap^D(U).
\end{align*}

It remains to prove~\eqref{eq:potential-boundary}.
As in the proof of Lemma~\ref{escape_prob_estimate},
the uniform interior ball condition ensures that, whenever
$\dist(x,N\mathsf V)\le2$, there is a lattice disk of radius
$\asymp N$ contained in $U$ and at distance $O(1)$ from $x$.
Since $\dist(x,D^c)\gtrsim N$, Lemma~\ref{lem:annulus-sur}(iii)
gives
\[
  1-\psi^D_U(x)=\P_x(\tau_{D^c}<\tau_U)\lesssim N^{-1}.
\]
The second bound follows analogously from the uniform exterior
ball condition on $\mathsf W$. This completes the proof. 
\end{proof}

\smallskip

\begin{proof}[Proof of Lemma \ref{lem_Gaussian_deviation}]
 The first assertion is a direct consequence of the main result in  \cite[Theorem 2.1]{PV18}, see Remark 2.4. (4) there. 
  
 For the second assertion,  let
$B_N^\diamond\subset D_N$ be a lattice box of side length
$\lfloor\delta N\rfloor$. 
Let $x_{*}$ minimize $h^{B_N}$ on $D_N$. Write $M_U:=\min_{x\in U}h_x^U$ for $U\in\{B_N,B_N^\diamond\}$.   We first show that  
  \[  \E[M_{B_N}] \le \E[h_{x_{*}}^{B_N}]
  \le \E[M_{B_N^\diamond}]. \]
  The first inequality is clear. For the second one, using the Gibbs--Markov decomposition, we can write $h^{B_N} = h^{B^{\diamond}_N} + \phi$  on $B_N^\diamond$, where  $h^{B_N^\diamond}$ and $\phi$ are independent.
  Let $x^{\diamond} = \argmin h^{B^{\diamond}_N}$. Then $h_{x_{*}}^{B_N}=\min_{x \in D_N} h^{B_N}_x \le M_{B_N^\diamond}+\phi_{x^{\diamond}}$. The claim follows since $x^{\diamond}$ is independent of $\phi$ so that $\E[ \phi_{x^{\diamond}}]=0$.  
  Because the side length of $B_N^\diamond$ is at least $\delta N/2$,  by \eqref{eq:center_max} and \cite[Theorem~1.2]{BZ12},
we have $\E[M_U]=-m_N+O_\delta(1)$ for both $U\in\{B_N,B_N^\diamond\}$. 
All together, we get   $\E[h_{x_{*}}^{B_N}]=-m_N+O_\delta(1)$.

We next show that  
$
\E\bigl|h_{x_{*}}^{B_N}+m_N\bigr| = O_\delta(1)$.
Indeed, since $h_{x_{*}}^{B_N}  \ge M_{B_N}   $, we have $\E[ (h_{x_{*}}^{B_N} + m_N)_{-} ] \le \E[ (M_{B_N} + m_N)_{-}  ]$.  Applying \cite[Corollary~1.2]{ding13} and \eqref{eq:center_max}, we get 
$  \E [ (M_{B_N}+m_N )^2 ] = \Var(M_{B_N}) +  ( \E[ M_{B_N}]+m_N)^2 = O(1) $. Using  $|s|= s + 2 s_{-}$ for $s \in \mathbb{R}$, we therefore get 
 \begin{equation}
  \E\bigl|h_{x_{*}}^{B_N}+m_N\bigr|\le   \E [h_{x_{*}}^{B_N}+m_N] + 2  \E [(h_{x_{*}}^{B_N}+m_N)_{-}] = O_\delta(1) 
 \end{equation}
as claimed. Using the fact $|\mathrm{Med}(Y)| \le 2 \E[|Y|]$ for any random variable $Y$, we get 
\begin{equation}
 |\mathrm{Med}( h_{x_{*}}^{B_N})+m_N| \le 2 \E\bigl|h_{x_{*}}^{B_N}+m_N\bigr| \le  C_\delta  . 
\end{equation}   
Also we have 
$ \E\bigl|h_{x_{*}}^{B_N}-\mathrm{Med}[h_{x_{*}}^{B_N}]\bigr| \le \E\bigl|h_{x_{*}}^{B_N}+m_N\bigr|
+|\mathrm{Med}( h_{x_{*}}^{B_N})+m_N| \le  C_\delta$.  For $t > 2  C_\delta$,  applying the first assertion in this Lemma to   $(h^{B_N}_x: x \in  D_N)$, with the concave function $f(\xi)=\min_{i=1}^{n} \xi_i$   gives
\[
  \P\bigl(h_{x_{*}}^{B_N}+m_N\ge t\bigr)
  \le \P\bigl(h_{x_{*}}^{B_N}-\mathrm{Med}[h_{x_{*}}^{B_N}]
              >t/2\bigr)
  \le \frac{1}{2} \exp\bigl(- c_\delta t^2 \bigr).
\]
After adjusting the constants, we obtain
$\P(h_{x_{*}}^{B_N}+m_N\ge t)\le  C_\delta e^{- c_\delta t^2}$ for all $t\ge0$. This completes the proof.  
\end{proof}

\begin{proof}[Proof of Lemma \ref{lem:dudley}]
\noindent\emph{(i).}
Equip $D$ with the intrinsic metric of $\xi$,
$ d_{\xi}(x,y) := \E\bigl[|\xi_x - \xi_y|^2\bigr]^{1/2} $ for all $ x,y \in D$. Then 
 \eqref{eq:dudley-increment} read as 
\begin{equation}
\label{eq:dudley-metric}
  d_{\xi}(x,y) \le K \Bigl(\frac{|x-y|}{\diam(D)}\Bigr)^{\alpha},
  \qquad x,y \in D.
\end{equation}
For $\varepsilon>0$, let $N(D,d_{\xi},\varepsilon)$ denote the smallest
cardinality of a $\epsilon$-net $S\subset D$, that is  every $x\in D$ satisfies
$d_{\xi}(x,z)\le\varepsilon$ for some $z\in S$.
Dudley's entropy bound (see, e.g., \cite[Theorem~8.1.3]{Vershynin2018}) gives
\begin{equation}
\label{eq:dudley-integral}
  \E\Bigl[\max_{x\in D}\xi_x\Bigr]
  \le C\int_0^\infty\sqrt{\log N(D,d_{\xi},\varepsilon)}\,\dif\varepsilon.
\end{equation}

To bound the integral in \eqref{eq:dudley-integral}, note that \eqref{eq:dudley-metric}
implies $N(D,d_{\xi},\varepsilon)=1$ for $\varepsilon\ge K$.
For $0<\varepsilon<K$, set
$ r_{\varepsilon}:= \diam(D)(\frac{\varepsilon}{K})^{1/\alpha} $.
The Euclidean covering number satisfies
$N(D,d_{\mathrm{Euc}},r_{\varepsilon})\le C(\diam(D)/r_{\varepsilon})^2$.
For $x,z\in D$, \eqref{eq:dudley-metric} gives
\[
  |x-z|\le r_{\varepsilon}
  \quad\Longrightarrow\quad
  d_{\xi}(x,z)
  \le K\Bigl(\frac{r_{\varepsilon}}{\diam(D)}\Bigr)^\alpha
  =\varepsilon.
\]
Thus every Euclidean $r_{\varepsilon}$-net of $D$ is an
$\varepsilon$-net for $d_{\xi}$, and
\[
  N(D,d_{\xi},\varepsilon)
  \le N(D,d_{\mathrm{Euc}},r_{\varepsilon})
  \le C\Bigl(\frac{K}{\varepsilon}\Bigr)^{2/\alpha}.
\]
Substituting this into \eqref{eq:dudley-integral}
and setting $\varepsilon=K t $, we obtain
\begin{equation}
\label{eq:dudley-max}
  \E\Bigl[\max_{x\in D}\xi_x\Bigr]
  \le CK\int_0^1\sqrt{1+\frac{2}{\alpha}\log(1/ t )}\,\dif  t 
  \le C_\alpha K,
\end{equation}
since the integral in \eqref{eq:dudley-max} is finite for every $\alpha>0$.
This proves part (i).

\smallskip
\noindent\emph{(ii).}
Assume $\max_{x\in D}\Var(\xi_x)\le M$.
The Borell--TIS inequality (see, e.g., \cite[Theorem~2.1.1]{AdlerTaylor2007}), together with
\eqref{eq:dudley-max}, gives, for every $t>0$,  
\begin{equation}
\label{eq:dudley-tail}
  \P\Bigl(\max_{x\in D}\xi_x>t\Bigr)
  \le\exp\Bigl(-\frac{(t-C_\alpha K)_+^2}{2M}\Bigr).
\end{equation}
The inequality $(t-C_\alpha K)_+^2\ge t^2/2-C_\alpha^2K^2$  yields
the second bound in \eqref{eq:Dudley-Borel-TIS}, proving (ii).

\smallskip
\noindent\emph{(iii).}
Fix $\lambda>0$, and let $\mathsf Q$ be a closed square of side length
$\diam(D)$ containing $D$.
Choose an integer $
  \ell \ge\sqrt{2}\max\bigl\{1,((C_\alpha+\sqrt{2\log4})/\lambda)^{1/\alpha}\bigr\}$
depending only on $\lambda,\alpha$, and partition $\mathsf Q$ into $\ell^2$
squares $(\mathsf Q_i:1\le i\le\ell^2)$ of side length $\diam(D)/\ell$,
assigning shared boundaries to one adjacent square.
For each index $i$ satisfying $D\cap\mathsf Q_i\ne\varnothing$, choose
$z_i\in D\cap\mathsf Q_i$.
Then 
 \begin{equation}
\bigcap_{i:D\cap\mathsf Q_i\ne\varnothing } \bigl\{ 
  |\xi_{z_i}| \le \lambda\sqrt{M},
 \max_{x\in D\cap\mathsf Q_i}|\xi_x-\xi_{z_i}| \le \lambda K \bigr\} \subset \bigl\{\max_{x\in D}|\xi_x| \le \lambda (K+\sqrt{M})\bigr\} . \label{eq-xi-sufficient-cond}
 \end{equation} 

Fix one such square $\mathsf Q_i$. We show that, by our choice of $\ell$, we have
\[
  \P\Bigl(\max_{x\in D\cap\mathsf Q_{i} }|\xi_x-\xi_{z_{i}  }|
          > \lambda K\Bigr)
  \le\frac12.
\]
If $D\cap\mathsf Q_i$ is a singleton, then
$\max_{x\in D\cap\mathsf Q_i}|\xi_x-\xi_{z_i}|=0$.
Otherwise, let $\xi'_x:=\xi_x-\xi_{z_i}$ for $x\in D\cap\mathsf Q_i$.
The process $(\xi'_x)_{x\in D\cap\mathsf Q_i}$ is centered Gaussian.
By \eqref{eq:dudley-metric} and
$\diam(D\cap\mathsf Q_i)\le\sqrt2\diam(D)/\ell$, for all
$x,y\in D\cap\mathsf Q_i$ we have
\[
  \E\bigl[|\xi'_x-\xi'_y|^2\bigr]^{1/2}
  =d_\xi(x,y)
  \le K\Bigl(\frac{\sqrt2}{\ell}\Bigr)^\alpha
       \Bigl(\frac{|x-y|}{\diam(D\cap\mathsf Q_i)}\Bigr)^\alpha.
\]
Moreover, 
$ \max_{x\in D\cap\mathsf Q_i}\Var(\xi'_x)
  =\max_{x\in D\cap\mathsf Q_i}d_\xi(x,z_i)^2
  \le K^2 (\frac{\sqrt2}{\ell} )^{2\alpha}$. 
The same increment and variance bounds hold for $-\xi'$.
Applying part (ii) to both $\xi',-\xi'$ gives 
\begin{align*}
  \P\Bigl(\max_{x\in D\cap\mathsf Q_i} |\xi_x-\xi_{z_i}|>\lambda K\Bigr) &\le
    \P\Bigl(\max_{x\in D\cap\mathsf Q_i}\xi'_x>\lambda K\Bigr)
    +\P\Bigl(\max_{x\in D\cap\mathsf Q_i}(-\xi'_x)>\lambda K\Bigr)\\
  & \le 2\exp\Big\{-\frac12
      \Big[\lambda\Bigl(\frac{\ell}{\sqrt2}\Bigr)^\alpha
  - C_\alpha\Big]_+^2\Big\}
    \le\frac12,
\end{align*}
where the last inequality follows from the choice of $\ell$. 
Also, $\Var(\xi_{z_i})\le M$ implies
\[
  \P\bigl(|\xi_{z_i}|\le\lambda\sqrt M\bigr)
  \ge\frac{1}{\sqrt{2\pi}}\int_{-\lambda}^{\lambda}e^{-u^2/2}\,\dif u.
\]
All representatives $\xi_{z_i}$ and differences $\xi_x-\xi_{z_i}$
are jointly  Gaussian. Applying the Gaussian correlation inequality (Lemma~\ref{lem:GCI}) to~\eqref{eq-xi-sufficient-cond}, we obtain
\begin{align}
  \P\Bigl(\max_{x\in D}|\xi_x|\le\lambda(K+\sqrt M)\Bigr) &\ge\prod_{i:\,D\cap\mathsf Q_i\ne\varnothing}
    \bigg[\P\bigl(|\xi_{z_i}|\le\lambda\sqrt M\bigr)
    \P\Bigl(\max_{x\in D\cap\mathsf Q_i}|\xi_x-\xi_{z_i}| \le\lambda K\Bigr)\bigg]\\
  &\quad\ge\left(\frac{1}{2\sqrt{2\pi}}
 \int_{-\lambda}^{\lambda}e^{-u^2/2}\,\dif u\right)^{\ell^2}>0 . 
\end{align} 
Since $\ell$ depends only on $\lambda,\alpha$,  this gives the
required constant $c(\lambda,\alpha)>0$, and completes the proof. 
\end{proof}



The following versions of the Holley and FKG inequalities follow
from \cite[Theorem~6 and equations~(1.1)--(1.5)]{Kem77}.
\begin{lemma}[FKG inequalities]
\label{lem:holley-fkg}
Let $V$ be finite. For $\xi,\eta\in\mathbb R^V$, write $\xi\wedge\eta$ and
$\xi\vee\eta$ for their coordinatewise minimum and maximum.
 Let $\mu$ be a probability measure on $\mathbb R^V$ with
Lebesgue density proportional to $\rho$. Suppose that, for all
$\xi,\eta\in\mathbb R^V$, 
\begin{equation}
    \rho(\xi)\rho(\eta)
    \le \rho(\xi\wedge\eta)\rho(\xi\vee\eta).\label{eq:FKG-lattice-cond}
\end{equation} 
Then for any (coordinatewise) increasing Borel functions $F,G$, we have 
\[ \int FG\,d\mu
  \ge  (\int F\,d\mu ) (\int G\,d\mu ) \]
whenever $F,G,FG$ are integrable under $\mu$. 
\end{lemma}

\begin{proof}[Proof of Lemma~\ref{lem:monotone-boundary-value}]
Given the boundary values $f$, let $\rho_{f}$ be the density of $h^{V,f}|_V$, that is $  \P (h^{V,f}|_V\in\dif\xi ) = \rho_{f}(\xi) \dif \xi $.  
By definition \ref{def:GFF}, there is a constant $Z_{f} \in \mathbb{R}$ such that 
\begin{equation}
  \log \rho_{f}(\xi)
   = Z_{f}
   -\frac12\sum_{x\in V}\xi_x^2
      +\frac{1}{4} \sum_{\substack{\{x,y\}\subset V\\x\sim y}}\xi_x\xi_y
      +\frac{1}{4}  \sum_{x\in V} \xi_x\sum_{\substack{y\sim x\\y\notin V}}  f(y) \quad \text{ for }  \xi \in \mathbb{R}^{V}. \label{eq:density-h-bnd-f}
\end{equation}

We now verify that FKG lattice condition \eqref{eq:FKG-lattice-cond} for this density $\rho_{f}$. Note that   at each $x\in V$, we have 
\begin{equation}\label{eq:fkg-site-identities}
  (\xi\wedge\eta)_x^2+(\xi\vee\eta)_x^2=\xi_x^2+\eta_x^2  \quad \text{ and } \quad  (\xi\wedge\eta)_x +(\xi\vee\eta)_x =\xi_x +\eta_x .
\end{equation}
For each edge $\{x,y\}$ in $V$, the two-term rearrangement inequality ($ac+bd \ge ad+bc$ for all $a \le b $ and $c \le d$) gives
\begin{equation}\label{eq:fkg-edge-rearrangement}
  \xi_x\xi_y+\eta_x\eta_y
  \le (\xi\wedge\eta)_x(\xi\wedge\eta)_y
     +(\xi\vee\eta)_x(\xi\vee\eta)_y.
\end{equation}
Applying \eqref{eq:fkg-site-identities}  and
\eqref{eq:fkg-edge-rearrangement} gives  
$\log\rho_f(\xi)+\log\rho_f(\eta) \le \log\rho_f(\xi \wedge \eta)+\log\rho_f(\xi \vee \eta)$, which  implies 
\eqref{eq:FKG-lattice-cond}.

The density of $h^{V,f}$ on $V$ conditioned on $h^{V,f}\ge\ell$ on $U$
is proportional to $\rho_f(\xi)\mathbf 1_{\{\xi\ge\ell\text{ on }U\}}$.
The indicators satisfy
\[
  \mathbf 1_{\{\xi\ge\ell\text{ on }U\}}
  \mathbf 1_{\{\eta\ge\ell\text{ on }U\}}
  =
  \mathbf 1_{\{\xi\wedge\eta\ge\ell\text{ on }U\}}
  \mathbf 1_{\{\xi\vee\eta\ge\ell\text{ on }U\}},
\]
since both sides equal $\mathbf 1_{\{\xi\wedge\eta\ge\ell\text{ on }U\}}$. 
Combining this identity with the FKG lattice condition \eqref{eq:FKG-lattice-cond} for $\rho_f$,  proves that $ \rho_f(\xi)\mathbf 1_{\{\xi\ge\ell\text{ on }U\}}$ satisfy 
\eqref{eq:FKG-lattice-cond}.  Hence
Lemma~\ref{lem:holley-fkg} applies to the conditioned field $h^{V,f}\ge\ell \mid \{ h^{V,f}\ge\ell  \text{ on } U \}$.

We now prove assertions (i), (ii). Note that it is enough to show them for bounded $F$.

For part (i), applying Lemma \ref{lem:holley-fkg} 
to the field  $h^V$ conditionally on $h^V\ge\ell$ on $U$, with increasing functions 
$F$ and $\xi \mapsto \mathbf 1_{\{\xi\ge\ell'\text{ on }U'\}}$   gives
\begin{align*} \E\bigl[F(h^V)\bigm|h^V\ge\ell'\text{ on }U'\bigr] &=  \frac{ \E\bigl[F(h^V)\mathbf 1_{\{h^V\ge\ell'\text{ on }U'\}}  \bigm|h^V\ge\ell\text{ on }U\bigr]}{   \P\bigl(h^V\ge\ell'\text{ on }U'\bigm|h^V\ge\ell\text{ on }U\bigr).} \\
 & \ge \E\bigl[F(h^V)\bigm|h^V\ge\ell\text{ on }U\bigr]. 
\end{align*} 
Here the equality holds because $U\subset U'$ and $\ell\le\ell'$ on $U$ imply
$\{h^V\ge\ell'\text{ on }U'\}\subset\{h^V\ge\ell\text{ on }U\}$. This proves part (i).

For part (ii), by the definition of conditional expectation, we have 
\begin{align*}
 &\E\bigl[F(h^{V,g})\bigm|h^{V,g}\ge\ell\text{ on }U\bigr] 
   =
  \frac{
    \int F(\xi)\rho_g(\xi) \ind{\xi \ge \ell \text{ on } U }\,\dif\xi}
       {
    \int \rho_g(\xi)\ind{\xi \ge \ell \text{ on } U }\,\dif\xi}\\
  & \qquad =
  \frac{
    \int
    F(\xi)\frac{\rho_g(\xi)}{\rho_f(\xi)}\rho_f(\xi)\ind{\xi \ge \ell \text{ on } U }\,\dif\xi}
       {
    \int
    \frac{\rho_g(\xi)}{\rho_f(\xi)}\rho_f(\xi)\ind{\xi \ge \ell \text{ on } U }\,\dif\xi} =
  \frac{\E\bigl[F(h^{V,f})(\frac{\rho_{g}}{\rho_{f}})(h^{V,f})
  \bigm|h^{V,f}\ge \ell \text{ on }U\bigr]}
  {\E\bigl[(\frac{\rho_{g}}{\rho_{f}})(h^{V,f})
    \bigm|h^{V,f}\ge \ell \text{ on }U\bigr]}.
\end{align*}
The last equality follows by dividing both integrals by
$\P(h^{V,f}\ge \ell \text{ on }U)$. Using  
the  expression\eqref{eq:density-h-bnd-f}, we get 
\[
  \frac{\rho_g(\xi)}{\rho_f(\xi)}\propto
  \exp\biggl\{\frac{1}{4} \sum_{x\in V}\xi_x
    \sum_{\substack{y\sim x\\y\notin V}}\bigl(g(y)-f(y)\bigr)\biggr\}.
\]
By our assumption  $f\le g$ on $\partial_{\mathrm{out}}V$, the function $\xi \mapsto \rho_g(\xi)/\rho_f(\xi)$ is increasing. Applying Lemma~\ref{lem:holley-fkg} to 
  $h^{V,f} \mid \{ h^{V,f}\ge\ell \text{ on }  U\}$ 
with  $F$ and $\rho_g/\rho_f$ gives 
\[   \E\bigl[F(h^{V,g})\bigm|h^{V,g}\ge\ell\text{ on }U\bigr]   \ge \E\bigl[F(h^{V,f})\bigm|h^{V,f}\ge\ell\text{ on }U\bigr],\] 
as required in  (ii). 
\end{proof}

\begin{proof}[Proof of Lemma~\ref{lem:hard-wall-domain-monotonicity}]
It suffices by truncation to consider bounded $F$.
For $D=V,V'$, let $\rho_D$ be the density of $h^D|_U$ on $\mathbb R^U$. 
Note that  $h^D|_U$ is a centered Gaussian vector with covariance matrix $G_D|_{U\times U}$. We fist show that  
\begin{equation}
    \rho_D(\xi)\propto
    \exp\biggl\{
      -\frac12\sum_{x\in U}\xi_x^2
      +\frac12\sum_{x,y\in U}\xi_x\xi_y\,
        \P_x\bigl(\tau_U^+<\tau_{D^c},\,X_{\tau_U^+}=y\bigr)
    \biggr\}. \label{eq-density-hD-onU}
\end{equation} 
Indeed, let $\tau_U^+=\inf\{n\ge1:X_n\in U\}$. Let $Y$ denote the trace
chain on $U$ obtained by recording the successive visits of $X$ to $U$
before $\tau_{D^c}$.
For $x,y\in U$, the Green function of $Y$ is $G_D(x,y)$, since $Y$
records every visit of $X$ to $y$ before $\tau_{D^c}$. Its  
transition probabilities are
$\P_x(Y_1=y)=\P_x(\tau_U^+<\tau_{D^c},\,X_{\tau_U^+}=y)$ (see \cite[Section~3.1]{LeJan24}). Hence we get 
\[
  \bigl[(G_D|_{U\times U})^{-1}\bigr]_{xy}
  =\mathbf 1_{\{x=y\}}
   -\P_x\bigl(\tau_U^+<\tau_{D^c},\,X_{\tau_U^+}=y\bigr).
\]
This proves \eqref{eq-density-hD-onU}. 

As in the proof   of Lemma~\ref{lem:monotone-boundary-value}, we have 
\begin{equation}
   \E\bigl[F(h^{V'}|_U)\bigm|\Omega^{V'}_{U,+}\bigr]  
   =
  \frac{\E\bigl[F(h^V|_U)(\rho_{V'}/\rho_V)(h^V|_U)
   \bigm|\Omega^V_{U,+}\bigr]}  {\E\bigl[(\rho_{V'}/\rho_V)(h^V|_U)  \bigm|\Omega^V_{U,+}\bigr]}
\end{equation}
and we also proved 
the law of
$h^V$ conditioned on $\Omega^V_{U,+}$ satisfies FKG lattice condition \eqref{eq:FKG-lattice-cond}. 
It suffices to show 
 that $\rho_{V'}/\rho_V$ is increasing on $[0,\infty)^U$.  It follows from \eqref{eq-density-hD-onU} that 
\[
  \frac{\rho_{V'}(\xi)}{\rho_V(\xi)}
  \propto
  \exp\biggl\{
    \frac12\sum_{x,y\in U}\xi_x\xi_y\,
    \P_x\bigl(\tau_{V^c}<\tau_U^+<\tau_{(V')^c},\,  X_{\tau_U^+}=y\bigr)
  \biggr\}.
\]
Since probabilities are nonnegative, this yields 
 $\xi \mapsto \frac{\rho_{V'}(\xi)}{\rho_V(\xi)} $ is increasing on $[0,\infty)^U$. We complete the proof.   
\end{proof}

\section*{Acknowledgements}
The research of O.L. and H.M. was supported by ISF grants no.~2870/21 and~3782/25.
The research of H.M. was also supported by a fellowship from the Lady Davis Foundation.
The research of M.F. was supported by the Deutsche Forschungsgemeinschaft (DFG) grant DR 1096/2-1.

\begingroup
\raggedright
\bibliographystyle{alpha}
\bibliography{entropyrepulsion}
\endgroup

 \end{document}